\documentclass[11pt,a4paper]{article}
\makeatletter
\RequirePackage{fontspec}
\RequirePackage[english]{babel}
\RequirePackage{amsmath,amssymb,amsthm,mathtools,mathrsfs}
\RequirePackage{tikz-cd,booktabs,array,longtable,tabularx,enumitem,graphicx,needspace}
\RequirePackage[a4paper,top=27mm,bottom=27mm,left=30mm,right=30mm]{geometry}
\RequirePackage[titles]{tocloft}
\RequirePackage{xurl,xcolor}
\RequirePackage{csquotes}
\RequirePackage[backend=biber,style=alphabetic,maxbibnames=99,doi=false,url=false]{biblatex}
\definecolor{paperblue}{HTML}{25435B}
\RequirePackage[unicode,pdfusetitle,bookmarksnumbered=true,colorlinks=true,linkcolor=paperblue,citecolor=paperblue,urlcolor=paperblue,linktoc=all]{hyperref}
\RequirePackage{bookmark}
\bookmarksetup{depth=2,open,openlevel=0}
\AtEveryBibitem{\iffieldundef{eprint}{}{\clearfield{url}}}
\DeclareFieldFormat[article,book,incollection,thesis,unpublished,misc,online]{title}{%
  \mkbibemph{\iffieldundef{doi}
    {\iffieldundef{url}{#1}{\href{\thefield{url}}{#1}}}
    {\href{https://doi.org/\thefield{doi}}{#1}}}}
\renewbibmacro*{in:}{\ifentrytype{article}{}{\printtext{\bibstring{in}\intitlepunct}}}

\AtBeginBibliography{\raggedright}
\theoremstyle{plain}
\newtheorem{theorem}{Theorem}[section]
\newtheorem{lemma}[theorem]{Lemma}
\newtheorem{proposition}[theorem]{Proposition}
\newtheorem{corollary}[theorem]{Corollary}
\theoremstyle{definition}

\newcommand*{\proofheading}[1]{%
  \par\addvspace{.5\baselineskip}%
  \noindent\textit{#1\@addpunct{.}}\par\nobreak
  \noindent\ignorespaces}
\numberwithin{equation}{section}

\newcounter{division}
\renewcommand*{\thedivision}{\Alph{division}}
\newcommand*{\toclevel@division}{0}
\renewcommand*{\@pnumwidth}{2.3em}
\renewcommand*{\@tocrmarg}{3.1em}
\newcommand*{\papertoc}{%
  \pdfbookmark[0]{\contentsname}{fullcontents}%
  \begingroup
  \let\paper@section\l@section
  \let\paper@subsection\l@subsection
  \def\l@division##1##2{%
    \par\Needspace{4\baselineskip}%
    \begingroup
    \setlength{\cftbeforesecskip}{8pt}%
    \renewcommand*{\cftsecfont}{\large\bfseries}%
    \renewcommand*{\cftsecaftersnum}{.}%
    \paper@section{##1}{##2}%
    \endgroup}%
  \def\l@section##1##2{%
    \par\Needspace{2.2\baselineskip}%
    \paper@section{##1}{##2}}%
  \def\l@subsection##1##2{%
    \par\nobreak
    \begingroup\small\paper@subsection{##1}{##2}\endgroup}%
  \tableofcontents
  \endgroup
  \clearpage}
\defbibheading{combined}[\refname]{%
  \section*{#1}\addcontentsline{toc}{division}{#1}}
\newcommand*{\divisionbreak}{\par\addvspace{2\baselineskip}}
\newcommand*{\division}[1]{%
  \par\Needspace{12\baselineskip}%
  \refstepcounter{division}\def\@currentlabelname{#1}%
  \addcontentsline{toc}{division}{\protect\numberline{\thedivision}#1}%
  {\noindent\LARGE\bfseries\raggedright
    \thedivision.\enspace#1\par}\nobreak}
\allowdisplaybreaks[2]
\makeatother
\title{Homogeneity of Convex\\Rationally Connected Varieties}
\author{%
  Tianshu Jiang\thanks{Nanjing University, \href{mailto:jts2026@nju.edu.cn}{\nolinkurl{jts2026@nju.edu.cn}}}%
  \hspace{5em}%
  Jiayu Li\thanks{Nanjing University, \href{mailto:jiayuli@nju.edu.cn}{\nolinkurl{jiayuli@nju.edu.cn}}}}
\date{}
\hypersetup{pdftitle={Homogeneity of Convex Rationally Connected Varieties},
pdfauthor={Tianshu Jiang, Jiayu Li},
pdfsubject={Convexity, rational connectedness and rational homogeneous spaces}}
\begin{document}
\providecommand{\PP}{\mathbb P}
\providecommand{\Q}{\mathbb Q}
\providecommand{\C}{\mathbb C}
\providecommand{\Z}{\mathbb Z}
\providecommand{\R}{\mathbb R}
\providecommand{\OO}{\mathcal O}
\providecommand{\LL}{\mathscr L}
\providecommand{\one}{\mathbb P^1}
\providecommand{\dd}{\mathrm{d}}
\providecommand{\CP}{\mathsf{CP}}
\providecommand{\NE}{\overline{\operatorname{NE}}}
\providecommand{\st}{^{\circ}}
\providecommand{\red}{\mathrm{red}}
\providecommand{\eps}{\varepsilon}
\providecommand{\sm}{\mathscr M}
\providecommand{\su}{\mathscr U}
\providecommand{\inv}{^{-1}}
\providecommand{\sH}{\mathscr H}
\providecommand{\sL}{\mathscr L}
\providecommand{\sK}{\mathscr K}
\providecommand{\sD}{\mathscr D}
\providecommand{\sP}{\mathscr P}
\providecommand{\sE}{\mathscr E}
\providecommand{\sF}{\mathscr F}
\providecommand{\cA}{\mathcal A}
\providecommand{\cB}{\mathcal B}
\providecommand{\cC}{\mathcal C}
\providecommand{\cD}{\mathcal D}
\providecommand{\cE}{\mathcal E}
\providecommand{\cF}{\mathcal F}
\providecommand{\cG}{\mathcal G}
\providecommand{\cH}{\mathcal H}
\providecommand{\cI}{\mathcal I}
\providecommand{\cJ}{\mathcal J}
\providecommand{\cK}{\mathcal K}
\providecommand{\cL}{\mathcal L}
\providecommand{\cM}{\mathcal M}
\providecommand{\cN}{\mathcal N}
\providecommand{\cP}{\mathcal P}
\providecommand{\cQ}{\mathcal Q}
\providecommand{\cR}{\mathcal R}
\providecommand{\cS}{\mathcal S}
\providecommand{\cT}{\mathcal T}
\providecommand{\cU}{\mathcal U}
\providecommand{\cV}{\mathcal V}
\providecommand{\cW}{\mathcal W}
\providecommand{\cX}{\mathcal X}
\providecommand{\cY}{\mathcal Y}
\providecommand{\cZ}{\mathcal Z}
\providecommand{\ord}{\operatorname{ord}}
\providecommand{\tr}{\operatorname{tr}}
\providecommand{\Tr}{\operatorname{Tr}}
\providecommand{\Aut}{\operatorname{Aut}}
\providecommand{\Pic}{\operatorname{Pic}}
\providecommand{\codim}{\operatorname{codim}}
\providecommand{\Gr}{\operatorname{Gr}}
\providecommand{\LG}{\operatorname{LG}}
\providecommand{\IG}{\operatorname{IG}}
\providecommand{\OG}{\operatorname{OG}}
\providecommand{\wt}{\operatorname{wt}}
\providecommand{\ch}{\operatorname{ch}}
\providecommand{\rk}{\operatorname{rk}}
\providecommand{\supp}{\operatorname{supp}}
\providecommand{\Ker}{\operatorname{Ker}}
\providecommand{\im}{\operatorname{im}}
\providecommand{\id}{\operatorname{id}}
\providecommand{\pr}{\operatorname{pr}}
\providecommand{\Sym}{\operatorname{Sym}}
\providecommand{\GL}{\operatorname{GL}}
\providecommand{\End}{\operatorname{End}}
\providecommand{\Hom}{\operatorname{Hom}}
\providecommand{\Span}{\operatorname{Span}}
\providecommand{\Spec}{\operatorname{Spec}}
\providecommand{\Proj}{\operatorname{Proj}}
\providecommand{\Ext}{\operatorname{Ext}}
\providecommand{\Tor}{\operatorname{Tor}}
\providecommand{\ev}{\operatorname{ev}}
\providecommand{\Hilb}{\operatorname{Hilb}}
\providecommand{\td}{\operatorname{td}}
\providecommand{\Picard}{\operatorname{Picard}}
\providecommand{\Ann}{\operatorname{Ann}}
\providecommand{\Endom}{\operatorname{Endom}}
\providecommand{\Gal}{\operatorname{Gal}}
\providecommand{\rad}{\operatorname{rad}}
\providecommand{\soc}{\operatorname{soc}}
\providecommand{\diag}{\operatorname{diag}}
\providecommand{\corank}{\operatorname{corank}}
\providecommand{\kerop}{\operatorname{kerop}}
\providecommand{\mult}{\operatorname{mult}}
\providecommand{\Sing}{\operatorname{Sing}}
\providecommand{\Sec}{\operatorname{Sec}}
\providecommand{\VMRT}{\operatorname{VMRT}}
\providecommand{\PGL}{\operatorname{PGL}}
\providecommand{\Lie}{\operatorname{Lie}}
\providecommand{\dtt}{\mathfrak t}
\providecommand{\dtp}{\mathbf q}
\newcommand{\doubleFl}{\operatorname{Fl}}
\maketitle
\begin{abstract}
We prove that every smooth complex projective variety that is
convex and rationally connected is a rational homogeneous space.
This answers a question of Pandharipande and implies the
Campana--Peternell conjecture for Fano manifolds with nef tangent
bundle. In Picard number one, a single unsplit covering family
of free rational curves suffices. We show that its members are
precisely the rational curves of least anticanonical degree.
We then compare the brackets of their tangent directions with
the cohomology of the space of curves through a point. In higher
Picard number, chains of free rational curves define smooth
contractions whose bases and fibres inherit convexity and
rational connectedness.
\end{abstract}
\papertoc
\section*{Introduction}
\addcontentsline{toc}{division}{Introduction}
\noindent
On a rational homogeneous space the tangent bundle is generated
by the infinitesimal action of the group. In particular, its
pullback to every rational curve is generated by global sections.
Pandharipande \cite[\S0, p.~1]{family:Pan} asked whether this
property characterizes homogeneous spaces among smooth projective
rationally connected varieties. We give an affirmative answer.

A smooth complex projective variety \(X\) is \emph{convex} if
\(H^1(\PP^1,f^*T_X)=0\) for every morphism \(f:\PP^1\to X\).
Equivalently, every such map is free. Indeed, a negative summand
of \(f^*T_X\) would contribute to first cohomology after
precomposition with a double cover of \(\PP^1\).

\medskip
\noindent\textbf{Main theorem} \textup{(Theorem~\ref{convex:main}).}
\emph{Every smooth complex projective variety that is convex and
rationally connected is a rational homogeneous space.}

\medskip
A smooth complex Fano manifold is rationally connected by
Koll\'ar, Miyaoka and Mori \cite[Theorem~0.1, p.~766]{gfrKMM}.
If its tangent bundle is nef, every rational curve is free.
The main theorem therefore implies the conjecture of Campana
and Peternell \cite[Special case~11.2, p.~185]{introCP}.

\medskip
\noindent\textbf{Corollary~\ref{direct:main}} \textup{(Campana--Peternell conjecture).}
\emph{Every smooth complex projective Fano manifold with nef
tangent bundle is a rational homogeneous space.}

\medskip
The proof starts with families of rational curves that do not
split. On a convex rationally connected variety, we choose families
whose indecomposable classes form a basis of the space of curve
classes. Subsets of these families define smooth contractions
by chains of their members. The bases and fibres are again
convex and rationally connected (Lemma~\ref{rank:contractions}).
This makes induction on dimension possible when the Picard
number is greater than one. The main part of the proof concerns
Picard number one, where this procedure gives no smaller base.

\smallskip
\noindent\textit{A single family in Picard number one.}
A \emph{beautiful family} is a proper covering component of the
normalized space of rational curves all of whose members are
free. In response to a question of Occhetta and Solá Conde
\cite[p.~2]{family:OS}, we prove the following characterization.

\medskip
\noindent\textbf{Theorem~\ref{family:main}.}
\emph{A smooth complex projective variety of Picard number one
that admits a beautiful family of rational curves is a rational
homogeneous space.}

\medskip
The degree of the family need not be prescribed.
A trace estimate gives a lift of each rational curve to the
universal family with positive relative tangent degree along
the projection to the parameter space. Changing sections on
a ruled surface then lowers the degree. This recovers all
curves of least degree from the given family
(Proposition~\ref{family:descent}). The same estimate
allows us to pass to another variety of Picard number one
with a beautiful family, of smaller dimension or of larger
pseudoindex in the same dimension (Lemma~\ref{front:variance}).

\smallskip
\noindent\textit{Two ways to measure the same bracket.}
Suppose \(\rho(X)=1\). Fix a beautiful family, now known to be minimal.
Its universal family \(\sm\xleftarrow{\pi}\su\xrightarrow{e}X\)
has two kinds of fibres. A fibre \(C\) of \(\pi\) traces one curve.
A fibre \(F\) of \(e\) parametrizes the curves through a point.
In the range left by Theorem~\ref{minimal:theorem}, write
\[
 n=\dim X,\qquad p=\dim F,\qquad -K_F=IL,\qquad
 d=2I-p>0,\qquad M=p+1-I ,
\]
where \(L\) is the tangent polarization on \(F\). The tangent
directions on \(X\) and their successive brackets generate
\(T_X\) at a general point. Let \(b_i\) be the rank added at
bracket length \(i\). A leading jet of a bracket can be measured
both on \(F\) and on \(C\). Its order enters the two estimates
with opposite signs. Eliminating the order gives
\[
          dn\le d\sum_i i b_i\le I(p+2).
\]
The useful equality is local to one term. If a single higher
jet attains the slope bound on \(F\), its coefficients yield
parallel quadrics vanishing on the directions of lines on \(F\).
This forces homogeneity of \(X\)
(Proposition~\ref{direct:bound} and Theorem~\ref{direct:rigid}).
In its absence each higher term contributes a positive integer
to the difference in the upper bound.

For a bound in the other direction we use the same family,
this time to carry classes from \(X\) to \(F\). A primitive
class of weight \(s\) on \(F\) starts a Lefschetz string of
length \(p+1-2s\). When the classes from \(X\)
reach every even string, the Euler formula applied to the
relations of \(H^*(X,\Q)\) gives a complete intersection
quotient. Its top weight is the sum of the string lengths, so
\(n\ge\dim H^{\rm ev}(F,\Q)\)
(Proposition~\ref{direct:pairs}). Thus we need to know which
strings are reached, and how long they are.

\smallskip
\noindent\textit{Parametrizations and primitive classes.}
Fix a point \(x\in X\). A minimal curve through \(x\), together
with a parametrization taking zero to \(x\), defines a point of
the double loop space of \(X\). Up to homotopy the choices of
parametrization form a circle bundle over \(F\), of Euler
class \(-L\). Its cohomology through degree \(p\) is the
primitive quotient \(W=H^*(F,\Q)/(L)\).

We use this family in two ways. Pulling the evaluation fibration
back to each sphere, we recover the original curve by counting a
single regular section. This gives injectivity on homology in the
relevant range. In the opposite direction, a model of the
ruled family with its marked section computes the pullbacks of
the primitive classes on the loop space. These are precisely the
linear images \(D_i\subset W_i\) of \(H^{2i+2}(X,\Q)\) under
divided difference, where the weight is half the cohomological
degree. Thus the \(D_i\) generate \(W\) as an algebra
(Proposition~\ref{sphere:gen}). We call a class detected when
it belongs to the linear image itself. The quantum characteristic
class is multiplicative on the double loop space, so its logarithm
has coefficients in these same linear images. The section count
identifies this logarithm with that of the normalized diagonal of
\(F\) (Proposition~\ref{sphere:log}).

The point class of \(F\) becomes a unit on inverting the quantum
parameter (Theorem~\ref{q:shift}). If \(L\) does not, the
argument ends in Theorem~\ref{nu:theorem}. For \(d=1,2\) the
polarization is always a unit by Lemma~\ref{dtwo:unit}.
In the unit case \(L=1\) gives a filtered algebra whose associated graded algebra
\(U\) recovers \(W\) on setting the parameter to zero. Only for
\(d=1\) does this last step remove a layer, the top weight \(M\).

\smallskip
\noindent\textit{Products of the first generators.}
In the presence of an intermediate weight we prove that the first
positive layer is one-dimensional and its four-point tensor
is nonzero (Proposition~\ref{lp:main}). These two statements
give a short list of possible multiplication tables. Comparing
a variation on the base with the motion of an insertion on the
fibre then restricts the products of one or two generators.
The relations on the base and the section equation over a
deformation of its cohomology give opposing bounds for the
dimension of a space of positions in \S\ref{done:section}.
When there are just two Lefschetz strings, the discriminant
of the middle intersection form imposes a further restriction.
A comparison of jets along a single curve determines the
complete tangent system in the remaining nine-dimensional case
(Theorem~\ref{high:main}).

\smallskip
\noindent\textit{Several contractions.}
In higher Picard number, induction gives homogeneous bases and
fibres. It remains to recover the total space from the different
contractions.
Section~\ref{rays:section} lifts a transitive action when a
two-ray fibre is indecomposable. In Picard number two the two
Serre symmetries and a pairing defined by Chern numbers constrain
the bases and fibres. We recover the incidence by following
neighbouring nodes in the parameter spaces of lines.

\smallskip
\noindent\textit{Finite calculations.}
For the numerical checks on generators and relations we
give the enumeration directly in \eqref{primitive:enumeration}.
Programs for the common
reductions and the induction on the Picard number are available in
the \path{direct-proof} directory of
\href{https://github.com/jiantianshu2021/cp-verification/tree/81a77094c97c86517d38c63ea905526b7fc9ce14/direct-proof}{\nolinkurl{https://github.com/jiantianshu2021/cp-verification}
(commit~\texttt{81a7709})}.
\divisionbreak
\division{The geometry of a beautiful family}
\section{Contractions and evaluation maps}\label{rank:reduction}

For \(\rho(X)=1\) we study the evaluation fibre \(F\) by moving
the mark on a member of a beautiful family. A trace bound on this family will
give chains of degree at most three on \(F\). When several curve
classes occur, its lines will lead to a second base to which
induction applies.

\subsection{Smoothness and the cohomology of a fibre}
We use the cone, contraction and base point free theorems
\cite[Theorems~1.1 and 13.1]{rankFuj}, in particular for every
face on a Fano manifold.

\begin{lemma}\label{minimal:lem:LH}
Let \(f:X\to S\) be a smooth projective morphism with connected
fibres over a smooth Fano manifold. A homogeneous basis of \(B(D)\)
on one fibre \(D\) lifts to a Leray--Hirsch basis after arbitrary
base change. Over \(\C\) the lifts may be taken by Hodge type.
\end{lemma}
\begin{proof}
Any connected finite étale cover of \(S\) is Fano, hence trivial
by multiplicativity of \(\chi(\OO)=1\). Thus the integral monodromy
modulo torsion is trivial, as it is trivial modulo every integer.
In \(E_2=H^*(S)\otimes H^*(D)\), a first nonzero differential
\(d_j\) would kill every primitive \(u\in H^v(D)\). Indeed for
a relatively ample \(L\) and \(s=\dim D\),
\(L^{s-v+1}d_ju=d_j(L^{s-v+1}u)=0\), and this power is
injective in fibre degree \(v-j+1\). Multiplicativity and hard
Lefschetz exclude such a differential. Restriction is therefore
onto, also by Hodge type, and the lifts work on all fibres.
\end{proof}

\begin{lemma}\label{q:diagonal-trace}
For a smooth projective map \(f:X\to S\) with a Leray--Hirsch basis,
let \(r\) be the fibre dimension and \(B=B(S)\). If the base has
only even cohomology, multiplication by an even class \(b\) has
relative supertrace
\[
 \operatorname{Tr}_{+/B}(b)-\operatorname{Tr}_{-/B}(b)
   =f_*\big(b\,c_r(T_f)\big).
\]
If the fibre has only even cohomology, the right side is the
ordinary relative trace, also for a base with odd cohomology.
\end{lemma}
\begin{proof}
The perfect pairing \(f_*(xy)\) has the relative diagonal as
coevaluation. Its pullback is the signed sum of products of dual
basis elements, with sign \((-1)^{\deg u}\) for \(u\), and equals
\(c_r(T_f)\) by self-intersection. Multiply by \(b\) and push down.
\end{proof}

\paragraph{Descent to a contraction.}
Let \(\varphi:Y\to B_0\) be a projective contraction with
connected fibres, \(Y\) smooth, \(B_0\) normal and \(-K_Y\)
relatively ample. For a Cartier divisor \(N\) we have
\begin{equation}\label{minimal:descent}
 N\equiv_\varphi0\ \Longrightarrow\ \OO_Y(N)\simeq\varphi^*P
                   \quad\text{for some }P\in\Pic B_0 .
\end{equation}
Indeed \(N\) is relatively nef and \(N-K_Y\) relatively ample.
With zero boundary the non-log-canonical locus is empty. Thus
\cite[Theorem~13.1, p.~763]{rankFuj} gives relative generation
of every sufficiently large multiple. Its morphism is constant
on each connected fibre by numerical triviality and descends
since \(\varphi_*\OO_Y=\OO_{B_0}\). Subtract two consecutive
multiples. In particular, for \(N=K_Y+rA\) with \(r\) a positive
integer and \(A\) relatively ample Cartier, trivializing \(P\)
on affine opens gives local adjoint contractions in the sense
of Andreatta and Wiśniewski \cite[(2.2)--(2.3)]{front:AW}.

\begin{lemma}\label{minimal:nojump}
In the setting of \eqref{minimal:descent}, suppose the general
fibre has dimension \(R-1>0\).
\begin{enumerate}
\item If \(K_Y+RA\equiv_\varphi0\) for a relatively ample
Cartier divisor \(A\), \(2R>\dim Y\) and every fibre has dimension
at most \(R\), then \(\varphi\) is equidimensional.
\item An equidimensional elementary contraction of length \(R\)
is a projective bundle.
\end{enumerate}
\end{lemma}
\begin{proof}
In (1) a fibre of dimension \(R\) would give \(2R\le\dim Y\)
by \cite[Theorem~4.1(ii) and Lemma~4.10]{front:AW} applied
locally as above. Part (2) is \cite[Theorem~1.3, p.~217]{minimal:HN}.
\end{proof}

\begin{lemma}\label{front:vertical}
In the setting of \eqref{minimal:descent}, an effective divisor
numerically trivial over \(B_0\) is the pullback of an effective
Cartier divisor. If \(\varphi\) is elementary of fibre type,
every vertical prime divisor is the pullback of a prime divisor.
In particular no divisor maps into codimension at least two,
the nonsmooth locus has codimension at least two in \(Y\), and
over a curve all fibres are integral.
\end{lemma}
\begin{proof}
Sections descend since \(\varphi_*\OO_Y=\OO_{B_0}\). In the
elementary case a vertical prime has degree zero on a general
contracted curve, hence on all. It therefore descends to a
prime divisor with multiplicity one. At its general point the
base is smooth, the map of divisors is generically smooth and a
transverse parameter pulls back with order one. This gives
smoothness in codimension one, using generic smoothness also
on horizontal divisors. Over a curve each fibre component is
then the entire scheme fibre.
\end{proof}

\subsection{Transport along a beautiful family}\label{double:operators}

A family of rational curves is a component of the normalized
space of rational curves, parametrizing birational maps from
\(\PP^1\) up to reparametrization. It is \emph{beautiful} if it
is proper, dominates the variety and every member is free.
Freeness means that the pullback of the tangent bundle to the
normalization is generated by global sections.

\begin{proposition}\label{minimal:prop:families}
Let \(X\) be smooth projective of Picard number one
with a beautiful family \(\sm\) of anticanonical degree \(s\).
Then \(X\) is Fano and the two maps
\[
                   \sm\xleftarrow{\pi}\su\xrightarrow{e} X
\]
are smooth projective surjections with connected fibres, respectively
projective lines and varieties of dimension \(s-2\).
The family is an open and closed component of the unmarked
stable map space. For any ample rational divisor \(D\) on
\(X\), the class \(\pi_*e^*D^2\) is ample on \(\sm\), and
\(\pi\) is finite on each evaluation fibre.

Conversely, if \(X\) is Fano of Picard number one and every
rational curve of least anticanonical degree is free, each
component of these curves is beautiful.
\end{proposition}
\begin{proof}
For a member \(g\), the differential and freeness give \(s\ge2\),
so \(-K_X\) is ample. At a free birational map the parametrized
space is smooth of dimension \(\dim X+s\), and evaluation at a
mark is smooth since \(H^1(g^*T_X(-1))=0\). The stabilizer is
trivial. Both spaces of unparametrized curves locally take the
same quotient by changes of parameter, which is already smooth.
Thus the family is open in the stable map space and closed by
properness. Projectivity follows from \cite[Theorem~1]{front:FP}.
Evaluation has trivial \'etale Stein factor since \(X\) is Fano.
For the converse, minimality excludes splitting and multiple
covers, so the same local argument applies to the entire
projective component.

The incidence divisors from intersections of two members of a
very ample \(|mD|\) are linearly equivalent by Chow pushforward
and can avoid any prescribed curve in the family. The system
defines a finite map since every curve in \(\sm\) sweeps out
a surface, its members being normalizations of their images.
Finiteness on evaluation fibres follows from finiteness of the
markings with prescribed value.
\end{proof}

\begin{lemma}[Two fixed points]\label{front:two-points}
A complete irreducible family of maps from smooth rational
curves through two fixed distinct points of a projective variety
has constant image curve. In particular, in a family of birational
parametrizations modulo automorphisms, projective and unsplit
through the first point, only finitely many pass through both.
\end{lemma}
\begin{proof}
Otherwise restrict to a complete curve of varying images.
After normalization and finite base change the marks give
disjoint sections \(A,B\) of a ruled surface. The pullback of
an ample class is nef and big and contracts both, so
\(A^2,B^2<0\) by Hodge index. Yet \(A-B\) is numerically a
multiple of a fibre, so \(A^2+B^2=0\). For the last assertion
the second point imposes a closed condition and the image
determines the normalization up to finitely many choices of marks.
\end{proof}

\begin{lemma}\label{front:maps}
For \(u:\PP^1\to V\) with \(V\) smooth projective the local
dimension of the space of maps is at least
\(\chi(u^*T_V)=\dim V-K_V\cdot u_*[\PP^1]\).
If \(f:V\to S\) is a surjection of smooth projective varieties,
let \(u\) be a lift of a fixed \(j:\PP^1\to S\) minimizing
the degree of a relatively ample divisor. Suppose \(f\) is smooth
over a general point of the curve. If \(j\) is free or \(f\) is
smooth along the full preimage of the curve, then
\[
                 -K_{V/S}\cdot u_*[\PP^1]\le0 .
\]
\end{lemma}
\begin{proof}
Embed \(V\) in projective space. In the smooth ambient space of
maps let \(J\) be the ideal imposing the equations of \(V\)
at \(u\), and \(\mathfrak m\) the maximal ideal. The universal
map modulo \(\mathfrak mJ\) gives a section of the pulled-back
normal bundle tensored with \(J/\mathfrak mJ\). Its coefficients
span \(J/\mathfrak mJ\), since they impose all the equations.
Thus the number of equations needed is at most the Euler
characteristic of this normal bundle, which is generated.
Subtraction gives the first bound.

For the second bound we may assume \(j\) free. Indeed in the
smooth case pull back to \(\PP^1\) and use its identity map.
Fixing the projection costs at most \(\chi(j^*T_S)\) conditions,
and fixing one value over the smooth locus costs at most
\(\dim V-\dim S\) more. If the relative anticanonical degree
were positive, a positive-dimensional family of these sections
would remain. It is complete, since in the stable-map space of
\(V\times_S\PP^1\) a vertical component would leave a section
of smaller degree. With one mark no contracted components can
remain. Over a complete parameter curve the source is therefore
a product with \(\PP^1\). The section at the fixed mark has
square zero and is contracted, impossible by the index theorem
as in Lemma~\ref{front:two-points}.
\end{proof}

\subsection{Polarizations and weight bounds for a single family}
\label{q:single}
Let \(X\) be smooth projective of dimension \(n\ge2\)
and Picard number one. Fix a beautiful family of anticanonical
degree \(d_0=p+2\), with
\[
 \sm\xleftarrow{\ \pi\ }\su\xrightarrow{\ e\ }X,\quad
 F=e^{-1}(x),\quad H=c_1(X)/(p+2),\quad h=e^*H .
\]
Evaluation
is smooth with connected \(p\)-dimensional fibres and admits
Leray--Hirsch bases by Proposition~\ref{minimal:prop:families}
and Lemma~\ref{minimal:lem:LH}. Put
\[
 \partial=\pi^*\pi_*,\quad D=\partial e^*,\quad c=c_1(T_\pi),\quad
 \sigma=1-c\partial,\quad z=\sigma h=h-c,\quad
 \ell=h+z,\quad L=\ell|_F .
\]
The relative diagonal of \(\pi\) has class \(h_1+h_2-\pi_*h^2\),
as one sees by integrating against \(1,h_1\) on the first line.
Restriction to the diagonal gives \(c=2h-\partial h^2\). In the
basis \(1,h\) the involution exchanges the roots of the quadratic
relation of \(h\). In particular
\begin{equation}\label{q:eq:dd}
 \partial h=1,\qquad
 \partial(ab)=(\partial a)b+(\sigma a)\partial b
             =a\partial b+(\partial a)\sigma b .
\end{equation}

\begin{lemma}\label{minimal:polar}
The class \(\ell=\partial h^2\) comes from an ample rational class on
\(\sm\), and \(L\) is the class of the ample line bundle \(T_{\su/\sm}^\vee|_F\).
On every fibre \(C\) of \(\pi\) we have
\(T_e|_C\simeq\OO_{\PP^1}(-1)^{\oplus p}\).
On the universal family,
\begin{equation}\label{eq:char}
 \ch(T_e)=\frac{c}{e^c-1}\partial e^*\ch(T_X)-1-e^{-c}.
\end{equation}
If \(c_1(F)=I L\) for one fibre, then \(c_1(T_e)=I\ell-ph\).
In particular this applies if \(b_4(X)=1\). In that case
\(\ch_2(T_X)=\gamma H^2\) gives \(I=p/2+\gamma\).
\end{lemma}
\begin{proof}
Both ampleness assertions follow from
Proposition~\ref{minimal:prop:families} since \(L=-c|_F\).
On \(C\), the tangent bundle of \(\su\) splits as \(\OO(2)\) plus
\(\dim \sm\) trivial summands. Its sections map onto the sections of
\((e|_C)^*T_X\), since first-order deformations of the parametrized
curve consist of moving its moduli point and changing parametrization.
Both spaces have dimension \(n+p+2\). Thus \(H^0(C,T_e|_C)\) and
\(H^1(C,T_e|_C)\) vanish, proving the splitting.
A class trivial on \(F\) in degree two comes from \(X\). Testing
\(c_1(T_e)-I\ell\) on \(C\) now proves the required formula.

By base change and evaluation
\(T_e^{\otimes 2}\otimes T_\pi\) descends under \(\pi\).
Taking the square root of its Chern character with constant term \(p\)
shows that \(e^{c/2}\ch(T_e)\) descends too (immediate for \(p=0\)).
Thus
\(\partial\ch(T_e)=(1-e^c)\ch(T_e)/c\). Apply \(\partial\) to
\(\ch(T_e)+e^*\ch(T_X)=e^c+\pi^*\ch(T_\sm)\) and use
\(\partial e^c=(e^c-e^{-c})/c\) to obtain \eqref{eq:char}.
In weight one this reads
\(c_1(T_e)=\partial e^*\ch_2(T_X)-pc/2\), giving the last assertion.
\end{proof}

Write \(B=H^*(X,\Q), A=H^*(\su,\Q), V=H^*(F,\Q)\).

\begin{proposition}\label{q:generators}
Suppose \(B\) is even. In a minimal graded polynomial presentation
of \(B\), the greatest relation weight \(a\) is at least \(p+2\)
and at least twice the greatest generator weight.
\end{proposition}
\begin{proof}
The second assertion follows by setting all but a last generator
to zero and using finite dimensionality. For the first, \(\partial h^{n+1}=0\) restricts to
\(L^n=0\), so \(p+1\le n\).
Give \(\epsilon\) weight \(p+2\) and impose \(\epsilon^2=0\).
On \(B[\epsilon]/(\epsilon^2)\) set
\(a*b=ab+\epsilon\, e_*((Da)(Db))\).
This is commutative, unital and associative. Indeed by
\eqref{q:eq:dd} and projection formula the two first-order
differences
\(e_*(D(ab)Dc)-a e_*(DbDc)\) and
\(e_*(DaD(bc))-e_*(DaDb)c\)
both equal \(e_*(Da\,\sigma(b)Dc)\).
Every relation of weight less than
\(p+2\) persists by homogeneity. On the other hand
\[
 H^{*(n+1)}
   =\epsilon\sum_{i=1}^{n} H^{n-i}e_*(D(H^i)).
\]
Pairing its coefficient with \(H^{p+1}\) gives
\(\sum_{i=1}^n\int_{\su\times_\sm\su} h_1^{n+p+1-i}h_2^i>0\).
Indeed both classes are nef and the term \(i=p+1\) equals
\(\int_X H^n\int_F L^p\) by \eqref{q:eq:dd}. Thus the
relations below weight \(p+2\) cannot generate.
\end{proof}

\subsection{Linear spaces and flags}\label{q:marked-system}
Keep the single family of \S\ref{q:single}, writing $F_x=e^{-1}(x)$.
The family is proper and dominating. At a general \(x\), the
differentials at the markings never vanish and define a finite
tangent map by \cite[Theorems~3.3--3.4]{front:Keb},
\[
       \tau_x:F_x\to\PP(T_xX),\qquad \tau_x^*\OO(1)=L .
\]

On any fibre $F_x$, consider a morphism $\PP^{a-1}\to F_x$,
$a\ge2$, pulling $L$ back to the hyperplane class. Pull back the line fibration over $\sm$
to this space. The marked section has normal bundle $\OO(-1)$.
Pushing forward its line bundle gives an extension of $\OO(-1)$
by $\OO$, split since $H^1(\OO(1))=0$. Thus the fibration is
the blowup of $\PP^a$ at a point with exceptional divisor the
marked section. Evaluation is constant on this section and
descends to $j:\PP^a\to X$ by normality. On the lines through the
centre $j^*H$ has degree one, so it is the hyperplane class. All
lines give stable maps in the original component since the
Grassmannian of lines is connected, the pencil belongs to
the family and the component is open and closed. In particular
they normalize their images. On the induced flag map
$\doubleFl(1,2;\C^{a+1})\to\su$ the classes $h,z$ become the
first Chern classes $x_0,x_1$ of the dual successive line quotients.
Thus $\ell$ becomes $x_0+x_1$. For $a=2$, the
pencil at any centre therefore gives a vertical line, of unchanged
numerical class as the centre varies. If a class $\widehat A$ from
$\sm$ has restriction $A$ on $F_x$ of degree $l$ on the lines
of $\PP^{a-1}$, it pulls back to $l(x_0+x_1)$ by Picard number
one of the line parameter space. The family is obtained by base
change, so $\partial$ on base classes may be computed on this flag
variety. The relation $\sum_{j=0}^{a}x_0^jx_1^{a-j}=0$ gives
\begin{equation}\label{double:eq:flflag}
  (x_0+x_1)^a=(a-1)x_0(x_0+x_1)^{a-1},\qquad
  x_0(x_0+x_1)^{a-1}\ne0\pmod{x_0^2}.
\end{equation}

Call an \(L\)-line in a fibre of \(e\) a vertical line.

\begin{lemma}\label{minimal:transport}
The union of vertical lines of any fixed numerical class in \(\su\)
is closed and \(\pi\)-saturated. Their tangent directions are
constant along every \(\pi\)-fibre \(C\) in the trivial projective
bundle \(\PP_{\rm lines}(T_e|_C)\).
\end{lemma}
\begin{proof}
Use properness and apply \S\ref{q:marked-system} with \(a=2\)
to the normalization of a vertical line. Moving the centre of
the pencil along a member gives vertical lines of the same class
through every mark. For a flag \(A_1\subset A_2\subset\C^3\)
with \(A_2\) fixed the tangent to the pencil is
\(\Hom(A_2/A_1,\C^3/A_2)=\OO(-1)\). Its differential to
\(T_e|_C=\OO(-1)^p\) is constant after twisting. Thus every
nonzero tangent direction persists, starting at any mark.
\end{proof}

\begin{lemma}\label{double:freepoint}
On a smooth projective variety, all maps from \(\PP^1\) of bounded
degree through a general point are free.
\end{lemma}
\begin{proof}
Stratify the reduced parametrized map spaces with one mark into
finitely many smooth strata. Over a common dense open set evaluation
is smooth on each dominating stratum and the others are absent.
Hence global sections generate the pulled-back tangent bundle at
the mark, which is equivalent to nonnegative splitting.
\end{proof}
\section{Chains of rational curves in Picard number one}
\label{minimal:section}
Use the family of \S\ref{q:single}. By Proposition~\ref{minimal:prop:families}
\begin{equation}\label{minimal:eq:families}
 \sm\xleftarrow{\ \pi\ }\su\xrightarrow{\ e\ }X,\qquad
 \dim\sm=n+p-1,\qquad \dim\su=n+p .
\end{equation}
Here \(p>0\), since otherwise \(e\) is an isomorphism and
\(\rho(X)\ge2\). We have \(A\simeq B\otimes V\) by
Lemma~\ref{minimal:lem:LH}, also by Hodge type. For \(\pi\)
use the basis \(1,h\). Since \(h|_F=0\), classes from \(\sm\)
restrict onto \(H^*(F)\).

\subsection{Transport along chains}
\begin{theorem}\label{minimal:hodge}
One has \(H^{a,b}(X)=0\) for \(a\ne b\) and \(\ker D=\Q\).
Moreover
\[
       H^4(X,\Q)\longrightarrow H^2(F,\Q),\qquad
       \beta\longmapsto (\pi^*\pi_*e^*\beta)|_F
\]
is injective.
\end{theorem}

Write \(S=\su\times_\sm \su\) for one step with two marks, allowing the
marks to coincide. For \(m\ge1\), let \(C_m\) be the fibre product
of \(m\) such steps over \(X\), equating the second endpoint of
each step to the first of the next. Denote the endpoints by
\(s_m,t_m\) and the projection to the \(j\)-th parameter space by
\(q_j:C_m\to \sm\). Set \(C_0=X\) with the identity endpoints.
Appending one step amounts to pulling back \(e\) and then \(\pi\).
Thus these are smooth connected projective varieties of dimension
\(n+m(p+1)\), and the endpoint maps are smooth surjections.

\begin{lemma}\label{minimal:prop:positive}
Suppose \(V\subset H^{u,v}(F)\), \(k=u+v\le p\), is lifted from
\(\sm\) and on every \(C_m\) the products of these lifts give
\(E_m=V^{\otimes m}\), the entire piece of bidegree \((mu,mv)\),
with \(H^{mu-1,mv-1}(C_m)=0\). For \(0\le m\le n\), \(h=s_m^*H,\ h'=t_m^*H\),
and an ample rational class \(A\), the form
\[
   \epsilon_{mu,mv}\int_{C_m} h^n(h')^m A^{m(p-k)}w\bar w',
   \qquad \epsilon_{a,b}=\mathrm i^{a-b}(-1)^{(a+b)(a+b-1)/2},
\]
is positive definite on \(E_m\). In particular \((s_n,t_n)\)
is onto, by taking \(V=\C\) in degree zero. If \(0\ne w\in V\)
and \(wD\alpha=0\), then \(\alpha\) is constant.
\end{lemma}
\begin{proof}
Write \(Q(P)\) for the same signed form with any product of
divisors of the required length. It is positive for ample factors
by cutting to dimension \(mk\) and applying weak Lefschetz and
Hodge--Riemann. Indeed complementary tests for primitivity in
degree \(mk-2\) come from the chain and the required Hodge
component vanishes. Hence \(Q\) is semipositive for nef factors.

For nef factors the determinants of
\(G_j=Q(P B^{l-j}D_0^j)\) are log concave with no internal
zeros when both ends are positive. To see this, approximate all
factors by ample classes and cut by the common factors of three
consecutive terms to dimension \(mk+2\). In the middle pairing
with the same sign, project \(D_0w\) orthogonally onto \(BE_m\).
The difference is \(B\)-primitive since in degree \(mk\) all
tests come from the chain by weak Lefschetz, and only
\(\overline{E_m}\) can pair. Its square is nonpositive by
Hodge--Riemann, giving
\[
        G_{j+1}\preceq G_jG_{j-1}^{-1}G_j,\qquad
 \det G_j\ge(\det G_0)^{1-j/l}(\det G_l)^{j/l}.
\]
The latter passes to the limit. Also a block of ample factors
can be replaced by any other ample factors while retaining
positivity, by subtracting small multiples and using semipositivity.

Induct from \(m=0\). On \(C_{m-1}\) take a reversal-invariant
ample power \(P\) of exponent \((m-1)(p-k)\) and denote the end
classes there by \(a,b\). The forms for
\(Pa^nb^{m-1}\) and \(Pa^{m-1}b^n\) are positive by induction and
reversal, hence so is \(G=Q(Pa^{n-1}b^m)\). Prepend one link.
For an ample class \(B\) on \(\sm\), integration at the two
marks gives
\[
 Q\big(h^n(h')^m q_1^*B^{p-k} P\big)
       = Q_F(B|_F^{p-k})\otimes G .
\]
Indeed integrating first along the old chain over its initial
point gives a divisor, necessarily \(G H/\int_X H^n\).
The new second mark integrates \(H\) to one, and the first
gives the fibre pairing times \(\int_X H^n\). The product sign
cancels the sign from permuting the conjugate factors.
The fibre form is positive by primitivity, since restriction to
\(F\) is surjective and the lower component vanishes already on
one link. Replace the \(m(p-k)\) remaining nef factors by an
ample power, which dominates a small multiple of each factor.

On a link the difference of the two pullbacks of \(\alpha\)
is the difference of the marking classes times \(D\alpha\)
by the projective bundle formula. Thus on \(C_n\) the endpoint
difference kills \(w^{\otimes n}\), by telescoping. Pair with
the conjugate tensor and the ample power and push to \(X^2\).
The signed product pushes to a positive constant by the assertion
just proved. Hence \(\pr_1^*\alpha=\pr_2^*\alpha\), as required.
\end{proof}

\begin{proof}[Proof of Theorem~\ref{minimal:hodge}]
If the base has an off-diagonal class, let \(\lambda>1\) be the
largest ratio \(a/b\) with \(H^{a,b}(X)\ne0,\ b>0\).
There are no holomorphic forms of positive degree. Choose nonzero
\(\alpha\) attaining this ratio. For \(\nu(i,j)=i-\lambda j\)
the maximum on the base is zero. On \(F\) take a component
\(V=H^{u,v}(F)\) maximizing \(\nu\), with \(v\) least among
ties. Its predecessor vanishes, so \(u+v\le p\).
By the two Leray--Hirsch formulas the same maximum on \(\su\)
is attained in this bidegree only from \(V\), and the component
comes from \(\sm\), since a marking factor decreases \(\nu\).
On \(C_m\) the same calculation gives \(E_m\) as in
Lemma~\ref{minimal:prop:positive}.
But \(D\alpha\) has \(\nu=\lambda-1>0\), so it kills \(V\),
a contradiction.

Taking \(V=\C\) in the lemma gives \(\ker D=\Q\).
If \(D\beta\) for a degree-four class restricts to zero on \(F\),
then it is a multiple of \(h\) by Leray--Hirsch.
Its degree on a \(\pi\)-fibre vanishes, so \(D\beta=0\)
and hence \(\beta=0\).
\end{proof}

\paragraph{Chains without weights.}
For ordinary pullbacks we also need a version allowing free lines
that specialize to nonfree ones, or steps in several fibrations.

\begin{lemma}\label{front:reach}
Let \(V\) be smooth projective of dimension \(m\). Take finitely
many pairs of maps \(a_i,b_i:C_i\to V\) with \(C_i\) projective,
and opens \(U_i\subset C_i\) on which both maps are smooth.
For every prime divisor \(D\subset V\) suppose that
\(b_i(U_i\cap a_i^{-1}D)\) is dense for some \(i\).
Then a chain of these steps dominates \(V^2\) by its endpoints.
In particular a class on \(V\) with equal pullbacks on each
\(C_i\) is constant.
\end{lemma}
\begin{proof}
Form chains in the \(U_i\), allowing the stationary chain.
Both endpoints are smooth on each component. Among their
two-end image closures \(R\subset V^2\) choose one of maximal
dimension \(m+l\). If \(l<m\), cut the first coordinate by
\(l+1\) general very ample divisors. The second coordinates of
actual chains then contain an open dense subset of a divisor.
Indeed at a general smooth pair of \(R\) both projections are
submersive. The cut has dimension \(m-1\) and its second
projection is generically immersive, since the hyperplanes
kill the \(l\)-dimensional kernel, which embeds by the first
differential.

By the hypothesis one more step gives a dense set of endpoints,
since \(a_i\) is smooth on \(U_i\). Yet for each of the finitely
many extensions by one step every two-end image has dimension
at most \(m+l\) before the general cut. This contradiction
proves dominance. Take the closure of the dominating chain
component in the corresponding product of the \(C_i\) and
resolve. Equality of the two pullbacks propagates to the ends.
The pullback from \(V^2\) is injective by the projection formula,
so the original class is constant.
\end{proof}

\begin{lemma}\label{family:chain}
A smooth projective variety swept out from one point by a
family of chains of rational curves is simply connected and
has no holomorphic forms in positive degree. In particular this
holds for \(X\).
\end{lemma}
\begin{proof}
On a smooth parameter space with dominant last endpoint we may,
after base change and shrinking, order the links and take their
domains to be smooth ruled families with two sections. A
holomorphic form pulls back equally at the two marks since it
comes from the parameter space on each such family. In positive
degree the initial pullback is zero and the final one injective.

The two marks also induce the same map on fundamental groups,
up to base paths, since the fibres are simply connected. Thus
the dominant endpoint induces the trivial map. Its image has
finite index, as we see by cutting to a generically finite
slice and restricting over a dense open where it is finite étale.
On a connected finite étale cover the chains lift after fixing
a lift of the initial point, since each pulled-back cover on a
ruled family comes from its base. The lifted endpoint is still
dominant, so the cover also has \(\chi(\OO)=1\). Multiplicativity
gives degree one, proving the assertion. For \(X\), apply
Lemma~\ref{front:reach} to a step with two marks. Every member
through a general point meets any fixed prime divisor, by
Picard number one.
\end{proof}
\section{The highest relations and the point class}\label{q:base}
We keep \(B,A,V\), the exchange \(\sigma\) and the product
rule \eqref{q:eq:dd} of \S\ref{q:single}, identifying \(B\)
with its pullback so that \(D=\partial|_B\).
By Theorem~\ref{minimal:hodge},
\(B\) is even and \(\ker D=\Q\).
Write \(B=P/J\) minimally, \(P=\Q[X_1,\ldots,X_m]\).
Let \(a\) be the greatest weight of a minimal relation.
By Proposition~\ref{q:generators}, \(a\ge p+2\) and the variables
have smaller weights. Put \(R=P/(J_{<a})\).

\subsection{Multiplication over the enlarged base}

The following consequence of hard Lefschetz will also allow
us to compare two quantum products by comparing just one operator.

\begin{lemma}\label{front:unique}
An endomorphism of \(V\) strictly lowering weight and commuting
with cup product by \(L\) vanishes. In an associative graded
commutative deformation of \(V\) over \(\Q[\mathbf q]\), with
\(\wt\mathbf q>p/2\) and fixed unit, multiplication by \(L\)
determines the product in the given module \(V[\mathbf q]\).
\end{lemma}
\begin{proof}
On a primitive of weight \(i\), use \(L^{p-2i+1}\), which
kills that primitive but is injective in every lower weight.
For the second assertion take the first differing coefficient
in multiplication by such a primitive. It commutes with classical
\(L\) and lowers weight since \(i\le p/2\), an impossibility.
The primitives and their successive products by \(L\) span by
reduction and graded induction.
\end{proof}

\begin{theorem}\label{thm:lift}
In a fixed homogeneous fibre basis containing \(1\), the product
of \(A=B\otimes V\) lifts uniquely to a graded commutative
associative \(R\)-algebra structure on \(R\otimes V\) with unit \(1\).
\end{theorem}
\begin{proof}
Write \(P_i\) for the primitive part of weight \(i\) in \(V\),
allowing half-integral weights and using graded signs throughout.
Over \(B\) take multiplication by lifts \(z,x\) of \(L\) and of
a basis of the \(P_i\) for \(i>0\). The vectors and the relative
pairing \(G(u,v)=e_*(uv)\) lift uniquely by weight, and \(G\)
stays perfect by triangularity. Lift the matrices to \(Z,M_x\),
taking their self-adjoint parts for \(G\). We enforce commutation
in increasing base weight \(r\ge a\). A correction in this weight
interacts only with the constant matrices at this step.

Identify \(u\otimes v\) with \(t\mapsto u\int_F vt\).
Adjoint is the graded switch, and commutation on the left by
ordinary multiplication by \(x\) acts by
\(\Delta x=x\otimes1-1\otimes x\).
Fix a coefficient direction of weight \(r\). The error
\([Z,M_x]\) for \(x\in P_i\) gives an alternating tensor
of weight \(w=p+1+i-r<i\). Its image \(d_x\) in
\(C=V\otimes_{\Q[L]}V\) satisfies
\[
             (\Delta y)d_x=(-1)^{|x||y|}(\Delta x)d_y
\]
by Jacobi, since the remaining commutator is divisible by
\(\Delta L\).

Suppose \(i\) minimal with \(d_x\ne0\). Then all lower primitive
differences kill \(d_x\). Each block of \(C_w\) is of the form
\(L^{w-j-l}(P_j\otimes P_l)\), \(j+l\le w<i\).
To test it multiply by \(u\otimes v\) with
\(u\in P_j,v\in P_l\) and project both legs onto the unit
strings. The coefficient of \(L^{w+j+l}\) detects just this
block by the two perfect primitive pairings, since
\(w+j+l\le2w<p\). Indeed a product of primitives contributes
to the unit string only at equal primitive weights.
But \((u\otimes v)d_x=(uv\otimes1)d_x=(1\otimes uv)d_x\)
is alternating, so all these tests vanish. Thus \(d_x=0\).

Subtract symmetric preimages under \(\Delta L\) from the
coefficients of \(M_x\), preserving self-adjointness by averaging.
The remaining errors \([M_x,M_y]\) commute in this weight with
ordinary multiplication by \(L\), by Jacobi. They lower fibre
weight since \(r>p\), hence vanish by Lemma~\ref{front:unique}.
This finite induction gives commuting lifts. \(Z\) itself is
fixed by weight. A first difference of two lifts of \(M_x\)
would again lower weight and commute with \(L\), giving uniqueness.
Finally the matrix algebra maps bijectively to \(R\otimes V\)
by evaluation at \(1\). Surjectivity follows by graded induction
from the Lefschetz basis, and a matrix killing \(1\) kills
all its translates. This gives the product.
\end{proof}

\subsection{Relations and first syzygies}

For any free lift \(\widehat A\) over a quotient of \(P\) above
\(B\), choose lifts \(\widehat c,v_i\) of \(c,DX_i\).
On \(P\) put
\[
  \widehat D X_i=v_i,\quad
  \Phi b=b-\widehat c\,\widehat D b,\quad
  \widehat D(bd)=(\widehat D b)d+\Phi(b)\widehat D d .
\]
The right side is symmetric in \(b,d\), so this defines a
divided difference and \(\Phi\) is multiplicative.
In the lift over \(R\), every minimal relation is killed by
\(\widehat D\) by weight. Thus the maps descend to \(R\),
fixing the highest relations under \(\Phi\).

We use two elementary facts. First, a finite graded \(B\)-module
\(M\) carrying a map \(\nabla:M\to A\otimes_B M\) of weight
\(-1\) with
\[
 \nabla(bv)=Db\otimes v+\sigma(b)\nabla v
\]
is free. Indeed take a homogeneous relation of least weight on
minimal generators ordered by increasing weight. Applying
\(\nabla\) gives a lower relation over \(A\), hence all coefficients
are zero by freeness of \(A\) over \(B\). The last nonzero
coefficient \(b\) of the original relation gives \(Db=0\),
so is constant, impossible.

Second, the first Koszul homology on all minimal relations over
\(P\) cannot surject onto \(B\). To see this complete the Koszul
complex to a free graded commutative differential algebra resolving
\(B\) by adjoining generators in degree \(i+1\) to kill homology
in degree \(i\), successively, with polynomial even generators.
If such a surjection existed, include a degree-two variable \(T\)
killing a cycle mapping to \(1\). Define a \(P\)-linear derivation
of degree \(-2\) commuting with the differential, zero on the
Koszul complex and sending each degree-two variable to a lift of
the image of its boundary class, with \(T\mapsto1\).
It extends to degree three since a boundary gives a relation
among those classes, and thereafter since the obstruction is a
cycle in positive degree already killed. Modulo \(P_+\) the
variable \(T\) is a cycle by minimality. The resulting derivation
of \(\Tor^P(B,\Q)\) sends its class to \(1\), impossible since
positive degree classes are nilpotent by the Koszul resolution
of \(\Q\).

\begin{lemma}\label{q:highregular}
The highest relations \(f_1,\ldots,f_l\) form a regular sequence
in \(R\).
\end{lemma}
\begin{proof}
On their Koszul complex apply \(\widehat D\) to coefficients,
leaving exterior symbols in place. This commutes with the
differential since \(\widehat D f_i=0,\ \Phi f_i=f_i\).
By freeness of \(\widehat A\), on first homology it gives
\(\nabla\) as above. This homology is therefore free over \(B\).
The full first Koszul homology over \(P\) surjects onto it,
since a lifted syzygy can be completed by the lower relations.
The second fact forces it to vanish. This gives regularity by
the exact sequence adjoining the last element and graded Nakayama,
inductively.
\end{proof}

\begin{theorem}\label{q:ci}
If \(A\), or just its even part, has a free graded commutative
lift over \(P/J^2\), then \(B\) is a complete intersection.
\end{theorem}
\begin{proof}
The lifted difference induces \(\nabla\) on \(J/J^2\), since
\(\widehat D,\Phi\) map \(J\) into the square-zero ideal of
the lift. Thus \(J/J^2\) is free over \(B\) and every syzygy
on minimal relations has all coefficients in \(J\).
On the resolution above each contraction of the degree-one
Koszul symbols extends to an odd derivation anticommuting with
the differential. The obstruction on degree-two variables is
a syzygy coefficient modulo \(J\), and thereafter is zero as
above. After reduction modulo \(P_+\), successive contractions
of the product of all degree-one classes give \(\pm1\). Hence
there are at most \(m\) relations by the same Tor bound.
They form a system of parameters in \(P\), hence a regular sequence.
\end{proof}

\subsection{The finite graph}

Put \(C=\Q[t_1,\ldots,t_l]\), with parameters of weight \(a\).
\begin{theorem}\label{q:tops}
The map \(t_i\mapsto f_i\) makes \(R\) free over \(C\) with
special fibre \(B\). On its free marked algebra \(\mathcal A\)
the exchange and divided difference lift with \eqref{q:eq:dd},
linearly over \(C\). In every complex specialization at
\(\lambda\), the kernel of \(\partial\) on \(R_\lambda\) consists
of constants. If \(\lambda\ne0\), the value of \(h\) at some
point of this finite scheme is nonzero.
\end{theorem}
\begin{proof}
Lifts of a homogeneous basis of \(B\) generate \(R\) over \(C\)
by graded induction and are a basis by the Hilbert series from
Lemma~\ref{q:highregular}. Choose a homogeneous fibre basis \(v_i\)
lifted from \(\sm\), using the two-term projective bundle formula
and \(h|_F=0\). On the algebra given by Theorem~\ref{thm:lift},
put \(\sigma(bv_i)=\Phi(b)v_i\) for \(b\in R\). It is \(C\)-linear
and invertible by reduction and grading. Pulling the product back
by it gives a second \(R\)-bilinear lift, hence the same product by
uniqueness. Its square fixes all weights below \(a\) by reduction,
so it is an involution.

The anti-invariant \(c\) carries the fixed part isomorphically
onto the anti-invariant part. Indeed these summands split by
projectors over \(C\), and the assertion holds at the origin
by the bundle formula, hence everywhere by graded Nakayama and
freeness. Thus \(\partial(u+cv)=2v\) for invariant \(u,v\)
satisfies \eqref{q:eq:dd} and \(\partial^2=0\). On \(R\) it
agrees with \(\widehat D\) by weight on generators.

Filter a specialization by the weights of the chosen lifts.
The associated graded recovers the central algebras and leading
operators, so taking leading symbols gives the kernel assertion.
Let \(\epsilon_x\) be the local idempotents of \(R_\lambda\)
and put \(h_x=h(x)\). Join \(x,y\) when
\(\mathcal A^+_{xy}=\epsilon_x\sigma(\epsilon_y)
\mathcal A_\lambda^{\rm ev}\ne0\). For the idempotent \(b\)
of a union of components,
\(\partial b=(b+\sigma b)\partial b\).
The multiplier is zero or two on every such block. Hence
\(\partial b=0\) and \(b\) is constant, proving connectedness.
Along an edge with
\(h_x=h_y\), the class \(c\) vanishes at each complex point,
so \eqref{q:eq:dd} gives \(x=y\). If all \(h_x=0\) there is
just one vertex, fixed by scaling with the \(a\)-th roots of
unity. All variables have weights strictly between zero and
\(a\), hence vanish there, forcing \(\lambda=0\).
\end{proof}

\begin{corollary}\label{q:markov}
Write \(N_+=\dim H^{\rm ev}(F)\). The relative even trace of
\(z\) is \(N_+t_+H\), with \(-1<t_+<1\). For \(\lambda\ne0\)
the connected stochastic matrix
\[
 P_{xy}=\frac{\dim_\C\mathcal A^+_{xy}}{q_xN_+},\qquad
 q_x=\dim_\C (R_\lambda)_x
\]
satisfies \(q_xP_{xy}=q_yP_{yx}\) and \(Ph=t_+h\).
\end{corollary}
\begin{proof}
Connectedness was proved above. Reversal gives detailed balance. Each summand over
the local ring at \(x\) is a direct summand of a free module and
hence free, of rank \(\dim_\C\mathcal A^+_{xy}/q_x\).
These ranks give the row sums. The relative trace is a multiple
of \(H\) by weight. Reduction at \(x\) shows that its value is
the sum of these ranks times \(h_y\), proving the eigenvalue equation.
With weights \(q_x\) the operator is self-adjoint and contractive.
Equality for eigenvalue 1 or \(-1\) forces equality or opposite
values across each edge. This permits at most two distinct values,
whereas a nonzero \(h_x\) has \(a\ge p+2\ge3\) values under scaling.
\end{proof}
\subsection{The section operator along a member}\label{q:sectionblock}
We now turn the strict trace bound into a degree bound on chains
in \(F\). For a general \(\pi\)-fibre \(C\), consider
\[
 b:W=C\times_X\su\to C,\qquad o:C\to W,\quad t\mapsto(t,t).
\]
Here \(s_0=b^*[\mathrm{pt}]=h\), \(\ell=2s_0-c\) is nef integral
and \(\ell+s_0\) ample by finiteness over \(C\times\sm\).
The reference section \(o\) has \(\ell\)-degree zero and normal
bundle \(\OO(-1)^p\). Put \(\zeta=c_1(T_{W/C})\).

Use McDuff's symplectic invariants on \(F,W\), writing \(\star\)
for the small product on \(F\), \(\mathbf q\) for \(L\)-degree
or \(\ell\)-degree and \(\tau\) for \(s_0\)-degree.
Contributions require the insertion supports to meet the stable-map
evaluation image. Indeed one may regularize in any neighbourhood
of the compact holomorphic zero set
\cite[\S\S4.1--4.2, Definition~4.7]{front:McD}. Thus exponents
are nonnegative with finitely many classes in each total degree.
For the inclusions \(\iota_1,\iota_2\) of two distinct fibres,
identified in cohomology by transport, set
\(\mathcal S=\sum_{j\ge0}\mathbf q^j\mathcal S_j\), where
\begin{equation}\label{q:eq:seideldef}
 \int_F(\mathcal S_j u)w
   =\sum_{\substack{s_0\cdot A'=1\\\ell\cdot A'=j}}
          \langle (\iota_1)_*u,(\iota_2)_*w\rangle^W_{0,2,A'} .
\end{equation}
This is invertible over \(\Q((\mathbf q))\), and
\begin{equation}\label{q:eq:seidelshift}
 \mathcal S(u)=\mathcal S(1)\star u,\qquad
 \mathcal S_{A'}H^i(F)\subset H^{i-2\zeta\cdot A'}(F)
\end{equation}
for the individual summands in the degree assertion. Indeed a
Kähler representative of \(\ell+s_0\) makes the fibration over
the sphere Hamiltonian. Apply \cite[\S1.1, Definition~2.1,
Corollary~2.6 and Proposition~3.7(ii)]{front:McD} with Poincaré
duality. By the homotopy sequence every spherical class over
degree one differs from \(o\) by a fibre class \(A''\).
The substitution \(e^{-A''}\mapsto\mathbf q^{L\cdot A''}\)
in the integral spherical Novikov ring preserves products and
inverses since area is \(L\)-degree and a series has only
finitely many terms below each area bound. The degree assertion
also follows from virtual dimension.

\begin{lemma}\label{q:ordtrace}
For each nonempty parity of \(V\) write \(N_\pm\) for its
dimension. With \(t_+\) as in Corollary~\ref{q:markov},
\begin{equation}\label{minimal:sectiondata}
 \Tr_{\pm/B}(c_1(T_e))=0,\qquad
 \ord_{\mathbf q=0}\det\mathcal S_+=N_+(1+t_+)<2N_+.
\end{equation}
\end{lemma}

\begin{proof}
Start with any divisor \(D'\). Take homogeneous lifts of a basis in
one parity, followed by their \(s_0\)-multiples. The matrices of
quantum multiplication by \(s_0,D'\) have the form
\[
\begin{aligned}
 M_s&=\begin{pmatrix}0&0\\1&0\end{pmatrix}
       +\tau\begin{pmatrix}P&\mathcal S\\ Q&R\end{pmatrix}+O(\tau^2),\\
 M_{D'}&=\begin{pmatrix}D&0\\ N'&D\end{pmatrix}
       +\tau\begin{pmatrix}P'&U\\ Q'&R'\end{pmatrix}+O(\tau^2).
\end{aligned}
\]
The constant term of \(M_s\) follows from the divisor axiom since
\(s_0\) has zero degree on vertical classes. Commutation gives the
form of the constant term of \(M_{D'}\). To read off the upper right
block, apply the matrix to \(s_0\widetilde u\) and pair with
\(s_0\widetilde w\), the Gysin classes of the fibre insertions.
The divisor axiom gives \eqref{q:eq:seideldef} for \(M_s\) and weights
each summand by \(D'\cdot A'\) for \(U\). See \cite[\S2.2.2, (6)--(7)]{front:McD}.

Comparing the upper right and upper left blocks in degree one
of \(M_sM_{D'}=M_{D'}M_s\) gives
\begin{equation}\label{front:commute}
             \mathcal S D=D\mathcal S,\qquad
             U=[P,D]+\mathcal S N' .
\end{equation}
These equations also hold with extra curve degrees recorded
and before inverting \(\mathcal S\). Where it is invertible
they give \(\tr N'=\tr(\mathcal S^{-1}U)\).
For \(D'=\zeta\), let \(D_0\) act on \(H^i(F)\) by \(i/2\).
Then \eqref{q:eq:seidelshift} gives
\(U=\mathcal S D_0-D_0\mathcal S\), and the last trace is zero.
For \(D'=\ell\), \(U=\mathbf q\,\dd\mathcal S/\dd \mathbf q\), so the constant
term of that trace is \(\ord_{\mathbf q}\det\mathcal S\). On the left the
constant term in \(\mathbf q\) is the \(s_0\)-coefficient of the classical
relative multiplication trace. Base change identifies it with the
\(H\)-coefficient of the trace on \(\su\). Now
\(\ell=h+z\) gives the formula.
\end{proof}

\begin{corollary}\label{front:section-invariants}
Let \(b:Y\to\PP^1\) be smooth projective with connected fibres
and a continuous section. For each relatively ample divisor \(A\)
there is an algebraic section \(u\) with
\[
                 \deg u^*A\le \deg\tau_{Y/\PP^1}(A),
\]
where \(\tau\) is the multiplication trace on even cohomology
over the base divided by its relative rank.
Multiplication by the relative first Chern class has trace zero
on each parity. If this class has degree \(-k\) on the given
section and degree divisible by \(d>0\) on all spherical fibre
classes, the sums of the Betti numbers of a fibre in weights
modulo \(d\) are invariant under translation by \(k\).
\end{corollary}
\begin{proof}
Use \(A\) for the exponents, adding a multiple of the base
class to make it ample. This adds the same amount to both
sides of the inequality. The above calculation applies with
a continuous reference section, since its class only indexes
the section classes. Multiplying the vertical Novikov
specialization by the monomial of the reference-section
degree gives the actual \(A\)-degrees. The even determinant has order
\(N_+\deg\tau_{Y/\PP^1}(A)\) by the calculation with \(D'=A\).
Thus some entry has a nonzero term of order at most the mean.
The corresponding stable map has a section component and
removing vertical components can only lower the degree.
The calculation with \(D'=\zeta\) gives the trace vanishing.
Finally the invertible operator shifts weights by \(k\)
modulo \(d\) by \eqref{q:eq:seidelshift}.
\end{proof}

\subsection{From the section operator to chains}\label{minimal:criterion}
Fix a general
\(t'\in C\), put \(y=o(t')\) in the fibre over \(t'\), and let
\(Z_y\) be the union of all lines in that fibre through \(y\).
The choice of \(C,t'\) makes \(y\) a general point in a general
evaluation fibre.

\begin{lemma}\label{q:lem:seidelimage}
The image of a genus-zero stable map to \(W\) of base degree one and
\(\ell\)-degree one meets the fibre at \(t'\) only in \(Z_y\).
More precisely the corresponding line \(D\) through \(y\) satisfies
\(c_1(F)\cdot D=p+\zeta\cdot A'\),
where \(A'\) is the map class. If \(u|_{Z_y}=0\), then
\(\mathcal S_1u=0\).
\end{lemma}

\begin{proof}
If the unique section in the tree has \(\ell\)-degree zero
it is constant in \(\sm\), hence equals \(o\) by birationality
of \(C\to X\). The remaining vertical line gives a plane by
\S\ref{q:marked-system}. Its pencil contains \(C\), so moving
the centre along \(C\) supplies a line through \(y\) of the
same class. Subtract the section of relative Chern number \(-p\).

Otherwise pull \(\pi\) back by the section's projection to
\(\sm\), obtaining \(\mathbb F_\nu\). The given section has self-intersection
\(\deg c=2-1=1\). If its class is the minimal section
plus \(j\) rulings, then \(2j-\nu=1\) and the minimal
section has \(h\)-degree \(1-j\ge0\). Thus \(j=\nu=1\). This contracted
section gives a plane. The original section has square one,
so corresponds to a line avoiding the centre, parametrizing
\(C\). At \(t'\) its recorded line and \(C\) are in the same
pencil. The original section is equivalent to the minimum
section plus a ruling, of relative Chern degree \(-p\), giving
the same formula.

Take the fibre at \(t'\) for the first insertion. If
\(u|_{Z_y}=0\), represent \(u\) away from \(Z_y\) by relative
cohomology and a retracting neighbourhood. A sufficiently small
Thom extension misses the compact evaluation image.
\end{proof}

\begin{corollary}\label{q:cor:point}
With \(P_F\) the point class,
\begin{equation}\label{q:eq:sectionpoint}
                      \mathcal S(1)=P_F+O(\mathbf q^2).
\end{equation}
\end{corollary}

\begin{proof}
The only section of \(\ell\)-degree zero is \(o\), regular and
isolated by its normal bundle. No positive vertical component
can occur and the marks are fixed, giving \(\mathcal S_0(1)=P_F\).
In degree one, the output cycle in the second fibre has virtual
dimension \(i=p+\zeta\cdot A'\). By Lemma~\ref{q:lem:seidelimage}
it is supported on the sweep of lines of anticanonical degree
\(i\) through a general point. These lines are free by
Lemma~\ref{double:freepoint}, so their parameter spaces have
dimension \(i-2\). The sweep has dimension at most \(i-1\),
giving \(\mathcal S_1(1)=0\).
\end{proof}

Extend the \(\mathbf q\)-adic order to an algebraic closure of
\(\Q((\mathbf q))\), with \(\nu(\mathbf q)=1\) and \(\nu(0)=\infty\).

\begin{lemma}\label{double:lem:abspower}
The even quantum ring has a character
\(\chi\) with
\[
       \nu(\chi(P_F))\le 1+t_+<2 .
\]
If \(c_1(F)\cdot C\le R' L\cdot C\) on every rational curve
with \(R'>0\), every such character satisfies
\(R'\nu(\chi(v))\ge w\) for \(v\in H^{2w}(F)\).
\end{lemma}
\begin{proof}
Simultaneously triangularize the regular representation. The diagonal entries give characters,
nonnegative in order on the ring over \(\Q[[\mathbf q]]\)
by integrality. By \eqref{minimal:sectiondata},
the eigenvalues of \(\mathcal S_+\) have average order
\(1+t_+\). Choose a diagonal entry of at most this order.
By \eqref{q:eq:seidelshift} and \eqref{q:eq:sectionpoint}
it is \(\chi(P_F)\) up to terms of order at least two.

For the second assertion take \(R'\) rational, which suffices
by approximation from above. The lattice over the valuation
ring generated by the rescaled homogeneous basis elements
\(\mathbf q^{-w/R'}v\) is closed under multiplication. Indeed
a contribution in class \(\gamma\) acquires exponent
\(L\cdot\gamma-c_1(F)\cdot\gamma/R'\ge0\) by virtual dimension.
Integrality for this lattice gives the claim.
\end{proof}

\begin{proposition}\label{minimal:pointpowers}
For every \(k\ge1\),
\(\ord_{\mathbf q}(P_F^{\star k})\le k(1+t_+)<2k\).
Every pair of points of every fibre of \(e\) can be joined by a chain
of rational curves of total \(L\)-degree at most three. On every fibre
\(H^{j,0}=0\) for \(j>0\), and \(b_2=\rho\).
Each fibre is simply connected.
\end{proposition}
\begin{proof}
For the character of Lemma~\ref{double:lem:abspower},
\(\ord_{\mathbf q}(P_F^{\star k})\le \nu(\chi(P_F^{\star k}))
=k\nu(\chi(P_F))\). Taking \(k=2\) gives a nonzero three-point invariant with two point
insertions in degree one, two or three. In fact \(P_F\cup P_F=0\).
The stable-map evaluation image must contain a general pair of points,
since otherwise representatives of the two point insertions avoid
the evaluation support. The relative spaces of two-marked maps in
these bounded degrees are proper over \(X\), using a fixed multiple
of \(L\) induced by a relatively ample bundle. Their images cover a
dense subset of \(\su\times_X \su\), hence all of it. Discarding any
branches off the path between the two marks proves the assertion.

The remaining assertions follow from
Lemma~\ref{family:chain} and the Lefschetz \((1,1)\) theorem.
\end{proof}

\subsection{Recovering the least degree}\label{family:least}

\begin{proposition}\label{family:descent}
Every nonconstant map \(\gamma:\PP^1\to X\) has positive integral
\(H\)-degree. The maps of degree one are precisely the
parametrizations of members of \(\sm\). In particular
\(d_0=p+2\) is the pseudoindex and the family is unique.
\end{proposition}
\begin{proof}
Write \(v=\deg\gamma^*H>0\). Pull \(e\) back to \(\PP^1\).
There is a continuous section because the fibre is connected and
simply connected by Proposition~\ref{minimal:pointpowers}.
Since \(-c=z-h\) is relatively ample, Corollaries~\ref{q:markov}
and~\ref{front:section-invariants} give a lift
\(u:\PP^1\to\su\) with
\[
          \deg u^*(-c)\le(t_+-1)v<0 .
\]
Indeed multiplication traces commute with this base change by
Lemma~\ref{minimal:lem:LH}.

Pull \(\pi\) back along \(\pi u\). On the resulting ruled
surface the section defined by \(u\) has positive
self-intersection \(\deg u^*c\). It is therefore equivalent
to a minimal section plus \(j\ge1\) rulings. The minimal
section gives a map to \(X\) of degree \(v-j\ge0\).
Iteration proves integrality.

For \(v=1\) the minimal section is contracted. If \(\pi u\)
is constant we recover the corresponding member. Otherwise
the surface is \(\mathbb F_\nu\) with \(\nu\le1\), by
intersection of the two sections. The degree of \(\ell\)
on the minimal section is \(\nu>0\), by ampleness on \(\sm\).
Blowing down this section gives the plane of
\S\ref{q:marked-system} associated with the resulting vertical
line. The other section is the strict transform of a line
avoiding the centre, hence gives a member of \(\sm\).
Since the argument applies to any beautiful family, all of them
parametrize the same minimal curves.
\end{proof}

\section{Lines and contractions on an evaluation fibre}
\label{minimal:firstfibres}

It will suffice in several cases to identify the fibres of \(e\).
By Proposition~\ref{minimal:prop:families}, our minimal family is
complete, unsplit and dominating, and \(e\) is smooth. Thus, on
the Fano manifold \(X\) of Picard number one, the criterion of
Occhetta, Solá Conde and Wiśniewski \cite[Theorem~1.1]{front:OSW} gives
\begin{equation}\label{minimal:all-fibres}
 \text{every \(F_x\) rational homogeneous}
       \quad\Longrightarrow\quad \text{\(X\) rational homogeneous}.
\end{equation}
For \(p=1\), Proposition~\ref{minimal:pointpowers} already gives
\(F_x\simeq\PP^1\) for every \(x\).

Often we know a model for just one fibre. If \(S\) is an
irreducible compact Hermitian symmetric space and \(Y\to B_0\)
is a smooth proper morphism of connected complex algebraic
varieties, Hwang and Mok \cite[Theorem~\(1'\)]{front:HM}
give
\begin{equation}\label{minimal:rigidity}
 Y_{b_0}\simeq S\text{ for some }b_0
      \quad\Longrightarrow\quad Y_b\simeq S\text{ for every }b .
\end{equation}
This applies to \(e\) by Proposition~\ref{minimal:prop:families}.
For auxiliary contractions we must check smoothness separately.

\paragraph{Recognition by the pseudoindex.}
For a smooth Fano \(m\)-fold \(Z\) let \(\iota_Z\) be the
least anticanonical degree of a rational curve. We will use
\cite[Theorem~1.3, p.~120]{minimal:DH} in the form
\begin{equation}\label{minimal:high-index}
 \iota_Z\ge m\ \Longrightarrow\ Z\simeq\PP^m\text{ or }Q^m,
 \qquad
 \iota_Z\ge m+1\ \Longrightarrow\ Z\simeq\PP^m .
\end{equation}
The second assertion follows by testing a line on the quadric
for \(m\ge2\) and is immediate for curves. Numerically
\(-K_Z\equiv jA\) with \(A\) ample integral gives \(\iota_Z\ge j\).

\subsection{Loci of curves on an evaluation fibre}\label{double:sec:absolutefamily}
In the dimension estimates write \(V=F\) and \(t=t_+\).
For curves on $V$ put $j=L\cdot C,\ i=c_1(V)\cdot C$.
For an irreducible component of rational curves proper and unsplit
after fixing a point and without multiple covers there, let $c_0$
be the codimension of the one-point evaluation image before fixing
the point. From a general point of the image the curves cover a closed
set of dimension at least \(i+c_0-1\). Indeed the space of
parametrizations has dimension at least \(p+i\) by
Lemma~\ref{front:maps}. Adding two marks, quotienting by
automorphisms and fixing the first value leaves at least
\(p+i+2-3-(p-c_0)=i+c_0-1\), and the second evaluation
has finite fibres off the fixed point by Lemma~\ref{front:two-points}.
If the entire family is proper and unsplit, semicontinuity
gives the bound at every point of its image.

All curves in the locus reached from a fixed point have numerical
class proportional to that of the family. More generally on a proper
family of connected genus-zero stable maps a divisor of degree zero
on every component pulls back equally by any two markings.
After clearing denominators the line bundle is trivial on every tree
and descends by base change. This works on the stack or after finite
base change over a test curve. When one mark is fixed and the other
dominates, the divisor is numerically trivial by injectivity of
numerical pullback under a proper surjection. Consequently if
$\rho(V)\ge2$, any nonzero indecomposable element of the additive
monoid generated by numerical rational curve classes satisfies
\begin{equation}\label{double:eq:abswidth}
                           i+c_0\le p .
\end{equation}
Indeed indecomposability excludes splitting and multiple covers.
The same bound holds for a family proper and unsplit through a
general point, since equality with the whole of $V$ in the locus
argument would again give $\rho(V)=1$.
Every rational curve class decomposes into such elements by positivity
and integrality of $j$.

Let $Z_0$ be irreducible and closed and let $\mathcal H$ be a
dominating family of lines with class outside the span of curves in
$Z_0$. Moving once from $Z_0$ by $\mathcal H$ gives a closed locus
having a component containing $Z_0$ with
\begin{equation}\label{eq:sweep}
  \dim\operatorname{Locus}(\mathcal H)_{Z_0}
       \ge \dim Z_0+i(\mathcal H)-1 .
\end{equation}
All curve classes there belong to the previous span enlarged by this
line direction, by the two-marking argument. For the dimension,
count endpoint pairs. With the last point fixed the starting points
are finite, since otherwise $Z_0$ would contain a curve proportional
to the line. Moving the last mark back to the first shows
that the component obtained from a family dominating $Z_0$
contains $Z_0$.

\subsection{The maximal anticanonical degree of a line}
\label{double:sec:absolutelines}

For \(\rho(V)\ge2\) write \(R\) for the largest anticanonical
degree of a line, temporarily \(-\infty\) if none exist. Once
\(R\) is finite put \(D_0=RL-c_1(V)\), \(\eta=2R-p\). Call
intersection with \(D_0\) the cost.

Use the character \(\chi\) of Lemma~\ref{double:lem:abspower}
on the even summand. Write \(\mu(v)=R\nu(\chi(v))\) once
\(R>0\).

\begin{lemma}\label{minimal:cost}
We have \(p/2<R\le p\), and \(D_0\) is nef and semiample.
For \(v\) of weight \(w\) we have \(\mu(v)\ge w\), and
\begin{equation}\label{double:eq:absbudget}
        0\le \mu(P_V)-p\le R(1+t)-p<\eta .
\end{equation}
Some term of \(P_V\star P_V\) costs less than \(2\eta\).
\end{lemma}
\begin{proof}
By \eqref{double:eq:abswidth} an indecomposable class of
\(L\)-degree at least two has \(i/j\le p/2\). Hence \(i\le R'j\)
on all rational curves for \(R'=\max(R,p/2)\). By the character
bound, \(p\le R'\nu(\chi(P_V))\le R'(1+t)<2R'\). Thus
\(R'=R>p/2\), proving \eqref{double:eq:absbudget} and the weight
bound. The upper bound \(R\le p\) is \eqref{double:eq:abswidth}.
Since \(D_0\) is nonnegative on rational curves and \(D_0-K_V\)
is ample, apply \cite[Theorems~1.1 and 13.1, pp.~728--729, 763]{rankFuj}.

In a product of classes of total weight \(w\), each term of
curve class \(\gamma\) has \(\mu\) at least
\(w+D_0\cdot\gamma\), including its power of \(\mathbf q\).
Since \(\mu(P_V\star P_V)=2\mu(P_V)<2p+2\eta\), the last
assertion follows.
\end{proof}

\begin{lemma}\label{minimal:noncover}
If the lines of anticanonical degree $R$ do not cover $V$, then
$\rho(V)=2$ and there is a covering line family of anticanonical
degree $a=p+1-R$, with $2\le a<R$.
\end{lemma}
\begin{proof}
From a point of the locus of a noncovering maximal family its
members cover at least $R$ dimensions. Every covering line family is
independent of it, so \eqref{eq:sweep} gives $i\le a$ for that family.

Suppose all covering lines have $i\le p-R$.
Every rational curve through a general point then has $D_0$-degree
at least $\eta$. Otherwise choose a counterexample of least $L$-degree
through a general point. Nefness of $D_0$ and minimality exclude
splitting and multiple covers after fixing that point. Thus $i\le p$
by the through-point bound. For $j\ge2$ we have $Rj-i\ge\eta$,
and for $j=1$ use the preceding paragraph.
A stable map through two general points has $D_0$-degree at least
$2\eta$. Indeed otherwise both points must be on the image of a
common nonconstant component. Take a counterexample connecting
two general points of least $L$-degree. Limits with both points
fixed remain normalizations of irreducible curves. Thus the
two-point fibre is finite by Lemma~\ref{front:two-points}. Freeness of a general curve in this dominating
family gives $p+i-1=2p$, hence $i=p+1$. We have $R\le p-1$
since a maximal family does not dominate. If $j\ge3$ then
$i>3R-2\eta=2p-R\ge p+1$, impossible. Lines were excluded.
If $j=2$ the family cannot degenerate even after fixing just one
general point, since two lines or a double line have anticanonical
degree at most $(p-R)+R=p$. The through-point family covers $V$,
contrary to $\rho(V)>1$.

This contradicts Lemma~\ref{minimal:cost} applied to two points.
Thus $i=a$ occurs. It is at least two by freeness and strictly below
$R$ by hypothesis. The two steps sweep all $p$ dimensions, so the two
classes span $N_1(V)$.
\end{proof}

\subsection{Chern numbers and the index of the fibre}\label{minimal:index}
For a smooth projective variety \(Z\) of dimension \(r\) put
\[
 e_Z=\chi_{\rm top}(Z),\qquad
 J_Z=\sum_{a,b}(-1)^{a+b}(a-r/2)^2h^{a,b}(Z).
\]
The second Taylor coefficient of \(\chi_y(Z)\) at \(-1\)
in \cite[Proposition~2.3, p.~143]{qLW}, together with the first
moment supplied by Serre duality, gives
\begin{equation}\label{q:eq:lw}
 6J_Z=\int_Z c_1(T_Z)c_{r-1}(T_Z)+\frac r2 e_Z .
\end{equation}
When \(e_Z\ne0\) put \(V_Z=J_Z/e_Z\), \(G_Z=12V_Z-r\).
For diagonal Hodge type \(V_Z\) is the variance of the weights
with multiplicities \(b_{2i}(Z)\).

For a divisor \(D\) on \(Z\) write
\(\mathfrak c_Z(D)=\int_Z D c_{r-1}(T_Z)\).
If \(f:Z\to B'\) is smooth with connected fibres \(V\) of
dimension \(a\), the tangent sequence gives
\begin{equation}\label{front:pushmoment}
 \mathfrak c_Z(D)=e_{B'}\mathfrak c_V(D|_V)
            +\mathfrak c_{B'}\big(f_*(D c_a(T_f))\big).
\end{equation}
In particular for a projective line fibration and \(D=c_1(T_f)\)
this gives \(\mathfrak c_Z(D)=2e_{B'}=e_Z\).
Indeed \(D^2=A D+B\) with \(A,B\) pulled back from the base.
The trace of \(D\) is \(A\) in the basis \(1,D\) and
\(f_*D^2=2A\) by Lemma~\ref{q:diagonal-trace}, so \(A=0\).

\begin{proposition}\label{q:twoV}
For \(p\ge2\) and \(c_1(T_F)=I L\) we have \(I>p/2\) and
\begin{equation}\label{primitive:moments}
  2I\int_F L c_{p-1}(F)+p e_F
     =12J_F=\frac{(2I-p)e_F}{p+2}(G_X-p-2).
\end{equation}
\end{proposition}
\begin{proof}
On even cohomology \eqref{minimal:sectiondata} and
Lemma~\ref{minimal:polar} give \(I(1+t_+)=p\), hence the bound.
By Lemma~\ref{q:diagonal-trace} the vanishing of both traces of
\(c_1(T_e)=(2I-p)h-Ic\) gives \(e_*(c\,c_p(T_e))=(2I-p)e_F H/I\).
Now compute \(\mathfrak c_{\su}(c)\) by \eqref{front:pushmoment}
over \(\sm\) and over \(X\), using \(c|_F=-L\). This gives
\[
 e_Xe_F=2e_{\sm}
       =-e_X\mathfrak c_F(L)+\frac{2I-p}{I}e_F\mathfrak c_X(H).
\]
Use \eqref{q:eq:lw} on \(X,F\), noting that \(e_X>0\)
by Theorem~\ref{minimal:hodge}. No division by \(e_F\) is needed.
\end{proof}

Thus \(c_1(F)=IL\) makes every evaluation fibre Fano.

\begin{proposition}\label{minimal:noline}
If the general fibre is not covered by lines, every
polarized fibre is \((\PP^p,\OO(2))\), and \(X\) is rational homogeneous.
Otherwise lines cover every fibre.
\end{proposition}
\begin{proof}
When \(\rho(F)\ge2\), Lemmas~\ref{minimal:cost}
and~\ref{minimal:noncover} give covering lines. Otherwise
\(c_1(F)=IL\). Take a covering family of minimal \(L\)-degree
\(j\), which exists by Proposition~\ref{minimal:pointpowers}.
It is proper and unsplit through a general point since a
smaller degree cannot pass through that point. Its locus from
there has dimension at least \(jI-1\). If \(j>1\), then \(j=2\)
and the locus is all of \(F\). Hence \(F=\PP^p\) by
\cite[Theorem~3.6]{front:Keb}, with \(L=\OO(2)\).
Apply \eqref{minimal:rigidity} and \eqref{minimal:all-fibres},
using transport of \(L\). In the covering case specialize the
lines by properness.
\end{proof}

\begin{proposition}\label{minimal:period}\label{prop:index}
Suppose \(p\ge2\), lines cover \(F\) and \(c_1(F)=I L\).
Then \(I\) is an integer in \((p/2,p+1]\).
Unless \(X\) is rational homogeneous we have
\begin{equation}\label{eq:int}
                  p\ge3,\qquad p/2<I<p .
\end{equation}
Multiplication by the point class is invertible over
\(\Q((\mathbf q))\), and for \(\epsilon=0,1\) the numbers
\[
              a_i^\epsilon=\sum_{j\equiv i\bmod I} b_{2j+\epsilon}(F)
\]
are invariant under \(i\mapsto i+\gcd(I,p)\).
\end{proposition}
\begin{proof}
Use Proposition~\ref{q:twoV} and test on a line. For \(I\ge p\)
use \eqref{minimal:high-index} and \eqref{minimal:all-fibres}.
Thus in the remaining case \(p\ge3\).
In the coefficient of \(\mathbf q^j\) in \(\mathcal S(1)\) the output weight is
\(p-jI\) by the dimension formula. It is negative for \(j\ge2\),
so \(\mathcal S(1)=P_F\) by \eqref{q:eq:sectionpoint}.
Use \eqref{q:eq:seidelshift} and \eqref{minimal:sectiondata}.
On either parity the operator shifts weight modulo \(I\) by \(p\),
forcing the stated equality of the corresponding dimensions.
\end{proof}
\subsection{The span of the tangent directions}
Let \(W\) denote the span at a general point of the directions of
the minimal curves. Their image under \(\tau_x\) of
\S\ref{q:marked-system} is the variety of minimal rational tangents
(VMRT). We work where \(W\subset T_X\) is a subbundle.

\begin{lemma}\label{geom:integrable}
Let \(V\) be a smooth Fano manifold of Picard number one and
\(\mathcal D\subset T_V\) a saturated integrable subsheaf.
Let \(V^\circ\) be the open set where \(T_V/\mathcal D\) is
locally free. If a nonconstant morphism \(f:\PP^1\to V^\circ\)
is tangent to \(\mathcal D\), then \(\mathcal D=T_V\).
\end{lemma}
\begin{proof}
The bracket modulo \(\mathcal D\) gives the Bott connection
on the quotient along \(\mathcal D\), hence a holomorphic
connection after pullback. Thus
\begin{equation}\label{geom:bott}
                \deg f^*\det(T_V/\mathcal D)=0 .
\end{equation}
The extended determinant is trivial by \(\rho(V)=1\)
and \eqref{minimal:descent}. In positive rank its dual gives a
nonzero form extending over codimension two by saturation,
impossible on \(V\).
\end{proof}

A general curve avoids any fixed codimension-two subset if
evaluation on the universal curve over a dense open of its
parameter space is smooth, by dimension. This holds on the
free locus of a full component, by vanishing of
\(H^1(f^*T_V(-t))\) at every mark \(t\).

\begin{lemma}\label{lem:bracket}
Let \(\Psi:\bigwedge^2 W\to T_X/W\) be the Frobenius tensor of
\(W\). At a general \(x\) each scalar component of \(\Psi_x\)
satisfies \(\omega(f,\dd f)=0\) on local lifts of \(\tau_x\).
If \(\Psi=0\), then \(W=T_X\) on its domain of definition.
\end{lemma}
\begin{proof}
For \(\xi\) framing \(T_\pi\) and \(\eta\) in \(E=T_e\),
\(\dd e[\eta,\xi]\) differentiates the lift \(\dd e(\xi)\)
along the fibre and belongs to \(W\). On a \(\pi\)-fibre the
map \(E=\OO(-1)^p\to T_{\sm,[C]}\otimes\OO\) has linear
columns in an affine coordinate. Their first derivatives and
values span a constant subspace. Hence
\([\xi,[\xi,E]]\subset T_\pi+E+[\xi,E]\)
at general points, proving the assertion by the pullback
Frobenius tensor. If \(\Psi=0\), apply the preceding lemma
to the saturation and a general member.
\end{proof}

\begin{lemma}\label{lem:linetangent}
Let \(Z\) be a smooth projective variety with a base point free
ample line bundle \(A'\). For a general point \(y\), the spaces of
rational curves of \(A'\)-degree one through \(y\) embed by the
tangent map as mutually disjoint smooth subvarieties of
\(\PP(T_y Z)\). A component of anticanonical degree \(i\) has
dimension \(i-2\). Its members are embedded and their normal bundles
have summands of degrees zero and one only.
\end{lemma}

\begin{proof}
The map given by \(|A'|\) is finite onto its image and a local
embedding at \(y\). Each curve maps isomorphically onto a line, so
is itself embedded. A tangent direction determines this image line
and hence the germ at \(y\) by the local embedding. This gives
injectivity. The normal bundle maps generically injectively into
the normal bundle of the image line in projective space, so no
summand has degree greater than one. Freeness at a general point
follows by Lemma~\ref{double:freepoint}.
For a line \(D\) the deformations fixing the point and its tangent
direction have space \(H^0(D,N_{D/Z}(-2))=0\), by taking the value
and first derivative of the normal section. Thus the tangent map
is a proper injective immersion, and the deformation space with
the point fixed is smooth of dimension \(i-2\).
\end{proof}

\subsection{Lines and secants}\label{geom:index}

\begin{lemma}\label{geom:lines-exist}
Let \(V\) be smooth projective of dimension \(m>0\), \(A\) an ample
line bundle, and \(c_1(T_V)=JA\) with \(J>0\) rational. The numerator
of \(J\) in lowest terms is at most \(m+1\). If \(2J>m+1\), there is a
covering family of rational curves of \(A\)-degree one.
\end{lemma}
\begin{proof}
Write \(J=P/Q\) with coprime positive integers \(P,Q\). By
Bézout's identity the numerical class \(A/Q\) is represented by an
ample line bundle \(B\). The Hilbert polynomial of \(B\) vanishes
at the integers \(-1,\ldots,-P+1\) by Kodaira vanishing. This proves
the first assertion.

Take a covering family of minimal \(A\)-degree \(j\), which
exists by \cite[Theorem~0.1, p.~766]{gfrKMM}. It is proper and
unsplit through a general point. As in
\S\ref{double:sec:absolutefamily}, its members through that point
sweep at least \(jJ-1\) dimensions. Thus \(jJ\le m+1\).
\end{proof}

On a smooth Fano \(m\)-fold \(V\) of Picard number one with a generated
ample polarization, let \(S\) be the smooth directions of a
covering component of lines through a general \(u\). Then
\begin{equation}\label{geom:vmrt-span}
     \dim S>(m-3)/2\quad\Longrightarrow\quad
                 \langle S\rangle=\PP(T_uV).
\end{equation}
Indeed if the span is proper, \(S\) is irreducible since
two components in that span must meet. Lemma~\ref{lem:bracket}
applies on free lines, since the kernel of evaluation of their
normal bundle is a sum of \(\OO(-1)\)'s.
A scalar bracket form \(\omega\) vanishes on pairs from the cone
whenever addition of two cone points has positive-dimensional
general fibres, as here. To see this, along a curve
\(a(t)+b(t)=v\) through a general pair the scalar \(\omega(a,b)\)
is constant since \(a'=-b'\). At a pole of order \(j\) the local
lifts \(t^ja,-t^jb\) coincide modulo \(t^j\) in the smooth cone.
Their pairing has order at least \(3j\), since for a local lift
\(f\) one has \(\omega(f,f_i)=0\), hence
\(\omega(f_i,f_l)=\omega(f,f_{il})=0\) by differentiation.
Thus the constant is zero. Integrability contradicts
Lemma~\ref{geom:integrable}.

\begin{lemma}\label{geom:span}
In Lemma~\ref{geom:lines-exist} assume \(\rho(V)=1\), \(A\) base
point free and \(m+2\le2J\le2m\). For general \(u\in V\) write
\(S_V\subset\PP(T_uV)\) for the directions of \(A\)-lines through
\(u\), and \(Z_u\subset V\) for their union.
\begin{enumerate}
\item If \(S_V\) is irreducible, it spans \(\PP(T_uV)\).
It is irreducible when \(2J\ge m+3\).
\item If \(\Sec(S_V)=\PP(T_uV)\), two general points are joined
by two lines and \([Z_u]^2\ne0\). If the secant variety is
proper, \(S_V\) is irreducible.
\end{enumerate}
\end{lemma}
\begin{proof}
By Lemma~\ref{lem:linetangent} the components are smooth and
disjoint of dimension \(s=J-2\), so \(2s\ge m-1\) implies
irreducibility. If \(S_V\) is irreducible, it spans by
\eqref{geom:vmrt-span}, since \(s\ge(m-2)/2\).

For (2) use addition on the affine cones of a pair of components
realizing the secant dimension. If the secant fills the space,
the two affine tangent spaces at general lifts sum to \(T_uV\).
Fix an exterior point on each of the corresponding lines.
With one exterior point held fixed, the possible motions of the
node \(u\) on that leg form the affine tangent space just described.
Indeed, modulo the line direction these motions are values of normal
sections vanishing at the exterior point, whereas variations of the
direction are first jets of sections vanishing at the node. Both
give the positive part of the normal fibre by the splitting in
Lemma~\ref{lem:linetangent}. Thus the motions of the two exterior
points lift simultaneously, by correcting the difference of the two
motions of the node. This proves dominance of two-line evaluation.

All legs over general endpoints \(v,w\) are free. The twice-marked
families are smooth over the node, so the chains through \(v,w\)
have dimension \(2(J-1)-m\). Their nodes give the whole intersection
\(Z_v\cap Z_w\), with finite fibres since each leg through a
general endpoint is determined by any second point. The two
sweeps have the same class by flatness on a dense open set, and
their proper nonempty intersection has positive degree against
\(A^{2(J-1)-m}\). Finally if two distinct components of \(S_V\)
exist, \(2s=m-2\). Addition on their cones has zero fibre
consisting only of the origin, and therefore has image of dimension
\(2s+2=m\). This proves the last assertion.
\end{proof}

\begin{corollary}\label{geom:severi}
Suppose \((V,A)=(F,L)\) in Lemma~\ref{geom:span} is a general
evaluation fibre with \((p,I)=(6,4)\) or \((27,18)\).
If the secant variety of \(S_F\) is proper, then \(F\) is
\(\LG(3,6)\) or \(E_7/P_7\), respectively, and \(X\) is rational
homogeneous.
\end{corollary}
\begin{proof}
The smooth irreducible \(S_F\subset\PP^{p-1}\) spans and projects
isomorphically to \(\PP^{p-2}\) from a point outside its secants.
Since \(I-2=2(p-3)/3\), Zak's classification
\cite[Theorem~5, p.~126]{primZakSeveri} gives the Veronese surface
or the Cayley plane in its minimal embedding. Irreducibility gives
a minimal covering family of lines with this entire tangent variety.
Mok's characterization \cite[Main Theorem, \S2.1]{front:Mok}
identifies the Picard number one Fano manifold \(F\) with the
corresponding Hermitian symmetric space. Apply
\eqref{minimal:rigidity} and \eqref{minimal:all-fibres}.
\end{proof}

\subsection{Changing the marked curves}
Write \(\PP_{\rm quot}\) for projectivization of one-dimensional
quotients. We will use the following construction several times.

\begin{lemma}\label{front:trivial}
Let \(G\) be a smooth projective variety swept from one point by a
projective family of chains of maps from projective lines,
allowing the domains to vary in smooth bundles.
A vector bundle trivial on every link is trivial on \(G\).
\end{lemma}
\begin{proof}
The pullbacks to the two marks on each link are isomorphic by
base change and evaluation. Thus the bundle becomes trivial on
a projective variety surjecting onto \(G\), using the endpoint
of the chain. Cut a dominating component down to a generically
finite surjection and take the Stein factor of its normalization.
The bundle stays trivial by the projection formula. Pull it
back to the normalization of \(G\) in a Galois closure. The group acts
in a frame by constant matrices by properness. Point stabilizers
act trivially on the fibres, so the quotient by the kernel of
this representation is a connected finite étale cover of \(G\).
It has degree one by Lemma~\ref{family:chain} and the frame descends.
\end{proof}

\begin{lemma}\label{minimal:smoothquotient}
On a smooth projective \(W\) consider finitely many diagrams
\(\sm_i\xleftarrow{\pi_i}\su_i\xrightarrow{f_i}W\)
of smooth projective varieties, with \(\pi_i\) a projective
line fibration and \(f_i\) a flat surjection with integral
geometric fibres. There is a smooth projective quotient
\(q:W\to Z\) whose fibres \(G\) are the chain classes of
the images of the \(\pi_i\)-fibres. On \(G\) the degrees on
these curves determine each class of \(H^2(G,\Q)\).
In the case of a single diagram with \(-K_W\cdot f_*C>0\)
on a \(\pi\)-fibre \(C\), each \(G\) is Fano with \(b_2(G)=1\)
and \(-K_G\cdot f_*C=-K_W\cdot f_*C\) for \(f(C)\subset G\).
\end{lemma}
\begin{proof}
Both ends of a step \(\su_i\times_{\sm_i}\su_i\to W\)
are flat and proper with integral fibres, and so are the end
maps of any chain space. Use each family once in a fixed
order and repeat this sequence, allowing stationary steps.
The successive loci from a point after each full sequence are
closed, irreducible and increasing. Equality after a repetition
gives stability under every step, so \(\dim W\) repetitions
suffice. For the end maps \(a,b\) of this chain space the
dimension of a class is the numerical dimension of \(b^*A\)
on a fibre of \(a\), with \(A\) ample on \(W\).
It is constant by flatness, testing with powers of a fixed ample
class on the chain space. The relation is closed by properness.

Consider each diagram in turn, suppressing its index.
For a reduced class \(G\), the preimage \(\su_G=f^{-1}(G)\)
is reduced by flatness and reduced fibres. Being \(\pi\)-saturated,
it is the inverse image of a reduced \(\sm_G\subset\sm\), so
its singular locus is saturated as well. If \(w\in G\) is singular,
the smooth locus of \(f\) in \(f^{-1}(w)\) is dense and consists
of singular points of \(\su_G\). On each \(\pi\)-fibre through
such a point, \(f\) is smooth on a dense open set, so the whole
image curve lies in the singular locus of \(G\). These curves
are dense in the one-step locus from \(w\) by flatness of the
projection to the first mark. The singular locus of \(G\) would
therefore contain its entire chain class. Thus \(G\) is smooth.

A degree-two class on \(G\) of degree zero on every link
pulls back on each \(\su_G\) from \(\sm_G\) by the bundle
formula. Its endpoint pullbacks agree on chains. Fixing the
first point and resolving the resulting chain space gives a
surjection to \(G\) with injective pullback, so the class is
zero. For each diagram the link degree is constant on \(G\)
since \(\su_G\) is integral. By flat base change
\(N_{\su_G/\su}=f^*N_{G/W}\), which also descends from
\(\sm_G\) by smooth pullback along \(\pi\). Thus \(N_{G/W}\)
is trivial on each link and hence on \(G\) by
Lemma~\ref{front:trivial}. For a single family of positive
anticanonical degree this proves the Fano assertion by
adjunction and \(b_2(G)=1\).

Put \(l=\codim_W G\). Since \(N_{G/W}=\OO_G^l\) and
\(H^1(\OO_G)=0\) by Lemma~\ref{family:chain}, the Hilbert scheme is smooth of dimension
\(l\) at \([G]\). Indeed the differences of local lifts of
regular equations over a square-zero extension give the
obstruction in \(H^1(N_{G/W})\), and global sections describe
first-order lifts. The universal family maps to \(W\) with
invertible differential along \(G\), by evaluation of constant
normal sections. Over a small analytic ball about \([G]\) this
identifies the family with a neighbourhood of \(G\) by compactness
and injectivity on the central fibre. All classes meeting a smaller
neighbourhood lie in the first one by closedness of the relation.
Each maps to a point in the ball by properness and hence is a
whole nearby member by dimension and connectedness of the smooth
fibres. Thus \(w\mapsto[G_w]\) is a holomorphic submersion onto
its image in the Hilbert scheme. It is algebraic by projectivity
and gives the required smooth quotient.
\end{proof}

\begin{lemma}\label{front:split}
Suppose \(e=gf\) with \(g:W\to X\) smooth of relative
dimension \(s\), and \(f\) smooth off a set of codimension at least two
in \(\su\). Suppose the tangents to \(f\)-contracted vertical
lines span the tangent space to a general \(f\)-fibre at a
general point. Then
\[
                f^*T_g|_C=\OO(-1)^s
\]
on every \(\pi\)-fibre \(C\), and \(\dd f:T_e\to f^*T_g\)
has constant rank along \(C\).
\end{lemma}
\begin{proof}
A general \(C\) misses the nonsmooth locus. By
Lemma~\ref{minimal:transport} the kernel is constant in
\(T_e|_C(1)\) after twisting, giving the splitting there.
Hence \(\deg f^*\det T_g|_C=-s\) on every \(C\). If \(C\)
contains one smooth point of \(f\), the maximal minors of
\(\dd f|_{T_e}\) are constants, not all zero. This gives
smoothness along \(C\) and the same splitting by constancy
of the kernel in Pl\"ucker coordinates.

The remaining fibres therefore lie over codimension at
least two in \(\sm\). Failure of the splitting is equivalent
to nonvanishing of cohomology on the fibre. Locally
\(R\pi_* f^*T_g\) is represented by a map of bundles of equal
rank, by twisting by a sufficiently positive relative divisor
finite flat over the base and restricting to it. Its determinant
cannot vanish only in codimension at least two. Now the entire
matrix on \(C\) is constant after twisting.
\end{proof}

\begin{proposition}\label{minimal:planeexchange}\label{minimal:quadexchange}
Suppose \(e=gf\) is a smooth factorization with connected fibres
and \(f\) has fibres \(\PP^r\) or \(Q^r\) with their hyperplane
polarization \(L\), where \(r\ge3\) in the quadric case.
The quotient of Lemma~\ref{minimal:smoothquotient} has fibres
\(\PP^{r+1}\) or \(Q^{r+2}\), respectively, polarized by \(h=g^*H\).
The original family on \(W\) is their relative incidence of
lines and marks. In the projective case
\(\su=\PP_{{\rm quot},W}(\Omega^1_{W/Z})\) with tautological
bundle \(T_\pi^\vee\).
\end{proposition}
\begin{proof}
In either model the lines through a point span its tangent
space. By Lemma~\ref{front:split}, \(T_f\) and \(f^*T_g\)
split as sums of \(\OO(-1)\) on each \(\pi\)-fibre \(C\).
Thus \(-K_W\cdot f_*C=r+2\) and Lemma~\ref{minimal:smoothquotient}
applies. On each \(G\), \(h\) is ample since it has degree one on
these curves and \(\rho(G)=1\). Every rational curve has \(h\)-degree
at least one by minimality on \(X\), so \(\iota_G=r+2\).

Consider the tangent directions on \(G\) from \(f^{-1}(G)\).
The calculation of Lemma~\ref{lem:bracket} applies verbatim,
since evaluation is smooth and its vertical tangent on \(C\)
is \(\OO(-1)^r\). At a general point the directions are a
linear image of the indicated projective space or quadric, by
the differential on \(T_\pi\). No alternating form on their
span can annihilate all wedges of lifts with first derivatives
unless it is zero. For the quadric pull it back before projection.
Using the quadratic form to raise one index gives an endomorphism
preserving all isotropic lines, hence scalar, and skewness gives zero.
The projective case is immediate. The span is therefore the whole
tangent space by Lemma~\ref{geom:integrable}. In particular
\(\dim G\le r+1\) or \(r+2\), respectively.

By \eqref{minimal:high-index}, \(G\) is a projective space or
a quadric, and \(h\) has degree one on its lines by minimality
and the class of \(f_*C\). Each such marked member is determined
by its line and mark, since projection to \(X\) recovers the
original parametrization. Hence \(T\) maps injectively to the
space of lines through the point, an isomorphism by dimension
and normality. This fixes the model of \(G\). The fibrewise
identifications give the relative incidence, and recording the
line tangent proves the last assertion.
\end{proof}

\begin{corollary}\label{front:uniform}
Suppose \(f,g\) have projective space fibres of dimensions
\(a-1,s\), with \(a\ge2,\ s\ge1\), as in
Proposition~\ref{minimal:planeexchange}. On each \(S=g^{-1}(x)\)
write \(F_x=\PP_{\rm quot,S}(V)\), where
\(V=\Omega^1_{W/Z}|_S\) is ample with tautological class \(L\).
If \(V\) has the same splitting type on every line of every \(S\),
in particular if \(\deg V\le a+1\), then \(X\) is homogeneous.
\end{corollary}
\begin{proof}
On a line of a \(q\)-fibre the pullback of \(g\) is given up
to twist by \(\OO\oplus\OO(1)^s\) since the indicated section
has relative tangent \(\OO(-1)^s\). On a line of \(S\), the
pullback of \(q\) is given by an extension of \(\OO\) by the
restriction of \(V\), by the section and its relative cotangent.
The extension splits by ampleness. Thus \(W\), of Picard number
two, carries two mutually uniform projective bundles in the sense
of \cite[Assumption~3.1 and Theorem~3.2, p.~7]{front:ORS}.
That theorem gives homogeneity of \(W\), hence of its contraction
base \(X\).
\end{proof}

\paragraph{Local triviality.}\label{minimal:blow}
A smooth projective family with all fibres isomorphic to one
Fano manifold is analytically locally trivial. Indeed high
anticanonical embeddings give points of one Hilbert orbit,
and the orbit map admits local sections. Projections given by
a distinguished extremal ray therefore glue. Their targets
in the applications below are again projective by the relative
anticanonical embedding.

\section{Several classes of lines on an evaluation fibre}
\label{minimal:directions}

For \(\rho(F)\ge2\) resume the notation of
\S\ref{double:sec:absolutelines}, with \(V=F\),
\(D=D_0=RL-c_1(F)\). Two covering line families whose degrees sum to
\(p+1\) sweep divisors in two steps when \(\rho(F)\ge3\).
The resulting pencil will give \(\rho(F)=3\) and determine
\(F\) up to the splitting types of two bundles.

\subsection{Two covering families and the Picard number}
\label{double:sec:absoluteflag}

\begin{proposition}\label{double:prop:abstwo}
If $b_2(V)\ge3$ then there are two numerically independent dominating
line families of anticanonical degrees $R,S$ with $R\ge S\ge2$ and
$R+S=p+1$.
\end{proposition}
\begin{proof}
By Lemma~\ref{minimal:noncover} a maximal family dominates.
Fix now a dominating family of maximal degree. If there is no
independent line of degree at least $S=p-R+1$, every rational
curve of $D_0$-degree zero is proportional to this family and
all other rational curves have $D_0$-degree at least $\eta$.
For lines this uses $i\le p-R$ outside the ray, and for the other
indecomposable classes $i\le p$. By the cone and contraction theorem
\cite[Thm.~1.1]{rankFuj} the morphism $\varphi:V\to V_0$ of $D_0$
contracts just that ray, since $-K_V$ is positive on the zero face.
Hence $\rho(V_0)\ge2$.

By Lemma~\ref{minimal:cost} take maps of cost below \(2\eta\)
joining two general points. Over \(V_0\) just one component is
nonconstant, also in every limit. Fix the first point and take a
proper family dominating by the other mark. Every divisor on
\(V_0\) annihilating the projected class has degree zero on every
component and is numerically trivial by the two-marking argument.
This contradicts \(\rho(V_0)\ge2\).

There is therefore an independent line of degree at least $S$.
Move from a point by this family and then by the dominating family
of degree $R$. If the first family failed to dominate or its degree
exceeded $S$, the dimension estimate would fill $V$ in two steps,
contrary to $\rho(V)\ge3$. Thus it dominates and has degree $S$.
Freeness gives $S\ge2$.
\end{proof}

\begin{proposition}\label{double:prop:absproduct}
Suppose \(\rho(V)\ge3\) and take two independent covering
line classes \(l_1,l_2\) as in Proposition~\ref{double:prop:abstwo}.
Then
\[
 V=\PP_{\PP^1}(\mathcal A)\times_{\PP^1}\PP_{\PP^1}(\mathcal B),
 \qquad L=A+B+U .
\]
The ranks are \(R,S\), the least splitting degrees are zero,
\(A,B\) are the tautological classes and \(U\) is the class
of a fibre over the curve. In particular \(\rho(V)=3\) and
the third ray dual to \(U\) is represented by a line.
This applies to any \(F_x\) carrying these two covering classes.
\end{proposition}
\begin{proof}
From any point take the locus by \(l_1\), then by \(l_2\).
By \eqref{eq:sweep} the successive dimensions are at least
\(R-1,p-1\) and must be equal to these bounds, since all
curves in the resulting locus lie in the two-dimensional span.
Use a component \(D\) containing the starting point, swept out
from an irreducible first locus \(D_1\). Its degrees on both
families are nonnegative by coverage. A positive degree would
make every line of that family meet \(D\), filling \(V\) by
the same two classes. Hence both degrees vanish. Distinct
such divisors are disjoint, since an effective nonzero
intersection would have degree zero on every curve of \(D\).

Two have proportional classes by countability of integral
cohomology, and positive multiples are linearly equivalent since
\(H^1(\OO_V)=0\). Their pencil after Stein factorization gives
\(V\to\PP^1\). Every \(D\) is contracted, and the supports of the
fibres are single such divisors by connectedness. Choose rational
classes \(A,B\) dual to \(l_1,l_2\) on their span. On the
two-step parameter space above, the endpoint pullback of \(A\)
equals numerically the middle pullback of \(L|_{D_1}\), by
descent along the second step. Thus \(A|_D\) is nef of numerical
dimension at most \(R-1\). Reverse the order for \(B\). Since
\(A+B\equiv L\) on \(D\), both dimensions attain their bounds.
Moreover \(-K_V\equiv RA+SB\) over the curve is relatively ample.

Relative generation by \cite[Theorem~13.1, p.~763]{rankFuj}
now gives contractions \(a:V\to V_A,\ b:V\to V_B\) over the
curve, with \(A=a^*\bar A,\ B=b^*\bar B\) relatively to
\(\PP^1\). The images \(D_A,D_B\) of each \(D\) have dimensions
\(R-1,S-1\). The joint map \(D\to D_A\times D_B\) is finite,
hence onto. Thus \(a,b\) are equidimensional elementary
contractions of lengths \(S,R\). By
Lemma~\ref{minimal:nojump}(2) they are projective
bundles, with relative hyperplane bundle \(L\).

For a general fibre \(D\), pushing \((L-A)^S=B^S=0\) along
\(a|_D\) gives \(c_1((a_*L)|_{D_A})=S\bar A|_{D_A}\)
numerically. The relative Euler sequence gives
\(c_1(D_A)=R\bar A|_{D_A}\), and similarly for \(D_B\).
Hence the joint map is unramified by the canonical divisor
formula and is an isomorphism since its target is Fano.
The supports \(D\) are numerically trivial over the curve,
so Lemma~\ref{front:vertical} makes them the scheme fibres.
The fibres on both bases are also reduced by smooth surjectivity.
Now the singular locus on any fibre is pulled back from
each factor by smoothness of \(a,b\). Surjectivity onto the
product forces it to be empty. Thus the joint map is finite
birational onto a smooth target, hence an isomorphism.

The two bases are projective space bundles since each factor
is a fibre of the other projection. Their hyperplane classes
lift since \(H^3(\PP^1,\Z)=0\) and \(H^2(\OO)=0\).
Normalize the least splitting degrees to zero, now taking
\(A,B\) tautological. Then \(L=A+B+d'U\) with \(d'\ge1\)
by a pair of minimum sections. The three classes define
nonconstant morphisms, so a chain joining general points has
positive degree for all three. Proposition~\ref{minimal:pointpowers}
gives \(2+d'\le3\). Thus the pair of minimum sections gives the
third line.
\end{proof}

\begin{lemma}\label{double:lem:abstrace}
In Proposition~\ref{double:prop:absproduct}, if the bundle degrees
are \(a,b\), then
\begin{equation}\label{double:eq:abslimits}
     0<2(1-t)=(2-a)/R+(2-b)/S-1,\qquad a+b\le1 .
\end{equation}
\end{lemma}
\begin{proof}
The classes \(A'=A-aU/R,B'=B-bU/S,U\) present \(B(V)\)
with relations \((A')^R=(B')^S=U^2=0\). Denote their lifts from
\(\sm\) by hats and the normalized relative even trace by
\(\mathcal P\). For each such variable \(D\) of
exponent \(l\), write \(\widehat D^l=hQ\) modulo base weights
at least two in the standard monomial basis. Only the coefficient
\(\lambda\) of \(D^{l-1}\) in \(Q\) contributes to the diagonal
of multiplication by \(\widehat D\), so
\(\mathcal P\widehat D=\lambda h/l\).
For \(A',B'\), restriction to the flags of the corresponding
projective fibres gives \(\lambda=l-1\) by \eqref{double:eq:flflag},
as both other lifts vanish. For \(U\) these flags first give
zero coefficients on \(A',B'\). The third line gives
\(\lambda=1\) by the same formula.
Now \(\widehat A+\widehat B+\widehat U=\ell\) has trace
\((1+t)h\), proving the formula. Use \(a,b\ge0,\ R,S\ge2\).
\end{proof}

\begin{proposition}\label{minimal:three}
For every complete minimal family as above,
\(b_4(X)\le b_2(F_x)=\rho(F_x)\le3\).
The restrictions \(N^1(\su)\to N^1(F_x)\) are onto. In case of
equality \(\rho(F)=3\), line classes span \(N_1(F)\) on the
general fibre.
\end{proposition}
\begin{proof}
The lower bound and surjectivity follow from
Theorem~\ref{minimal:hodge}, Proposition~\ref{minimal:pointpowers}
and Lemma~\ref{minimal:lem:LH}, with the Lefschetz \((1,1)\) theorem.
If \(\rho(F)\ge3\), apply Propositions~\ref{double:prop:abstwo}
and~\ref{double:prop:absproduct}.
\end{proof}

\begin{lemma}\label{minimal:special}
The maximum degree of a line is \(R\) on every \(F_x\). A numerical
class in \(\su\) giving a covering line family on the general fibre
does so on every fibre.
\end{lemma}
\begin{proof}
Properness gives the second assertion and also existence of \(R\)-lines
everywhere. Conversely a covering family on any one fibre has a free
member, where relative one-marked evaluation is smooth since
\(H^1(f^*T_{F_x}(-1))=0\). Hence its class covers the general fibre.
A line of higher degree \(R'\) on a special fibre could thus only be
noncovering. Its locus from a point has dimension at least \(R'\).
Following by a covering line of degree \(R\) or, in the case of
Lemma~\ref{minimal:noncover}, of degree \(a\), gives dimension greater
than \(p\). These classes are independent since they all have
\(L\)-degree one and different anticanonical degrees.
\end{proof}

\subsection{Three Picard generators on the evaluation fibre}

\begin{proposition}\label{minimal:rankthree}\label{bd:twofam}
If \(\rho(F)=3\), then \(X\) is homogeneous.
\end{proposition}
\begin{proof}
The two families in Proposition~\ref{double:prop:abstwo}
cover every \(F_x\) by Lemma~\ref{minimal:special}, so
Proposition~\ref{double:prop:absproduct} applies everywhere.
The three line classes are constant in \(\su\) by properness,
since they are the only lines by \(L=A+B+U\) and nefness.
Their dual classes extend by Proposition~\ref{minimal:three},
hence \(a=\int A^RB^{S-1}\) and \(b=\int A^{R-1}B^S\) are constant.
By \eqref{double:eq:abslimits} either all bundles are trivial,
giving the assertion by \eqref{minimal:all-fibres}, or just one
summand has degree one. In the latter case every fibre is
\[
 \PP^t\times\PP_{{\rm quot},\PP^1}
      (\OO(2)\oplus\OO(1)^{a-1}),\qquad
 L=\OO(1)\boxtimes\OO_{\rm quot}(1),\qquad a\ge2,\ t\ge1 .
\]
By \S\ref{minimal:blow} and constancy of the rays the scroll
projection with fibres \(\PP^{a-1}\) gives \(f:\su\to W\).
The divisor \(E\) of quotients killing \(\OO(2)\) is swept
out by the third line class and contains all its members.
Thus it is \(\pi\)-saturated by Lemma~\ref{minimal:transport}.
By Proposition~\ref{minimal:planeexchange},
\(\su=\PP_{\rm lines}(T_q)\) for a \(\PP^a\)-fibration \(q\)
on \(W\), with tautological line \(T_\pi\).
The hyperplanes cut by \(E\) give a quotient \(T_q\to M\)
with \(\OO(E)=T_\pi^\vee\otimes f^*M\).
Saturation gives \(M|_{\PP^a}=\OO(2)\). Thus the quotient
is a relative contact form. Indeed on each fibre a nowhere
vanishing section of \(\Omega^1(2)\) comes by Euler from
a nondegenerate alternating form, whose restriction at \(v\)
induces the contact pairing on \(v^\perp/\langle v\rangle\).
Hence \(2c_1(T_q)=(a+1)c_1(M)\). But on a line of \(\PP^t\),
\(\Omega_q^1=f_*T_\pi^\vee\) restricts to \(\OO(1)^a\)
and \(M\) to \(\OO(-1)\) by the formula for \(E\), impossible.
\end{proof}

\section{Long projective and quadric fibres}\label{minimal:switch}
Suppose now that \(\rho(F)=2\). Write \(e=gf\) when we
contract one ray in the evaluation fibres. We first treat the
cases in which the fibres of \(f\) are projective spaces of
dimension \(r\) with \(2(r+1)>p\), or quadrics of dimension
at least three. We will then construct such a factorization
from a noncovering maximal line class or from proportionality of
\(c_1(F)\) and \(L\).

\subsection{Excluding singular quadrics}\label{minimal:quad}

\begin{lemma}\label{minimal:quadnosplit}
Let \(e=gf\) with \(f:\su\to W\) an equidimensional elementary Mori
contraction and general fibre a smooth quadric \(Q^r,\ r\ge2\),
polarized by \(T_{\su/\sm}^\vee\) as a hyperplane. Then \(W\) is smooth
and \(f,g\) are smooth.
\end{lemma}
\begin{proof}
The relative Picard number is one, so the equality
\(K_\su+r(-c)\equiv_f0\) can be tested on a line in a general
quadric fibre. Apply \eqref{minimal:descent} with \(A=-c\)
to obtain a local adjoint contraction. By the quadric bundle
criterion of Andreatta and Wiśniewski \cite[Theorem~4.1(i)]{front:AW},
\(W\) is smooth
and \(f\) is a quadric bundle, possibly with degenerations.
Its relative hyperplane is \(T_{\su/\sm}^\vee\) up to an irrelevant
base twist, by the relative linear system of the adjoint contraction.
Also \(g\) is smooth by surjectivity of \(de\).
Write \(s=p-r\), which we can assume positive.

The lines on the general quadric span each tangent space. Thus
Lemma~\ref{front:split} applies by Lemma~\ref{front:vertical}.
If a singular fibre occurs, the general member of a discriminant
component has corank one. Indeed the base derivatives of a local
equation restrict to a base point free system of quadrics on the
kernel by smoothness of \(\su\), and vanish there for derivatives
along the constant-corank stratum.

Take a \(\pi\)-fibre \(C\) through such a vertex. All its points
are vertices by constancy of the rank of \(\dd f\). At a vertex
\([v]\) the lines of the fibre through it have directions given
by the induced quadratic form modulo \(v\). These directions
are constant along \(C\) by Lemma~\ref{minimal:transport}, so
they remain a smooth \(Q^{r-1}\) and the corank stays one.
On \(C\) the kernel and cokernel of \(\dd f:T_e\to f^*T_g\)
are therefore \(K=\OO(-1)^{r+1}\) and \(\OO(-1)\).
The intrinsic second differential on \(K\) is the nondegenerate
Hessian at the vertex with values in this cokernel. This would
identify \(K\) with \(K^\vee(-1)\), impossible.
\end{proof}

\subsection{A common degree bound}
Consider a smooth factorization \(e=gf\) as in
Proposition~\ref{minimal:planeexchange}, with \(f\)-fibre
\(\PP^r\) or \(Q^r\), the latter for \(r\ge3\), and with the
hyperplane polarization \(L\). Write \(S=g^{-1}(x)\),
\(s=p-r\), \(d=r+2=d_0-s\), and put
\[
  C=c_1(T_g)+sh,\quad D=dh-c_1(T_q),\quad
  V=\Omega^1_{W/Z}|_S .
\]
Here \(q:W\to Z\) is the quotient of that proposition and
\(h=g^*H\) on \(W\). We may suppose \(s>0\), as otherwise
\eqref{minimal:all-fibres} applies.

The variety \(W\) has Picard number two and \(Z,S\) have Picard
number one, by restriction of divisors and Leray--Hirsch.
Proposition~\ref{minimal:pointpowers} descends to give rational
chains on \(S\), so \(S\) is Fano by testing on a general free
curve. Both \(C,D\) come from \(Z\), since they vanish on the
lines of the \(q\)-fibres. Moreover \(C\) is positive on \(S\),
so \(c_1(W)=dh+C\) is ample by finiteness of \((g,q)\).

The incidence description realizes \(F_x\) inside
\(\PP_{\rm quot,S}(V)\), with tautological class \(L\).
Every rational curve on \(S\) has \(D\)-degree at least
\(\operatorname{rk} V\). Indeed \(D|_S=c_1(V)\), and in the projective
case \(V\) is ample. In the quadric case a least-degree quotient
of \(V\) on the normalized curve may be chosen isotropic. If
its degree is below the mean this follows by degree, and in
the balanced case the form is constant up to twist. Thus this
degree is positive by ampleness of \(L\) on the incidence.

Write \(\tau\) for the normalized trace over \(H^*(X)\) on
even cohomology of \(W\) or \(\su\), in units of \(H\).
The two traces agree on classes from \(W\) by
Lemma~\ref{minimal:lem:LH} since \(f\) has even fibres.
Pulling \(g\) back along the projection of a \(\pi\)-fibre
supplies a section, so Corollary~\ref{front:section-invariants}
gives \(\tau(C)=s\). Also \(\tau(c_1(T_f))=0\) by
Lemma~\ref{q:ordtrace} and additivity. With \(z=h-c\) on
\(\su\), the relative Euler sequence gives
\[
 c_1(T_f)=
 \begin{cases}
    h+(d-1)z-D & \PP^r,\\
    r(z-D/d) & Q^r .
 \end{cases}
\]
Indeed the quadratic form on \(T_q\) takes values in a line
bundle of class \(2(h-D/d)\) by determinants, so the isotropic
equation has class \(2(z-D/d)\). As
\(\tau(z)=t_+<1\), this proves
\begin{equation}\label{minimal:projectivetrace}
        \tau(D)<d,\qquad dC>sD\ \text{on }S,\qquad
        \iota_S>(s/d)\operatorname{rk} V .
\end{equation}

In the projective case put \(a=r+1\) and assume \(a>p/2\),
equivalently \(s\le a\). Then \(\operatorname{rk} V=d-1\) gives
\(\iota_S\ge s\). In the quadric case \(\operatorname{rk} V=d\) gives
\(\iota_S\ge s+1\) for every \(s\). Hence \(S=\PP^s\) or
\(Q^s\) by \eqref{minimal:high-index}, with the type constant
by the anticanonical volume. The latter possibility requires
projective first fibres and \(s\ge3\). There
\(a\le D\cdot l<a+1\) on lines \(l\) of \(S\), so \(V(-1)\)
is trivial on them. Two successive lines reach every point of
a smooth quadric from a fixed point, by intersecting the two
tangent hyperplanes with the quadric. Lemma~\ref{front:trivial}
gives \(V=\OO(1)^a\). Thus \(F_x=\PP^{a-1}\times Q^s\) and
\eqref{minimal:all-fibres} applies.

\subsection{Numerical constraints on the second base}
We also use the following calculation when \(f\) has other
fibres. Assume \(\rho(F)=2\), \(e=gf\), with \(f\) flat with
integral geometric fibres and \(g\) smooth with fibres
\(S=\PP^s,\ s>0\). Write
\[
         d=d_0-s=p+2-s,\qquad \xi=(c_1(T_g)+sh)/(s+1).
\]

\begin{lemma}\label{front:bundle-data}
Suppose \(f^*T_g|_C=\OO(-1)^s\) on each \(\pi\)-fibre \(C\).
There is a smooth chain quotient \(q:W\to Z\) with \(Z\) and
its fibres \(G\) Fano of Picard number one and of diagonal
Hodge type. The class \(\xi\) comes from an ample rational class
on \(Z\), \(h|_G\) is an ample integral polarization, and
for an integer \(k\)
\begin{equation}\label{front:common}
\begin{gathered}
 c_1(W)=dh+(s+1)\xi,\quad c_1(T_q)=dh-k\xi,\quad
 c_1(Z)=(k+s+1)\xi,\quad T_g|_G=\OO_G(-h)^s,\\
 b=\dim G\ge d-1,\qquad \tau_{W/Z}h=(k/d)\xi,\qquad
 x^k P_G(x)\equiv P_G(x)\pmod{1-x^d},
\end{gathered}
\end{equation}
where \(\tau_{W/Z}\) is the normalized relative trace and
\(P_G(x)=\sum b_{2i}(G)x^i\).
\end{lemma}
\begin{proof}
The formula for \(c_1(W)\) gives \(-K_W\cdot f_*C=d\).
Apply Lemma~\ref{minimal:smoothquotient}. Since \(\xi\) vanishes
on the chain curves and has degree one on the lines of \(S\), it
descends numerically to an ample class on \(Z\). Indeed \(\rho(W)=2\)
by Leray--Hirsch for \(g\), so \(\rho(Z)=1\). The images of
the lines of \(S\) are free curves since \(T_W\) is nef there
and \(q\) is smooth. Thus \(Z\) is Fano, and
\(k+s+1=c_1(Z)\cdot q_*l\) for a line \(l\) of \(S\).
Lemma~\ref{minimal:lem:LH} for \(g,q\) and Theorem~\ref{minimal:hodge}
give diagonal Hodge type.

On \(G\) the class \(h\) is ample by its degree on \(f_*C\).
Lemma~\ref{front:trivial} trivializes \(\End(T_g)|_G\).
Its algebra structure in a frame is constant by properness, so
matrix units split \(T_g|_G\) as copies of one line bundle,
necessarily of class \(-h\). Thus \(c_1(G)=dh|_G\) gives the
dimension bound by \eqref{minimal:high-index}. Pull \(q\) back
along the projection of \(l\). Its section has relative Chern
number \(-k\), and Corollary~\ref{front:section-invariants}
gives both the trace and the divisibility.
\end{proof}

For the Picard number one assertion of
Theorem~\ref{family:main} we use induction in lower dimension
and, in the same dimension, for larger pseudoindex. Equivalently, in the least dimension of
failure take a counterexample of maximal pseudoindex, which is
bounded by the dimension plus one.
For the rest of this subsection assume
\begin{equation}\label{front:gap}
                 b\ge s,\qquad d<k<(1+1/s)d .
\end{equation}

\begin{lemma}\label{front:variance}
The variety \(Z\) is homogeneous with primitive polarization
\(\xi\) and index \(I=k+s+1\). For \(L_Z=G_Z/I\) we have
\begin{equation}\label{front:moment}
          G_G=\frac{(s+1)d-sk}{s} L_Z-(s+1)d,\qquad
          b_4(G)+b_4(Z)=b_4(X)+[s>1].
\end{equation}
\end{lemma}
\begin{proof}
We transfer freeness of the minimal curves from \(X\) to \(Z\).
Take a rational curve of \(\xi\)-degree \(0<v\le1\) in \(Z\).
The fibres of \(q\) are simply connected by
Lemmas~\ref{minimal:smoothquotient} and~\ref{family:chain}, so
Corollary~\ref{front:section-invariants} and \eqref{front:common}
give a lift over its normalization of \(h\)-degree
\[
                    h_0\le(k/d)v<(1+1/s)v .
\]
The integer \((s+1)v-sh_0\), the degree of \(c_1(T_g)\),
is positive. Hence \(h_0\le1\). If \(h_0=0\), the lift is a
line in a \(g\)-fibre and \(v=1\). Otherwise
Proposition~\ref{family:descent} gives \(h_0=1\), so again
\(v=1\), and the projection to \(X\) is free.

In the second case pull \(g\) back to this parametrized curve
in \(X\). A section of smallest \(\xi\)-degree has nonpositive
relative anticanonical degree by Lemma~\ref{front:maps}.
It therefore has \(\xi\)-degree zero, since the degrees of
sections differ by integers. It lies in a fibre \(G\) of \(q\),
so its relative tangent bundle is \(\OO(-1)^s\) by
\eqref{front:common}. The pullback of \(g\) is consequently
\(\PP_{\rm lines}(\OO\oplus\OO(-1)^s)\). Indeed a section
lifts the projective bundle to a vector bundle, and after
twisting to make the section line trivial, the quotient is
\(\OO(-1)^s\) and the extension splits. Our original lift
corresponds to a subline of degree \(-1\), so \(T_g\) there
is a quotient of \(\OO(1)\oplus\OO^s\).

In both cases \(T_W\) is nef on the lift, hence so is its
quotient \(q^*T_Z\). Lines in the \(g\)-fibres realize \(v=1\).
Thus \(Z\) has pseudoindex \(I>d_0\), dimension \(n+s-b\le n\)
and a beautiful family by Proposition~\ref{minimal:prop:families}.
Induction gives homogeneity and hence primitivity of \(\xi\).

The bundle formula and Leray--Hirsch give diagonal Hodge type,
the Betti number identity and \(G_X+s(s+1)=G_Z+G_G\).
Apply \eqref{front:pushmoment} to \(h\) over both bases.
Multiplying by \(2/e_W\) and using \eqref{q:eq:lw} gives
\[
       \frac{G_X}{d+s}=\frac{G_G}{d}+\frac{k}{d}\frac{G_Z}{I},
\]
since \(q_*(h c_b(T_q))=e_G(k/d)\xi\) by the relative diagonal
formula. Elimination gives \eqref{front:moment}.
\end{proof}

\begin{lemma}\label{front:line-projection}
We have \(T_g(h)=q^*E\) for a rank \(s\) bundle on \(Z\).
For \(G=q^{-1}(z)\) there is a finite map
\(\lambda_z:G\times\PP^{s-1}\to D_z\) to the directions of lines
on \(Z\) through \(z\), pulling back the polarization to
\(h+\OO_{\PP^{s-1}}(1)\). In particular \(h|_G\) is generated
and \(b\le k\).
\end{lemma}
\begin{proof}
The class \(h\) is integral. The integral class \(h|_G\) lifts to \(W\)
by Leray, since \(H^1(G,\Z)=0\) and the homogeneous base is
simply connected with \(H^3(Z,\Z)=0\). It lifts as a line bundle
since \(H^2(W,\OO)=0\). The difference from \(h\) is a multiple
of \(\xi\), integral on a line of \(S\). Hence \(T_g(h)=q^*E\)
for a rank \(s\) bundle \(E\) on \(Z\), by fibrewise triviality.

The map \(q\) embeds each \(S\) linearly. Thus
\(T_g|_G\subset T_zZ\otimes\OO_G\).
Its projectivization gives the stated map and polarization.
Finiteness follows by ampleness and implies
\(b+s-1\le\dim D_z=I-2\).
\end{proof}

\paragraph{Reading a marked diagram.}
For a homogeneous \(Z\) of Picard number one with \(\xi\) primitive
write \(A_{ij}=\langle\alpha_i,\alpha_j^\vee\rangle\) and
let \(i\) be its mark. Then \(b_4(Z)\) counts its neighbours
by the length-two Schubert cells, and
\begin{equation}\label{front:root}
       I=\sum_{\beta}\langle\beta,\alpha_i^\vee\rangle,\qquad
       L_Z=2\sum_j(A^{-1})_{ij}.
\end{equation}
The sum runs over positive roots outside the Levi. Their sum is
\(I\omega_i\) by the tangent representation. For the second
identity, \(L_Z=2\mathfrak c_Z(\xi)/e_Z\) by \eqref{q:eq:lw}.
The functional \(2\mathfrak c/e\) is unchanged by pullback to the
full flag by \eqref{front:pushmoment}. There it takes the value
two on every simple root, the relative tangent class of the
corresponding line fibration. Expand \(\xi=\omega_i\) in simple roots.

Let \(D_z\) be the lines of \(Z\) through \(z\), polarized by
their directions. It is smooth of dimension \(I-2\) since \(T_Z\)
is generated. It is connected since each component would contain a
Borel-fixed line, and the Schubert curve is unique. For a long
mark, \(D_z\) is the product of the flag varieties of the adjacent
Levi components marked at the neighbours \(j\), with degrees
\(-A_{ij}\). Indeed the Levi orbit of the simple root direction
is this closed orbit by its weight. Its dimension counts positive
Levi roots \(\gamma\) with
\(\langle\gamma,\alpha_i^\vee\rangle=-1\).
In the first sum of \eqref{front:root} reflection in \(\alpha_i\)
pairs off all terms except \(\alpha_i\) and \(\gamma+\alpha_i\)
for precisely these roots. Thus it has the full dimension.

In particular the Lagrangian Grassmannian has Veronese directions,
and the spinor variety of maximal isotropic \(m\)-spaces in
dimension \(2m\) has index \(2m-2\) and directions \(\Gr(2,m)\)
with the Pl\"ucker polarization. These follow also by writing the
respective tangents as symmetric and alternating matrices.

For a terminal classical mark the remaining cases are
\(\PP^{I-1}\) or \(Q^I\), hence \(L_Z\le I+1\)
by \eqref{front:root}. Here we identify the odd orthogonal
maximal Grassmannian with a spinor variety in one higher dimension.

\subsection{Two projective space fibrations}

\begin{theorem}\label{minimal:longplane}
Suppose \(e=gf\) is a smooth factorization with \(f\)-fibres
\(\PP^{a-1}\), polarized by \(L\) as a hyperplane, \(a\ge2\).
If \(a>p/2\), then \(X\) is rational homogeneous.
\end{theorem}
\begin{proof}
By \eqref{minimal:projectivetrace}, its sequel and
Lemma~\ref{front:bundle-data}, take
\(S=\PP^s,\ 1\le s\le a\), with \(G=\PP^a,\ k=\deg V=a+v\).
We may assume \(v\ge2\) by Corollary~\ref{front:uniform}.
Thus \(d=a+1<k<(1+1/s)d\), and Lemmas~\ref{front:variance}
and~\ref{front:line-projection} apply.

We mark a line of \(S\) through the given point. The flag variety
\(W'=\PP_{\rm lines}(T_g)=W\times_Z Z'\), with
\(Z'=\PP_{\rm lines}(E)\), fibres over the space \(X'\)
of lines of \(g\) and over \(Z'\), by \(g',q'\) respectively.
On a \(q'\)-fibre \(G\), \(T_{g'}\) is \(\OO(-1)\).
A \(g'\)-fibre \(l\) maps isomorphically into \(Z'\), already
mapping to a line of \(Z\). Thus \(N_{l/Z'}\) has degrees at most
one since \(T_{Z'/Z}|_l=\OO(-1)^{s-1}\) by \(T_g|_l=\OO(2)\oplus\OO(1)^{s-1}\) and the marked tangent \(\OO(2)\).
Also \(-K_{Z'}\cdot l=2+k\) since \(T_{q'}|_l=V^\vee|_l\).

Apply Lemma~\ref{minimal:smoothquotient} to \(g',q'\).
Over a chain class \(Y\subset Z'\) the \(g'\)-saturated inverse
image gives smooth fibrations
\(X_1\xleftarrow{g_1}W_1\xrightarrow{q_1}Y\)
with fibres \(\PP^1,\PP^a\). Thus \(\rho(X_1)=1\), and \(X_1\)
is Fano since \(-K_{X_1}\) has degree \(a+2\) on the image of a line of \(G\). For \(l=g_1^{-1}(x')\),
\[
  0\to V^\vee|_l\to T_{x'}X_1\otimes\OO_l\to N_{l/Y}\to0
\]
dualizes to a surjection on sections onto \(H^0(l,V|_l)\)
since \(N_{l/Y}\subset N_{l/Z'}\).
Thus the directions on \(X_1\) of lines of \(G\) form the scroll
\(\PP_{\rm quot}(V|_l)\) in its complete tautological system,
spanning a subbundle \(A\subset T_{X_1}\) of rank \(2a+v\).
Lemma~\ref{lem:bracket} applies here, since evaluation from the
relative incidence of lines of \(q_1\) is smooth with vertical
tangent an extension of \(\OO(-1)\) by \(\OO(-1)^{a-1}\)
along a marked member.

If any \(V|_l\) has a degree-one summand choose that chain class.
The quotient gives a linear section of the scroll. At each of
its points the affine tangent contains the whole section and
the ruling. It is isotropic for the Frobenius tensor by
differentiating the bracket identity. As the rulings span \(A_{x'}\), every such section annihilates the tensor. Move the mark along a corresponding line
of \(G\). By Lemma~\ref{minimal:transport} on the original family,
the horizontal \(L\)-line tangent is transported, and its image by
\(\dd f\) is projectively constant in \(T_g\) along this line by
Lemma~\ref{front:split}. Hence the transported section projects
to the line of the new flag, being of degree one with that tangent.
The projected curve in \(X_1\) is everywhere tangent to the kernel
of the Frobenius tensor. The Bott connection on \(T_{X_1}/A\) exists along it
since bracket modulo \(A\) is independent of the lift in those
directions. As in Lemma~\ref{geom:integrable}, \(A=T_{X_1}\).

Hence \(\dim Y=k+1\) and \(Y=\PP^{k+1}\) by
\eqref{minimal:high-index}, since \(\xi\) has degree one on \(l\).
The directions of the \(g_1\)-fibres are linear on each \(G\)
since \(T_{g_1}|_G=\OO(-1)\), giving
\(W_1=\PP_{\rm lines}(B)\) for a subbundle \(B\subset T_Y\) of rank \(a+1\).
Euler on \(l\) gives \(\deg B=2(a+1)-k\), so
\((T_Y/B)(-1)\) has rank and degree \(v\).
Its Chern polynomial divides \(1+t+\cdots+t^{k+1}\).
The roots are simple of modulus one, while linear coefficient
\(v\) requires \(v\) copies of \(-1\), impossible.

Thus all degrees are at least two with sum \(k\le2a+1\),
so the splitting is constant. Apply Corollary~\ref{front:uniform}.
\end{proof}

\subsection{The quadric incidence}

\begin{theorem}\label{minimal:longquad}
Under the hypotheses of Lemma~\ref{minimal:quadnosplit} with \(r\ge3\),
\(X\) is rational homogeneous.
\end{theorem}
\begin{proof}
By that lemma and \eqref{minimal:projectivetrace} we may
assume \(S=\PP^s,\ s>0\). On each line \(l\) of \(S\)
the mean degree \(D\cdot l/d\) of \(V\) belongs to
\([1,1+1/s)\) and is half-integral by the form. If it equals
one, \(V=\OO(1)^d\) by the least-degree bound and
Lemma~\ref{front:trivial}. After twisting the quadratic form
is constant, so \eqref{minimal:all-fibres} applies.

It remains that \(s=1,\ D\cdot l/d=3/2\).
By duality and the lower bound on the least degree we have
\(d=2m\) and the splitting on \(S\) is
\(\OO(1)^m\oplus\OO(2)^m\). The high summands form a global
subbundle by base change and evaluation after twisting by
\(T_g^\vee\). The projectivized low quotient lies in the
quadric by degree and defines \(E\subset \su\), with
\(E_x=\PP^1\times\PP^{m-1},\quad L|_{E_x}=\OO(1,1)\).
It is swept by the \(L\)-lines projecting to degree one on
\(S\), and conversely each such line comes from the low
quotient. Thus \(E\) is \(\pi\)-saturated by
Lemma~\ref{minimal:transport}, and its normal bundle is trivial on
each of its \(\pi\)-fibres.

On \(E\), the relative tangent \(T'=T_{E/W}\) is maximal
isotropic in \(T_f\) for the nondegenerate form with values in
a line bundle \(\mathcal L\) given at an isotropic line \(A\)
by the description \(\Hom(A,A^\perp/A)\).
Hence \(N_{E/\su}=(T')^\vee\otimes\mathcal L\).
Along a \(\pi\)-fibre in \(E\) the normal bundle is trivial
and \(T_f\) has all degrees \(-1\). Thus \(\mathcal L\) has
degree \(-2\), so \(T'\otimes T_\pi\) descends to
\(\pi(E)\), smooth since \(E\) is smooth and saturated.

Consequently \(\mathcal T=\operatorname{Fl}_E(T')\) has a
projective line fibration over the complete flag bundle of
this descent. Over \(X\) its fibre is
\(\PP^1\times\operatorname{Fl}(1,\ldots,m-1;m)\), since a
tangent flag on \(\PP^{m-1}\) completes the tautological line
to a flag. The two factors of \(E_x\) are distinguished by
\(f\). Thus by \S\ref{minimal:blow} forgetting the first factor
or one step of the flag gives \(m\) further smooth projective
line fibrations.

The vertical tangent degrees form the nonsingular Cartan matrix
of \(A_1\sqcup A_{m-1}\). The first fibration gives a further
class by \(h\)-degree one. Leray bounds \(b_2\) by \(m+1\), so
these independent \(K\)-negative elementary rays number exactly
\(\rho(\mathcal T)\). By \cite[Theorem~A.1]{front:OSW},
\(\mathcal T\) is a complete flag variety, so its contraction
onto \(X\) is parabolic.
\end{proof}

\subsection{A noncovering line class}
\begin{lemma}\label{front:fill}
Suppose \(\rho(F)=2\). On each \(F_x\) let a covering family
of lines of anticanonical degree \(2\le a\le p\) have degree zero for
a fixed rational divisor \(B'\) on \(\su\). Suppose also that
\(B_x=B'|_{F_x}\) is numerically \(L\) on an irreducible
\(Z\subset F_x\) of dimension at least \(p+1-a\).
Then equality holds and \(B'\) gives a smooth factorization
\[
         \su\xrightarrow{f}W\xrightarrow{g}X
\]
with first fibres \(\PP^{a-1}\) polarized by \(L\).
Each such \(Z\) is finite over \(g^{-1}(x)\).
\end{lemma}
\begin{proof}
The line class is outside the span of curves of \(Z\) by
\(L-B_x\). Thus \eqref{eq:sweep} gives equality and the lines
from \(Z\) fill \(F_x\). On this two-marked family the pullback
of \(B_x\) at the second mark equals its nef pullback at the
first. Hence \(B'\) is relatively nef. Since
\(c_1(F_x)=aL+b B_x\) for a fixed \(b\), \(mB'-K_\su\) is
relatively ample for large \(m\). Relative generation by
\cite[Theorem~13.1]{rankFuj} gives the contraction, elementary
since \(\rho(\su/X)=2\). Its length is \(a\) by integrality of
\(L\) and the given lines.

Every component \(J\) of a fibre of \(f\) meets \(Z\). Indeed
a general point of \(J\) is reached by a line from \(Z\)
contained in this fibre and therefore in \(J\). As \(B_x|_Z\)
is ample, the intersection is finite. The dimension inequality
in \(F_x\) gives \(\dim J\le a-1\), with the reverse bound from
the lines through a general point of \(J\). Hence \(f\) is a
projective bundle by Lemma~\ref{minimal:nojump}(2).
Now \(g\) is smooth by surjectivity of \(\dd e\).
\end{proof}

\begin{proposition}\label{minimal:twostep}
Suppose that the lines of largest anticanonical degree do not
cover \(F\), or that \(\rho(F)=2,\ c_1(F)=RL\) and some
numerical class of lines does not cover \(F\). Then \(X\) is
rational homogeneous.
\end{proposition}
\begin{proof}
We have \(\rho(F)=2\) and independent line classes of degrees
\(R,a\) with \(R+a=p+1\), the first noncovering and the
second covering. Indeed use Lemma~\ref{minimal:noncover} in
the first case. In the second choose any covering class and
apply \eqref{eq:sweep} after the noncovering one, giving
\(2R-1\le p<2R\). The classes and their coverage properties
persist by Lemma~\ref{minimal:special} and its proof. We use
\(R\)-lines and \(a\)-lines for these fixed classes even if \(R=a\).

By Proposition~\ref{minimal:three} choose a class \(B'\) on
\(\su\) of degrees \(1,0\) on the two classes in this order.
On any \(F_x\) the first family from a point of its locus
sweeps an irreducible \(Z\) of dimension at least \(R=p+1-a\),
on which \(B_x\equiv L\). Apply Lemma~\ref{front:fill} with
the second family, using its notation.

If \(R=a\), Theorem~\ref{minimal:longplane} applies.
Otherwise take general \(x\). On \(F_x\) the semiample class
\(RL-c_1(F_x)=(R-a)(L-B_x)\) contracts the \(R\)-lines by
Lemma~\ref{minimal:cost}. Its fibres map finitely to
\(T=g^{-1}(x)\) since \(B_x\) is ample on them. Thus \(Z\) is a
fibre component of maximal dimension \(R\). The \(R\)-lines
through a general point of \(Z\) sweep it by the same dimension
bound. Hence any two general points of its normalization are
joined by a line, by lifting across the finite normalization.
A component of these lines dominates pairs and is proper by
degree one. Apply \cite[Theorem~3.6]{front:Keb} with twice
the pullback of \(L\). The normalization is \(\PP^R\) and
the pullback is \(\OO(1)\).

Write \(v:\PP^R\to T\) for the resulting finite surjection
and \(\varphi=f|_{F_x}\). Then \(F_x=\PP_{{\rm quot},T}(V)\)
with tautological class \(L\) for
\(V=\varphi_*\OO(L)\), an ample bundle of rank \(a\). Write \(d\)
for the degree of \(v^*c_1(V)\). Positivity on lines gives
\(d\ge a\). The projective bundle and ramification formulas give
\[
     c_1(F_x)=aL+\varphi^*(c_1(T)-c_1(V)),\qquad
     R-a+d=\deg v^*c_1(T)\le R+1 .
\]
Equality \(d=a\) would give splitting \(\OO(1)^a\) on every line
upstairs, so the degree-one quotients would give covering \(R\)-lines.
Thus \(d=a+1\) and \(v\) is étale. Since
\(1=\deg(v)\chi(T,\OO_T)\), \(v\) is an isomorphism.

By \eqref{minimal:rigidity} for the smooth family \(g\), every
fibre is \(\PP^R\). The corresponding ample bundles \(V\) all
have degree \(a+1\) by the projective bundle formula and
local constancy. Apply Corollary~\ref{front:uniform}.
\end{proof}

\subsection{Proportional polarizations}

\begin{theorem}\label{minimal:proportional}
If \(c_1(F)\) is proportional to \(L\) and \(\rho(F)>1\),
then \(X\) is rational homogeneous.
\end{theorem}
\begin{proof}
By Propositions~\ref{minimal:noline}, \ref{prop:index},
\ref{minimal:rankthree} and~\ref{minimal:twostep} we can assume \(\rho(F)=2\),
\(c_1(F)=RL,\ 2R>p\) and all line classes covering on \(F\).
Every extremal ray on each \(F_x\) has a line, by
\eqref{double:eq:abswidth} applied to a minimal curve in it.
Both rays on \(F\) cover every \(F_x\). No new ray can occur.
Indeed its lines could not cover by the proof of
Lemma~\ref{minimal:special}. Their locus from a point has
dimension at least \(R\ge p+1-R\). Applying the nefness
argument of Lemma~\ref{front:fill} on this \(F_x\) with
each original covering class makes both original rays extremal.

Thus both contractions exist over \(X\), using lifts of the
supporting classes by Proposition~\ref{minimal:three}.
Their fibres meet in finite sets, so one has general dimension
at most \(R-1\) since \(p<2R\), hence exactly \(R-1\) by
the line locus bound. Its restrictions to the \(F_x\) have
the same general dimension by constancy of the numerical
dimension of the supporting class. Every fibre component has
dimension at most \(p-(R-1)\le R\), by the lines of the other
ray. Since \(K_{F_x}+RL\equiv0\), Lemma~\ref{minimal:nojump}(1)
on each \(F_x\) gives equidimensionality. Part (2) on \(\su\)
and Theorem~\ref{minimal:longplane} conclude.
\end{proof}

\section{The other contraction in relative Picard number two}
\label{minimal:ranktwo}

Assume henceforth that \(c_1(F)\notin\Q L\), and suppose
\(X\) is not rational homogeneous. By Propositions~\ref{minimal:three},
\ref{minimal:twostep} and \ref{minimal:rankthree}
we have \(\rho(F)=2\), and the lines of degree \(R\) cover.
By Lemma~\ref{minimal:special}, \(\mathcal D=-Rc-c_1(T_e)\) restricts
on each \(F_x\) to a nonzero nef \(D_x=RL-c_1(F_x)\).
As \(\mathcal D-K_\su\) is relatively ample, it gives an elementary
contraction of fibre type and length \(R\),
\[
                \su\xrightarrow f W\xrightarrow g X .
\]
The contraction with connected fibres on \(F_x\) is denoted
by \(\varphi_x:F_x\to Y_x\). Write \(s=\dim Y_x\) for the
numerical dimension of \(D_x\), independent of \(x\), and
put \(r=p-s\). Thus \(1\le s,\ R-1\le r\le p-1\).

In fact \(g\) is flat with scheme fibres \(Y_x\). For the
pullback \(A_0\) of a very ample divisor on \(W\), the class
\(mA_0-K_\su\) is relatively ample over \(X\) for all large \(m\).
Kodaira vanishing and base change give locally free
\(e_*\OO(mA_0)\) commuting with restriction to every fibre.
Taking the relative Proj of a sufficiently divisible Veronese
gives the assertion, since \(f_*\OO_\su=\OO_W\).

If \(r=R-1\) and all fibres have dimension at most \(R\),
apply Lemma~\ref{minimal:nojump}(1) on each \(F_x\) since
\(K_{F_x}+RL=D_x\). Part (2) makes \(f\) a projective bundle,
contrary to Theorem~\ref{minimal:longplane}.
If \(r=R\) and all fibres have dimension
at most \(R\), then the smooth general fibre has anticanonical
class \(RL\) and is a quadric by
\eqref{minimal:high-index}. Divisibility rules out projective
space. This contradicts Theorem~\ref{minimal:longquad} for \(R\ge3\).
For \(R=2\) we would have \(p=3,\ s=1\). By Lemma~\ref{minimal:quadnosplit}
the base \(Y_x\) is smooth, hence \(\PP^1\) by vanishing of
\(H^1(\OO)\) on \(F_x\). Deligne's theorem for the smooth
proper map to this simply connected curve gives \(b_2(F_x)=3\).
This proves, in particular, that
\(p\ge5,\quad R\le p-1\).
Indeed a fibre component has dimension at most \(p-1\), and
\(R\ge p-1\) when \(p\le4\).

\subsection{A line transverse to the contraction}

Take any line class independent of the \(R\)-lines, of
anticanonical degree \(i\). On any \(F_x\) where it occurs let
\(E\) be the locus of a family of these lines, of codimension
\(b\). For a component \(J\) of a \(\varphi_x\)-fibre we have
\begin{equation}\label{front:meet}
  i+b-1\le
  \begin{cases}
       p-\dim J &\text{if }E\cap J\ne\varnothing,\\
       p-R &\text{otherwise}.
  \end{cases}
\end{equation}
In the first case move from a point of \(E\cap J\) by the
given family. The resulting locus has dimension at least
\(i+b-1\) and maps finitely to its image on \(Y_x\) by the
numerical class of its curves. In the second case move from
any point of \(E\) by the family and then by the covering
\(R\)-lines. This cannot reach a general point of \(J\), since
an \(R\)-line through it is contained in \(J\). Apply
\eqref{eq:sweep}.

By the exclusions above some \(J\) has dimension at least
\(R+1\). Specializing any independent line from the general
fibre to that \(F_x\) preserves its degree and independence.
Thus \(i\le p-R\), since in the disjoint case \(b\ge1\).

\begin{proposition}\label{minimal:range}
There are independent lines. For the maximum \(i\) of their
anticanonical degrees on \(F\), put \(u=s+1-i,\ e_0=r+1-R\).
Then
\begin{equation}\label{minimal:eq:carange}
             u\ge0,\quad e_0+u\ge2,\qquad (s+1)e_0+su\le R+s .
\end{equation}
Each family with this \(i\) has image of codimension at most \(u\).
If one of them covers, the largest fibre dimension of \(f\) is
at most \(r+u\).
\end{proposition}
\begin{proof}
Every rational curve of positive \(D\)-degree costs at least
\(\eta\), by the preceding argument and \eqref{double:eq:abswidth}.
Take \(Z\) of weight \(p-s\) with \(D^sZ=P\).
By the divisor equation, every quantum correction in
\(D^{\star s}\star Z\) has positive cost, hence \(\mu\) at least
\(p+\eta\) in the notation of Lemma~\ref{minimal:cost}.
Thus \eqref{double:eq:absbudget} gives
\[
        s\mu(D)+p-s\le s\mu(D)+\mu(Z)=\mu(P)<p+\eta .
\]
Since \(D^{s+1}=0\) and
\(\mu(D^{\star(s+1)})<(s+1)(1+\eta/s)\), some term has cost
less than \((s+1)\eta/s\). Costs add along a product, so at
its first correction some \(D\star D^b,\ 1\le b\le s\),
has a contribution of class \(\gamma\) with
\(0<D\cdot\gamma<(s+1)\eta/s\). Its output has nonnegative
weight, so \(i(\gamma)\le b+1\le s+1\). If \(j(\gamma)\ge2\),
then \(i(\gamma)>p-\eta/s\ge s+1\), since
\(\eta\le p-2\) and
\(s(p-s-1)-(p-2)=(s-1)(r-2)\ge0\).
Thus the class is that of an independent line.

Any independent family of degree \(i'\) with locus of
codimension \(b'\) satisfies \(i'+b'-1\le s\) by the first
case of \eqref{front:meet}, taking a component through that
locus. This gives \(u\ge0\) and the
codimension estimate. The bound \(i\le p-R\) gives
\(e_0+u\ge2\), and \(R-i\le D\cdot\gamma<(s+1)\eta/s\)
gives \((s+1)e_0+su<R+s+1\). For a covering family use Lemma~\ref{minimal:special} and
\eqref{front:meet} on every fibre.
\end{proof}

\section{The base of the elementary contraction}
\label{minimal:projectivebase}

Set \(\delta=r-R\ge-1\). On a general \(F\) denote the contraction
by \(\varphi:F\to S\) and write \(D=\varphi^*A\). Every rational
curve meeting the open set over which \(\varphi\) is smooth
lifts after normalization. Indeed the general fibre is Fano,
hence rationally connected by \cite[Theorem~0.1]{gfrKMM}.
Apply \cite[Theorem~1.1]{front:GHS} to a resolution of the
dominant component of the pullback. Thus such curves have
\(A\)-degree at least \(\eta=2R-p\).

\begin{lemma}\label{minimal:base}
We have \(S\simeq\PP^s\).
\end{lemma}
\begin{proof}
For \(s=1\) the normal curve \(S\) is rational by
Proposition~\ref{minimal:pointpowers}. Suppose \(s\ge2\).
Some term of \(P\star P\) has cost below \(2\eta\), by Lemma~\ref{minimal:cost}. Thus a tree joining
two general points has just one noncontracted component over
\(S\). Its projection is birational onto its image by the
lifting bound. Take a component of the space of stable maps to
\(S\) containing such curves and dominating \(S^2\) with two
marks. Every limit through a general \(a\in S\) still has just
one positive component, birational onto its image. In fact the
images of the proper stable-map spaces of \(F\) cover a dense
open subset of this component by lifting. These are countably
many closed sets, so one contains the component. The cost bound
applies on any lift.
After forgetting the second mark the family through \(a\) is
therefore proper with smooth domains and trivial stabilizers.

Choose a component through \(a\) sweeping out \(S\), normalize
it and write \(U_a\to H_a\) for the universal ruled family with
section \(E\) and evaluation \(\mu\). Only finitely many members
go through any distinct second point by Lemma~\ref{front:two-points}. Thus \(\dim H_a=s-1\) and
a general member misses the singular locus, of codimension at
least two. Its parametrization \(j:\PP^1\to S_{\rm reg}\) has
\(j^*T_S=\OO(2)\oplus\OO(1)^{s-1}\). Indeed two-point dominance
makes all summands positive by generic smoothness, and finiteness
with two values fixed leaves only reparametrizations among the
sections vanishing at both marks. In particular \(j\) is immersive
and \(\mu\) is locally an isomorphism away from \(E\) along a
general ruling, by evaluation of normal sections vanishing at
the mark.

By \cite[Theorems~3.3--3.4]{front:Keb}, the tangent map
\(H_a\to\PP(T_aS)\) is a finite surjective morphism. We use
the argument of \cite[Proposition~3.1 and Claim~3.2]{front:KebP}
on this normal base. If a general tangent had two preimages,
lift the general member through the second branch in the blow-up
at \(a\). Indeed \(\mu\) lifts near \(E\) by immersivity at the
mark, and the lift is locally an isomorphism there over general
tangents. Closing this branch gives a curve in \(U_a\) over
\(j(\PP^1)\) meeting \(E\) and nonconstant over \(H_a\), since
a general member has just one mark over \(a\).

Pull back the ruled family to its normalization. The new section
\(B\) satisfies \(B\equiv E+m l\), with \(l\) a ruling and
\(m\) the degree over the normalization of the general member,
by testing with \(\mu^*A\). The map of this surface to \(S\)
has rank two at a general point of \(B\), since the nongeneral
rulings sweep at most \(s-1\) dimensions. Thus the normal of \(B\)
maps nontrivially to the pullback of \(N_j=\OO(1)^{s-1}\).
This gives \(B^2\le m\), contrary to \(B^2=m+BE>m\).

Consequently \(H_a=\PP^{s-1}\) and \(N_{E/U_a}=\OO(-1)\).
Pushing down \(\OO(E)\) gives the split extension of \(\OO(-1)\)
by \(\OO\), so \(\mu\) induces a finite surjection
\(\PP^s\to S\). It is étale over \(S_{\rm reg}\) by testing the
ramification divisor on a general line through the centre,
where both anticanonical degrees are \(s+1\).
By Lemma~\ref{front:vertical} no divisor of \(F\) maps into
\(S_{\rm sing}\). Hence by connectedness of the fibres this
cover pulls back to a connected étale cover off codimension two
in \(F\), extending by purity. It has degree one by
Proposition~\ref{minimal:pointpowers}.
\end{proof}

\begin{proposition}\label{minimal:horizontalall}
The map \(g\) is a smooth \(\PP^s\)-fibration,
\(D_x=(R-i)\varphi_x^*\OO(1)\), and every line downstairs
in a fibre of \(g\) lifts to an \(L\)-line.
\end{proposition}
\begin{proof}
On \(S=\PP^s\) of Lemma~\ref{minimal:base} write \(A\equiv a\,c_1(\OO(1))\).
Then \(a\ge\eta\), and \(R-i\)
is a positive integral multiple of \(a\) below \(2\eta\), so
\(a=R-i\). Take a section of minimum \(L\)-degree
\(j\) over a general base line. The line is free, so
Lemma~\ref{front:maps} gives \(Rj-(R-i)\le s+1\).
By the bound in the proof of
Proposition~\ref{minimal:range} this forces \(j=1\).
Properness gives the assertion on a general \(S\).

On a contractible Stein neighbourhood in \(X\), the class
\(\mathcal D/(R-i)\) is integral by transport and comes from
a line bundle by the exponential sequence and
Proposition~\ref{minimal:pointpowers}. On each fibre it descends
to an ample bundle \(H_x\) by \eqref{minimal:descent}. Comparing
leading terms in
\(\chi(F_x,\varphi_x^*(mH_x))=h^0(Y_x,mH_x)\) for \(m\gg0\)
by Kodaira vanishing gives \(H_x^s=1\). Semicontinuity gives
\(h^0(H_x)\ge s+1\). Thus \(Y_x=\PP^s\). Indeed a section of
an ample bundle of degree one on a normal variety cuts an
integral divisor. Restriction to its normalization gives by
induction the bound \(s+1\), and equality gives generation,
hence a finite degree-one map to projective space.
Flatness now gives smoothness of \(g\), and lifts of lines
specialize by properness.
\end{proof}

\begin{proposition}\label{minimal:product}
If \(u=0\), there are smooth factorizations with connected fibres
\[
             \su=W\times_X W',\qquad
                 W\xrightarrow g X,\quad W'\xrightarrow {g'}X .
\]
Here \(g\) has fibres \(\PP^s\) and \(g'\) has Fano fibres
\(T_x\) of dimension \(r\), with \(\rho(T_x)=1\) and
\[
 (F_x,L)=(\PP^s\times T_x,\OO(1)\boxtimes H_x),\qquad
                   c_1(T_x)=R H_x ,
\]
where \(H_x\) is an integral ample polarization.
\end{proposition}
\begin{proof}
Now \(i=s+1<R\). Such lines cover every \(F_x\) by
Proposition~\ref{minimal:range} and Lemma~\ref{minimal:special}.
Use Lemma~\ref{front:fill} with \(a=i,\ B'=\ell-\mathcal D/(R-i)\)
and \(Z\) a general fibre of \(\varphi_x\), of dimension
\(r=p+1-i\). This gives a second factorization \(e=g'f'\)
with first fibres \(\PP^s\).

By Proposition~\ref{minimal:horizontalall}, \(f\) restricts
to an isomorphism of each \(f'\)-fibre onto the corresponding
\(g\)-fibre, since \(D_x/(R-i)\) has degree one on its lines.
Thus the joint map is an isomorphism. The second factor has
Picard number one. Restrict \(L\) and \(c_1(F_x)\) to the two
factors to obtain the assertion.
\end{proof}

\begin{lemma}\label{minimal:split}
For every \(\pi\)-fibre \(C\) we have
\(f^*T_g|_C=\OO(-1)^s\).
\end{lemma}
\begin{proof}
On a smooth general fibre \(T\) of \(f\) we have
\(c_1(T)=RL|_T\), and degree-\(R\) lines cover \(T\).
In fact \(\rho(T)=1\). Otherwise take a minimum curve on an
extremal ray independent of a covering line. Its unsplit family
followed by covering lines gives \(r\ge2R-2\) by \eqref{eq:sweep}.
Since \(2R>r+s\) we have \(s=1,\ r=2R-2\). Then
\eqref{minimal:eq:carange} gives \(R+u<4\), so \(p\ge5\)
forces \(R=3,\ u=0\), contrary to Proposition~\ref{minimal:product}.

The tangent system on a general \(F\) generates \(L\) by
\S\ref{q:marked-system}. Restrict to \(T\).
By Lemma~\ref{lem:linetangent} the directions of a covering family
of lines at a general point form a smooth embedded variety of dimension
\(R-2>(r-3)/2\). Thus it spans by \eqref{geom:vmrt-span}.
Apply Lemma~\ref{front:split} using Lemma~\ref{front:vertical}.
\end{proof}

Put \(\xi=(c_1(T_g)+sh)/(s+1)\), trivial along \(\pi\).
With twists by rational classes interpreted on Chern roots, put
\(x_j=c_j((\OO\oplus T_g)(h-\xi))\). Then
\begin{equation}\label{minimal:formal}
 x_j\in B_j,\qquad \sum_{j=0}^{s+1}x_j(\xi-h)^{s+1-j}=0 .
\end{equation}
Indeed after pullback by \(g\) the diagonal section makes the
fibration a projectivization. The Euler sequence gives both
assertions there, hence downstairs by the projective bundle formula.
By Lemma~\ref{minimal:split}, the classes of \(T_g(h-\xi)\)
descend under \(\pi\) as in Lemma~\ref{minimal:polar}.
Thus by the Euler sequence on \(\PP^s\), for \(1\le j\le s+1\),
\begin{equation}\label{minimal:rootsdiff}
 (\partial x_j)|_F=c_{j-1}(T_g(-\xi))|_F=\xi^{j-1}.
\end{equation}

\begin{lemma}\label{minimal:power}
For \(m=\min(r,s)\), the class \(\xi^m\) does not belong to \(LH^{2m-2}(F,\Q)\). Hence \(x_{m+1}\) is indecomposable by
\eqref{minimal:rootsdiff} and \eqref{q:eq:dd}.
\end{lemma}
\begin{proof}
Restrict to the smooth inverse image, of dimension \(r+m\), of a general \(\PP^m\).
If \(Lw=\xi^m\) there, hard Lefschetz gives \(w\) of type
\((m-1,m-1)\), restricting to zero over a general hyperplane,
so \(\xi w=0\) by the projection formula. Use Kähler forms \(\omega_t=\omega+t\theta\)
for \(L+t\xi\), with \(\theta\) pulled back from Fubini--Study.
For the harmonic norms the Kähler identities give
\[
 \|w\|_t^2\le\|[\omega_t]w\|_t^2=\|\xi^m\|_t^2
 \le C t^{-m}\int\theta^m\omega_t^r=O(t^{-m}).
\]
Indeed Lefschetz multiplication expands harmonic norms below
middle degree. For the upper bound the eigenvalues of \(\theta\)
relative to \(\omega_t\) are at most \(t^{-1}\).
But on \((m-1,m-1)\)-forms the squared norm including volume
is bounded below by \((1+C't)^{1-m}\) times the original one.
In a diagonal frame the volume cancels the holomorphic inverse
metric factors. Minimizing over representatives gives a contradiction.
\end{proof}

\begin{theorem}\label{minimal:highfree}
We have \(r\ge s+1\), and \(f\) is equidimensional and flat.
With \(V=H^*(F,\Q),\ N=H^*(W,\Q)\), the modules
\(V,H^*(\su,\Q)\) are free over \(\Q[\xi]/(\xi^{s+1}),N\), respectively.
The quotient \(V_0=V/\xi V\) embeds in \(H^*(T,\Q)\)
with perfect pairing, and its pieces on either parity grouped by
weight modulo \(R\) are invariant in dimension under translation
by \(r\). The normalized even traces satisfy
\begin{equation}\label{minimal:firsttrace}
  \tau_{\su/W}(c_1(T_e))=c_1(T_g),\qquad
  \tau_{\su/W}(z)=\frac{r-R}R h+\frac{R+u}R\xi .
\end{equation}
\end{theorem}
\begin{proof}
As \(2R>r+s\) and \(R\le r+1\), we have \(r\ge s-1\),
with \(R=r+1\) if \(r\le s\).
In \eqref{minimal:formal} send only \(x_{m+1}\) to \(-\epsilon\)
with \(\epsilon^2=0\). The matrix \(U_0+\epsilon U_1\) of \(\xi\)
satisfies
\[
 U_0^{s+1}=0,\qquad \sum_{j=0}^s U_0^j U_1 U_0^{s-j}=U_0^{s-m}.
\]
For \(m=s\) all blocks have length \(s+1\), by applying the identity to \(\ker U_0\). For \(m=s-1\) no lengths \(2,\ldots,s-1\) occur, by
applying the identity to the second vector from the kernel
in such a block. Only \(j=s-1,s\) can contribute, both zero
after projection back to that block.

In the latter case a general line in the base of \(\varphi_x\), for general \(x\), has
inverse image a \(\PP^{s-1}\)-bundle. Indeed it avoids fibre jumps
by Lemma~\ref{front:vertical}. The flat fibres there are
Cohen--Macaulay of \(L\)-degree one by \eqref{minimal:high-index}
on the general fibre, hence projective spaces by generation and
ampleness. Thus \(\xi^{s-1}\) has rank at most \(2s\) by restriction
and Gysin. The full strings from \(1,L,\ldots,L^{s-1}\) already
attain this since \(\int_F L^{s-1}\xi^s=1\).
Hence \(A/\sum_{j=0}^{s-1}B[\xi]z^j\) is a free \(B\)-module
by \eqref{minimal:formal} and graded basis extension, with
\(\xi\) acting by zero modulo \(B_+\).
This quotient is nonzero since on some evaluation fibre a component \(J\) has dimension
at least \(r+2\) by \S\ref{minimal:ranktwo}, giving a nonzero
class killed by \(\xi\) below weight \(s\).
This property is independent of \(x\) by smoothness of \(e\). On basis elements of least weight, \(\xi-h\) therefore acts by
\(h\) times a constant matrix. An eigenvector gives
\(\sum_{j=0}^{s+1}x_j(\lambda h)^{s+1-j}=0\) in \(B_\C\).
Apply \(\partial\) and restrict to any evaluation fibre:
\[
 \lambda^s(1+\lambda)L^s+
 \sum_{j=2}^{s+1}(\lambda L)^{s+1-j}\xi^{j-1}=0 .
\]
Restricting to \(J\), where \(\xi=0\) and \(L^s\ne0\), forces \(\lambda=0\) or \(-1\). The former
contradicts \(\xi^s\ne0\), and in the latter multiplication by
\(\xi^{s-1}\) leaves only \(\pm L^{s-1}\xi^s\ne0\).

Thus \(m=s\). Lift a basis of \(V_0\) and its first \(s\)
multiples by \(\xi\). Leray--Hirsch gives both freeness assertions,
and \(\int_F\xi^s ab=\int_T ab\) has radical \(\ker\xi^s=\xi V\).
On each \(F_x\) a fibre component of dimension \(>r\) would
give a class killed by \(\xi\) below weight \(s\). This gives flatness
and excludes \(r=s\) by \S\ref{minimal:ranktwo}.

On a general \(\pi\)-fibre \(C\), the pullback \(W_C\) of
\(g\) is \(\PP_{\rm quot}(\OO\oplus\OO(1)^s)\), with
\(\xi\) tautological, by Lemma~\ref{minimal:split} applied along the
given section. Its section of degree zero is unique.
Record the two degrees \(\ell,\xi\) by \(Q,t\) in the construction
of \S\ref{q:sectionblock}. Both degrees are nonnegative on vertical
curves and on sections. The first degree bounds the second for
fixed base degree by relative ampleness, so we may work over
\(\Q((Q))[[t]]\), with specialization at \(t=1\) coefficientwise
in \(Q\). Equivalently perturb the symplectic class by a small
positive irrational multiple of \(\xi\), separating the areas,
and use deformation invariance. In Lemma~\ref{q:ordtrace} take
\(D'=\xi\) with \(t\partial_t\). At \(t=0\) vertical multiplication
by \(\xi\) is classical by the divisor equation. Hence
\begin{equation}\label{minimal:pencilorder}
     \ord_t\det S_\pm=[h]\Tr_{\pm/B}(\xi)=sN_\pm/(s+1)
\end{equation}
by the two free bases. Thus \(S_\pm(Q,0)\) has rank at least
\(N_\pm/(s+1)\). In fact \(S(Q,0)\) is multiplication by the
point \(P\) at zero \(\xi\)-degree, by
\(c_1(T_e)=R\ell-ph-(R-i)\xi\), \(2R>p\) and the classwise
degree-one vanishing of Corollary~\ref{q:cor:point}.
Since \(P\) is divisible by \(\xi^s\) even in this product,
the rank bound gives an isomorphism \(V_0\to\xi^s V\)
over \(\Q((Q))\). Removing \(\xi^s\) gives shift \(r\) modulo \(R\).

For the trace use \(D'=\ell\) at \(t=0\) in \eqref{front:commute}
on even cohomology. Both ends of the base-degree-one terms
project to the zero section, so \(P,\mathcal S\) factor through
\(V_0^{\rm ev}\) into \(\xi^s V^{\rm ev}\). Identify the latter by
\(\xi^s\), writing \(\bar P,\bar S\) for the resulting operators.
Since \(D\) commutes with \(\xi\) it induces the same \(\bar D\)
on both spaces. Thus
\[
 [\bar S,\bar D]=0,\qquad Q\partial_Q\bar S
      =[\bar P,\bar D]+\bar S N'_{00},
\]
where \(N'_{00}\) is the block on the zeroth power of \(\xi\).
Multiply by \(\bar S^{-1}\) and take traces. By homogeneity
\(\det\bar S\) is a monomial of degree \((r/R)\dim V_0^{\rm ev}\)
since \(\bar S\) has weight \(r\). Hence at \(Q=0\),
\(\tau_{\su/W}(\ell)=(r/R)h+v\xi\).
Use \(c_1(T_e)=R\ell-ph-(R-i)\xi\), transitivity and
\eqref{minimal:sectiondata} with \(\tau_{W/X}(\xi)=sh/(s+1)\)
to obtain \eqref{minimal:firsttrace}.
\end{proof}

\subsection{Detection by lines through a point}

The same argument works on a whole evaluation fibre and on
the general fibre of its contraction. We use the following conventions.
\begin{itemize}
\item In Proposition~\ref{minimal:period} with \(I<p\), put
\(s=0,\ \xi=0,\ T=F,\ r=p,\ R=I,\ V_0=H^*(F,\Q)\).
\item In Theorem~\ref{minimal:highfree} keep the notation there.
In this case \(r>R\) by equidimensionality and the exclusions
at the start of \S\ref{minimal:ranktwo}.
\end{itemize}
Put \(\delta=r-R,\ d'=2R-r>0\). Retain in the quantum product on
\(F\) the terms of \(\xi\)-degree zero, and write \(\star_m\)
for the coefficient of \(L\)-degree \(m\) in this product.

\begin{proposition}\label{q:lines}
For general \(o\in T\), the space \(S\) of lines on \(T\)
through \(o\) is smooth of pure dimension \(R-2\) and embeds
by directions in \(\PP(T_oT)\). With hyperplane class \(l\),
universal line \(b:Y\to S\) and evaluation \(g:Y\to F\),
put \(\psi=b_*g^*\). For positive-degree classes,
\[
 \psi(vw)=l\psi(v)\psi(w),\qquad
 P_F\star_1 v=g_* b^*\psi(v).
\]
The map \(\psi\) factors through \(V_0\) and is injective
there in cohomological degrees \(0<j<2d'\). For \(0<j<d'\)
the degree-\(j\) part of \(V_0\) vanishes in odd degree and
is spanned by \(L^{j/2}\) in even degree. In particular
\(R\le3\delta+2\), and for \(s>0\) either \(s=1\) or \(u=0\).
\end{proposition}
\begin{proof}
The tangent system generates \(L\) on a general \(F\) by
\S\ref{q:marked-system}. Apply Lemma~\ref{lem:linetangent}
on \(T\). Since \(g^*\xi=0\), pullback factors through \(V_0\).
Put \(A'=g^*L\). The fixed section has class \(A'-b^*l\)
by its normal bundle. Thus \((A')^2=A'b^*l\) and
\(g^*v=A'b^*\psi(v)\) for positive-degree \(v\), proving the
product rule.

With one of the three evaluations fixed to \(o\), the remaining
two marks on a line give a proper map to \(Y\times_S Y\),
birational on each component, by stabilizing. The lines in
question are free in \(F\) by Lemma~\ref{double:freepoint}.
The normalization sequence gives vanishing of \(H^1\) and
smoothness of the first evaluation even with contracted twigs.
The regular count thus uses the fundamental class of this
fibre product, giving the formula for \(P_F\star_1\).

Multiplication by \(P_F\) identifies \(V_0\) with \(\xi^sV\)
over Laurent series by Proposition~\ref{minimal:period} or
Theorem~\ref{minimal:highfree}. After removing \(\xi^s\) its
term of degree \(m\) on a class of degree \(j\) has weight
\(r+j/2-mR\). For \(0<j<2d'\) only \(m=1\) can contribute,
giving injectivity of \(\psi\). For \(j<d'\) the target
\(H^{j-2}(S)\) has only ambient cohomology. Indeed for the
inclusion \(i\) the composition \(i^*i_*\) is multiplication
by \((\deg S)l^{\delta+1}\), injective by hard Lefschetz since
\(j-2+\delta+1\le R-2\). Now use \(\psi(L^a)=l^{a-1}\).

If \(R\ge3\delta+3\), the even Betti sum in weight
\(\delta+1\bmod R\) on \(V_0\) is one by \(2\delta+2<d'\).
In weight \(1\bmod R\) it is at least two by the powers of
\(L\) in weights \(1,R+1\). This contradicts periodicity
by \(r\) in the same two results. For \(s\ge2,\ u>0\),
\eqref{minimal:eq:carange} gives \(R\ge(s+1)\delta+su+1
\ge3\delta+3\), also impossible.
\end{proof}

\section{Curves on the fibres of the chain quotient}
\label{minimal:lastregime}

We are left with \(r=R+\delta,\ \delta\ge1\) and the bounds
\[
      (s+1)\delta+su<R\le3\delta+2,\qquad
                   s=1\ \text{or}\ u=0 .
\]
\paragraph{The fibres of \(f\).}\label{minimal:pencil}
For \(u=0\) they are smooth and connected by
Proposition~\ref{minimal:product}. For \(s=1\) they are integral
by Lemma~\ref{front:vertical} for each elementary contraction
\(\varphi_x:F_x\to\PP^1\). Thus \(f\) is flat with integral
fibres. Lemmas~\ref{minimal:split} and~\ref{front:bundle-data}
give the smooth chain quotient \(q:W\to Z\) and the identities
\eqref{front:common} with \(d=r+2\).

\begin{proposition}\label{minimal:pq}
The base \(Z\) is homogeneous with primitive polarization \(\xi\)
and index \(k+s+1\). The fibres \(G\) of \(q\) satisfy
\[
      d+1\le b=\dim G\le k=\frac{d(R+u)}{R-\delta}<(1+1/s)d,
         \qquad b=k\ \text{if}\ u=0 .
\]
For general \(G\) and \(w\in G\), the fibre
\(T=f^{-1}(w)\) embeds in \(\PP(T_wG)\) with polarization \(L\)
as the variety of minimal rational tangents of a complete
minimal family.
\end{proposition}
\begin{proof}
The involution from \(\pi\) is linear over \(H^*(Z)\).
Conjugacy of \(h,z\) and \eqref{minimal:firsttrace} now give
\(k/d=(\delta/R)(k/d)+(R+u)/R\). Thus \(k/d<1+1/s\).

Since \(b\ge d-1\ge s\), this proves \eqref{front:gap}.
Lemma~\ref{front:variance} gives the pseudoindex and homogeneity
of \(Z\). By Lemma~\ref{front:line-projection}, \(b\le k\)
and \(h|_G\) is generated.

Take \(S=f^{-1}(G)\), smooth and connected for general \(G\).
It is saturated for \(\pi\), with base a smooth irreducible
subvariety \(\sm_G\) of \(\sm\). Its parametrized curves in \(G\)
are minimal, of \(h\)-degree one. Their projection into \(X\)
recovers the original parametrized members, so the map of
parametrized families is injective on points and tangent spaces.
The space \(\sm_G\) is proper of dimension \(b+r-1=b+d-3\).
Its image fills an irreducible component by freeness of a general
member. Lemma~\ref{lem:linetangent} proves the
embedding assertion, including the polarization from
\(T_\pi^\vee\). For \(b=d-1,d\), the high-index bound and
divisibility make \(G\) a projective space or a quadric with
its hyperplane class. Then \(T\) would be linear or a quadric,
contradicting \(R<r\).

When \(u=0\), \(2d-k-3=(R-2\delta-1)r/(R-\delta)\ge0\).
Thus \(r>(b-3)/2\), so the smooth tangent variety spans
by \eqref{geom:vmrt-span}. On a general
\(g\)-fibre \(P_x=\PP^s\), the maps
\[
         T_\pi|_{P_x\times\{y\}}=\OO_{P_x}(-1)
                  \longrightarrow T_q|_{P_x},\qquad y\in T_x ,
\]
give all these directions at a general point, by the product
description of \(F_x\). Hence \(T_q|_{P_x}(1)\) is generically
generated, so \(b-k\ge0\). This proves equality.
\end{proof}

\subsection{Jets on the quotient fibre and the second moment}\label{front:final}

\begin{theorem}\label{minimal:independent}
If \(c_1(F)\) and \(L\) are independent, then \(X\) is rational homogeneous.
\end{theorem}
\begin{proof}
Suppose otherwise and use the reductions of \S\ref{minimal:ranktwo},
 Theorem~\ref{minimal:highfree} and Propositions~\ref{q:lines}
and~\ref{minimal:pq}.

If \(u=0\), the family on \(G\) has smooth evaluation by
Proposition~\ref{minimal:product}. Its directions span by the proof of Proposition~\ref{minimal:pq}, and \(b=k\) gives
\[
                   (2R-r)b=R(r+2).
\]
Thus the first layer of the jet estimate in
Proposition~\ref{direct:bound} attains equality, with
\((G,T,r,R,b)\) in place of \((X,F,p,I,n)\).
We specify why those arguments apply independently here.
The proof of Lemma~\ref{direct:stable} uses only Picard number one
of \(T\), the generated ample polarization with covering lines,
and \(2R>r\), all verified in Lemma~\ref{minimal:split}.
On a general marked curve the vertical tangent of evaluation
is \(\OO(-1)^r\) by Lemmas~\ref{minimal:polar} and~\ref{minimal:split} applied to \(0\to T_f\to T_e\to f^*T_g\to0\). Thus the first-layer jets on \(T\) and on
this curve have precisely the two slope bounds used there.
The second symbol is nonzero since the embedded directions
are nonlinear. Equality supplies a nonzero parallel system of
quadrics on \(T\) vanishing on the directions of its lines.
The argument of Theorem~\ref{direct:rigid} up to its identification
of the fibre now makes \(T\) an irreducible compact Hermitian
symmetric space. Apply \eqref{minimal:rigidity} to \(g'\) in
Proposition~\ref{minimal:product}, then \eqref{minimal:all-fibres}
to \(e\), a contradiction.

Hence \(s=1,\ u\ge1\). Write \(a=k-d\).
By \eqref{front:moment} \(b_4(G)=b_4(Z)=1\), so the mark of \(Z\) is terminal. We have
\[
 a=\frac{d(\delta+u)}{R-\delta}\ge 2(\delta+u)\ge4,\qquad
 a<d\le4(\delta+1)\le2a.
\]
For the Lefschetz string lengths \(m\) of \(G\), counted with
multiplicity, \(d\nmid k\) and \eqref{front:common} at \(e^{2\pi i/d}\) give
\(\sum_m\sin(\pi m/d)=0\) since all strings have the same centre.
For \(0\le x\le2\),
\(\sin(\pi x)\ge\pi x(1-x^2)/2\). Indeed the remaining factor in
Euler's sine product, \(\prod_{j\ge2}(1-x^2/j^2)\), decreases
through \(1/2\) at \(x=1\). Since \(m\le b+1\le2d\), summation yields
\[
            12V_G+1=\frac{\sum_m m^3}{\sum_m m}\ge d^2.
\]

If \(L_Z\le k+3\), then \eqref{front:moment} gives
\[
 12V_G\le (d-a)(d+a+3)-2d+b
        \le d^2-a^2+2(d-a)<d^2-1.
\]
The only classical cases left are
Lagrangian and spinor varieties. At a general point of \(G\) the differential of \(\lambda_z\) embeds \(T\) in the directions
of lines of \(D_z\), since the map is finite with pullback polarization \(h\) by Lemma~\ref{front:line-projection}. Veronese varieties contain no lines.
For spinors the directions in \(\Gr(2,m)\) are
\(\PP^1\times\PP^{m-3}\), hence the first projection is constant
on \(T\). But \(2m-4=k<2d\) implies \(r=d-2\ge m-3\), and
\(T\) is nonlinear.

For exceptional terminal marks, \eqref{front:root} gives
\[
 k\in\{1,3,6,9,10,12,15,16,21,27\}.
\]
Since \(k=d+a\ge5\delta+3u+3\), only \(1\le\delta\le4\)
need be checked. Substitution of
\(2\delta+u<R\le3\delta+2\) in the formula for \(a\) leaves
only \(k=12,d=8\), for \(E_7(2)\).
There \(D_z=\Gr(3,7)\) by deletion. Its directions of lines
have dimension five, too small for \(T\) of dimension six.
\end{proof}

\begin{proposition}\label{minimal:geometric}
Under the induction hypotheses of \S\ref{minimal:switch},
let \(X\) be a smooth complex projective variety of Picard
number one with a beautiful family \eqref{minimal:eq:families}. Either \(X\) is rational homogeneous, or its smooth
evaluation has connected fibres of dimension \(p\ge3\) and the
general fibre satisfies
\[
  b_4(X)=b_2(F)=1,\qquad
  -K_F=I L,\qquad p/2<I\le (3p+2)/4,\quad I\in\Z .
\]
In the latter case \(H^*(X,\Q)\) has diagonal Hodge type,
and lines of \(L\)-degree one cover every evaluation fibre
\(F_x\). In fact \(\Pic F_x=\Z L_x\) and \(-K_{F_x}=I L_x\)
for \(L_x=T_\pi^\vee|_{F_x}\).
\end{proposition}
\begin{proof}
Use Proposition~\ref{minimal:prop:families} and Theorem~\ref{minimal:hodge}.
As seen above we may take \(p\ge2\). By Proposition~\ref{minimal:noline}
we may suppose that lines cover every fibre. Theorem~\ref{minimal:independent}
leaves \(c_1(F)\) proportional to \(L\), so Proposition~\ref{minimal:period}
gives the strict index range. By Theorem~\ref{minimal:proportional}
and Proposition~\ref{minimal:three} we have \(b_4(X)=b_2(F)=1\).
On every fibre \(b_2=1\) by smoothness and \(c_1(F_x)=I L_x\)
with \(L_x\) ample by Lemma~\ref{minimal:polar}. The lines give
primitivity and \eqref{minimal:descent} over a point excludes
numerically trivial line bundles other than the trivial one.
The strict inequalities for the integer \(I\) imply \(p\ge3\).
Proposition~\ref{q:lines} with \(s=0\) gives the stated upper bound.
\end{proof}
\divisionbreak
\division{The primitive quotient}
\section{Parametrized minimal curves}\label{sphere:section}

Continue in the second alternative of Proposition~\ref{minimal:geometric}.
We will recover all the generators of the cohomology of \(F\) from
the two evaluations on a minimal curve. The family of parametrizations
retains precisely the information needed to work modulo \(L\).

Write \(D=\pi^*\pi_*e^*\). For the family in question
\(c_1(T_e)=I\ell-ph\) by restriction to the two fibres.

\begin{proposition}\label{sphere:gen}
The algebra \(W^\bullet=H^*(F,\mathbb Q)/(L)\) is generated by the
classes \([Db]\) for \(b\in H^{>0}(X,\mathbb Q)\), where brackets
include restriction to \(F\). In particular \(F\) has diagonal Hodge structure. If \(k\) is the
first positive weight in \(W^\bullet\), then
\[
  W^\bullet_i=[D H^{2i+2}(X,\mathbb Q)]\qquad(0<i<2k).
\]
\end{proposition}

\begin{proof}
Write \(Z=F\times_{\mathcal M}\mathcal U\), with projection
\(q:Z\to F\), marked section \(s\) and second evaluation \(g:Z\to X\).
Choose a circle reduction \(u:P\to F\) of the bundle of
parametrizations of the pointed fibres \((Z_o,s(o))\).
The derivative at the mark has contractible kernel in
\(\operatorname{Aut}(\mathbb P^1,0)\), so \(P\) is the circle bundle of
\(s^*T_q\), of Euler class \(-L\). The parametrizations give
\[
 r:P\times S^2\longrightarrow Z,\qquad
 j:P\longrightarrow Y_\beta=\operatorname{Map}_*(S^2,X)_\beta
\]
where \(j\) is adjoint to \(gr\) and \(\beta\) is the curve class
in \(\pi_2(X,x)\). The Gysin sequence and hard Lefschetz identify
\(H^a(P)\) with \((H^*(F)/(L))^a\) for \(a\le p\), and the
quotient vanishes above this range. Here superscripts are real degrees.

\proofheading{Recovering the marked member}
We claim that \(j^*\) is surjective in degrees at most \(p\).
Choose a Kähler form on \(\mathcal U\) in the class
\(\ell+Nh\) for \(N\gg0\). Its symplectic connection gives a
Hamiltonian bundle since \(X\) is simply connected and \(H^1(F)=0\).
Pulling it back to based spheres gives a family of Hamiltonian
fibrations, canonically marked by \(F\) over \(0\).
In a smooth family their clutching loops are obtained by parallel
transport on the two hemispheres, normalizing the transition at
one equatorial point. Since \(F\) is closed and monotone,
Savelyev's quantum characteristic classes apply
\cite[Theorems~1.6 and 1.9, Definitions~3.2 and 3.6, (20)]{spSav}.

We explain why a natural class on smooth families here pairs
with ordinary homology of the mapping space. For any finite
collection of singular chains their adjoints form a compact
equicontinuous family. Embed \(X\) in Euclidean space. Approximate
each sphere by a weighted sum of finitely many sample values
using a common partition of unity, then retract in a tubular
neighbourhood. Use only the fixed value \(x\) at the mark.
Straight interpolation followed by retraction gives a based
homotopy. The approximations form a smooth family over an open
set of the finite-dimensional space of samples. A compact smooth
domain containing the sampled chains in its interior can be
doubled, smoothing the fold away from their supports. Thus we
can evaluate the class using a closed oriented parameter manifold.
A homology between cycles from smooth families can be sampled
together with its boundary. The sampling maps and the interpolation
on the original parameter manifolds are smooth, so naturality and
homotopy invariance give the same pairing on the two cycles.
This also applies to products of parameter spaces.

For our family \(j\), consider just the coefficient with vertical
Chern number \(-p\). In the original complex structures every
section of this Chern number, including any vertical bubbles, has total
\(\ell\)-degree zero. Its projection to \(\mathcal M\) is constant.
The parametrized curve normalizes its image, so the unique section
is the diagonal and there can be no bubbles. Its linearization
is the Dolbeault operator on \(\mathcal O(-1)^p\), an isomorphism.
Thus the family is regular for this coefficient and evaluation at
zero gives precisely the graph of \(u\), with the complex orientation.
Compactness allows the same computation with a small regular
perturbation. Pairing the characteristic class with any
\(\alpha\in H_a(P,\mathbb Q)\) therefore gives \(u_*\alpha\)
in this coefficient. It depends only on \(j_*\alpha\), by applying
the characteristic class to the double loop of the classifying
map \(X\to B\operatorname{Ham}(F)\). As \(u_*\) is injective
for \(a\le p\), the claim follows.

\proofheading{The image of the sphere coordinates}
Work over \(\mathbb R\). For a space \(T\), the pointed family
\(T\times S^2\to X\) is constant on \(T\times\{0\}\).
Use the minimal model \((\Lambda V,d)\) of \(X\), where
\(V=V^{\ge2}\). In a model for the pullback we can replace the
forms vanishing along the mark by
\[
        A(T)\omega,\qquad \int_{S^2}\omega=1,\qquad \omega^2=0
\]
and adjoin the unit. Indeed the inclusion of this algebra into
the forms constant along the mark is a quasi-isomorphism by
relative Künneth. Here one may use piecewise forms on a simplicial
model, or smooth forms on manifolds
\cite[Theorem~2.1]{spDGMS}.
Quasi-isomorphisms of targets induce bijections on homotopy classes
out of a minimal algebra
\cite[\S3, Corollary~3.6]{spSul}.
Since the ideal is square zero, each \(v\in V^a\) maps to
\(z_v\omega\) with \(z_v\) closed, and a homotopy preserves
\([z_v]\). Applied to evaluation this gives classes
\(c_v\in H^{a-2}(Y_\beta)\). The pinch map adds these classes,
as is seen using the two area forms on a wedge of two spheres.

For \(a>2\) the \(c_v\) freely generate the cohomology.
Indeed translation identifies the component with \(Y_0\) and
preserves the positive coordinates. On a sphere in \(Y_0\)
pairing with \(c_v\) is the minimal model pairing with the
adjoint sphere in \(X\), by the degree-one quotient to the smash
product. Thus these pairings identify \(V^a\) with the dual of
\(\pi_{a-2}(Y_0)\otimes\mathbb R\)
\cite[Corollary~3.4(a), p.~259]{spDGMS}.
The connected \(H\)-space \(Y_0\) is simple and of finite type,
by \(\pi_i(Y_0)=\pi_{i+2}(X)\),
\cite[Chap.~III, \S2, Corollaire~1]{spSer} and its Postnikov tower. Its cohomology is free
graded commutative. Indeed a first relation among lifts of
indecomposables has no mixed terms under coproduct, by minimality
of its degree. Its shortest word part would be primitive for
additive coproduct, impossible in word length \(m>1\) since doubling
the generators acts by \(2^m\). Hence this algebra with zero
differential is a minimal model. The dimension of the
indecomposables equals the rational homotopy rank by
\cite[Theorem~10.1(i)]{spSul},
proving the assertion.

In particular the primitive classes in positive degrees are
exactly the linear combinations of these coordinates, again by doubling.

It remains to compute \(j^*c_v\). All maps \(g,q,s\) are
holomorphic between compact Kähler manifolds. Hence we may
simultaneously use their cohomologies by the natural diagram
\(\Omega^*\leftarrow\ker d^c\to H_{d^c}^*\)
of \cite[\S6, first proof]{spDGMS}.
Write \(B_F=H^*(F,\mathbb R)\) and \(\xi=g^*H\). The section
class is \(\xi-L\) by self-intersection and \(s^*\xi=0\), so
\[
 H^*(Z)=B_F[\xi]/(\xi^2-L\xi),\qquad
 g^*b=\xi(Db)|_F\quad(\deg b>0).
\]
A relative model for \(Z\) over \(B_F\) adjoins \(\xi,\eta\)
of degrees two and three with \(d\eta=\xi^2-L\xi\), both zero
on the section. For \(P\) adjoin \(t\) of degree one with \(dt=L\)
using a signed connection form. In these models \(r^*\) is
represented, up to pointed homotopy, by
\[
             \xi\longmapsto\omega,\qquad
             \eta\longmapsto-t\omega .
\]
Indeed the same models work over \(\ker d^c_F\) using a closed
representative of \(L\). Represent \(\xi\) there on \(Z\) by
pullback from \(X\) and choose a primitive for the relation
vanishing on the section by subtracting its restriction.
Its image under the formality projection belongs to
\(\ker(s^*:H^3(Z)\to H^3(F))=\xi H^1(F)=0\).
The relative model maps quasi-isomorphically to \(\ker d^c_Z\)
since the relation is monic. This remains true on the kernels
of restriction to the mark with the unit adjoined, by the
splitting given by \(q^*\). Thus the map from the minimal
algebra can also be lifted up to homotopy in these pointed models.
The asserted images of \(\xi\) agree in relative cohomology by
fibre degree. Extend a homotopy between them to \(\eta\) by
integrating the relation along the homotopy. Any endpoint discrepancy
is relatively exact since
\(H^3(P\times S^2,P\times\{0\})=H^1(P)=0\).

Projection to \(W^\bullet\) kills \(t,L\) and is an isomorphism
on cohomology through degree \(p\). The displayed model now
factors through \(H^*(Z)\) with \(\xi\mapsto\omega\).
Thus \(j^*c_v\) in this range is \([Db_v]\), where \(b_v\) is
the image of \(v\) under the model map to \(H^*(X)\).
Together with surjectivity this proves generation, which descends
to \(\mathbb Q\). The Hodge assertion follows by push-pull and
Lefschetz decomposition. Products of positive weights cannot occur
below \(2k\).
\end{proof}
\section{The section operator and quantum multiplication}\label{q:family}

We extend the section operator \(\mathcal S\) of
\S\ref{q:sectionblock} to moving minimal curves. To insert
classes at both ends we use algebraic virtual cycles, so first
we compare the two products on \(F\). We retain \(W=C\times_X\su\),
\(o,s_0,\mathbf q\) and \eqref{q:eq:seideldef}--\eqref{minimal:sectiondata}.

\subsection{Conics and the two quantum products}

Work in the remaining case of Proposition~\ref{minimal:geometric}.
Write \(d=2I-p,\ M=p+1-I\). The following observation will
also be used to study families of conics of positive dimension.

\begin{lemma}\label{q:pointed-conics}
For two general points of \(F\) the space of two-marked stable
maps of \(L\)-degree two through them, if nonempty, is smooth
of dimension \(d-1\), with smooth reduced boundary. With a third
free mark the space is smooth of dimension \(d\). Both spaces
have trivial stabilizers.
\end{lemma}
\begin{proof}
Lines through a general point sweep only \(I-1<p\) dimensions.
Hence no line contains both points. With two marks there is
either a birational irreducible map or a pair of distinct lines
with one mark on each. Contracted components would force equal
values or one line through both points. All positive components
are free by Lemma~\ref{double:freepoint}. Thus \(H^1(g^*T_F)=0\)
for the map \(g\), by the normalization sequence and surjectivity
at the node. This also holds after adding a mark and any contracted
components, by removing leaves of the tree. The positive components
and all special points are fixed by any automorphism. The ambient
map spaces are therefore smooth here, with independent node
smoothing parameters. Generic smoothness for the two evaluations
and their restriction to the two-marked boundary proves the claim.
\end{proof}

\begin{lemma}\label{q:lem:gwcomparison}
In the case left by Proposition~\ref{minimal:geometric}, the
small products on \(F\) defined by symplectic and algebraic
invariants agree after grouping by \(L\)-degree. In particular
quantum multiplication by \(P_F\) preserves Hodge difference.
\end{lemma}
\begin{proof}
Give \(\mathbf q\) weight \(I>p/2\). By Lemma~\ref{front:unique}
we need only compare multiplication by \(L\). Its constant term
is classical. By the divisor equation only two-point invariants
are required. A coefficient of degree \(j\ge2\) requires
\(jI\le p+1\), hence \(j=2,\ 2I=p+1\), with input \(P_F\)
and scalar output. This is twice the count through two general
points. By Lemma~\ref{q:pointed-conics} the maps are transverse,
with smooth domains and trivial stabilizers, so both theories
count them with multiplicity one.

It remains to compare degree one. For the projective structure,
Siebert identifies the algebraic virtual cycle class with
his symplectic class
\cite[Theorem~0.1, p.~1745]{qSiebert}. Both his evaluation class
and McDuff's are invariant under changing the compatible almost
complex structure for a Kähler form representing \(L\)
\cite[Definition~7.2 and Theorem~7.4, p.~71]{qSiSym},
\cite[Definition~4.7 and the following paragraph, pp.~42--43]{front:McD}.
Since \(L\) is integral, every map of area one has a single
nonconstant component, which is simple. For a generic compatible
structure these spheres with two marks are regular of real
dimension \(2(p+I-1)\) by
\cite[Theorems~2.120 and 4.8, pp.~89, 122]{qWendl}.
Represent the two incident classes by smooth rational singular
cycles transverse to evaluation on open simplices and their
faces. They can be taken disjoint since the total real codimension
\(2(p+I-1)\) exceeds \(2p\). Thus no contracted twig occurs, as
it would carry both marks. The intersections are finite by
compactness, miss the proper faces and have trivial stabilizers.
In both counts each contributes its intersection sign with the complex orientation
of the Cauchy--Riemann determinant. Indeed McDuff's spaces
\(R_\tau\) in \cite[\S4.2, pp.~40--42]{front:McD} may be zero
near regular solutions, with all other cutoffs supported away
from them. For Siebert use the local transverse calculation in
\cite[proof of Theorem~1.21(1), pp.~16--17]{qSiSym}. The compact
complement of these neighbourhoods misses the closed incidence
conditions, so small perturbations there add no solutions.
Finally the algebraic evaluation class shifts the two Hodge indices
equally upon insertion of \(P_F\).
\end{proof}

\subsection{Vertical products and change of base}
We henceforth use algebraic virtual cycles. By
Lemma~\ref{q:lem:gwcomparison} and Proposition~\ref{minimal:period},
multiplication by \(P_F\) remains invertible over
\(\Q((\mathbf q))\), and Proposition~\ref{q:lines}
applies with \(s=0,\ T=F,\ R=I,\ d'=d\). We continue to write
\(\star_j\) for the coefficient of \(\mathbf q^j\).

\begin{lemma}\label{q:basechange}
Let \(f:Z\to D\) be smooth and projective, with \(Z,D\) smooth
projective varieties. Consider the genus-zero virtual cycles for
classes of degree zero against the pullback of an ample class on \(D\).
They admit smooth change of base and restriction to any fibre by
refined Gysin pullback, with summation over classes having the
specified degrees.
\end{lemma}
\begin{proof}
All components of the source map to the same point of \(D\).
This holds in families since the direct image of the structure
sheaf of the source is the structure sheaf of the parameter space,
universally. Thus there is a map to the smooth stack
\(\mathfrak M\times D\), where \(\mathfrak M\) is the stack of marked
prestable curves. We may restrict to substacks of finite type
covering the images in question. With \(\pi_0,u\) the universal
curve and universal map, the dual of the obstruction theory
relative to this stack is \(R\pi_{0*}u^*T_{Z/D}\). Over
\(\mathfrak M\) the corresponding complex is \(R\pi_{0*}u^*T_Z\)
by Behrend's construction of the relative obstruction theory
\cite{qBehr}.
The two complexes fit into the triangle induced by
\(0\to T_{Z/D}\to T_Z\to f^*T_D\to0\), with last term the
pullback of \(T_D\) because \(R\pi_{0*}\OO=\OO\). The maps to
the cotangent triangles are compatible by the naturality of the
differential of \(u\) and adjunction. Global two-term resolutions
exist by \cite{qBehr}.

To compare the virtual classes, denote the stack of vertical maps
by \(P\) and its projection to \(D\) by \(\rho\). Over
\(\mathfrak M\times D\) form the cartesian square
\[
\begin{array}{ccc}
 P & \xrightarrow{(1,\rho)} & P\times D\\
 \downarrow && \downarrow\\
 \mathfrak M\times D & \xrightarrow{1\times\Delta_D} &
                    \mathfrak M\times D\times D .
\end{array}
\]
The right arrow records the curve, its value under \(\rho\) and
the additional point of \(D\). The structure maps on the right
use the last \(D\). Give the upper right stack the pullback of
the ordinary theory over \(\mathfrak M\), and the upper left stack
the vertical theory over \(\mathfrak M\times D\). Dualizing and
rotating the tangent triangle above gives the compatibility
triangle with last term \(\rho^*\Omega_D[1]\). Both lower stacks
are smooth over \(\mathfrak M\times D\). By
\cite[Proposition~7.5, p.~86]{qBF} the vertical virtual class is
the refined pullback of the ordinary virtual class times \([D]\).
On each cycle the pullback is its graph, with multiplicity one.
Thus the two theories give the same class on \(P\).

For the vertical theory use \cite[Proposition~7.2, p.~85]{qBF}
on the change of base \(\mathfrak M\times D'\to\mathfrak M\times D\),
flat for a smooth map and a regular embedding for the inclusion of a
point. The obstruction complex pulls back by derived base change
for the universal curve. The stable-map stacks are separated
Deligne--Mumford stacks and the maps of bases have finite unramified
diagonal. Evaluation pushforwards commute with these pullbacks.
\end{proof}

We use the splitting and forgetting identities for these virtual
classes \cite{qBehr}. In particular the
three-point products are associative by comparing the two
boundary points of \(\overline M_{0,4}\) representing the two
bracketings. A divisor marking on a nonzero class gives its
degree by integration on the universal curve. Both assertions
hold for the vertical part, since degree zero on the base is
preserved under effective splittings.

\subsection{The two ends of a minimal curve}
Write \(M_0=H^*(\sm,\Q)\) in this subsection and set
\[
 T=\su\times_X\su,\qquad r_1,r_2:T\to\su,\qquad b=\pi r_1,
 \qquad \mathcal E=H^*(T,\Q)=A\otimes_B A.
\]
Give \(\mathcal E\) the \(A\)-module structure from \(r_1\), and
put \(\mathcal E^\sigma=A\otimes_{A,\sigma}\mathcal E\).
These modules are free with bases lifting a homogeneous basis on
the second fibre. Write \(\epsilon:\mathcal E\to A\) for
multiplication of the factors, and \(\eta\) for its adjoint with
respect to integration along \(r_1\). Superscript \(\sigma\) on a
matrix denotes the same change of scalars as on the module.

\begin{theorem}\label{q:shift}
There are even polynomial operators
\[
 N:\mathcal E[\mathbf q]\to\mathcal E[\mathbf q],\qquad
 S:\mathcal E^\sigma[\mathbf q]\to\mathcal E[\mathbf q]
\]
of weights \(1,p\) respectively for \(\wt \mathbf q=I\). They satisfy
\begin{equation}\label{q:eq:shift}
 N_0=1\otimes(\ell\cup-),\qquad S_0=\eta\epsilon^\sigma,\qquad
 NS-SN^\sigma=c\mathbf q\,\partial_{\mathbf q} S .
\end{equation}
With the coefficients in the first copy of \(A\) specialized at a
point, \(N,S\) become quantum multiplication by \(L,P_F\) on \(F\).
In particular \(S\) is invertible over \(A[\mathbf q,\mathbf q^{-1}]\).

More generally, for \(a\) an even insertion on the second factor,
the vertical quantum multiplication \(N_a\) is defined over \(B\)
and satisfies
\begin{equation}\label{q:eq:coincident}
                  N_a S-SN_a^\sigma\in c\,\Hom_A
                  (\mathcal E^\sigma,\mathcal E)[\mathbf q].
\end{equation}
\end{theorem}
\begin{proof}
In the product on \(T\) take only maps vertical for \(b\), with
monomial \(t^i\mathbf q^j\) for the degrees against \(r_1^*h,r_2^*\ell\).
The first degree is the degree onto the fibre of \(\pi\).
The second is integral since \(r_2^*\ell=2r_1^*h-r_2^*c\).
Both degrees are nonnegative. They bound the degree against the
sum of the two pullbacks of \(h+\ell\), an ample class.
As \(c_1(T_e)=I\ell-ph\), the anticanonical degree is
\((2-p)i+Ij\). The multiplication matrices are \(M_0\)-linear
since all evaluations have the same projection to \(\sm\).

Use \(Q_h,Q_a\) for multiplication by \(r_1^*h,r_2^*a\).
The divisor identity gives
\[
 Q_h=h+tD(\mathbf q)+O(t^2),\qquad
 Q_a=N_a+tD_a(\mathbf q)+O(t^2),\qquad
 D_\ell=\mathbf q\partial_{\mathbf q}D,\quad N=N_\ell.
\]
The classes at \(t^0\) have constant first projection. By
Lemma~\ref{q:basechange}, their operations come by change of base
from the vertical theory of \(e\), giving the assertion about
\(B\) and the specializations of \(N_a\).
Commutativity in degree one in \(t\) reads
\(N_aD-DN_a=[h,D_a]\).
The coefficient of \(\mathbf q^j\) in \(D\) has weight \(p-1-jI\).

Using \(\pi_*\), represent the matrix entries of \(D\) by
kernels in \(A\otimes_{M_0}A\). Thus \(u\otimes v\) acts by
\(f\mapsto u\pi^*\pi_*(vf)\), with the usual graded convention
when a coefficient crosses a basis vector. This is an isomorphism
by perfection of the pairing. Apply \(u\otimes v\mapsto u\sigma(v)\)
to each kernel to obtain \(S\). This increases weight by one,
since fibre integration had lowered it by one. In particular
\(S\) and \(N\) are polynomials by boundedness of the grading.
Left and right compositions with \(N_a\) induce \(N_a S\) and
\(SN_a^\sigma\). The difference of the two actions of \(h\)
becomes \(c=h-z\). This proves \eqref{q:eq:coincident} and the
differential identity in \eqref{q:eq:shift}.

In bidegree \((1,0)\) the second map records a fixed member of
\(\sm\) with the same image in \(X\) as the first. Both maps
parametrize the normalization and the markings coincide on the
two factors. A collision of the two evaluation marks adds only a
constant twig. Along the diagonal the normal bundle restricted to
the moving fibre is \(\OO(-1)^p\), and the remaining deformations
are those of the fibres of \(\pi\). Thus \(H^1\) vanishes, also
on the boundary by normalization. The two-point operator is
\(\eta\pi^*\pi_*\epsilon\), giving \(S_0\) as stated.

We justify the last specialization without identifying the
symplectic and algebraic virtual classes of \(W\).
First restrict to a point of \(\sm\) using
Lemma~\ref{q:basechange}, then take both roots to be zero.
The coefficient ring on the ruling is \(\Q[s_0]/s_0^2\),
with \(\int_Cs_0=1\). Hence the constant part of a kernel is
computed by applying it to \(s_0\) times the input and taking
the output modulo \(s_0\). By the divisor equation this is
\eqref{q:eq:seideldef} with algebraic invariants.
The support and dimension proof of
Corollary~\ref{q:cor:point} applies directly to these cycles,
giving value \(P_F\) at the unit in degrees zero and one combined.
All degrees \(j\ge2\) give zero there, since \(p-jI<0\).
The commutator calculation above holds with any homogeneous \(a\)
in place of an even insertion, as \(Q_h\) is even. After
augmentation it says that the resulting operator commutes with
each quantum multiplication on \(F\). Its value at \(1\) determines
it. This proves the identification with \(M_{P_F}\).

By Proposition~\ref{minimal:period} and
Lemma~\ref{q:lem:gwcomparison}, the fibre operator is invertible
over \(\Q((\mathbf q))\). Its determinant is a monomial times a nonzero
rational scalar by homogeneity. Inverting \(\mathbf q\) suffices, and the
positive-weight ideal of \(A\) is nilpotent.
\end{proof}

\subsection{Pencils on a plane and two marks}
\label{q:planes}

For all lines in all fibres of \(e\), let \(J^-\) and \(J\) be the
spaces with zero and one mark respectively, and write \(j:J\to\su\)
for evaluation. They are the unions of the stable-map spaces with
\(h\)-degree zero and \(\ell\)-degree one. These are projective
schemes. Indeed there is precisely one nonconstant component, mapping
birationally to its image by integrality of \(L\), and no contracted
component. In particular the stabilizers are trivial. We retain the
scheme structures. The maps at a specified \(x\in X\) are precisely
those into \(F_x\), also over nonreduced bases by the factorization
in Lemma~\ref{q:basechange}.

Here a \emph{plane} is a morphism \(a:\PP^2\to X\) with \(a^*H\)
the hyperplane class. Such a morphism is finite onto its image. All
incidences and complete flags used below are on its source.

\begin{lemma}\label{q:pencil}
A point of \(J^-\) is equivalently a plane with a centre \(\gamma\)
whose pencil gives the specified line in the evaluation fibre. All
lines of the plane belong to \(\sm\). The corresponding point of
\(J\) also specifies a line through the centre. Moving the centre
preserves the numerical class of the line in \(\su\).
\end{lemma}
\begin{proof}
For an individual line this is the construction of
\S\ref{q:marked-system} with \(a=2\). The inverse uses the ruling
of the plane blown up at its centre.

Here are details of the relative construction. Choose a mark
locally in the étale topology. On the relative ruled surface
tensor the line bundle of the negative section with the pullback
of the line bundle of the mark on the source of the pencil. This
restricts to the pullback of a plane line on every fibre. Its
direct image has rank three and commutes with base change, with
surjective evaluation. This constructs the relative plane and
the contraction, locally the blowup of the centre section.
Indeed the ruling with its negative section is locally obtained
from \(\OO\oplus\OO(1)\) on the relative line, by cohomology and
base change and the vanishing of \(H^1(\OO(1))\). The contraction
has derived direct image of the structure sheaf equal to the
structure sheaf. The map descends scheme-theoretically, as can
be seen on affine subsets of \(X\) using saturated neighbourhoods
of the contracted fibres. The reverse construction recovers the
ruling since each of its fibres is the normalized source of the
corresponding minimal curve. Uniqueness descends the construction
from the marked charts.
\end{proof}

For the forgetful morphism \(J\to J^-\), write \(\mathcal T\)
for the tangent line along the pencil and put \(y=j^*z-c_1(\mathcal T)\).
On the flag of a plane use \(t_0,t_1,t_2\) for the negatives of the
first Chern classes of the successive tautological line quotients.
Shift them by a common rational class from the base so that
\(t_0=a^*H\). The two relative tangent classes are then \(t_0-t_1\)
and \(t_1-t_2\). At the given flag the three classes restrict to
\(h,z,y\). This description works on the whole flag bundle over
\(J\), with its section given by the chosen centre and line.
The elementary integrations followed by pullback are
\[
 \partial_i=\frac{1-s_i}{t_i-t_{i+1}}\quad (i=0,1),
\]
where \(s_i\) interchanges the adjacent variables. Polynomial division
precedes passage to cohomology. Only symmetric relations are needed
for the flag presentation. Hence
\(\partial_0\partial_1\partial_0=\partial_1\partial_0\partial_1\),
both sides being alternation divided by the Vandermonde.
In applying these rules to \(a\in A\) we first pull it to the
flag bundle by its evaluation in \(\su\), and finally restrict
to the section. Thus \(\partial_0\) agrees with \(\partial\) on
classes from \(\su\), and \(\partial_1 b=0\) for \(b\in B\).
In particular
\begin{equation}\label{geom:braid}
                        \partial_0\partial_1 Db=0.
\end{equation}
On the component \(S\) of lines through a fixed general \(u\in F\)
in Proposition~\ref{q:lines}, the corresponding section of the flag
bundle satisfies
\begin{equation}\label{sp:section}
                  (t_0,t_1,t_2)|_S=(0,0,l),
\end{equation}
since \(h,z\) restrict from the point \(u\) and \(\mathcal T\)
is the tautological tangent line.

\begin{lemma}\label{q:planegap}
On every reduced component of \(J\) dominating \(\su\), the powers
\(1,y,\ldots,y^{I-2}\) are independent over \(A\).
In weights \(2\le w\le I+1\),
\begin{equation}\label{geom:scalar}
 \alpha\in B_w,\quad D\alpha\in\Q[h,z]\quad\Longrightarrow\quad
 \alpha=\lambda H^w,\qquad D\alpha=\lambda\sum_{i=0}^{w-1}h^iz^{w-1-i}.
\end{equation}
If \(b_{2j}(F)=1\) for \(0\le j\le a\), then
\[
 b_{2w}(X)=1\qquad(0\le w\le\min(a+1,I+1,n)).
\]
\end{lemma}
\begin{proof}
The restriction of \(y\) to a general evaluation fibre of \(j\)
is the ample direction class of Proposition~\ref{q:lines}.
On the component \(j_*y^{I-2}>0\), whereas all smaller powers
push to zero. Successively multiplying by powers of \(y\) and
pushing forward proves independence. The same proof works on a
resolution.

For \eqref{geom:scalar}, write \(D\alpha=f(h,z)\), taking \(f\)
homogeneous and symmetric by averaging under \(\sigma\).
Put \(G(a,b)=(a-b)f(a,b)\). For \(w\ge3\), expanding
\(\partial_0\partial_1 f=0\) gives
\[
 \left.\frac{G(a,b)+G(b,d')+G(d',a)}
 {(a-b)(b-d')(a-d')}\right|_{(a,b,d')=(h,z,y)}=0 .
\]
This polynomial has degree \(w-3\le I-2\). Its coefficients vanish
as formal polynomials in \(h,z\), by independence first of the
powers of \(y\) and then of the monomials in \(h,z\) in that degree.
Taking \(d'=0\) in the numerator gives
\(G(a,b)=\lambda(a^w-b^w)\). This is automatic for \(w=2\).
Now \(D(\alpha-\lambda H^w)=0\), so use Theorem~\ref{minimal:hodge}.
For the Betti numbers induct from \(w=2\). Up to weight \(w-1\)
the base and fibre are spanned by powers of \(H,L\), respectively.
Thus Leray--Hirsch gives \(D\alpha\in\Q[h,z]\), and
\eqref{geom:scalar} completes the induction.
\end{proof}

Write \(w\) for the pullback of \(z\) from a second mark.
On \(J\times_{J^-}J\) the projective bundle formula gives
\begin{equation}\label{q:eq:binary}
              (w-z)(w-y)=0,\qquad
              v_2-v_1=(w-z)\partial_1v
                     \quad (v\in A).
\end{equation}
Here and below the paired marks may coincide. The stable map at
coincidence carries the unique three-pointed constant tail.
In particular a relation in \(\partial_1v\) of degree \(j>0\)
can be multiplied by \((w-z)^j\) to eliminate that class and
replace \(y\) by \(w\). A further factor \(w-z\) is needed for any
remaining power of \(y\) in the leading coefficient. These identities
can be capped with a virtual cycle before pushing forward.

\subsection{The virtual cycle on the pencil space}
Let \(Z^-,Z\) denote the virtual classes of \(J^-,J\).
The latter is the flat pullback of the former.
For a class \(v\) on \(J\) write \(j_!v\) for the Poincaré dual
of \(j_*(v\cap Z)\). Set
\(\mathcal P(a)=j_!\partial_1a\).
The two evaluation maps push the flat pullback of \(Z\) to
the symmetric correspondence on \(\su\times_X\su\) inducing
\(\mathcal P\). This correspondence has weight \(p+1-I\)
and specializes to the full operator \(L\star_1-\) on \(F\),
by Lemma~\ref{q:basechange} and the divisor equation. In the
notation of Theorem~\ref{q:shift}, it gives \(N_1\).
No component of \(J\) is discarded, including those supported
over special loci.

For our projective stable-map schemes, the absolute virtual tangent
class \(\mathbb T\) includes the tangent complex of the stack of
prestable curves. The relative map complex has a global resolution by
\cite[Proposition~5]{qBehr}. The absolute perfect obstruction
theory admits a two-term resolution by projectivity. On parts of constant virtual dimension
\cite[Theorem~4.6]{qFulton} therefore gives the cycle
\begin{equation}\label{q:eq:fulton}
       \{c(\mathbb T)^{-1}\cap c_{\rm Fult}\}_{\mathrm{vdim}} .
\end{equation}
Under smooth pullback the Fulton class gains the Chern class of
the relative tangent bundle by the normal cone formula. Thus we
may compare smooth pullbacks by adding the relative tangents to
\(\mathbb T\).

Over \(J^-\) let \(a:Q\to X\) be the relative plane with
centre \(\gamma\). Write \(D\) for the source of the pencil, \(R=\operatorname{Bl}_\gamma Q\)
for its ruling over \(D\), and \(\chi\) for relative derived pushforward
to the parameter space in \(K^0\). Suppress bundle pullbacks and
take source tangents relative to this space. We have
\begin{equation}\label{q:eq:planeK}
 \mathbb T_{J^-}=\chi_D(T_{\sm}-T_D)
       =\chi_Q(a^*T_X-T_Q)+\gamma^*T_Q.
\end{equation}
Indeed the negative section contributes no relative tangent
cohomology in the ruling. By freeness
\(T_{\sm}=\pi_!(e^*T_X-T_\pi)\), so the first expression equals
\(\chi_R(a^*T_X-T_R)\). The quotient of the pulled-back plane tangent
bundle by \(T_R\) is the tautological quotient line on the exceptional
curve, with direct image \(\gamma^*T_Q\) and no higher cohomology.

Adding two ordered points on one line of \(Q\), the first being
the centre, gives \(J\times_{\sm}\su\). Exchanging them preserves the
flat pullback of \(Z\) by \eqref{q:eq:fulton} and \eqref{q:eq:planeK},
since the augmented tangent term records the line and both points by Lemma~\ref{q:pencil}.
It preserves the third root \(y\) as well. Thus
\[
 \mathcal P(z^{i+1})-z\mathcal P(z^i)=j_!y^i,\qquad
                     \partial j_!y^i=0\qquad(i\ge0).
\]
The first identity follows by integrating \eqref{q:eq:binary}. The second push-pull
after exchange integrates a pullback along a projective line.

\subsection{The section term of bidegree \texorpdfstring{\((1,1)\)}{(1,1)}}
Write \(\mathcal S_1(a,b)\in A\) for the kernel of \(S_1\)
paired with \(a,b\) on the second factors at output and input,
respectively, using \(u\otimes v\mapsto u\sigma(v)\) on coefficients.

\begin{theorem}\label{q:incidence}
In the notation of Section~\ref{q:planes},
\begin{equation}\label{q:eq:twoends}
 \mathcal S_1(a,b)=j_!\big((\partial_1a)\,s_0(\partial_1 b)\big).
\end{equation}
Consequently \(S_1(1)=0\),
\(\mathcal S_1(a,\ell)=\mathcal P(a)\) and
\(\mathcal S_1(\ell,b)=\sigma\mathcal P(b)\).
\end{theorem}
\begin{proof}
The unmarked maps to \(T\) vertical for \(\pi r_1\) of bidegree
\((1,1)\) form the dual plane \(\mathcal N\) over \(J^-\), choosing
\(C\subset Q\) with source the full transform \(E\) of \(C\) in \(R\).
Indeed stabilization in the second \(\sm\) gives a single pencil
\(D\), by integrality of the second degree on each component and
the computation \(1=2k+\nu\) of Lemma~\ref{q:lem:seidelimage}.
The negative section exists uniquely in families since its
normal \(\OO(-1)\) is acyclic. In the ruling the source
is either a section disjoint from it or its union with one ruling
fibre. No contracted component is stable. In families this is a
closed immersion by proper quasi-finiteness and Nakayama, hence a
relative Cartier divisor. Its bundle is the pulled-back plane line
bundle up to a base twist by fibrewise triviality of the quotient
and base change, étale locally. Thus it recovers \(C\).
The blowdown to \(C\) and the stabilized first projection give
the same stabilization over \(X\). Thus the first map is recovered
by marking the minimal member defined by \(C\), the second by
incidence in \(R\). The constructions are inverse with trivial stabilizers.

The tangent contribution relative to \(r_2\) is acyclic, being
\(\OO(-1)^p\) on the first moving component and trivial on any
tail. The cotangent complex of \(E\subset R\) thus gives
\[
 \mathbb T_{\mathcal N}
 =\chi_E(T_{\sm}+T_{R/D}-T_R+\OO_E(E))
 =\mathbb T_{J^-}+\chi_E\OO_E(E).
\]
Indeed \(\OO_R(-E)\) is acyclic on each ruling fibre, so the derived
pushforward of \(\OO_E\) to \(D\) is \(\OO_D\).
The divisor sequence identifies the last term with the tangent
along the dual plane. Hence the virtual class is pulled back
from \(Z^-\) by \eqref{q:eq:fulton}.

Markings give successive flat pullbacks by
\cite[Theorem~6, Axiom~IV]{qBehr}.
The first marked space is the universal curve, hence exactly
the incidence
\[
                  \gamma\in D_x\ni x\in C
\]
on \(Q\). Even at \(x=\gamma\) the direction \(D_x\) is retained. The node corresponds to the unique three-pointed bridge. Starting from \((\gamma,D_x)\in J\) we
choose \(x\), then \(C\). By the exchange just proved and the
symmetry of two lines through \(x\) over \(J^-\), its class is
equally the flat pullback of \(Z\) from \((x,C)\in J\).
Over this flag we now choose \(D_x\), then \(\gamma\in D_x\), then
the second mark recording \(y'\in C\) and \(D_{y'}\) through
\(y'\) and \(\gamma\). Forgetting \(\gamma\) pushes the cycle to
the flat pullback for independent choices of \(D_x,y',D_{y'}\).
Indeed, over each integral cycle in a representative of \(Z\) the successive
flat fibrations have geometrically integral generic fibres and the
proper map has generic inverse \(\gamma=D_x\cap D_{y'}\).
This includes collisions and nodal fibres without extra components.

Integrating over the two pencils gives the two \(\partial_1\)'s,
and taking the other root along \(C\) acts by \(s_0\), proving
\eqref{q:eq:twoends}. Use \(\partial_1 1=0\), \(\partial_1\ell=1\)
and exchange the ends for the consequences.
\end{proof}

\section{Traces and the logarithm of the diagonal}\label{q:trace}

We use the parity traces and relative supertrace of
Lemmas~\ref{q:ordtrace} and~\ref{q:diagonal-trace}. From here on,
unless specified otherwise, work on even cohomology with complex
coefficients. Write \(V=H^{\rm ev}(F,\C)\),
\(\mathcal Q=(V[\mathbf q],\star)\),
\(Q=\mathcal Q/(\mathbf q-1)\) and
\(W=V/(L)\), using the ordinary product in \(W\).
We reserve \(q\) for the image of \(\mathbf q\) after setting \(L=1\).
For \(a\in A^{\rm ev}\) write \([a]\) for restriction to \(F\)
and projection to \(W\). Define
\[
 \delta_i:B_{i+1}\longrightarrow W_i,\qquad
 b\longmapsto[Db],\qquad D_i=\operatorname{im}\delta_i\quad(i>0).
\]
These are linear images. The ideal they generate will be indicated
explicitly when needed. The product formula \eqref{q:eq:dd} shows
that a product of two positive base classes has zero image.

Let \(\delta\in W\otimes\mathcal Q\) be the projection of the
even-even part of the ordinary diagonal of \(F\). Only the second
factor is multiplied quantum mechanically. Over the Laurent ring set
\[
 \mathcal L=\log\big(\delta\star(1\otimes P_F^{-1})\big)
           =\sum_{i>0}\mathcal L_i,\qquad
 \mathcal L_i\in W_i\otimes\mathcal Q[\mathbf q^{-1}].
\]
This is a finite sum because the constant term on the first factor
is \(1\). For a homogeneous basis of \(B\), write \(N_b\) for the
coefficient of \(b\) in the even block of the vertical matrix \(N\)
of Theorem~\ref{q:shift}, in a basis lifted from \(F\).
Use \(M_f\) for quantum multiplication by \(f\).

\begin{theorem}\label{q:logarithm}
For \(i>0\) and \(f\in\mathcal Q[\mathbf q^{-1}]\),
\begin{equation}\label{q:eq:log}
 i\,\Tr(M_fM_{\mathcal L_i})=
       -I\sum_{\wt b=i+1}[\partial b]\,\Tr(M_fN_b).
\end{equation}
At every point of \(\Spec Q\) the value of \(\mathcal L_i\)
belongs to \(D_i\). The same assertion holds on
\(\Spec(\mathcal Q/(L-1))\).
\end{theorem}

\begin{proof}
Perform the following calculation on the full cohomology modulo
\(L\) when odd classes are present, and take the even-to-even
block on the second marking. The scalar coefficients in this
block are even. Both \(h,z\) vanish on restriction to \(W\),
and the two maps from \(B\) to \(W\) are the augmentation.
By \eqref{q:eq:coincident}, the specialized \(S\) commutes with
every even fibre multiplication. Its value at \(1\) is \(\delta\)
in the even block by Theorem~\ref{q:incidence}, since
\(p-2I<0\) excludes all terms of degree at least two there.
Thus \(S^{(0)}=M_\delta\).

For \(\varepsilon^2=0\) make the further calculation with the map
\(a\longmapsto [a]+\varepsilon[\partial a]\).
It is multiplicative by \eqref{q:eq:dd}, since
\([\sigma(a)]=[a]\). The two ordered roots are
\(\varepsilon,-\varepsilon\), and \(\partial\sigma=-\partial\).
The two matrices \(N,N^\sigma\) specialize on the even block to
\(M_L\pm\varepsilon K_0\), with \(K_0=\sum_b[\partial b]N_b\).
These matrices are obtained from \(B\), so no odd block mixes into
this computation. If \(S^{(1)}\) denotes the coefficient of
\(\varepsilon\), \eqref{q:eq:shift} reads
\([M_L,S^{(1)}]+K_0S^{(0)}+S^{(0)}K_0
                =2\mathbf q\,\partial_{\mathbf q} S^{(0)}\).
Right multiply by \((S^{(0)})^{-1}M_f\) and take traces. The three
matrices \(M_L,S^{(0)},M_f\) commute, so the left side gives
\(2\Tr(M_fK_0)\). Let \(H_0\) be the weight operator on the fibre
basis and \(\mathfrak e\) the weight derivation on the first factor.
Homogeneity gives
\(I\mathbf q\,\partial_{\mathbf q} S^{(0)}
        =p S^{(0)}-[H_0,S^{(0)}]-\mathfrak e S^{(0)}\).
The commutator contributes zero to the same trace. Moreover
\((\mathfrak e S^{(0)})(S^{(0)})^{-1}=M_{\mathfrak e\mathcal L}\)
since the derivation acts only on the first factor. The positive
weights give \eqref{q:eq:log}.

Set \(\mathbf q=1\) and project the first factor modulo \(D_i\).
On a finite local algebra the regular trace is its length times
the residue character. Testing against the individual block
idempotents gives the pointwise assertion, including multiple
roots. At \(L=1\) the parameter cannot be zero since ordinary
multiplication by \(L\) is nilpotent. Scaling by weight therefore
reduces to a point at \(\mathbf q=1\), with
\(\mathcal L_i\) homogeneous of weight \(-i\) on the second factor.
\end{proof}
\subsection{A logarithm before passage to the reduced algebra}
\begin{proposition}\label{sphere:log}
For every \(i>0\),
\(\mathcal L_i\in D_i\otimes\mathcal Q[\mathbf q^{-1}]\).
\end{proposition}
\begin{proof}
Return to the map \(j:P\to Y_\beta\) of \S\ref{sphere:section}.
On all components of \(\Omega^2 X\) the characteristic
class used there gives a ring homomorphism from homology with
the Pontryagin product to quantum homology with its degree shift
\cite[Theorem~1.9, \S\S4.3--4.4]{spSav}. Indeed the double loop
of the classifying map respects concatenation, corresponding
to multiplication of clutching loops. Identify the target with
quantum cohomology by Poincaré duality. The monotone product
of \cite[\S2.8]{spSav} is the product used here. The proof of
Lemma~\ref{q:lem:gwcomparison} applies verbatim by the simple
sphere counts there. In the notation of \cite[Definition~3.2]{spSav}
we use \(\mathbf q=q_S^{-I}t^{-1}\) since the area on the fibre is
\(L\) and \(c_1(F)=IL\).

Use \(C_\beta\) for the resulting class on \(Y_\beta\) with
quantum coefficients, and project \(H^*(P)\) to \(W\) by the
low-degree identification, killing degrees above \(p\).
We claim that in this quotient
\[
                      j^*C_\beta=q_S^p t^{-a_0}\delta,
\]
where \(a_0\) is the coupling area of the diagonal section.
Section classes differ by vertical spheres, so the monomial
for \(\ell\)-degree \(m\) is the displayed monomial times
\(\mathbf q^m\). The computation of Proposition~\ref{sphere:gen}
excludes negative degrees and gives the displayed diagonal
in degree zero. Degrees \(m\ge2\) give zero since the output
on a parameter cycle of dimension \(a\) has real homology
degree \(a+2mI>2p\).

We give the comparison for degree one. Take a cycle
\(\alpha\) of dimension \(a\) in \(P\) and a cycle \(v\) of
dimension \(2p-a-2I\) in \(F\). Write
\(\iota:F\times F\hookrightarrow T=\su\times_X\su\).
The pairing with \(v\) is, up to orientation convention, the
sum of one-point invariants of \(T\) in \(b\)-vertical
bidegree \((1,1)\) with incidence
\(\iota_*((u_*\alpha)\times v)\). To see that the sum vanishes, put
\(\mathscr D_1=[\mathbf q]D(\mathbf q)\) in the expansion of
\(Q_h\) in the proof of Theorem~\ref{q:shift}. By the divisor
equation twice, the sum is the pairing of this incidence
with \(\mathscr D_1(h)\). For each kernel entry use
\(\partial(hv')=\sigma(v')+h\partial v'\). Thus
\[
       \mathscr D_1(h)=S_1(1)+h\mathscr D_1(1)=0
\]
by Theorem~\ref{q:incidence} and the unit axiom.

Here are details justifying the comparison of counts.
Let \(\Omega\) be the sum of the two pullbacks of a Kähler
form in \(\ell+Nh\). Vary the compatible vertical structures
slightly and lift the base complex structure by the horizontal
distribution of \(\Omega+dK\), with \(K\) a small one-form
annihilating vertical vectors for \(r_1\). The resulting
structure keeps \(r_1\) holomorphic and is tamed by \(\Omega\).
Over a ruling fibre the horizontal space has real dimension
two, so the structure there is compatible with \(\Omega+dK\).
This gives admissible data for the family of spheres
\cite[Definitions~2.3, 2.4 and 2.11, Proposition~2.14]{spSav}. Projection gives a
single graph over a ruling fibre plus possible bubbles.
For smooth graphs the constrained moduli coincide. Indeed
the first projection contributes the regular operator on
\(\OO(2)\oplus\OO^{\dim\sm}\), whose marked kernel modulo
reparametrizations is \(T_{u(o)}\su\) at parameter \(o\in P\).
The incidence replaces this parameter space by \(\alpha\)
and imposes \(v\) on the vertical evaluation at zero.

Use general small perturbations and smooth singular cycles,
working on each open face. Horizontal perturbations supported
over small discs along a graph give arbitrary vertical variations
of its equation, with evaluation at a point also submersive.
A negative-degree main section is excluded by compactness
as the data approach the complex ones, since the total area
is bounded and \(\ell\) is nef. Thus only a degree-one
vertical bubble is possible. If the mark evaluates on the
main section, its constrained index is \(-2I\). If on the bubble,
the latter is simple and its two marks contribute
\(2p+2I-2\) real dimensions before matching the node,
so the constrained index is \(-2\). Vertical variations give
transversality on the simple sphere, after which the horizontal
ones still vary the graph independently. Thus the count consists
of finitely many regular smooth graphs with trivial stabilizers,
away from proper faces. It persists for unrestricted nearby
regular data by compactness. The local Euler class calculation,
deformation invariance and comparison for the projective
target \(T\) now give the stated algebraic invariant
\cite[proof of Theorem~1.21, \S7, Theorem~7.4]{qSiSym},
\cite[Theorem~0.1]{qSiebert}. Equivalently one may stabilize
the source with two general divisor insertions pulled back
from the first \(X\) and remove them by the divisor equation.

Translation to the zero component divides \(C_\beta\) by
its point value \(q_S^p t^{-a_0}P_F\). Multiplicativity makes
the logarithm of the translated class primitive, degree by
degree in the parameters. By \S\ref{sphere:section}, every
positive primitive class pulls back into the linear image
of \(D\) modulo \(L\). This gives the asserted inclusion
since the substitution for \(\mathbf q\) is injective.
\end{proof}
\section{Presentations and the first detected classes}\label{primitive:presentations}

Continue in the range of Proposition~\ref{minimal:geometric},
with \(d=2I-p\), \(r=p-I\) and \(M=r+1\).
We first compare the two quotients by the polarization.
We then use the ordinary one to bound the weights of generators
and relations on \(X\). The point class is a unit over
\(\Q[\mathbf q,\mathbf q^{-1}]\) by Theorem~\ref{q:shift}.
No invertibility assumption on \(L\) is needed here.

\subsection{Two reductions of the quantum polarization quotient}
\label{primitive:quotient}

Write $V^\bullet=H^*(F,\Q)$, $V=(V^\bullet)^{\rm ev}$ and
$W^\bullet=V^\bullet/(L)$, with even part $W$. We use weights in
$\frac12\Z$ for $V^\bullet$. Hard Lefschetz places $W^\bullet$ in
$[0,p/2]$. Denote the small quantum algebra by
$\mathcal Q^\bullet=(V^\bullet[\mathbf q],\star)$, where $\wt \mathbf q=I$ and
$\star_j$ denotes the coefficient of $\mathbf q^j$. Set
\[
 \begin{gathered}
 D_{\mathbf q}=\Q[\mathbf q],\qquad D_{\mathbf q}'=\Q[\mathbf q,\mathbf q^{-1}],\qquad
 U^\bullet=\mathcal Q^\bullet/(L),\\
 T=\ker(U^\bullet\longrightarrow U^\bullet[\mathbf q^{-1}]),\quad
 G=U^\bullet/T,\quad G^0=G/\mathbf q G .
 \end{gathered}
\]
The quotient $U^\bullet/\mathbf q U^\bullet$ is $W^\bullet$. Every torsion element of the finite graded
$D_{\mathbf q}$-module $U^\bullet$ is killed by a power of $\mathbf q$. Indeed one can
take homogeneous generators for the kernel of the map to the fraction
field, and a homogeneous torsion element is killed by each homogeneous
term of an annihilating polynomial. The quotient $G$ is free, with a
homogeneous basis lifting any homogeneous basis of $G^0$.

\begin{proposition}\label{primitive:torsion}
There is a perfect pairing of $T_i$ with $T_{M-i}$ satisfying
$(ub,v)=(u,bv)$ for $b\in U^\bullet$. If $d\ge2$ or $G\ne0$, then
$\mathbf q T=0$ and the map $\Theta(a)=[L\star_1a]$ gives
\begin{equation}\label{primitive:exact}
 0\longrightarrow T\longrightarrow W^\bullet\longrightarrow G^0
       \longrightarrow0,\qquad
 T=\im\left(\ker(L\cup-)\xrightarrow{\Theta}W^\bullet\right).
\end{equation}
If $G=0$, then $U^\bullet$ is a Poincaré duality algebra of top weight
$M$. For $d\ge2$ it equals $W^\bullet$ and
$\Theta^{-1}[u]=C\cup u$ for the unique $C\in V_{I-1}$ such that
$L\star C=\mathbf q$. For $d=1$ we have $U^\bullet_I=\Q \mathbf q$ and
$W^\bullet=U^\bullet/(\Q \mathbf q)$.
\end{proposition}

\begin{proof}
Let $A=L\star-$, self-adjoint for the $D_{\mathbf q}$-linear extension of the
intersection pairing $\langle-,-\rangle$. For $u,v\in T$ lift them to
$\tilde u,\tilde v\in\mathcal Q^\bullet$ and solve
$Ax=\tilde u$ over $D_{\mathbf q}'$. The class of $\langle x,\tilde v\rangle$
in $D_{\mathbf q}'/D_{\mathbf q}$ is independent of the choices. Indeed $\tilde v$ also
lies in the image of $A$ over $D_{\mathbf q}'$, so a change of solution pairs
to zero, and changes of lifts contribute polynomials. Take the
coefficient of $\mathbf q^{-1}$ to obtain $(u,v)$. The Frobenius identity for
$\star$ gives the stated compatibility in the indicated order, including
odd classes.

If $u$ pairs to zero with all $v$, applying the same assertion to
$\mathbf q^jv$ kills every negative coefficient. Thus $x$ pairs integrally over
$D_{\mathbf q}$ with
\(S=\mathcal Q^\bullet\cap A(\mathcal Q^\bullet[\mathbf q^{-1}])\).
The quotient by $S$ is free, so this functional extends over
$\mathcal Q^\bullet$ and is represented by some $x_0\in\mathcal Q^\bullet$.
Now $x-x_0$ is orthogonal to $A\mathcal Q^\bullet$, whence
$Ax=Ax_0$ and $u=0$. This proves perfectness since $T$ is finite
dimensional over $\Q$. In weight $i$ one may use a solution of
weight $i-1$. A nonzero coefficient of $\mathbf q^{-1}$ requires
$i-1+\wt v-p=-I$, giving the asserted complementary weights.

The resulting support is contained in $[0,M]$. For $d\ge2$ one has
$M<I$, and for $G\ne0$ neither endpoint occurs in $T$, since the unit
survives in $G$. Thus $\mathbf q T=0$ in either case. Freeness of $G$ gives
exactness after reduction modulo $\mathbf q$. If $L\cup a=0$, write
$L\star a=\mathbf q b$. The image of $b$ in $U^\bullet$ is torsion and reduces
to $\Theta(a)$. Conversely, for any lift $b$ of a torsion class with
$\mathbf q T=0$ one has $\mathbf q b=L\star x$. The coefficients of $1$ and $\mathbf q$ give
$L\cup x_0=0$ and $[b_0]=\Theta(x_0)$ respectively.

Finally $G=0$ is equivalent to invertibility of $L$ over $D_{\mathbf q}'$.
The pairing is then given by a linear functional on products, by
inserting the unit. For $d\ge2$, $\mathbf q$ is in $(L)$, so a homogeneous
solution $C$ exists and is unique by localization and freeness.
Comparing the coefficients of $1,\mathbf q$ in $L\star C\star u=\mathbf q u$ gives
$LC=0$ and $\Theta(C\cup u)=[u]$. The two spaces have the same
dimension. In particular $[L\star_1P]$ spans the top layer. For
$d=1$ the top weight $I$ is dual to weight zero and
$W^\bullet_I=0$, so the top is spanned by $\mathbf q$ and equals $\mathbf q U^\bullet$.
\end{proof}

\subsection{Presentations of the base}
\label{primitive:base}

Take the even rational parts of \(A,B,V\) of \S\ref{q:base}
and the operators in \eqref{q:eq:dd}, so \(D=\partial|_B\).
By Leray--Hirsch, \(A\) is free over \(B\) with fibre \(V\),
regardless of the odd cohomology of \(F\).
Write \(B=\mathcal P/\mathfrak a\) minimally, with variable weights
\(1=u_1\le\cdots\le u_m\) and \(\mathfrak a\subset\mathcal P_+^2\).
Here \(m\) counts base variables.

\begin{lemma}\label{primitive:lowerdual}
Choose homogeneous lifts $v_j$ of a basis of $V$, including $1$.
If a graded subalgebra $R\subset B$ contains $H$ and $\partial$ preserves
$\sum Rv_j$, then $R=B$.
\end{lemma}
\begin{proof}
By Theorem~\ref{minimal:hodge}, \(\ker D=\Q\). If $R^\perp\ne0$ in $B$, choose $0\ne\alpha\in R^\perp$ of least
weight, necessarily positive since $H^n\in R$. As $e_*(\sum Rv_j)
\subset R$ and $\partial$ is self-adjoint, $D\alpha$ pairs to zero
against $\sum Rv_j$. Therefore $e_*((D\alpha)v_j)$ belongs to
$R^\perp$. Its weight is at most $\wt\alpha-1$ as $\wt v_j\le p$,
so it is zero. The classes \(b v_j\), \(b\in B\), span \(A\).
By the projection formula \(D\alpha\) pairs to zero with all of
them. Thus \(D\alpha=0\), contradicting its positive-weight source.
\end{proof}

\begin{lemma}\label{primitive:relative}
Suppose $V$ has a homogeneous presentation in positive weights, with
variables and relations of weights at most $J$. Then $u_m\le J$.
If $V$ is a complete intersection, so is $B$.
\end{lemma}
\begin{proof}
Lift the variables, taking $z$ for $L$, and choose a monomial basis of
$V$. Lift each relation to $A$ by subtracting its expansion in this
basis with coefficients in $B_+$. The lifted relations present $A$
over $B$. Indeed reduction by these relations expresses every monomial
in the chosen basis by induction on the weight in the fibre variables,
and the basis is free by Leray--Hirsch. All coefficients used belong to
the subalgebra $R$ generated by $B_{\le J}$. Thus the $R$-span of the
basis is a subalgebra. The images of its generators under $\partial$
have weight at most $J-1$, so it is stable under $\partial$ by the
product formula and $c=h-z$. Apply Lemma~\ref{primitive:lowerdual}.

For the second assertion choose a regular sequence of relations and
lift all coefficients of the corrections homogeneously to
$\widetilde B=\mathcal P/\mathfrak a^2$. The resulting quotient of
the polynomial ring over $\widetilde B$ is free with the same basis.
Indeed filter its Koszul complex by powers of $\widetilde B_+$.
The associated graded complex is the original Koszul complex tensored
with $\operatorname{gr}\widetilde B$, and has no positive homology.
The filtration is finite, so the associated graded of the quotient is
$\operatorname{gr}\widetilde B\otimes V$. This proves the freeness and
gives a lift of $A$. The first-order criterion \ref{q:ci} applies,
since $c$ and $DB$ are even and $\ker D=\Q$. Only this even algebra
is needed to lift $\partial|_B$ and $\sigma|_B$.
\end{proof}

\begin{lemma}\label{primitive:short}
With $K=\max\{i:W_i\ne0\}$, every base relation has weight at least
$p-K+2$.
\end{lemma}
\begin{proof}
Suppose $f$ has least relation weight $t\le p-K+1$. For weights at most
$t-1$, the classes $c^a v_\alpha$ with $v_\alpha$ lifts of a primitive
basis, $a\ge0$, form a free basis over $B$ in the indicated range.
Indeed $-c|_F=L$, and no string ends before weight $p-K$. Thus
multiplication by any power of $c$ is injective with output in that
range. Use only variables $X_i$ of weight less than $t$, with images
$x_i\in B$, as these suffice for $f$. For substitutions
$x_i(T)\equiv x_i\bmod T$ in $A[T]$ define
\[
 \Delta_x g=
 \left.\frac{g(x(T))-g(x)}{T}\right|_{T=c}.
\]
Changing any coordinate by a multiple of $T(T-c)$ preserves this
operation. Start with $x_i(T)=x_i-TDx_i$. Then
$\Delta_x g=-D(g(x))$ by the product formula.

At step $j\ge1$, suppose $x_i(T)=x_i+T^j b_i$ and $\Delta_x f=0$.
Write $f_i=\partial f/\partial X_i$. Expansion gives
\[
        0=c^{j-1}\left(\sum f_i(x)b_i+c^j b\right)
\]
for some $b\in A$. The output has weight $t-1$, so the parenthesis
vanishes. Write $b_i=\sum b_i^\alpha v_\alpha+c b_i'$ with
$b_i^\alpha\in B$. The coefficients at $c^0v_\alpha$ give
$\sum f_i(x)b_i^\alpha=0$. Lifting the $b_i^\alpha$ to polynomials
$\widetilde b_i^\alpha$ gives polynomial identities
$\delta_\alpha f=0$, where
$\delta_\alpha=\sum\widetilde b_i^\alpha\partial/\partial X_i$,
since their weights are below $t$.
Apply $\exp(-T^j\sum v_\alpha\delta_\alpha)$ to the variables
and then substitute $x(T)$. The coefficients $v_\alpha$ are held
constant and the exponential terminates because each derivation lowers
weight. The result preserves $f(x(T))$ and gives
$x_i+T^j c b_i'$ modulo $T^{j+1}$. Replacing $T^j c$ by $T^{j+1}$
and $T^{j+1+l}$ by $T^{j+1}c^l$ completes the step.

Choose a variable $X_s$ of largest weight occurring in $f$.
All coefficients of the $\delta_\alpha$ on variables occurring in
$f$ are independent of $X_s$, so $\delta_\alpha f_s=0$. The entire
procedure therefore preserves $\Delta_x f_s$. At the end the
coordinates are constant by weight, giving $D(f_s(x))=0$.
This is impossible since $f_s$ is nonzero of positive weight less
than $t$.
\end{proof}

\begin{lemma}\label{primitive:gap}
If \(k\) is the first positive weight of \(W\), then
\(B_j=\Q H^j\) for \(j\le k\) and \(\ker\delta_k=\Q H^{k+1}\).
Thus \(B\) has \(\dim D_k\) variables of weight \(k+1\).
If \(W=\Q\), all variables besides \(H\) have weight at least \(I+2\).
\end{lemma}
\begin{proof}
Apply Lemma~\ref{q:planegap} with \(a=k-1\), or \(a=p\) if
\(W=\Q\). For \(\delta_k\alpha=0\), we have \(D\alpha|_F\in\Q L^k\),
so \(D\alpha\in\Q[h,z]\) by Leray--Hirsch. Now \(k\le p/2<I\),
and \eqref{geom:scalar} identifies the kernel with the decomposables.
\end{proof}

If $B$ is a complete intersection, write $r_1\le\cdots\le r_m$ for
its relation weights and $g(j)=j(j-1)$. We shall use
\begin{equation}\label{primitive:basebounds}
 r_i\ge 2u_i,\qquad r_1\ge p-K+2,\qquad r_m\ge p+2,\qquad
 \Hilb_B(t)=\prod_i\frac{1-t^{r_i}}{1-t^{u_i}} .
\end{equation}
Indeed on setting all variables of index less than $i$ equal to zero,
at least $m-i+1$ relations must remain, all of weight at least $2u_i$
by minimality. The other bounds are Lemma~\ref{primitive:short} and
Proposition~\ref{q:generators}. In particular the number of variables divisible in
weight by any fixed integer is bounded by the number of such relations,
by evaluating orders at a primitive root of unity.
Taking the degree and the second logarithmic derivative
of the Hilbert series (at \(t=e^s,\ s=0\)) gives
\begin{equation}\label{primitive:g}
 n=\sum_i(r_i-u_i),\qquad 12V_X=\sum_i(r_i^2-u_i^2),
 \qquad G_X=\sum_i(g(r_i)-g(u_i)).
\end{equation}
Thus when the full fibre cohomology is diagonal and is a complete
intersection of variable and relation weights \(a_j,b_j\),
\eqref{primitive:moments} gives
\[
 G_X=(p+2)\left(1+\frac{\sum_j(b_j^2-a_j^2)}{2I-p}\right).
\]

In the finite tests below we prescribe some of the variables,
a range for the others, \(r_1\ge R_0\) and \(n\le n_0\).
Each variable costs at least \(\max(u_i,R_0-u_i)\) in \(n\).
Append the extra weights in nondecreasing order and sort the full
list. For \(i=1,\ldots,m\) run through
\begin{equation}\label{primitive:enumeration}
 \max(R_0,2u_i,r_{i-1})\le r_i\le
 \left\lfloor\frac{n_0+\sum_j u_j-\sum_{j<i}r_j}{m-i+1}\right\rfloor,
 \qquad r_0=0 .
\end{equation}
The upper bound uses the ordering of the remaining relations.
Keep the lists satisfying \eqref{primitive:basebounds},
the divisibility counts and the prescribed \(G_X\).

\subsection{Testing one base variable}\label{primitive:axis}

At equal roots \(c=h-z=0\) the divided difference on \(B\)
is a derivation. In particular, writing \(A_0=A^{\rm ev}/(h,z)\),
the map \(D:B\to A_0\) satisfies the Leibniz rule for
the base action on \(A_0\) and \(D(H)=1\).
We give a single test for relations using this derivation.
It will apply both to presentations of \(V\) and to the
quantum parameter at polarization zero.

Fix \(l>0,\ w=l+1\) and a functional \(\alpha\in W_l^\vee\)
nonzero on \(D_l\). Work over \(\C\). We extend \(\alpha\)
by zero in other weights. Write \(B\) on minimal homogeneous
generators including \(H\). Use representatives \(P_x\) of
\(Dx\) for each base generator \(x\). In a presentation of
\(A_0\) take polynomial representatives and substitute the images
of the fibre variables in \(W\). More generally we may take
coordinates in a graded free \(B\)-module surjecting onto \(A_0\),
lifting \(Dx\) and applying \(\alpha\) on its closed fibre via
the map to \(W\). Represent the coefficients by polynomials in
the base generators. With \(s\) of weight \(w\), set
\begin{equation}\label{q:eq:curve}
 x(s)=
 \begin{cases}
 \dfrac{s^a}{a}\,\alpha([s^{a-1}]P_x(s))&\wt x=aw,\\
 0&w\nmid \wt x .
 \end{cases}
\end{equation}
This is recursive since \(Dx\) has smaller weight than \(x\).
It makes \(H(s)=0\) and \(\alpha(P_x(s))=x'(s)\) in both
cases. The coefficient of \(s^a\) has degree \(a\) in \(\alpha\).
Some generator of weight \(w\) maps to a nonzero multiple of
\(s\), since \(\delta_l\) kills products of positive base weights.
After scaling that generator and subtracting its powers from
the others we may use \(s\) as a single coordinate.

\begin{lemma}\label{primitive:axisobstruction}
Let \(b\) be the least exponent for which a base relation
specializes to a nonzero multiple of \(s^b\). Then
\(2\le b\le1+\lfloor n/w\rfloor\). On the resulting base
\(D'=\C[s]/(s^b)\), the coefficientwise application of
\(\alpha\) to the chosen representatives cannot factor through
a \(D'\)-linear map \(A_0\otimes_B D'\to D'\).
\end{lemma}
\begin{proof}
The bounds follow from minimality and the nilpotence of the
weight-\(w\) generator. If the map existed, composing with \(D\)
would give a derivation \(B\to D'\) taking each \(x\) to
\(x'(s)\) by \eqref{q:eq:curve}.
Applied to a relation specializing to \(s^b\) it gives
\(0=b s^{b-1}\) in \(D'\).
\end{proof}

Put \(w_i=\dim W_i\).

\begin{proposition}\label{q:axisrank}
Suppose the ordinary even fibre ring has a homogeneous presentation
with \(L\) among the variables and relation weights \(b_\nu\),
counting repetitions. Write \(w=l+1\), \(b_\nu=a_\nu w+r_\nu\)
with \(0\le r_\nu\le l\). Then
\begin{equation}\label{reduced:axisrank}
 \dim D_l\le\sum_{1\le a_\nu\le\lfloor n/w\rfloor}
                  \min(w_{r_\nu},w_{l-r_\nu}).
\end{equation}
\end{proposition}
\begin{proof}
Choose a subspace of \(W_l^\vee\) restricting isomorphically
to \(D_l^\vee\). For \(\alpha\) in this subspace use
\eqref{q:eq:curve}, lifting the fibre presentation over \(B\)
as in Lemma~\ref{primitive:relative}, with \(z\) lifting \(L\).
Evaluate the lifted relation of weight \(b_\nu\) in \(W[s]\).
Its constant term is zero. Only the coefficient \(v_\nu\) of
\(s^{a_\nu}\), of weight \(r_\nu\), can survive after arbitrary
multiplication and application of \(\alpha\). For
\(1\le a_\nu\le\lfloor n/w\rfloor\) impose either \(v_\nu=0\) or
\(\alpha(v_\nu W_{l-r_\nu})=0\), choosing the smaller system.
These are homogeneous equations of positive degrees. If their
number is smaller than the dimension of the chosen linear space,
the height theorem gives a common nonzero solution.

For such a solution \(\alpha\) kills all multiples of the
lifted fibre relations modulo \(s^b\), and \(h,z\) already
vanish. Thus \(\alpha\) descends, contrary to
Lemma~\ref{primitive:axisobstruction}. Indeed the omitted
positive exponents are all at least \(b\).
\end{proof}

\begin{lemma}\label{primitive:axislemma}
Choose a presentation of $V$ with variables $L,v,v_2,\ldots,v_s$,
where $\wt v=k>1$, and homogeneous relation weights $b_\nu$.
Suppose
\[
   (L,v,v_2,\ldots,v_s)\longmapsto(0,U,0,\ldots,0)
       \quad\text{defines}\quad V\longrightarrow\Q[U]/(U^{j+1}),
       \qquad j\ge1.
\]
If $D_{jk}$ is nonzero in this quotient, then for some $\nu$
\begin{equation}\label{primitive:axiseq}
         b_\nu=t(jk+1)+ik,\qquad t\ge1,\quad 0\le i\le j .
\end{equation}
\end{lemma}
\begin{proof}
In \eqref{q:eq:curve} take \(\alpha\) to be the coefficient
of \(U^j\) in the stated quotient. Here \(l=jk\).
As in Proposition~\ref{q:axisrank}, some lifted fibre relation
must have a surviving term \(s^t U^i\) with \(t>0\),
or the functional would descend. Comparing weights gives
\eqref{primitive:axiseq}.
\end{proof}
\section{The section equation over the top parameters}\label{q:edgegraph}

In this section we assume \(p/2<I<p\), \(b_4(X)=b_2(F)=1\),
\(c_1(F)=IL\) and the covering by lines. We write
\(d=2I-p\), \(M=p+1-I\). We will extend the section equation
from the original base to its simultaneous deformation, without
assuming invertibility of the quantum polarization or reducedness
of either spectrum. We allow odd cohomology. In the kernel
calculation \(V\) denotes the full cohomology and the tensor product
is graded with the usual signs. In the numerical argument we take
the even block.

\subsection{An obstruction on three copies of the family}
We use the simultaneous deformation of Theorem~\ref{q:tops}.
There are three copies of \(A\), a central copy numbered 0 and
two outer copies numbered 1 and 2. Copies 1 and 2 are taken over
the first and second endpoint of 0, respectively. Thus a coefficient
from the base of 2 is pulled to 0 by \(\sigma\). Write \(\mathcal T\)
for this tensor product, \(h,z\) for the central polarizations,
and \(z_1,z_2\) for the two outer polarizations. Use the notation
\[
 d_f=(\sigma f)_1-(\sigma f)_2,\qquad
 U_i(f)=(Df)_i,\qquad d_H=z_1-z_2,\qquad
                    \mathcal D=\mathcal T/(d_H).
\]
We indicate by a tilde the corresponding objects over the top
parameters. Use \(a\) for the maximum relation weight, and put
\(s=a-p\), so \(s\ge2\). The letter \(s_1\) in a kernel identity
denotes the kernel of \(S_1\), as distinct from the permutation
of the last two roots on a flag.

\begin{proposition}\label{q:obstruction}
For each parameter there is a class \(f_*\in\mathcal D^{\rm ev}\)
of weight \(M-s\), killed by \(d_f\) for every \(f\in B\).
If all these classes vanish then \eqref{q:eq:shift} lifts to the
simultaneous deformation. On the original family the coefficient of
degree one satisfies
\begin{equation}\label{detected:full}
     d_f s_1=\Delta_1 R_2 U_2(f)-U_1(f) R_1\Delta_2 ,
\end{equation}
where \(\Delta_i\) is the relative diagonal and
\(R_i=(N_1)_i\Delta_i\) on the indicated side.
\end{proposition}
\begin{proof}
We first prove \eqref{detected:full} on the original family.
In \eqref{q:eq:twoends}, insert \(\sigma f\) successively at the
first and second mark and subtract. On the full flag, denote
the adjacent permutations by \(s_0,s_1\) and their divided
differences by \(\partial_0,\partial_1\). Put \(U=Df\).
Since \(s_1 f=f\), the two terms with both insertions differentiated
cancel by \(s_1s_0f=s_0s_1s_0f\). Also
\(\partial_1(s_0 f)=s_0s_1 U,\quad
                 s_0(\partial_1 U)=\partial_1 U\),
the latter by the braid relation. Thus for test classes \(u,v\)
the remaining integrand is
\[
    u(s_0s_1 U)s_0(\partial_1 v)
       -(\partial_1 u)(s_1 U)s_0v
      =u\,s_0(\partial_1(Uv))-\partial_1(Uu)\,s_0v .
\]
The projection formula and the description of \(N_1\) in
Section~\ref{q:planes} give the required identity, including its
sign. The inserted base class is even.

A matrix of weight \(j\) on the relative module has coefficients
of weights at most \(p+j\). Thus \(N_i\) and \(S_j\) for \(j\ge2\)
lift uniquely by weight. We use the same formula for \(S_0\),
lifting the relative pairing on the free fibre basis. This pairing
is perfect since its determinant is a nonzero constant by
homogeneity and the complementary fibre weights. Its compatibility
with the product follows by taking the relative integral given by
the coefficient of the top fibre class. In particular \(N_0\)
is multiplication by \(\ell\) on the second factor, and
\(\sigma\ell=\ell\) gives the order-zero identity. At orders
\(j\ge2\) the entries in the equation have weights at most
\(2p+1-jI<a\), so there is no error.

Take any homogeneous lift of \(s_1\) and write \(F_f\) for the
left side minus the right side of \eqref{detected:full}. The
order-one equation is \(F_H=0\). Its error has weight
\(2p+1-I<2a\), so by freeness it is linear in the parameters
with coefficients determined at zero. Changing the lift adds
a multiple of \(d_H\) to each coefficient, giving exactly the
classes of the assertion. In the deformed algebra, restriction
to either relative diagonal still gives
\[
  d_f\Delta_1=d_H U_2(f)\Delta_1,\qquad
  d_f\Delta_2=d_H U_1(f)\Delta_2 .
\]
Hence \(d_H F_f=d_f F_H\). Passing to first parameter order
proves \(d_f f_*=0\).

If the classes vanish, correcting the lift gives the equation
in order one as well.
\end{proof}

\begin{lemma}\label{q:edgebasis}
Write \(\widehat W=H^*(F,\C)/(L)\) including odd cohomology.
Choose lifts of a homogeneous basis from \(\sm\). In
\(\mathcal D\), put \(w=z_1=z_2\). A module presentation uses
\(B[z,w]\otimes\widehat W^{\otimes3}\)
and the string relations in the three factors. A string starting
at weight \(i\) gives a relation of weight \(p+1-i\). When
changing coefficients on side 2 the base change through side 0
must be applied before reducing the resulting central products.
\end{lemma}
\begin{proof}
On one side, multiply the lift by the powers of the polarization
through \(p-2i\). On the fibre these are a basis by hard Lefschetz
and triangularity with respect to primitive weight. Use
Leray--Hirsch to rewrite the next power on this basis. The relations
suffice since at fixed base weight each reduction uses strings
of strictly smaller initial weight, and the remaining corrections
strictly raise base weight. Now take the three module presentations
successively, tensoring over the indicated endpoint rings, and
identify the two outer polarizations. Right exactness gives
the asserted list. In particular there is no loss of independence
by identifying the roots in weights below the first relation.
\end{proof}

\subsection{The dimension of the position space}
Put \(b=\dim H^{\rm ev}(F,\Q)\), \(m=bd/I\). In the case
\(d=1\) with invertible quantum polarization one has \(m=\dim U\)
by freeness over the polarization. For the point class write
\[
  P_F^{\star-1}=\mathbf q^{-2}C+\mathbf q^{-3}B',
  \qquad v=\dim (B'\cup H^{\rm ev}(F,\Q)).
\]
The exponents are forced by weight. We have \(v\ge I+1-m\). Indeed the elementary divisors of
multiplication by \(P_F\) over \(\C[[\mathbf q]]\) have orders
at most three. Exactly \(v\) have order three, by reducing
\(\mathbf q^3 P_F^{\star-1}\) modulo the parameter, and one has
order zero. Their sum is \(pb/I=2b-m\) by homogeneity of the
nonzero determinant. The number of order one is therefore
\(m-2+v\). It equals the rank of \(P_F\star_1-\) from the
kernel of ordinary multiplication to its cokernel. This rank
is at least \(I-1\), since the powers of \(L\) of weights
\(1,\ldots,I-1\) pair nontrivially with complementary powers
by the degree of the lines in \ref{q:lines}.

Throughout the rest of this section it suffices to assume that the
classes of Proposition~\ref{q:obstruction} vanish on the summand even
on each of the three copies. The proof there applies to that summand,
since all endpoint actions preserve each parity. Use the even graph
of Corollary~\ref{q:markov} at a nonzero
specialization, writing \(K_{xy}\) for the integer multiplicities,
\(q_x\) for the local lengths and \(h_x\) for the values of \(H\).
The row sums equal \(b\), and \(q_x K_{xy}=q_y K_{yx}\).
For an edge \(x\to y\) with distinct endpoints,
\(c_0=h_x-h_y\ne0\) by the divided difference identity.
The leading coefficient of the determinant of \(S\) in the even
block is nonzero. Indeed the coefficient of
\(\mathbf q^{pb/I}\) has weight zero and at the origin it is
the determinant coefficient for multiplication by the point.
Take the trace of \eqref{q:eq:shift} after multiplication by
\(S^{-1}\). The positive-order \(N_j\) have zero trace by
weight. Hence the logarithmic derivative of the determinant
times the parameter is constant when \(c_0\ne0\), so the determinant
is a monomial on each such edge.
Comparing its order gives \(Kh=(b-m)h\), since the relative trace
of \(z\) is proportional to \(H\).

For clarity, let \(\mathcal L_x=V_x[[\mathbf q]]\) be the even
lattice at \(x\) and \(\mathcal L'=S\mathcal L_y\).
The operator \(N-c_0\mathbf q\,d/d\mathbf q\) preserves both
lattices and intertwines with the corresponding operator at \(y\).
Modulo \(\mathbf q\), the leading spaces
\[
 U_j=\im\left(\mathbf q^{-j}(\mathcal L'\cap
       \mathbf q^j\mathcal L_x)\longrightarrow V_x\right)
\]
increase to \(V_x\). On \(\mathcal L'/\mathbf q\mathcal L'\)
the opposite filtration has quotients \(U_j/U_{j-1}\), with
operator \(N_0-jc_0\), by taking the first coefficient.
Thus the two lists of neighbours \(u_i,w_i\) can be paired with
orders \(j_i\) satisfying
\[
 h_{u_i}-h_{w_i}=(j_i-1)c_0,\qquad j_i\ge0,\qquad
                      \sum_i j_i=2b-m.
\]
The single order-zero pair is the reverse edge \(y,x\), by
\(S_0=\eta\epsilon^\sigma\). At order one we take the induced
map of \(S_1\) from the kernel to the cokernel of \(S_0\).
Its image is \(U_1/U_0\), since a series with constant term
\(v\in\ker S_0\) has image under \(S\) with linear term
\(S_1 v\) modulo \(U_0=\im S_0\).
Its rank is at least \(m-2+v\). To see this, take split
homogeneous bases, eliminating the evaluation by the unit and
its adjoint by the dual basis element. A minor of that size
nonzero at the origin has weight zero, so remains nonzero.

View the positions as vectors \(v_x\) in their rational span
tensored with \(\R\), of dimension \(D\). By Theorem~\ref{q:tops} some position is nonzero at every
nonzero specialization. Scaling by \(a\)-th roots of unity preserves
their multiset. Thus the span is a cyclotomic vector space, giving
\begin{equation}\label{q:eq:topdimension}
                         \varphi(a)\mid D,\qquad D\ge\varphi(a).
\end{equation}

Since \(B_2=\Q H^2\), the second moment satisfies
\(K(h^2)=(b-q_2)h^2\), with \(q_2>0\) by connectedness
and the scaling orbit. Write \(\gamma=2m-q_2\).
This is an integer congruent to \(m^2\) modulo two. The relative coefficient
of \(T^2\) in \(\det(1+T(h-z))\) is
\((m^2-\gamma)H^2/2\). At any nonzero rational specialization
take, for a given prime, a position of maximum absolute value
in an extension of that prime-adic norm. Dividing by its square
exhibits the rational coefficient as integral at this prime.

Put \(\alpha_i=v_x-v_{u_i}\), \(c=v_x-v_y\),
\(k_i=2-j_i\), and \(n_i=(j_i-2)_+\).
The outgoing list at \(y\) is \(\alpha_i-k_i c\). We obtain
\begin{align}
 \sum_i\alpha_i&=m v_x,\qquad \sum_i k_i=m,\notag\\
 \sum_i k_i\alpha_i&=\gamma v_x+A c,\qquad
 A=\tfrac12\left(\sum_i k_i^2-\gamma\right)
           \ge 1+(m-\gamma)/2+v=:A_0 .\label{q:eq:edgepair}
\end{align}
Indeed subtract the two complex second moments and divide
by \(h_x-h_y\). The resulting identity is rational linear
in the positions. For the inequality, the number of ones is
\(m-2+\sum_i n_i\), so \(\sum_i n_i\ge v\).
Taking symmetric tensors, the difference between
\(\sum_i\alpha_i\alpha_i^{\rm t}\) and \(\gamma v_x v_x^{\rm t}\)
is now constant along edges. Reversibility gives its value by
weighted averaging,
\[
           \Omega=q_2\,\frac{\sum_xq_xv_xv_x^{\rm t}}{\sum_xq_x}.
\]
Use \(\Omega^{-1}\) for the metric. In orthonormal coordinates,
\(\sum_i\alpha_i\alpha_i^{\rm t}=\id+\gamma v_x v_x^{\rm t}\).

\subsection{Projection at a vertex of maximum norm}

\begin{proposition}\label{q:edgeposition}
Suppose the obstructions vanish on the even summand and \(m\ge2\).
At every nonzero specialization,
\[
                (m^2/b-\gamma)D\le2m-\gamma .
\]
For \(\gamma=0\) we have \(A_0D\le 2b\), strictly if \(A_0>m\).
If \(\gamma>0,\ v>0\), then
\begin{equation}\label{q:positive-projection}
 2\gamma v\le(m-2)(m-\gamma).
\end{equation}
\end{proposition}
\begin{proof}
Choose \(x\) with maximum squared norm \(H_*=|v_x|^2\),
so \(H_*\ge D/(2m-\gamma)\).
Let \(T\) have columns \(\alpha_i\) and write
\(P=TT^{\rm t}=\id+\gamma v_xv_x^{\rm t}\).
Centering the columns gives
\(P-(m^2/b)v_xv_x^{\rm t}\ge0\), proving the first inequality.

Suppose \(\gamma>0,\ v>0\). All projections
\((v_x,\alpha_i)\) are nonnegative. Take an edge \(c\)
maximizing \(z=(v_x,c)/H_*\), so \(0<z\le2\).
Project \eqref{q:eq:edgepair} onto this same direction \(v_x\).
Since one coefficient is two and all others are at most one,
\[
 \gamma+A z\le m+z,\qquad
 v z\le (m-\gamma)(1-z/2).
\]
Alternatively, retaining only the positive coefficients gives
\[
 \gamma+A z\le \big(m+\textstyle\sum n_i\big)z,\qquad
 2\gamma\le(m-2+\gamma)z ,
\]
since \(A\ge1+(m-\gamma)/2+\sum n_i\).
Together these give \(\gamma<m\) and \eqref{q:positive-projection}.

To keep track of individual edges put \(H=H_*\),
\(p_i=(v_x,\alpha_i)\), \(\delta=\gamma-m^2/b\).
Assume \(A_0>0\). Take \(t_i=1/A\) and \(k\) from
\eqref{q:eq:edgepair} for \(c=\alpha_i\ne0\), and \(t_i=0\),
\(k=0\) for a loop. For any vector \(u\), subtracting the mean
from the entries of \(t_i k-T^{\rm t}u\) gives squared norm
\[
     2t_i-|\alpha_i|^2+|u-\alpha_i|^2+
                       \delta(t_i-(v_x,u))^2 .
\]
Taking \(u=\alpha_i+r v_x\), nonnegativity for all \(r\) yields
\begin{equation}\label{q:centered-edge}
 (1+\delta H)(|\alpha_i|^2-2t_i)\le\delta(p_i-t_i)^2,
 \qquad 0\le t_i\le 1/A_0 .
\end{equation}
This includes \(1+\delta H=0\), when the linear term vanishes.
For \(\gamma=0\) take \(u=\alpha_i\) in the norm formula.
Then \(|\alpha_i|^2\le2t_i\), giving \(D\le2b/A_0\).
Equality requires \(p_i=t_i=1/A_0\) throughout, so
\(v_x=TT^{\rm t}v_x=mv_x/A_0\).
\end{proof}
\section{Small evaluation fibres}\label{minimal:small}

Continue in the nonhomogeneous alternative of
Proposition~\ref{minimal:geometric}. Before treating \(p\le7\)
we record a test for generators of weights three and four which
we will also use for larger fibres. On the plane flag we keep
the roots \(h,z,y\) of \S\ref{q:planes}. A class on \(F\)
admits a lift invariant under the first exchange. Indeed,
subtracting \(h\partial_0\) of a lift makes it invariant without
changing its restriction.

\begin{lemma}\label{direct:betti}\label{geom:kernel}
For \(p\ge7\),
\[
 \ker\delta_2=\Q H^3,\quad \ker\delta_3=HB_3,\qquad
 \dim D_2=b_6(X)-1,\quad \dim D_3=b_8(X)-b_6(X).
\]
In particular \(D_2=0\) implies \(B_3=\Q H^3\) and
\(\ker\delta_3=\Q H^4\).
\end{lemma}
\begin{proof}
The first kernel follows from Lemma~\ref{primitive:gap} since
\(W_1=0\), using \(B_3=\Q H^3\) if \(W_2=0\).
The product rule gives \(HB_3\subset\ker\delta_3\).

For \(t\in\ker\delta_3\), write \(Dt|_F=L\gamma\). Choose an
invariant lift \(v\) of \(\gamma\). In the Leray--Hirsch expansion
of \(Dt-(h+z)v\) let \(f\) be the pure base term in a complement
of \(\Q H^3\). Since \(D(Hf)=f+zDf\), we get
\[
       D(t-Hf)=(h+z)v'+P(h,z)+hv'',\qquad v'=v-Df ,
\]
where \(v''\) is a combination of invariant lifts of a primitive
basis in weight two. Exchange \(h,z\) and restrict to \(F\).
This gives \(Lv''|_F\in\Q L^3\), so \(v''=0\) by hard Lefschetz
and we may take \(P\) symmetric.

Put \(u=\partial_1v'\) on a covering component. The braid
relation \eqref{geom:braid} gives
\[
              u+(z+y)\partial_0u=-\partial_0\partial_1P .
\]
Since \(\partial_0u\) is constant and \(u\) is invariant under
exchange of \(z,y\), we get \(u|_{h=0}=\lambda(z+y)\) on
the pointed family over \(F\). Now \(\partial_1(z^2)=z+y\),
so \(v'|_F-\lambda L^2\) has equal pullbacks at both marks
on the square of the universal line by \eqref{q:eq:binary}.
This holds over the complete component, including nonfree
members, by Lemma~\ref{q:pencil}. On the free
open both evaluations are smooth, and every prime divisor
meets each line since \(\rho(F)=1\). Lemma~\ref{front:reach}
gives \(v'|_F=\lambda L^2\). Thus \(v'\in\Q[h,z]\),
and \eqref{geom:scalar} gives
\(t-Hf\in\Q H^4\). The dimensions follow since
\(H:B_3\to B_4\) is injective by hard Lefschetz.
\end{proof}

\subsection{One string and the first extra class}
\begin{lemma}\label{direct:one-generator}
In the setting of Section~\ref{minimal:small}, if \(B\) is generated
by \(H\), then \(I\ge 2p/3\).
\end{lemma}
\begin{proof}
Specialize \(H^{n+1}=1\) in Theorem~\ref{q:tops} and take the even
part of the fibre over \(h=1\). Multiplication by \(z=\sigma h\)
is rational there and \(z^{n+1}=1\). Moreover \(1+z+\cdots+z^n=0\)
by applying the lifted divided difference to \(h^{n+1}\) before
taking the fibre. Each Galois orbit of eigenvalues has mean
\(\mu(m)/\varphi(m)\le1/2\) for its order \(m>1\). Here \(\mu\)
is the Möbius function. By Corollary~\ref{q:markov},
Lemma~\ref{minimal:polar} and \eqref{minimal:sectiondata}, the mean
over all eigenvalues is \(t_+=(p-I)/I\).
\end{proof}
\begin{lemma}\label{direct:string}
In the setting of Section~\ref{minimal:small}, the even
cohomology of \(F\) cannot consist of a single Lefschetz string.
\end{lemma}
\begin{proof}
Suppose \(W=\Q\). The counts in Proposition~\ref{minimal:period}
on the even part are two on the consecutive residues
\(0,\ldots,p-I\) modulo \(I\), one elsewhere. A proper interval
cannot be preserved by translation by \(p\) since \(I<p<2I\).
Thus \(p=2I-1\), with \(I\ge2\).

We use the graph of Section~\ref{q:edgegraph} on its even block.
Write \(R\)
for the largest relation weight in \(B\).
Suppose \(B\) needs a generator \(x\) besides \(H\), of least such
weight \(u\). Then \(u\ge I+2\) by Lemma~\ref{primitive:gap},
and \(R\ge2u\) by finiteness and minimality. Write \(Dx=P(h,z)\)
by Leray--Hirsch and minimality of \(u\). Set
\(G(a,b)=(a-b)P(a,b)\).

Identify the two outer polarizations with \(w\) as in
Lemma~\ref{q:edgebasis}. On the summand even in each copy the
endpoint difference for \(x\) is
\[
                 d_x=G(h,z)+G(z,w)-G(h,w).
\]
It is nonzero as a polynomial. Otherwise setting \(w=0\) gives
\(G(h,z)=c'(h^u-z^u)\), so \(D(x-c'H^u)=0\), contrary to
Theorem~\ref{minimal:hodge}. An obstruction \(f_*\) in
Proposition~\ref{q:obstruction} has weight \(3I-1-R\).
Consequently \(d_x f_*\) has weight at most
\(3I-1-u\le2I-3\). In this range there are no relations in the
three copies, whose even strings end in weight \(2I-1\), or in
the base by Lemma~\ref{primitive:short}. Thus \(d_x f_*=0\)
is a polynomial identity and \(f_*=0\) on this summand.

In the graph notation \(b=2I,\ m=2,\ v\ge I-1\).
By \eqref{q:eq:topdimension}, \(D\ge\varphi(R)\ge4\),
as \(R\ge8\). Proposition~\ref{q:edgeposition} excludes positive \(\gamma\)
since \(m=2,\ v\ge1\). A negative \(\gamma\) is at most \(-2\),
giving \(D<3\). Thus \(\gamma=0\) and
\(D\le 2b/A_0\le4I/(I+1)<4\), a contradiction.

By Lemma~\ref{direct:one-generator} it remains only to exclude
\(p=3,\ I=2\), when equality holds in its mean estimate.
All eigenvalues must then be primitive sixth roots. But the
specialized even fibre at \(h=1\) is generated by \(z\) with
basis \(1,z,z^2,z^3\) by Theorem~\ref{q:tops}, and \(z^{n+1}=1\)
has simple roots. Four distinct eigenvalues cannot be obtained
from the two primitive sixth roots.
\end{proof}
\begin{lemma}\label{minimal:quartic}
If \(p=7,\ I=4\), put \(m=b_4(F)-1\). There is no new base
variable of weight four. For \(m\ge2\) this configuration is impossible.
\end{lemma}
\begin{proof}
Proposition~\ref{minimal:period} gives \(b_6(F)=b_4(F)\).
Write \(V_2=\Q e_2\oplus W_0\), where \(e_2=L^2\) and \(W_0\)
is primitive. Thus \(W_3=0\), and Lemma~\ref{direct:betti}
gives \(B_4=HB_3\).

For \(m\ge2\) define \(a*b\in V_2\) by \(ab=e_2(a*b)\).
Hard Lefschetz makes this well defined. The form
\(\int_F L^3ab\) is nondegenerate and all left multiplications are
self-adjoint. The point class is divisible by \(L\) in small
quantum cohomology, since \(L\star L^6-L^7\in \mathbf q V_3\) and
\(V_3=L\star V_2\). Thus \(L\), and also \(e_2\), are invertible.
Define a scalar form \(c_2\) and an injection \(T:W_0\to V_2\) by
\[
 a\star b=e_2\star(a*b)+\mathbf q c_2(a,b),\qquad
 e_2\star e_2\star w=\mathbf q Tw.
\]
The second equation uses \(L^4 W_0=0\). The first identifies
\(c_2|_{W_0}\) with the product pairing to the top
\(\Q\mathbf q\) of the quotient by \(L\) in the small quantum
algebra. It is perfect by Proposition~\ref{primitive:torsion},
whose proof only uses the graded Frobenius pairing. Indeed the
even quotient has series \(1+mt^2+t^4\) by injectivity before
localization.
For \(a,b,w\in W_0\) put \(R(a,b)w=a*(b*w)-b*(a*w)\).
The operators \(R\) are skew-adjoint with image in \(W_0\).
Associativity gives
\[
  T R(a,b)w=c_2(a,w)b-c_2(b,w)a+
           (c_2(b,a*w)-c_2(a,b*w))e_2 .
\]
Modulo \(e_2\) the right sides span \(W_0\) by perfection
and \(m\ge2\), hence the images of \(R\) span \(W_0\).
Thus in the ordinary presentation imposing only \(ab=L^2(a*b)\)
for \(a,b\in W_0\) already gives \(L^4W_0=0\) by comparing triple
products, and then \(L^8=0\). The resulting spanning monomials are
exactly the Lefschetz basis.

All relations thus have weight four. If a cubic base variable
occurs, take a primitive coordinate detecting it. The test of
Lemma~\ref{primitive:axislemma} for \(j=1,\ k=2\) would require
\(4=3t\) or \(3t+2\), impossible. Hence \(B\) is generated by
\(H\) by \(B_4=HB_3\) and Lemma~\ref{primitive:relative}.
This contradicts \(I<2p/3\) by Lemma~\ref{direct:one-generator}.
\end{proof}

\begin{lemma}\label{minimal:middle}
Suppose \(p=2k+\epsilon,\ I=k+1+\epsilon\) with \(k\ge2\) and
\(\epsilon=0,1\). If the Lefschetz strings start in
weights \(0,k\), once each, then \(X\) is rational homogeneous.
\end{lemma}
\begin{proof}
By Proposition~\ref{sphere:gen}, \(D_k=W_k\).
Let \(v_0\) generate the primitive line of weight \(k\).
Choose
\(x\in B_{k+1}\) with \(v=Dx\) restricting to \(v_0\), adjusting
by \(H^{k+1}\) for the \(L^k\) term.
Lemma~\ref{primitive:gap} shows that \(x\)
is the only extra variable through this weight.

If \(\epsilon=1\), the ordinary relations \(L^2v_0=0\),
\(v_0^2=\lambda L^{2k}\), \(\lambda\ne0\), present \(V\)
by the top pairing and the two strings. Neither relation
weight \(k+2,2k\) is \(0\) or \(k\) modulo \(k+1\),
contrary to Lemma~\ref{primitive:axislemma} with \(j=1\).

Assume \(\epsilon=0\). Expand \(zv\) in the basis
\(1,z,\ldots,z^{2k},v\) over \(B\). Applying \(\partial_0\)
and comparing the coefficient of \(v\) gives
\[
 (z-\gamma h)v+(1+\gamma)x+P(h,z)=0,\qquad
 P(h,z)=P(z,h),\quad hz\mid P .
\]
Indeed \(P\) has zero divided difference and no \(z^{k+1}\)
term by primitivity. If \(\gamma=0\), \(D(hx)=-P\) implies
\(hx\in\Q h^{k+2}\) by \eqref{geom:scalar}. Hard Lefschetz
gives \(n\le2k+2\), so the pseudoindex \(p+2\) suffices by
\eqref{minimal:high-index}.

Otherwise set \(Q=(P(h,z)-P(h,y))/(z-y)\).
Apply \(\partial_1\) and then \(\partial_0\). Since
\(\partial_0\partial_1 v=0\) by the braid relation, we get
\[
 \partial_1v=-R,\quad R=-\partial_0Q/\gamma,\qquad
 v=(y-\gamma h)R-Q .
\]
The coefficient of \(y^k\) on the right is nonzero by
independence through \(y^{k-1}\) and primitivity. Normalize it
to one. Thus the algebra generated by \(A,y\) in the flag has
just this monic relation over \(A\). Modulo \(B_+\) it has
\(v_0=yR_0\), where \(R_0=R(0,z,y)\), \(R_0(0,y)=y^{k-1}\).
The second divided difference is defined on this quotient
since it kills \(B\). Applying it to \(v_0^2=\lambda z^{2k}\)
and then setting \(z=0\) gives
\[
       -y^{2k-1}=\lambda y^{2k-1}.
\]
Indeed the exchange sends \(v_0\) to \(zR_0\), and
\(y^{2k-1}=v_0 y^{k-1}\ne0\) by the free basis over \(V/(L)\).
Thus \(\lambda=-1\), so \(k\) is odd by Hodge--Riemann.

Suppose \(k\ge5\). Write
\(P=-\gamma\sum_{j=0}^{k-1}c_j h^{j+1}z^{k-j}\). Thus
\(R_0=\sum_{j=0}^{k-1}c_j z^j y^{k-1-j}\), with
\(c_0=1,\ c_j=c_{k-1-j}\). We use the first variation in the
direction \(h\) alone. Put \(h^2=0\) and set all other base
generators to zero. With \(S_i(Z,Y)=\sum_{j=0}^i Z^jY^{i-j}\), put
\[
 Z=z-\gamma h,\quad Y=y-\gamma h,\quad V=v-\gamma h z^{k-1},
 \qquad R_*=R+\gamma h S_{k-2}(z,y).
\]
Substitution and homogeneity give
\[
 ZV=0,\quad V=YR_*,\quad \partial_1 V=-R_*,
 \qquad V^2=-Z^{2k}+A h Z^{2k-1}.
\]
Hence \(Z^{2k+1}=A h Z^{2k}\). Computing the trace of \(z\)
in this basis and using \eqref{minimal:sectiondata} with
\(c_1(T_e)=I(h+z)-ph\) gives \(A+(2k+2)\gamma=2k-2\).

Apply \(\partial_1\) to the last relation for \(V^2\) and
then put \(V=0\). The divided difference of \(V^2\)
is then a multiple of \(R_*\), so
\[
 R_*\mid S_{2k-1}(Z,Y)-A h S_{2k-2}(Z,Y)
       =S_{2k-1}(Z-Ah/(2k),Y-Ah/(2k)).
\]
Indeed the only relations after this quotient are \(YR_*=0\)
and \(Z^{2k}=A h Z^{2k-1}\), the latter above the weight in
question. The monic factor lifting \(R_0\) is unique since
the roots are simple after setting \(Z=1\). Comparing the
linear terms in \(h\) thus gives, for \(a=(k-1-\gamma)/k\),
\[
 [h]R(h,Z,Y)+\gamma S_{k-2}(Z,Y)
           +a(\partial_Z+\partial_Y)R_0(Z,Y)=0 .
\]
The coefficient of \(Z^jY^{k-2-j}\) in the first term is
\(c_j+c_{j+1}-1\) by the definition of \(R\). The first
coefficient and the successive differences \(D_j=c_j-c_{j-1}\)
therefore satisfy
\[
 (1+a)c_1=a-k+1,\qquad
 (1+(j+1)a)D_{j+1}=-(1+(k-j)a)D_j\quad(1\le j\le k-2).
\]
Now \(R_0(t,1)\) is a monic rational factor of
\((t^{2k}-1)/(t-1)\), hence integral. Its \(k-1\) roots are
nonreal since its degree is even and the roots are simple.
Thus \(|c_1|<k-1\), and \(1\le R_0(-1,1)\le k\) by evaluating
the factorization after removing \(t+1\). The first equation
gives \(c_1\ne1\) and either \(a>0\) or \(a<-1\).
The \(D_j\) therefore alternate in sign, with absolute values
strictly increasing up to the middle pair and then decreasing.
Since \(2R_0(-1,1)=2+\sum_{j=1}^{k-1}(-1)^jD_j\), we must
have \(D_1=-1\). But then \(a=k-1\), and integrality of
\(D_2=(1+(k-1)^2)/(2k-1)\) requires \(2k-1\mid5\), impossible.

We are left with \(k=3\).

Let \(o\) be general in \(F\). The tangent linear system generates
\(L\) on a general \(F\) by \S\ref{q:marked-system}.
For a component \(S\) of line directions at \(o\) let \(Y\) denote its
hyperplane class. By Lemma~\ref{lem:linetangent}, \(S\) is a smooth
surface in \(\PP^5\). On the universal line \(\epsilon:\mathscr D\to F\)
over \(S\), set \(T=\epsilon^*L\). The section marking \(o\) has
normal bundle \(\OO_S(-1)\), hence class \(T-Y\) and \(T(T-Y)=0\).
The relative tangent class is \(2T-Y\). On this subfamily of the
plane flags of Section~\ref{q:planes} we therefore have
\(h=0,z=T,y=Y-T\). The preceding identities for \(v_0\) hold on
every component since they were obtained by divided differences on
the whole flag family. In particular
\[
 \epsilon^*v_0=(Y-T)R_0(T,Y-T)=(Y-T)^3=-TY^2=-T^3 .
\]
The pushforward of \(\mathscr D\) is proportional to \(L^3+v_0\)
by pairing against \(L^3,v_0\). Each component maps generically
finitely to its sweep since the image line through two distinct
images is unique and determines its germ at \(o\). Hence the union
\(Z_o\) of all sweeps has square zero. Lemma~\ref{geom:span}
gives a proper secant variety, so Corollary~\ref{geom:severi}
applies with \((p,I)=(6,4)\).
\end{proof}

We record the two polarized models used here and in
\S\ref{direct:spinor-section}.

\begin{lemma}\label{minimal:models}
Let \(V\) be a smooth Fano \(m\)-fold with \(\Pic V=\Z A\)
and \(A\) ample.
\begin{enumerate}
\item If \(m=6,\ -K_V=5A\) and \(A\) is generated, then
\(h^0(V,A)=A^6+5\). For \(A^6\ge5\) we have \(V=\Gr(2,5)\)
with the Pl\"ucker polarization.
\item If \(m=9,\ -K_V=7A\), put \(g=1+A^9/2\).
If \(A\) is generated, \(h^0(V,A)=8+g\).
For \(g\ge7\), even without assuming generation, \(g=7\) and
\(|A|\) embeds \(V\) as a hyperplane section of
\(\mathbb S_5=\operatorname{OGr}_+(5,10)\).
\end{enumerate}
\end{lemma}
\begin{proof}
When \(A\) is generated, cut to a smooth surface \(S\) by
\(m-2\) general members. Each cut lowers \(h^0\) by one by
Kodaira vanishing. In (1) we have \(-K_S=A|_S\), in (2)
\(K_S=0\), and \(h^1(\OO_S)=0\) by weak Lefschetz.
Riemann--Roch gives both formulas.
In (1), \(b_2(S)=10-A^m\) by Noether's formula, so \(A^m\le9\).
The total deficiency \(m+A^m-h^0(V,A)\) is one. Fujita
\cite[(5.1), (5.7), (5.9), (5.18)]{front:FujI} excludes degrees
six to nine in dimension six, and
\cite[(12.16)--(12.17), p.~433]{minimal:FujII} gives (1).

For \(g\ge7\) use the classification announced in
\cite[Theorem~2, p.~3001]{minimal:Mukai}, in the proved form of
\cite[Theorem~1.1(a) and preceding table, pp.~112--113,
Lemma~6.1(a) and Corollary~6.3, pp.~144--145]{minimal:BKM}.
Smoothness gives the local complete intersection hypothesis,
so the model is a linear section in the embedding by the complete
system. The ambient dimensions for
\(g=7,8,9,10,12\) are \(10,8,6,5,3\), respectively. Only
the spinor model remains.
\end{proof}

\subsection{The numerical possibilities in dimensions three to seven}
\begin{proposition}\label{minimal:low}
In the setting of \S\ref{minimal:small}, if \(p\le7\) then \(X\) is rational homogeneous.
\end{proposition}
\begin{proof}
The upper bound in Proposition~\ref{minimal:geometric}
excludes \((p,I)=(7,6)\). For \(p\ge4\) put \(u=b_4(F)\) and for \(p\ge6\) put \(v=b_6(F)\).
Summing each residue class in Proposition~\ref{minimal:period}
and using Poincar\'e duality gives
\[
\begin{array}{c|c|c|c}
 p&I&u&v\\ \hline
 4&3&2&-\\
 5&3,4&1,2\ \text{respectively}&-\\
 6&4&1\text{ or }2&2\\
 6&5&2&2\\
 7&4&u&u\\
 7&5&1&2
\end{array}
\]
For example for \(p=6,I=4\) the sums are \(1+u,2,1+u,v\),
and hard Lefschetz gives \(u\le v\). For \(p=7,I=5\) they
are \(1+u,2,1+u,v,v\), all equal. For \(p=3\) we would have \(I=2,\ W=\Q\). Lemma~\ref{direct:string} excludes this and all other rows with \(W=\Q\).

For \(p=6,\ I=5\), consider a general \(F\).
As \(L\) is generated by \S\ref{q:marked-system},
Lemma~\ref{minimal:models}(1) gives \(L^p\ge2\).
In degrees two to four Fujita
\cite[(2.1), (2.2), (2.5)]{front:FujI} gives a double cover
of \(\PP^p\) branched along a smooth quartic, a cubic, or two
quadrics. In each case \(u=1\) by weak Lefschetz, applied in
the first case to the smooth ramification divisor in \(|2L|\)
and to its image in \(\PP^p\). Thus \(F=\Gr(2,5)\) by the same
lemma. Apply \eqref{minimal:rigidity} and \eqref{minimal:all-fibres}.

Lemma~\ref{minimal:middle} handles \(p=4\), \(p=5,I=4\),
\(p=6,I=4,u=1\) and \(p=7,I=5\).
Lemma~\ref{minimal:quartic} handles \(p=7,I=4,u>2\).
For \(p=6,7,\ I=4\) with \(p=6,u=2\) or \(p=7,u\le2\),
the form \(\int_F L^{p-6}(-)(-)\) on \(H^6(F,\R)\) is positive
definite. Indeed the even primitive strings start in weights zero
and possibly two, and the latter primitive line has type \((2,2)\).
Odd periodicity would give \(b_3>0\) if any odd group were nonzero.
A nonzero pure-type class \(w\) of degree three would give
\(\sqrt{-1}\,w\bar w\ne0\) by Hodge--Riemann, with square zero.
Hence the cohomology is diagonal. For \(p=6\) this gives \(e_F=10\),
\(J_F=30\), so \(4\int_F Lc_5(F)=6J_F-3e_F=150\)
by \eqref{q:eq:lw}, impossible.

\proofheading{The last seven-dimensional fibre}
It remains that \(p=7,\ I=4,\ b_4(F)=b_6(F)=2\). For a
primitive generator \(v_0\) of weight two the ordinary presentation
of the even part is
\[
 L^4v_0=0,\qquad v_0^2=cL^2v_0+\mu L^4,\qquad \mu\ne0 .
\]
Indeed the pairing gives \(\mu\ne0\), and these relations imply
\(L^8=0\), giving the required string basis. Thus \(B\) is a
complete intersection by Lemma~\ref{primitive:relative}.

Its extra variables have weights
in \(\{3,5,6\}\) by Lemma~\ref{minimal:quartic}, each at most once.
Indeed in the lifted relations of weights four and six, variables of
weight at least five occur only as \(hY+zY'+T\) in the latter.
Here \(Y,Y'\) are linear in the weight-five variables and \(T\)
in the weight-six variables. Use an invariant primitive lift,
choosing \(Dx\) if there is a cubic \(x\).
If \(T=0\), applying \(\partial\) and comparing indecomposables
gives \(Y=Y'\), since
\(\partial(hY+zY')=Y-Y'+zDY+hDY'\), and the quartic
is the only relation needed to reduce fibre terms in weight five.
Otherwise use \(T+hY\) as a variable, leaving \(zY'\).
The resulting coefficients use at most one variable in each weight.
Their differences also belong to the span over this subring, by
weight for weight five and by applying \(\partial\) to the relation
for weight six. Lemma~\ref{primitive:lowerdual} proves the bound.

Write \(R\) for the greatest relation weight of \(B\).
The two strings have lengths eight and four, so \(e_F=12\)
and \(12J_F/e_F=(8(8^2-1)+4(4^2-1))/12=47\).
Hence \(G_X=9(1+47)=432\) by \eqref{primitive:moments}.
Use \eqref{primitive:g} with \(g(j)=j(j-1)\).
We have \(R\ge13\). Otherwise three relations contribute at
most \(3g(12)=396\). Four would require all weights \(1,3,5,6\),
leaving a deficit of \(4g(12)-432-56=40\). Decreasing one
weight from twelve costs \(22\) or at least \(42\).

As in Lemma~\ref{direct:string}, use Section~\ref{q:edgegraph}.
The obstruction has weight \(11-R<0\). We have \(b=12,\ m=3\),
and \(v\ge2\). The position dimension satisfies
\(D\ge\varphi(R)\ge6\), and \(\gamma\) is odd. Positive \(\gamma\) is impossible by \eqref{q:positive-projection}
since \(2\gamma v\ge4>3-\gamma\).
For \(\gamma\le-1\),
Proposition~\ref{q:edgeposition} gives
\(D\le(6-\gamma)/(3/4-\gamma)\le4\), again a contradiction.
\end{proof}

\begin{theorem}[The reduction in Picard number one]\label{minimal:theorem}
Under the induction hypotheses of \S\ref{minimal:switch},
let \(X\) be a smooth complex projective variety with \(\rho(X)=1\)
and a beautiful family \eqref{minimal:eq:families}.
Either \(X\) is rational homogeneous or the general evaluation
fibre satisfies
\begin{equation}\label{primitive:range}
 p\ge8,\qquad b_4(X)=b_2(F)=1,\qquad
 -K_F=I L,\qquad p/2<I\le(3p+2)/4,\quad I\in\Z .
\end{equation}
In this range we retain the diagonal Hodge type of \(X\) and
the covering by \(L\)-lines on every evaluation fibre.
\end{theorem}
\begin{proof}
Combine Proposition~\ref{minimal:geometric} with
Proposition~\ref{minimal:low}.
\end{proof}
\section{Primitive quotients with few generators}
\label{primitive:section}

We now assume \eqref{primitive:range}. Recall the notation of
\S\ref{primitive:quotient}, in particular \(r=p-I,\ M=r+1\)
and \(d=2I-p\). The free part of the quantum quotient by \(L\)
survives inversion of \(\mathbf q\). Its generators are severely
restricted by the action of the point class.

\subsection{The period of the free part}

\begin{lemma}\label{primitive:period}
Suppose that $L$ fails to be a unit over $D_{\mathbf q}'$. Put $g=\gcd(p,I)$
and $m=I/g$. Then $g\ge2$, $m\ge2$ and $d=g$ or $2g$.
There is an element $t\in G_g$ with $t^m=\lambda \mathbf q$ for
$\lambda\in\Q^\times$, and as graded vector spaces
\[
 G^0=\bigoplus_{j=0}^{m-1}t^j
      \left(\bigoplus_{0\le i\le g-d/2}G_i\right).
\]
For $d=2g$, $m$ is odd and $G=\Q[\mathbf q,t]/(t^m-\lambda \mathbf q)$.
\end{lemma}

\begin{proof}
We have $G\ne0$. For integers $a,b$ with $ap+bI=g$, the image of
$P^a \mathbf q^b$ is a unit of weight $g$ in $G[\mathbf q^{-1}]$. The free basis of
$G$ has weights in $[0,p/2]\subset [0,I)$, so localization and reduction
modulo $\mathbf q$ both identify the pieces in $[0,I)$ with those of $G$.
Since $I<p<2I$, $g<I$. Our unit belongs to $G_g$, and its $m$th
power divided by $\mathbf q$ is a nonzero scalar. As $W_1=0$, $g\ge2$.
Now $I-g=\wt t^{m-1}\le p/2$, whence $d\le2g$ and $g\mid d$.
Multiplication by $t^{m-1}$ takes a nonzero vector of weight $i<g$
to weight $i+I-g\le p/2$. This gives the displayed decomposition by
shifting with powers of $t$ in the localization. When $d=2g$, only
weight zero survives in parentheses and $\gcd(m,2)=1$.
\end{proof}

\subsection{The first primitive degree and the two-point class}
\label{primitive:lines}

Let \(\mathcal R\in(V^\bullet\otimes V^\bullet)_M\) be the
correspondence for \(L\star_1-\) in \S\ref{q:family}.
For \(\delta x=x\otimes1-1\otimes x\) we have
\begin{equation}\label{primitive:twodifferences}
             (\delta x)(\delta y)\mathcal R
                    \in(\delta L)^2(V^\bullet\otimes V^\bullet).
\end{equation}
Apply \eqref{q:eq:binary} to lifts of \(x,y\) in that order,
cap with the full virtual line cycle and push forward. This
uses no interchange of odd factors.

By Proposition~\ref{q:lines}, including the odd degrees,
\begin{equation}\label{primitive:linebound}
                       W^\bullet_i=0\quad (0<i<d/2).
\end{equation}

\subsection{A generator of the free quotient}
\label{primitive:slopes}

Assume throughout this subsection that $L$ is not invertible after
localization at $\mathbf q$. We first extract one power of $L$ from
$\mathcal R$. Project its second factor to $G^0$. The result lies in
$LV^\bullet\otimes G^0$. Indeed contraction of its first factor against
$\ker(L\cup-)$ gives zero by \eqref{primitive:exact}, and
$(\ker L)^\perp=LV^\bullet$. Lefschetz decomposition gives an isomorphism
of $V^\bullet$-modules of weight one
\[
 W^\bullet/W^\bullet_{p/2}\longrightarrow LV^\bullet/L^2V^\bullet,
                  \qquad [x]\longmapsto Lx .
\]
Only the strings of length one are lost. Apply its inverse on the first
factor modulo $L^2$. We obtain
\begin{equation}\label{primitive:Y}
 Y\in\big((W^\bullet/W^\bullet_{p/2})\otimes G^0\big)_r,\qquad
                (\delta x)(\delta y)Y=0\quad(x,y\in W^\bullet).
\end{equation}
Here each factor acts through its indicated quotient. The vanishing
follows from \eqref{primitive:twodifferences}, since the second copy
of $L$ acts by zero. It is important to retain the entire second factor.

\begin{proposition}\label{primitive:free}
For some integer $k\ge2$ and $N=I/k$,
\[
 G=\Q[\mathbf q,v]/(v^N-\lambda \mathbf q),\qquad G^0=\Q[v]/v^N,\qquad
              \wt v=k,\quad \lambda\in\Q^\times .
\]
Either $k=g$, or $d=g$ and $k=g/2$. In particular the free part
has no odd classes.
\end{proposition}
\begin{proof}
By Lemma~\ref{primitive:period}, only $d=g$ remains. Put $b=g/2$,
allowing a half-integer. By \eqref{primitive:linebound} we have
\[
     G^0=\bigoplus_{i=0}^{m-1}t^i(\Q\oplus S),\qquad S=G^0_b .
\]
If $S=0$ we are done. If $xy=t$ for $x,y\in S$, then for every
$z\in S$ we have $tz=x(yz)\in\Q tx$. Multiplication by $t$ is injective
on $S$, so $S$ is one-dimensional. Its generator must be even and have
nonzero square. These identities also hold in $G$ since $g<I$.
They give the second alternative of the proposition. A nonzero product
in $S S$ can always be rescaled to $t$.

Suppose $S\ne0$ and $S S=0$. Let $w\in V_I$ be the ordinary dual of
the coefficient of $t^{m-1}$ in $V_r\to G^0_r$.
Then $Lw=0$, and $wu=0$ for every lift $u\in V^\bullet_b$ of a class in
$S$, since $G^0_{r-b}=t^{m-2}S$. We have
\[
 L\star w=a\mathbf q L,\qquad H_0=w-a\mathbf q,\qquad L\star H_0=0
\]
for some $a\in\Q$, by $b_2(F)=1$. For $u$ lifting $0\ne x\in S$,
$H_0\star u=\mathbf q z_0$ with $z_0$ of weight $b$. Hence $L\star z_0=0$
and $z_0=0$ by ordinary hard Lefschetz, since $b<p/2$.
The image of $H_0$ in $U^\bullet_I$ is a multiple of $\mathbf q$.
But $\mathbf q x\ne0$ in $G$, so $H_0\in (L)$ and $H_0\star H_0=0$.

For a lift $u'$ of $t^{m-1}$ write
$P=H_0\star u'+\mathbf q f$, $f\in V_r$. This uses $wu'=P$ and $p<2I$.
The image of $f$ in $G^0_r$ is nonzero, by invertibility of $P$ on the
nonzero quotient $G[\mathbf q^{-1}]$ and $r<I$. Consequently
\[
            -a\mathbf q=\int_F H_0\star P=\mathbf q\int_F H_0\star f
                                   =\mathbf q\int_F wf\ne0 .
\]
Project also the first factor of $Y$ to $G^0/G^0_{p/2}$. The bidegree
$(0,r)$ term is $a(1\otimes t^{m-1})$, as contraction on the second
side with $w$ gives $L\star_1 w=aL$. For $x,y\in S$ the component of
\eqref{primitive:Y} of bidegree $(b,r+b)$ now reads
\[
       a\big(x\otimes t^{m-1}y+
                (-1)^{\deg x\deg y}y\otimes t^{m-1}x\big)=0 .
\]
Both pure products vanish, and $r+b=p/2$ is still present in the
second factor. For integral $b$ take $x=y\ne0$. Otherwise $S$ is a
rational Hodge structure of odd degree, hence has even dimension.
Indeed $T$ is the image of the algebraic correspondence $\Theta$,
which shifts both Hodge indices equally. Taking independent $x,y$
gives the same contradiction because $t^{m-1}$ acts injectively on
$S$.
\end{proof}

\subsection{The second moment of a section}\label{new:section-moment}
Take successive general sections
\(F_j\) of the tangent linear system on \(F=F_0\) and put
\(e_j=\chi_{\rm top}(F_j)\). The system is base point free on the
general evaluation fibre. Thus these sections are smooth and we
can use the Lefschetz theorems for the ample class \(L\).

Let \(P^{a,b}\) count the Lefschetz strings starting in bidegree
\((a,b)\) on \(F\). Let \(m^{a,b}\) be the Hodge numbers of the
middle cohomology of \(F_1\) modulo restriction. Put
\(x=M-a-b,\ y=a-b\). We claim that
\begin{equation}\label{new:moment}
\begin{split}
 &(-1)^{p-1}\sum_{a+b=p-1}(d-1+3y^2)m^{a,b}\\
 &\qquad=\frac1I\sum_{a+b\le p}(-1)^{a+b}P^{a,b}
                 x(I^2+1-d-x^2-3y^2).
\end{split}
\end{equation}
Indeed write \(C(F)=\int_F Lc_{p-1}(T_F)\), and similarly on
\(F_1\). Adjunction gives \(C(F)=C(F_1)+e_1\). In
\(2IC(F)=12J_F-pe_0\) from \eqref{q:eq:lw}, a string of length
\(s=p+1-a-b=I+x\) contributes
\((-1)^{a+b}s(s^2-1-p+3y^2)\).
Restriction shortens it by one, by weak and hard Lefschetz. Only
the middle degree can acquire new classes. Multiplying the
adjunction identity by \(2I(I-1)\), the old contribution up to sign is
\[
\begin{aligned}
 &(I-1)s(s^2-1-p+3y^2)-I(s-1)((s-1)^2-p+3y^2)\\
 &\hspace{12mm}-2I(I-1)(s-1)=x(I^2+1-d-x^2-3y^2).
\end{aligned}
\]
This proves \eqref{new:moment} since a new class contributes
\(-(-1)^{p-1}I(d-1+3y^2)\).

The right hand side cancels on pairs of starts in bidegrees
\((a,b)\) and \((M-a,M-b)\). This applies to the torsion pairing
of Proposition~\ref{primitive:torsion}. Indeed give \(\mathbf q\)
bidegree \((I,I)\). The quantum correspondences are algebraic,
a homogeneous preimage under \(L\star-\) lowers both indices by one,
and the coefficient of \(\mathbf q^{-1}\) in the pairing requires
both sums of indices to be \(M\). Thus cancellation includes the
odd and off-diagonal parts.

\begin{lemma}\label{dtwo:unit}
Under \eqref{primitive:range}, if \(L\) is not a unit after inverting
\(\mathbf q\), the generator weight \(k\) in
Proposition~\ref{primitive:free} satisfies
\begin{equation}\label{nu:indices}
 d=2k\quad(k\ge2),\qquad\text{or}\qquad
 d=k\quad(k\ge3\text{ odd}).
\end{equation}
In particular \(L\) is a unit after localization for \(d=1,2\).
\end{lemma}
\begin{proof}
Lemma~\ref{primitive:period} and Proposition~\ref{primitive:free}
give \(d=2k\) or \(d=k\) with \(k\ge2\).
In the latter case the only uncancelled starts in
\eqref{new:moment} are \((jk,jk)\), \(0\le j<N\), since each
free piece in Proposition~\ref{primitive:free} is a rational
Hodge line. With \(I=Nk\) and \(x_j=1+(N-1-2j)k\), the right
side is
\[
       \frac1I\sum_{j=0}^{N-1}x_j(I^2+1-k-x_j^2)=k-1 .
\]
It is positive, so \(p=(2N-1)k\) is odd. Moreover exactly one
new class occurs on \(F_1\), of diagonal type.
\end{proof}

\subsection{The first coefficients on the free quotient}
Assume again that \(G\ne0\).
Write $d=l k$, $l\in\{1,2\}$, and put $s=N-l\ge1$, so $r=sk$.
Let \(D'_i\) be the image of the detected subspace \(D_i\)
of \S\ref{q:trace} in \(G^0_i\).

\begin{proposition}\label{primitive:slope}
We have $T^2=0$. If $d=2k$, then $T=0$ and $D'_{ik}=G^0_{ik}$
for every $1\le i<N$. If $d=k$, then $D'_{ik}=G^0_{ik}$ for
$2\le i<N$, and there is a rational number $\gamma$ such that
\[
 \gamma\ne0\ \Longrightarrow\ vT=0,\qquad
 \gamma\ne-1\ \Longrightarrow\ D'_k=G^0_k .
\]
\end{proposition}

\begin{proof}
Use $v$ also for a lift in $V_k$. Let $w_i\in V_{p-ik}$ represent the
ordinary dual of the coefficient of $v^i$ in $V_{ik}\to G^0_{ik}$
for $0\le i<N$. Then $w_0=P$, $Lw_i=0$ and
$w_i=w_{N-1}\cup v^{N-1-i}$, by testing against arbitrary classes in
weight $ik$. For $l=1$ let $H_0=w_{N-1}-a\mathbf q$, with
$L\star w_{N-1}=a \mathbf q L$. For $l=2$ take $H_0=w_{N-1}$.
In both cases $L\star H_0=0$. Its weight is strictly greater than
$M$, so in $U^\bullet$ it is represented by $\mu \mathbf q$ for $l=1$ and by
$\mu v^{N-1}$ for $l=2$. Write $C=\mu$ in the former case,
$C=\mu\lambda$ in the latter. Since $p<2I$ we have
\begin{equation}\label{primitive:wi}
 w_i=H_0\star v^{\star(N-1-i)}+\mathbf q f_i,\qquad
 f_i\in V_{(s-i)k},\quad [f_i]_{G^0}=a_i v^{s-i}
                                     \quad (0\le i\le s).
\end{equation}
For $l=2$ set $f_{s+1}=0$, $a_{s+1}=0$.

For $i+j=s$, integration of $w_i\star w_j$ gives
\(0=\mathbf q(C+a_i+a_j)\).
Indeed the leading product is $H_0^{\star 2}\star v^{\star(N-2+l)}$.
Because $L\star H_0=0$ we may replace the second copy of $H_0$ by its
representative in $U^\bullet$ and use $v^{\star N}=\lambda \mathbf q$
modulo $L$, as $T_I=0$. The contribution is then $C\mathbf q$, and the two
cross terms give $\mathbf q a_i,\mathbf q a_j$ by duality. The term involving both
$f_i$ and $f_j$ has zero integral. Point invertibility gives
\begin{equation}\label{primitive:slopeend}
  [P]_G=(C+a_0)\mathbf q v^s,\qquad C+a_0=-a_s\ne0 .
\end{equation}

Now $L\star_1 w_i=L f_i$ by \eqref{primitive:wi}. Consequently
$Y=\sum_{i=0}^s[f_i]_{W^\bullet}\otimes v^i$. In
\eqref{primitive:Y} with $x,y\in T$, the coefficient of $v^s$ in
the second factor gives $a_sxy=0$ modulo $W^\bullet_{p/2}$.
By duality and $T_0=T_{1/2}=T_1=0$, $T$ is supported strictly below
$r$ and hence below $p/2$. This proves $T^2=0$. If $l=2$, use $x\in T$
and $y=v$ and take the coefficient of $v^{s+1}$. We obtain $-a_sx=0$,
so $T=0$.

Projecting now also the first side to $G^0/G^0_{p/2}$, the coefficient
of $v^{s+2-i}\otimes v^i$ in $(\delta v)^2Y$ gives
\[
        a_i-2a_{i-1}+a_{i-2}=0\qquad(2\le i<N).
\]
Neither displayed power is truncated. Write
$a_i=(1+\gamma(s-i))a_s$ for $0\le i<N$, with $\gamma\in\Q$.
For $N=2$ the two entries already define this progression.
For $l=2$ the vanishing of $a_{s+1}$ forces $\gamma=1$.
For $l=1$, taking the coefficient of $v^s$ in $(\delta x)(\delta v)Y$
before projecting the first side gives
$(a_s-a_{s-1})vx=0$ for $x\in T$, since $T^2=0$.

Finally $C=-(2+s\gamma)a_s$. At each quantum point given by
$\mathbf q=1$, $L=0$, $v=\rho$, $\rho^N=\lambda$, we find
\(w_i(\rho)/P(\rho)=(1+\gamma i)\rho^{-i}\).
This includes $i=s+1$ for $l=2$ by $\rho^N=\lambda$.
Apply the logarithmic trace identity of \ref{q:trace} at this point,
projecting the first marking to $G^0$. With $X_0=v/\rho$, the resulting
finite logarithm is
\[
 \log\left(\sum_{i=0}^{N-1}(1+\gamma i)X_0^i\right)
     =\sum_{j=1}^{N-1}\frac{2-(1-\gamma)^j}{j}X_0^j
                                                 \pmod{X_0^N}.
\]
Its component of weight $jk$ belongs to $D'_{jk}\otimes\C$.
A rational $j$th power cannot equal two for $j\ge2$. The remaining
coefficient is $1+\gamma$, proving the assertion.
\end{proof}

\subsection{One primitive generator}\label{primitive:profiles}

\begin{proposition}\label{primitive:profile}
If \(W=\Q[\bar v]/(\bar v^N)\) with \(k=\wt\bar v\ge2,\ N\ge2\),
then \(V\) is diagonal and is a complete intersection on \(L,v\)
with relation weights \(Nk,a=p+1-(N-1)k\). The base is a complete
intersection and \(\dim V=Na\). If \(F\) has no odd cohomology,
\begin{equation}\label{primitive:moment}
 G_X=(p+2)\left(1+\frac{a^2+(N^2-1)k^2-1}{d}\right).
\end{equation}
\end{proposition}
\begin{proof}
Take the primitive lift $v$ of $\bar v$. Each even primitive subspace
is one-dimensional when nonzero, hence of diagonal Hodge type.
Lefschetz decomposition gives $V=\Q[L,v]$ as an algebra. The Koszul
complex of $L,v$ on $V$ has first and last terms in homology of
dimension one, the latter by the perfect pairing on $V$. Its middle
homology has dimension two by Euler characteristic, and counts
the minimal relations, by the Koszul resolution over the polynomial
ring. The relations form a regular sequence by finiteness. One has
weight $Nk$ as seen modulo $L$, and the other has weight $a$ from
the top weight $p$. Apply Lemma~\ref{primitive:relative}.

The Hilbert series gives \(\dim V=Na\) and, in the absence
of odd classes, \eqref{primitive:moment} by the calculation
following \eqref{primitive:g}.
\end{proof}

The following restriction on \(N\) will apply in both the unit
and the nonunit case.
\begin{corollary}\label{primitive:three}
Suppose the preceding presentation has \(k=3,\ N\ge3\) and
relation weights \(3N,3N+1\). If \(D_{3j}\ne0\) for
\(j=\lfloor(N-1)/2\rfloor\), then \(N=4\).
\end{corollary}
\begin{proof}
By Lemma~\ref{primitive:axislemma} one of \(3N,3N+1\) equals
\(t(3j+1)+3i\) with \(t\ge1,\ 0\le i\le j\).
Since \(2j<N\), \(t=1\) is impossible. Congruence modulo three
gives \(t\ge3\), hence \(N\ge3j+1\), leaving only \(N=4\).
\end{proof}

\subsection{The zero locus of the polarization}\label{primitive:heavy}

Suppose \(d=k\). Thus \(k\ge3\) is odd, \(s=N-1\),
\(r=sk,\ M=r+1,\ I=Nk\). We use the coefficients \(C,\gamma\)
of Proposition~\ref{primitive:slope}. At \(\mathbf q=1\) write
\(Q\) for the even quantum algebra over \(\C\). Its quotient
by \(L\) is \(\C[v]/(v^N-\lambda)\). Each factor over \(L=0\)
is thus generated by \(L\), with residue \(v=\rho\),
\(\rho^N=\lambda\). No odd part survives on these factors, by
the same quotient and nilpotence of \(L\).

Hard Lefschetz gives \(w_s=L^k u\) in ordinary cohomology, with
\([u]_{G^0}\ne0\). Indeed \(T_r=0\) and \(u=L u'\) would imply
\(L^{k+2}u'=0\), impossible in weight \(r-1\).
Consequently
\[
 H_0=L^{\star k}\star u+C\mathbf q ,
\]
by weight and projection to \(G\). In \(Q\) the \(N\) elements
\(H_0\star v^{\star i}\), \(0\le i<N\), span \(\ker L\), since
their highest ordinary terms \(w_{s-i}\) are independent.
Thus \(H_0\) is nonzero on every factor over \(L=0\).
The factors have length one for \(C\ne0\), and length \(k+1\)
for \(C=0\), since \(u\) is a unit there.

Write
\[
 [Db]_{G^0}=\sum_{l=0}^s\xi_l(b)U^l,\qquad U^N=0 ,
\]
identifying \(v\) in the first marking with \(U\). Each \(\xi_l\)
is a tangent direction on the base, supported in weight \(lk+1\).
Let \(K_l\) be the variation of vertical multiplication by \(z\)
in this direction at \(\mathbf q=1\). For every \(f\in Q\)
the trace calculation of Theorem~\ref{q:logarithm} gives
\begin{equation}\label{primitive:exacttrace}
 \Tr(M_f K_0)=\frac rI\Tr M_f,\qquad
 \Tr(M_f K_l)=-\frac lN\Tr(M_f M_{[U^l]\mathcal L})\quad(l>0).
\end{equation}
Indeed the constant coefficient in that calculation gives
\(p/I\) for \(h+z\), and \(\xi_0(H)=1\).
These same directions test both possible lengths.

\begin{proposition}\label{primitive:simplezeros}
All the zeros of \(L\) are simple.
\end{proposition}
\begin{proof}
Suppose \(C=0\). Then \(\gamma=-2/s\), \(vT=T^2=0\) and
\(\xi_s\ne0\), by the logarithm in Proposition~\ref{primitive:slope}.
Use the normalized axis of Lemma~\ref{primitive:axislemma} for \(j=s\).
Its coordinate \(x\) has weight \(M\) and tangent \(\xi_s\), with
base ring \(D=\C[x]/(x^a)\). Besides \(z,v\) use lifts \(X_i\)
of an even torsion basis, indexed by weight with repetitions.
We can take them zero on the sum \(Q_R\) of the factors over
\(L=0\). Indeed \(L^b v^c\), \(0\le b\le k,\ 0\le c<N\),
give a basis there by the successive \(L\)-adic quotients.
In the expansion on these factors of a torsion lift, \(b>0\)
and \(b+ck=i\) by grading modulo \(I\), since
\(0<i<r\) and \(b+ck\le I\). Subtract these monomials before
normalizing the axis.

Work first over \(D/(x^3)\) with \(\mathbf q=1\).
Idempotents lift uniquely across nilpotents. The factor at \(\rho\)
is free with basis \(1,z,\ldots,z^k\) by reduction modulo \(x\).
In its monic relation for \(z\) the constant term has weight
one modulo \(k\), since the \(k\)th roots of unity fix the factor.
Thus it is a multiple of \(x\). That multiple vanishes. Indeed
the derivative of the trace of \(z^{k+1}\) on the factor is
\[
        (k+1)\Tr(M_{e_\rho L^k}K_s)=0
\]
by \eqref{primitive:exacttrace} for the nilpotent \(e_\rho L^k\),
where \(e_\rho\) is the central fibre idempotent. A change to a
basis respecting the lifted factors adds only a commutator with
\(M_L\). Taking traces in the relation gives the assertion since
all positive powers of \(L\) have zero trace on this factor.
We therefore have a character at \(z=0\) with values in \(D/(x^3)\),
sending \(v\) to \(\rho\) by the same grading.

This character kills every \(X_i\). Otherwise take the least
exceptional weight \(i\). Write in the ordinary family
\[
                      v X_i=z B_i+x Z_i .
\]
This relation also holds vertically since \(k+i<I\). If
\(k+i>M\), the coefficient \(Z_i\) has weight strictly below
both \(k\) and \(i\), so vanishes at the character. If \(k+i<M\)
it is absent. Hence \(i=M-k\), \(Z_i\) is a nonzero scalar,
and \(s\ge2\) since \(T_1=0\).

By torsion duality take a lift \(Y\) of a nonzero class of \(T_k\),
also zero on \(Q_R\). We have \(vY=zB_Y\) since \(2k<M\).
On the fibre \(B_iY=X_i B_Y\). Indeed this holds in \(Q\),
by division by \(L\) off \(Q_R\) and by the chosen lifts on
\(Q_R\). Specialization at \(\mathbf q=1\) is injective on each
homogeneous weight, so it holds also at \(\mathbf q=0\).
In the ordinary family modulo \(x^2\), associativity now gives
\[
                   x Z_iY=z(X_i B_Y-B_iY)\in xz A_D ,
\]
where \(A_D=A\otimes_B D\). Freeness forces \([Y]=0\) modulo
\(L\) on the fibre, a contradiction.

Finally present \(V\) over \(\C[L]\) on \(1,v,\ldots,v^s,X_i\).
Expand \(v^N,vX_i,X_iX_j\) in these generators with coefficients
divisible by \(L\), then add the string relations. This suffices
by reduction in nonpolar weight, and all relation weights are
at most \(p+1\). Lift the presentation to \(A_D\).
For a relation of weight \(w\) the vertical correction is
\(\mathbf q\) times a polynomial of weight \(w-I\), by induction
modulo \(\mathbf q\). Under \(z=X_i=0,\ v=U\), any surviving
term \(x^bU^c\) in \(D[U]/(U^N)\) has
\[
            w=bM+ck,\qquad b\le2,\qquad bM>w-I ,
\]
since \(3M>p+1\). At the character its coefficient times
\(\rho^c\) must vanish. Indeed \(c\) is unique for this \(b\),
and the correction cannot contribute. Thus the ordinary
substitution defines the homomorphism excluded in the proof of
Lemma~\ref{primitive:axislemma}.
\end{proof}

\subsection{The last direction and the torsion}\label{primitive:simple}

\begin{proposition}\label{primitive:torsionline}
If \(T\ne0\), then \(\gamma=2\), \(N\) is even and \(T\) is
a single even line of weight \(M/2\). In all cases \(F\) has
diagonal cohomology.
\end{proposition}
\begin{proof}
Take complementary torsion classes \(x,y\) of weights adding to
\(M\), and write the ordinary product of lifts on \(F\) as
\(xy=Lw\), since \(T^2=0\). Then
\begin{equation}\label{primitive:mu}
             [w]_{G^0}=c_{xy}v^s,\qquad c_{xy}=-C(x,y)_T .
\end{equation}
Indeed \(b=L^{\star(k-1)}\star u\) satisfies
\(L\star b=H_0-C\mathbf q\), and \(H_0\star x=0\) since
\(\mathbf q x\in(L)\) in the quantum ring. In the torsion pairing
of Proposition~\ref{primitive:torsion} we may thus use
\(b\star x/\mathbf q\) as a preimage of \(-Cx\). Taking the
residue gives \(\int_F bxy=\int_F w_s w=c_{xy}\).
The pairing is nondegenerate by Proposition~\ref{primitive:simplezeros}.

Use all the directions together, sending a base class \(f\) to
\(f(0)+\epsilon[Df]_{G^0}\), with \(\epsilon^2=0,\ U^N=0\).
For lifts \(X,Y\) in the universal family write
\(XY=z\widetilde w+\sum f_\alpha a_\alpha\), with \(f_\alpha\in B_+\).
Put \(P(U,V)=\sum [Df_\alpha]_{G^0}(U)[a_\alpha]_{G^0}(V)\),
homogeneous of degree \(s\). Here \(V\) denotes a second indeterminate.
The ordinary map \(a\mapsto [a]_{G^0}+\epsilon[\partial a]_{G^0}\)
sends \(z\) to \(-\epsilon\), so
\(P(U,U)=c_{xy}U^s\).

In the vertical algebra at \(\mathbf q=1\), the same product
formula holds because \(M<I\). Its factor at \(\rho\) lifts
freely in rank one. By \eqref{primitive:exacttrace} at \(e_\rho\)
and Proposition~\ref{primitive:slope}, the scalar value of \(z\) is
\[
 \epsilon\left(\frac rI-\frac1N
          \sum_{l=1}^s (2-(1-\gamma)^l)(U/\rho)^l\right).
\]
Both \(X,Y\) specialize to zero at order zero. Consequently
\[
 P(U,V)=c_{xy}\left(-\frac rI V^s+
     \frac1N\sum_{l=1}^s (2-(1-\gamma)^l)U^lV^{s-l}\right),
\]
as seen at \(V=\rho\). For \(c_{xy}\ne0\) the diagonal evaluation
gives \(\sum_{l=0}^s(1-\gamma)^l=0\). Thus \(\gamma=2\) and
\(s\) is odd by rationality. In particular \(vT=0\).

Now use only \(\xi_s\) over the dual numbers, so \(\wt\epsilon=M\).
Write \(A_s\) for the resulting ordinary family, with both parities.
In \(A_s/(z)\) complementary lifts satisfy
\[
                     XY=(3/N)c_{xy}\epsilon
\]
by the \(U^s\) coefficient. Products of two torsion lifts of
smaller total weight vanish. If \(j\) is the least weight of
\(T\), the kernel of multiplication
\[
               W^\bullet_j\longrightarrow (A_s/(z))_{M+j},
                       \qquad t\longmapsto\epsilon\tilde t
\]
has dimension at most \(\dim W^\bullet_{I-j}\), by the kernel and
cokernel sequence of \(z\) on
\(0\to\epsilon V^\bullet\to A_s\to V^\bullet\to0\).
This bound is zero unless \(j=lk\), when it is one, since
\(T_{I-j}\) pairs with \(T_{j-k+1}=0\).
In that case \(2j<M\). Take \(y\in T_j\) with \(c_{xy}\ne0\).
Then \(Yv^l=0\) in the quotient, by weight and \(vT=0\).
Hence \(v^l\) already spans the kernel. In particular no
nonzero \(t\in T_j\) is killed in either case.

If \(T\) has dimension greater than one, choose homogeneous \(x\)
independent of such a \(t\), and complementary \(y\) pairing
nontrivially with \(x\) and trivially with \(t\). Then
\(Y\tilde t=0\) but \((XY)\tilde t\ne0\), a contradiction.
The sole line has weight \(M/2\) and is even by the nonzero
pairing in \eqref{primitive:mu}. Its weight is not divisible
by \(k\). All starts are thus rational Hodge lines, also for
\(T=0\) by Proposition~\ref{primitive:free}.
\end{proof}

\begin{corollary}\label{primitive:torsionCI}
When $T\ne0$, set $j=M/2$. Then $V$ is a complete intersection on
variables of weights $1,k,j$ with relations of weights
$2j,k+j,Nk$. Moreover
\[
         \dim V=N((N+1)k+1),\qquad G_X=N(p+2)^2 ,
\]
and $B$ is a complete intersection.
\end{corollary}
\begin{proof}
Choose a rational lift $x$ of a generator of $T_j$. Expand
$x^2,xv,v^N$ on the $L$-strings starting at $1,v,\ldots,v^s,x$.
These strings form a basis by a triangular change from primitive
lifts. Their first relation weight is $I+1$. The three expansions
give ordinary relations of the stated weights, all right sides
divisible by $L$, with nonzero coefficient of $Lv^s$ in $x^2$
by \eqref{primitive:mu}. The first two weights are below $I$, and
the last relation has quantum value $\lambda \mathbf q$ by projection to $G$.

Set $L=1$ formally in the first two relations, obtaining
$x^2=B_0(v)+a x$, $xv=D_0(v)+b x$ with $\deg B_0=s$ and
$\deg D_0\le(s+1)/2$. They reduce $xv^i$ to a multiple of $x$ plus
a polynomial of degree at most $(s+1)/2+i-1$ for $i\ge1$.
Comparing $x^2v$ and $x(xv)$ now expresses $vB_0(v)$ in the span
of $1,v,\ldots,v^s,x$. Thus this span is closed under multiplication
and gives the entire quotient. It embeds in the part $Q'$ of the
quantum algebra where $L$ is invertible, by $v\mapsto L^{-k}v$,
$x\mapsto L^{-j}x$. Indeed multiplying these images by $L^r$
gives the projected basis of $V_r$, which injects into $Q'$ since
$L$ kills the complementary factor and is injective on $V_r$
by $r+1<I$ and hard Lefschetz. The last relation becomes
$\lambda L^{-I}$, a unit in $Q'$, hence a unit already in the finite
subalgebra. Thus there is no common zero with $L=1$. At $L=0$
only the origin remains. Homogeneity gives a regular sequence whose
quotient has dimension
$(2j)(k+j)Nk/(kj)=N((N+1)k+1)=N(I+1)+I$, the last number being
the sum of the actual string lengths. This gives the presentation.
Apply Lemma~\ref{primitive:relative} and \eqref{primitive:moments};
here $12J_F/e_F=(2j)^2+(k+j)^2+I^2-1-k^2-j^2=p(I+1)$.
\end{proof}

\begin{corollary}\label{primitive:torsionshort}
If $T\ne0$ in the nonunit case, then $N=2$ or $(N,k)=(4,3)$.
\end{corollary}
\begin{proof}
Take $N=2a+2$ with $a\ge1$. Since $\gamma=2$, the layer $ak$
is detected after projection to $G^0$ by Proposition~\ref{primitive:slope}.
Apply Lemma~\ref{primitive:axislemma} to the quotient
$G^0/(v^{a+1})$. For the relation of weight $Nk$ we would need
$N\ge ak+1$. For the weight $2j=(N-1)k+1$, the coefficient of
$ak+1$ in \eqref{primitive:axiseq} is $1$ modulo $k$. If it is one,
we would need $N-1\le2a$, and if it is greater, we would need
$N-1\ge(k+1)a+1$. Both fail. For weight
$j+k=((N+1)k+1)/2$, the coefficient is at least $(k+1)/2$ by
reduction modulo the odd integer $k$, so
$(N+1)k+1\ge(k+1)(ak+1)$, or $N\ge(k+1)a$.
Since $k\ge3$, the two surviving inequalities, taken as alternatives,
both force $a=1$ and $k=3$.
\end{proof}
\divisionbreak
\division{Brackets and primitive strings}
\section{The family of minimal curves and its two polarizations}\label{geom:setup}

Under \eqref{primitive:range} keep the notation of
\S\ref{q:single} and \S\ref{q:trace}, writing \(\cL=T_\pi^\vee\)
and \(\nabla=\partial e^*\) when \(D\) denotes a divisor.
Lemma~\ref{minimal:polar} gives \(c_1(T_e)=I\ell-ph=dh-Ic\).
Since \(e\) has connected
fibres and \(-K_{\su}\) is \(e\)-ample, \eqref{minimal:descent}
gives an integral line bundle on \(X\) with numerical class
\(-dH\). It is unique by the same descent applied to \(X\to\mathrm{pt}\).
Thus
\begin{equation}\label{geom:integral}
       K_{\su/X}\otimes\cL^I=e^*\OO_X(-dH).
\end{equation}
In particular \(dH\) is integral. If \(\Pic X\) is generated by
\(l_0H\) with \(l_0>0\), then \(l_0\) is an integer dividing \(d\),
by evaluation on a member of \(\sm\).

For general \(x\) the finite tangent map \(\tau=\tau_x\)
of \S\ref{q:marked-system} is birational
onto its image by \cite[Theorem~1, p.~51]{bighighTangent}, applied
to the minimal component of the normalized space of rational curves
in Proposition~\ref{minimal:prop:families}. Its image is nonlinear,
since a finite birational map to a linear space is an isomorphism
and \(I<p\).

\paragraph{Chern characters of the directions of lines.}
We will use the same calculation on \(F\) and, when it too is
covered by lines, on its space of directions. Let \(V\) be a
smooth projective variety covered by lines for a base point free
ample polarization \(A\). Write \(S_V\) for the smooth space of
lines through a general point and \(l\) for its tangent
polarization as in Lemma~\ref{lem:linetangent}. If
\(c_1(T_V)=JA\) and \(\ch_2(T_V)=a_2 A^2\), then
\begin{equation}\label{geom:line-chern}
 \begin{aligned}
       c_1(T_{S_V})&=\big(a_2+(J-2)/2\big)l,\\
       \ch_2(T_{S_V})&=\big(a_3+a_2/2+(J-6)/12\big)l^2
          \qquad\text{if }\ \ch_3(T_V)=a_3A^3.
 \end{aligned}
\end{equation}
Indeed \eqref{eq:char} holds over the open family of free
lines. Its proof uses only smooth evaluation and the full space
of first-order deformations there. All lines through the general
point belong to this open set by Lemma~\ref{double:freepoint}.
On their universal line with projection \(b\), evaluation \(g\)
and marked section \(\Sigma\), one has \(g^*A=\Sigma+l\) and
\(\Sigma^2=-l\Sigma\) by fibre degree and restriction to \(\Sigma\).
Thus \(b_*g^*A^i=l^{i-1}\) for \(i\ge1\). On the fixed-point
fibre \(c=-l\), so the required terms follow by expanding
\(l/(1-e^{-l})=1+l/2+l^2/12+\cdots\) in \eqref{eq:char}.
\section{Stability and the directions of lines}\label{direct:stable-section}

We work under \eqref{primitive:range}. Fix a general evaluation fibre
\(F\) and a general point \(o\in F\). In this section \(V=T_o F\).
Denote by \(S\subset\PP V\) the space of directions of all \(L\)-lines
through \(o\). Write \(l=I-1\) and let \(U_v\subset V\) be the affine
tangent space of the cone at \(v\ne0\). By Lemma~\ref{lem:linetangent},
the components are disjoint and smooth of dimension \(l-1\). On the line
\(D\) with direction \([v]\) we have
\[
 T_F|_D=\OO(2)\oplus\OO(1)^{l-1}\oplus\OO^{p-l}.
\]
The positive summands at \(o\) span \(U_v\), by taking first derivatives
of normal sections vanishing at \(o\).

Here a covering family of lines means an irreducible component
of the space of \(L\)-lines whose universal family dominates \(F\).
Evaluation on the free locus is smooth. By the dimension count
following Lemma~\ref{geom:integrable}, lines meeting a fixed subset of
codimension at least two have positive codimension in each
covering family. Their marked space therefore cannot contain
a whole component through a general point.

\paragraph{Two facts about tangent spaces.}
We state these for a smooth irreducible projective variety \(A\).
For a closed irreducible \(Y\subset A\), let \(T(Y,A)\) be
the union of the projective tangent spaces to \(A\) along \(Y\)
and \(J(Y,A)\) the join. Since the relative tangent stars are
ordinary tangent spaces along \(Y\), \cite[Chapter~I, Theorem~1.4]{Zak}
gives
\begin{equation}\label{direct:join}
 T(Y,A)\ne J(Y,A)\ \Longrightarrow\
 \dim T(Y,A)=\dim J(Y,A)-1=\dim Y+\dim A .
\end{equation}
For a linear projection of \(A\) with nonlinear image \(Z\),
the projection inequality of Muñoz, Sierra and Solá Conde
\cite{MSS} gives
\begin{equation}\label{direct:projection}
 \delta(Z)\ge\delta(A),\qquad
 \delta(B)=2\dim B+1-\dim\Sec B .
\end{equation}
The projection may be rational. Smoothness is required of its
source \(A\). Before Proposition~\ref{direct:connected} establishes
irreducibility of the direction variety, we apply
\eqref{direct:join} only to an irreducible variety at a time.

For later use we record the consequence for second derivatives.
\begin{lemma}\label{direct:osculating}
Let \(A\) be smooth, irreducible and nonlinear of dimension \(s\).
At a general point \([v]\) the affine second osculating space
has dimension at least \(2s+1\) if \(\dim\Sec A=2s+1\).
Otherwise it fills the affine span, and the second fundamental
form maps dominantly onto the image of projection from the tangent space.
\end{lemma}
\begin{proof}
Write \(U_v\) for the affine tangent space and \(\beta\) for
the second fundamental form. Modulo \(U_v\), the differential
of evaluation on affine tangents has image \(\beta(a,-)\)
at a general tangent vector \(a\). Its rank modulo \(U_v\) is
therefore \(\dim T(A,A)-s\). In the first case \(T(A,A)\)
has dimension \(2s\) by \eqref{direct:join}, giving the bound.
Otherwise \(T(A,A)=\Sec A\). Thus \([a]\mapsto[\beta(a,a)]\)
has image of dimension \(\dim\Sec A-s-1\), the dimension of the
projection of \(A\) from \(\PP U_v\) by Terracini's lemma.
Expansion along arcs gives containment, so the closures agree.
The projection spans the quotient of the affine span by \(U_v\).
\end{proof}

\begin{lemma}\label{direct:span-test}
Suppose a covering family of \(L\)-lines has irreducible
directions \(A\subset\PP V\) at a general point. If the span
\(R=\langle\widehat A\rangle\) is proper, then
\[
 d=1,\qquad \dim R=2l=p-1,\qquad \Sec A=\PP R .
\]
\end{lemma}
\begin{proof}
By \eqref{geom:vmrt-span} only \(d=1\) remains. Its proof shows that
positive-dimensional general fibres of addition on \(\widehat A\)
force the span to be integrable and hence full. Thus
\(2l-1=\dim\Sec A\le\dim R-1\le p-2=2l-1\).
\end{proof}

\begin{lemma}\label{direct:stable}
The tangent bundle \(T_F\) is slope stable with respect to \(L\).
\end{lemma}
\begin{proof}
Put \(B'=\langle\widehat S\rangle\), \(k'=\dim B'\).
For distinct components the kernel of addition meets the product of
their cones only at the origin. Projectivizing gives a morphism
pulling back the hyperplane bundle to an ample bundle, hence finite.
Thus \(k'\ge2l\) and generic separability gives \(U_v\cap U_w=0\).

Since \(2l=p+d-2\), this and Lemma~\ref{direct:span-test} for
irreducible \(S\) give
\[
          k'<p\quad\Longrightarrow\quad d=1,\quad k'=2l=p-1 .
\]

Now let \(\mathcal D\subset T_F\) be a saturated subsheaf of rank
\(0<r<p\). Set \(D_0=\mathcal D_o\) and \(a=\deg_D\det\mathcal D\),
where degree on a line equals the degree with respect to \(L\)
divided by \(L^p\). Along a general line in a component whose
directions are outside \(\PP D_0\), no summand of \(\mathcal D|_D\)
has degree two since the only such line would be \(T_D\). Its
positive summands thus give \(\dim(D_0\cap U_v)\ge a\).
If \(D_0\) contains all directions then \(r=2l=p-1\). The rank-one
quotient has nonnegative degree on a general line. Degree zero would
give a nonzero one-form as above, so \(a\le I-1=l\).
If there are two components and one lies outside \(\PP D_0\), take
one general direction from each. Their affine tangents meet trivially.
If the second is also outside, \(2a\le r\). Otherwise
\(a+l\le r\le2l\), with the same consequence.

In the remaining case project the irreducible \(S\) from
\(\PP(B'\cap D_0)\) inside its span. Put \(r'=\dim(B'\cap D_0)\).
A general fibre has dimension \(b=\dim(D_0\cap U_v)\), by the
differential of projection. If the image fills the target then
\(b=l-k'+r'\). For \(k'=p\) this gives
\(a/r\le1-(p-l)/r<I/p\). For \(k'=2l=p-1\) it gives \(a\le r/2\).
Otherwise the inverse image of the projective tangent space at a
general image point is a proper linear subspace of dimension
\(l-1-b+r'\), tangent along the general fibre closure. Take a component
\(Y\) of dimension \(b\) in this closure. The union of tangent spaces
to \(S\) along \(Y\) lies in this proper linear space, whereas
the join of \(Y\) with \(S\) contains \(S\). By
\eqref{direct:join} the former has dimension \(b+l-1\).
Hence \(b+l-1\le l-1-b+r'\), or \(2a\le2b\le r'\le r\).
In particular \(a/r\le1/2<I/p\) in this case. This proves
stability.
\end{proof}
\subsection{One family of lines through a general point}\label{ls:main}

All line spaces are taken before normalization. It suffices to use
their reductions in this subsection.

\begin{proposition}\label{ls:connected}\label{direct:connected}
Under \eqref{primitive:range}, on a general \(F\) there is a unique
covering irreducible family of \(L\)-lines. Its directions at a
general point are irreducible and span the projective tangent space.
The entire line space and its universal family are connected.
\end{proposition}

For \(d\ge3\), irreducibility and spanning follow from
Lemma~\ref{geom:span}(1). Until we consider noncovering
families take \(d=1,2\), so \(p=2M+d-2,\ s=I-2=M+d-3\).

\proofheading{Common quadrics}
Let \(A,B\subset\PP V\) be disjoint irreducible projective varieties,
\(N=\dim V\). We need the following two assertions about quadrics
containing both.
\begin{enumerate}
\item If \(\dim A+\dim B=N-2\), every such quadric contains both
linear spans.
\item If \(\dim A+\dim B=N-3\) and each variety spans \(\PP V\),
there is at most one such quadric up to scale.
\end{enumerate}
On the product of resolutions \(A',B'\) let \(L_A,L_B\) be the
pullbacks of the polarizations. On \(W=\PP(L_A^{-1}\oplus L_B^{-1})\)
with the lines convention, put \(H=\OO_W(1)\).
Write \(x,y\) for the two tautological vectors with values in
\(V\otimes H\). Their sum \(f\) has no zeros. The map given by
\(f\) is generically finite onto its image. Indeed it factors through
the projectivization of the product of the affine cones, where linear
projection from the disjoint centre is finite. Thus \(H\) is big and
nef. We use \(H^i(W,-aH)=0\) for \(a>0,\ i<\dim W\). For instance
the pullback of the Fubini--Study metric has semipositive curvature,
positive on a dense open set. The Bochner--Kodaira identity kills
harmonic forms of type \((\dim W,j)\), \(j>0\), with values in \(aH\)
on this set, hence everywhere. Apply duality.

For a common quadratic form \(Q\), write \(Qv=Q(v,-)\).
Then \(\iota_f Q(x-y)=0\). Use the exact Koszul complex with terms
\(K_j=\bigwedge^jV^*\otimes\OO_W((b-j)H)\) and differential
\(\iota_f\). In the first case take \(b=2\). Since \(\dim W=N-1\),
\(H^{j-2}(K_j)=0\) for \(3\le j\le N\).
Consequently \(Q(x-y)=\iota_f T\) for a constant alternating
two-form \(T\). Setting \(y=0\) gives \(Qx=Tx\) on the span
of the first cone, and similarly \(Qy=-Ty\) on the second span.
This proves the first assertion.

In the second case take \(b=4\). For two common forms \(Q,R\),
\(g=Q(x-y)\wedge R(x-y)\) lies in the kernel at \(H^0(K_2)\).
Let \(Z_j\) be the kernel sheaf at \(K_j\).
Since \(\dim W=N-2\), we have \(H^{j-3}(K_j)=0\) for \(5\le j\le N\),
so \(H^2(Z_4)=0\). Hence \(H^1(K_4)\to H^1(Z_3)\) is surjective.
Its composite with the map to \(H^1(K_3)\) is injective.
Indeed the two summands of \(H^1(\OO_W)\) are those of the two
factors. In \(H^1(H)\) project to
\[
 H^1(\OO_{A'})\otimes H^0(L_B)
 \ \oplus\ H^0(L_A)\otimes H^1(\OO_{B'}).
\]
Here \(H^0(L_A),H^0(L_B)\) denote sections on the respective
factors. By the projective bundle formula and K\"unneth this gives
contraction by \(y\) on the first summand and by \(x\) on the other,
both injective by spanning. Thus \(H^1(Z_3)\to H^1(K_3)\) is
injective and \(g=\iota_f(\Phi_A+\Phi_B)\), with
\(\Phi_i\in\bigwedge^3V^*\otimes H^0(L_i)\). In bidegree \((1,1)\),
\[
             -Qx\wedge Ry-Qy\wedge Rx
                       =\iota_y\Phi_A+\iota_x\Phi_B .
\]
Reduce the first factor modulo \(V^*\subset H^0(L_A)\). Only the
first term on the right survives, so \(\Phi_A\) uses only ambient
linear forms since \(B\) spans. The same holds for \(\Phi_B\).
The identity is now bilinear on \(V\times V\). Set \(x=y=v\)
and contract with \(v\). This gives
\(Q(v,v)Rv=R(v,v)Qv\). If \(Q\ne0\), the ratio \(R/Q\) has zero
differential, proving the second assertion.

\proofheading{Distinguishing the components}
Let \(S_i\) be the smooth components of the direction variety at
a general \(o\in F\), and put \(D_i=\int_{S_i} l^s\),
\(l=c_1(\OO(1))\). The classes \(\mu_i\in H^{2M}(F,\Q)\)
of the cones of lines are linearly independent. For \(d=2\)
they are already middle-dimensional. For \(d=1\)
move the mark of the general minimal curve \(C\) represented by
\(o\), using its normalization. Let \(Y=C\times_X\su\) and
let \(\Sigma\) be the distinguished section, of normal bundle
\(\OO(-1)^p\). We use \(h\) for the point class of \(C\).
The cones sweep cycles \(A_i\) of dimension \(M\) in \(Y\)
by moving the centre on the same source planes, as in
Lemma~\ref{q:pencil}. For \(d=2\) keep the centre fixed, with
\(C\) a point, \(h=0,\ Y=F,\ \Sigma=o,\ A_i=\mu_i\).
The fixed-centre normal bundle calculation below works for
any \(d\) with \(s=I-2\).
In the blowup \(b:\widehat Y\to Y\) along
\(\Sigma\), their strict transforms \(P_i\) are disjoint smooth
ruled families over \(C\times S_i\).

Here are details concerning the moving mark for \(d=1\). For a plane
\(j:P\to X\) let \(\cE=j^*T_X\). A pencil \(R\) with centre \(a\)
is free in the evaluation fibre precisely when
\(H^1(P,\cE(-1))=0\). Indeed on \(\alpha:\operatorname{Bl}_a P\to P\)
with exceptional divisor \(D\), push \(\alpha^*\cE(-D)\) down the
pencil. Its quotient by the source vector fields vanishing at the
mark is the pullback of the tangent bundle of the evaluation fibre.
Those fields give \(\OO\oplus\OO(1)\) by the ruled surface formula,
and the higher direct image is zero since each line of \(P\)
parametrizes a free member of \(\sm\). Twist by \(-1\)
on the pencil and use that \(D\) plus a ruling pulls back a line.
This proves the criterion, independent of the centre.
The differential of a pencil at the marked member \(C\) maps
\(\OO_C(-1)\) to \(T_e|_C=\OO_C(-1)^p\) as the centre varies.
The source is the tangent to the pencil at the fixed line in
the dual plane. This map is constant after twisting, and nonzero
at a general mark. Since \(C\) is standard, the tangent system
is immersive there at every mark, by the splitting of \(T_X|_C\).
On each pencil the system has degree one and nonzero differential
at \(C\), so it embeds the whole pencil, even over a special
point of \(X\). With fixed centre these properties follow directly
from Lemma~\ref{lem:linetangent}. In both cases distinct pencils
give distinct image lines. Projection from their common point
recovers the embedded direction
away from the section. At the section the transforms meet the
exceptional divisor transversely along \(C\times S_i\), with
the fixed direction embedding. This proves the assertions on \(P_i\).

Write \(\xi=\ell|_{P_i}\), \(N_i=N_{S_i/\PP^{p-1}}\).
On each ruling freeness and immersion at the mark give the
normal bundle \(\OO(1)^s\oplus\OO^M\) in the evaluation fibre,
as in Lemma~\ref{lem:linetangent}. Blowing up twists it by
minus the mark, and varying the direction accounts for all
trivial summands. Thus \(N_{P_i/\widehat Y}(\xi)\) descends.
Restrict to the section, of normal class \(-l-h\), where
\(\xi\) vanishes. This gives, with pullbacks understood,
\begin{equation}\label{directions:normal}
       N_{P_i/\widehat Y}=N_i(-\xi),\qquad \xi^2=(l+h)\xi .
\end{equation}
For \(d=1,2\) we obtain
\[
 (-1)^{d-1}\int_{\widehat Y}[P_i]^2
 =\int_{S_i}\left[\frac{c(N_i)}{(1+l)^{3-d}}\right]_s
 =\sum_{j=0}^s\int_{S_i} c_j(N_i(-1))l^{s-j}=:Q_i>0 .
\]
The first equality integrates \(c_M(N_i(-\xi))\) on the rulings,
then takes the coefficient of \(h\) if \(d=1\). The last inequality follows
from global generation of \(N_i(-1)\) and the term \(D_i\).
On the exceptional divisor \(\iota:C\times\PP^{p-1}\hookrightarrow
\widehat Y\) the normal class is \(-h-l\).
Restriction and the blowup formula give
\[
 [P_i]=b^*A_i-\iota_*D_i(l^{M-1}-hl^{M-2}),\qquad
 (-1)^{d-1}\int_Y A_iA_j=\delta_{ij}Q_i-D_iD_j .
\]
Indeed the exceptional corrections pair to \((-1)^{d-1}D_iD_j\), with
zero cross terms against pullbacks. If \(\sum t_i\mu_i=0\)
with real coefficients, then \(\sum t_iD_i=0\) by pairing with
\(L^{s+1}\). Also \(\sum t_i A_i\) has square zero, immediately
for \(d=2\) and for \(d=1\) by the Leray
filtration over the simply connected curve \(C\), since it
restricts to zero on a fibre. Thus \(\sum Q_i t_i^2=0\), as claimed.

The classes of the cones are locally constant in the pullback of
\(R^{2M}e_*\Q\) on the open set of smooth direction families.
The system on \(X\) is constant by Lemma~\ref{minimal:lem:LH}.
A loop can therefore permute the components only if it fixes each
of their classes. Linear independence makes this permutation
trivial, even as \(x\) varies. Each covering component has
irreducible general direction variety. Fix the component of
the relative space of \(L\)-lines in the fibres of \(e\) obtained
by closing one such family over the general points of \(X\).

\proofheading{Spanning for each family}
For \(d=2\), \eqref{geom:vmrt-span} applies to each family.
If there were two families, their disjoint directions would have
dimension sum \(p-2\). The first common quadrics assertion
would imply that no nonzero quadric contains them both, whereas
the second fundamental form of the nonlinear tangent image
gives such a quadric. It is nonzero since otherwise the tangent
spaces would be constant, and vanishes on the directions since the
lines map to lines.

Consider now \(d=1\), with \(p=2s+3,\ s\ge3\).
Apply Lemma~\ref{direct:osculating} to the directions of one family.
By Lemma~\ref{direct:span-test}, a proper span is a hyperplane
\(R\) of dimension \(2s+2\), and the secants fill \(\PP R\).
The space of alternating forms on \(R\) zero on all
\(U_v\wedge U_v\) has dimension at most one. In fact contraction
with \(v\) kills also the second osculating space, by differentiating
on the cone. This leaves at most one dimension. For two nonzero
forms the proportionality of the contractions is constant by
evaluating on a second general vector of the cone and interchanging
the vectors. Moreover such a form has rank at least four. A rank
two form would project the cone to a spanning irreducible cone of
dimension at most one in a symplectic plane.

Saturate these spans inside \(T_e\). Along a general \(\pi\)-fibre
the resulting bundle is \(\OO(-1)\otimes R\) by transport on the
planes. Its vertical Frobenius tensor is therefore a section of
\(\OO(1)\) times a fixed alternating form as above. It is generically
nonzero by the Bott argument. Hence it has a simple zero divisor
dominating \(\sm\). If this divisor comes from \(X\), restrict
to the fibre over a general point of its image. The quotient
form is generically nonzero there by saturation, and its kernel
is integrable. We need a line in the regular locus of the saturated kernel on
this particular fibre \(F_x\).

The marked family of the chosen component still covers \(F_x\),
since its evaluation is proper and dominant onto \(\su\).
In a stable limit the \(L\)-degree is one, so there is a single
nonconstant component. With only one mark every contracted
subtree would have an unstable leaf. Choose such a limit \(f\) through a general point of
\(F_x\). It is free by Lemma~\ref{double:freepoint}.
The relative space of maps is smooth over \(X\) at \(f\), since
\(H^1(\PP^1,f^*T_{F_x})=0\). Thus the chosen component contains
all nearby deformations in \(F_x\), and their marked evaluation
is smooth by the same vanishing with one point subtracted.
Tangency persists by closure wherever the original quotient
form is defined, hence on the regular locus of the saturated
kernel by density. A general nearby map in \(F_x\) therefore
avoids the singular set of that kernel and is tangent throughout.
By Lemma~\ref{minimal:polar} and smoothness of \(e\), \(F_x\)
is Fano with \(b_2=1\). Lemma~\ref{geom:integrable} now gives
a contradiction.

Otherwise the divisor dominates \(X\). Locally at its general
point on \(F\), write the distribution as \(\ker\theta\) and
the reduced divisor as \(f=0\). Then
\(\dd\theta=\theta\wedge\alpha+f\beta\), where the restriction
of \(\beta\) to the kernel has rank at least four there.
Taking the exterior derivative again shows that
\(\dd f|_{\ker\theta}\wedge\beta|_{\ker\theta}=0\) on the divisor,
so \(\dd f|_{\ker\theta}=0\). Yet a general line of the family
is tangent to this distribution and meets the divisor transversely,
by Picard number one and smooth evaluation on free lines. This
proves spanning.

\proofheading{A small second fundamental form}
Write \(Y_o\) for the vector-valued second fundamental form of
\(\tau\) at an immersive point, with values in
\(Q_o=T_xX/\Pi_o\) up to a line factor, where \(\Pi_o\) is the
affine tangent space. Put \(q=n-p-1\). If the space of scalar
components of \(Y_o\) at a general point has dimension \(b\le3\),
then \(q=b\), which we now exclude. In fact its nonzero quadrics have
rank at least three, since they vanish on an irreducible spanning
direction variety. A cubic with all first partials in this system
would have at most three essential variables. In three variables
a three-dimensional system has a nonzero singular member by the
determinant, also impossible. Varying a section vanishing to order
three with the base point shows that each derivative of its leading
cubic belongs to the system. Hence there is no third symbol. The same
differentiation at each successive order rules out higher symbols
as well, working on the open set of constant jet ranks for the
finite system of linear sections. The bracket of the
first distribution on \(X\) vanishes, since contraction of each
alternating component with a velocity gives a linear section
vanishing to order at least three at the corresponding point,
by differentiating the identities of Lemma~\ref{lem:bracket}.
By that lemma the distribution is all of \(T_X\), giving \(n=1+p+b\).
Nonlinearity gives \(b>0\).

We rule out all \(q\le3\) by comparing Lefschetz strings.
Here \(p=2I-1\), \(I\ge5\). By Lemma~\ref{primitive:period}
the quantum polarization is invertible after localization.
Thus by Proposition~\ref{primitive:torsion} the starts of the
strings of \(F\), with one extra start of weight \(I\), are symmetric
about \(I/2\). The extra string has length zero. The lengths
\(m=2I-2i\) therefore have mean \(I\).

Both \(X\) and \(F\) have diagonal Hodge type by
Theorem~\ref{minimal:hodge} and Proposition~\ref{sphere:gen}.
A string of length \(m\) has variance \((m^2-1)/12\).
On \(X\) every length is at most \(n+1\), whereas on \(F\)
convexity gives \(\sum m^3\ge I^2\sum m\). Hence
\eqref{primitive:moments} yields
\[
 n(n+1)\ge G_X=(2I+1)(1+12V_F)\ge(2I+1)I^2,
\]
impossible for \(n\le 2I+3\).

If two covering families existed, their general direction varieties
would be disjoint since the lines through a general point are free
and the direction map is an embedding. The second common quadrics
assertion gives \(b\le1\), a contradiction.

\proofheading{A separate noncovering component}
For any \(d\), suppose that some irreducible component is
disconnected from the covering family. Write \(Z\subset F\) for
its sweep and \(a=\codim Z\ge1\). At a general \(o\in Z\) we
have line spaces of dimensions at least \(s+a,s\), by the
dimension estimate for unsplit families and properness. Their
images under the finite tangent morphism \(\tau\) of
Section~\ref{geom:setup} are lines. The map to image directions
has finite fibres, since each inverse image of a line has only
finitely many components. The two sets of directions in
\(\PP(\im\dd\tau_o)\) are disjoint. Indeed a common image
line belongs to \(\tau Z\). Both lines would lie locally in
\(Z\), the only branch of \((\tau^{-1}\tau Z)_{\rm red}\)
there. The restriction to \(Z\) is generically immersive, so
the lines would agree. The dimension theorem gives
\(a+\dim\ker\dd\tau_o\le2-d\). Thus only \(d=1\) remains,
with \(Z\) a divisor and \(\tau\) immersive at \(o\).
The directions \(A,B\) of the two families there, taking an
irreducible component of each, are disjoint of dimensions
\(M-1,M-2\) respectively. This follows by equality in the
dimension count. Put \(V=T_oF\), \(E=\langle\widehat B\rangle\).
By the first common quadrics assertion,
\[
                            Y_o(E,E)=0 .
\]

Choose a general covering line \(R\) and a point \(o\) where
it crosses \(Z\), taking \(B\) to contain its direction \(v\).
Such crossings are general on \(Z\) by the smooth evaluation of
free lines and Picard number one. Along the section given by \(R\)
in the families of directions over \(R\), the second fundamental
form of the directions in the projective tangent spaces is a map
\[
                \Sym^2(\OO(-1)^s)\longrightarrow\OO(-2)^M .
\]
Indeed the tangent bundle along the section is the kernel of
evaluation of \(N_{R/F}=\OO(1)^s\oplus\OO^M\), mapped by first
derivative to \(\operatorname{Hom}(T_R,N_{R/F})\) with the stated
quotient. This calculation holds at every mark by freeness and
\(H^0(N_{R/F}(-2))=0\). The form is constant after twisting.
At \(o\) the corresponding direction germ lies in \(B\), by
properness and the immersion of \(\tau\) there. Thus \(E\)
contains a second osculating space of the general dimension,
which is at least \(2s+1=p-2\) by Lemma~\ref{direct:osculating}.
It follows that \(\rk Y_o(v,-)\le2\).

This rank is constant at all immersive points on \(R\).
In the normal bundle of its image line twisted by \(-1\),
remove the constant image of the positive normal summands.
The remaining matrix has the form \(A_0+t A_1\) in an affine
coordinate. The derivative of the tangent space has rank
\(\dim(\im A_0+\im A_1)-M\) at every full rank point.
Thus at a general point and in a general direction \(w\) of
the covering family we have \(\dim Y(w,V)\le2\).
This implies \(b\le3\). Indeed for a general \(w\) these spaces
are spanned by \(Y(w,w')\) as \(w'\) ranges over the same
irreducible spanning cone. Two general such spaces intersect
in at least the line of their nonzero pairing. A third general
one is spanned by its pairings with the first two, so all lie
in the sum of the first two. Thus \(b\le3\), excluded by the same
coindex argument. This proves Proposition~\ref{ls:connected},
since the universal line has connected fibres over the line
space.\qed
\section{Jets of brackets in two directions}\label{direct:slope}

Keep the setting of \eqref{primitive:range} and the line
directions \(S\subset\PP(T_oF)\) of \S\ref{direct:stable-section}.
The two maps out of \(\su\) measure the same leading term in
different ways. On a fibre \(F\) of \(e\), stability bounds the
slope of a tensor in the cotangent bundle. On a fibre \(C\) of
\(\pi\), the target splits into line bundles of a single degree.
The jet order enters with opposite signs. Eliminating it gives a
dimension bound, while equality on \(F\) for even one higher term
gives the quadrics used in \S\ref{direct:equal}.

Let \(\mathcal D^1\) be the span of the tangent directions of the minimal
family on \(X\), as in Lemma~\ref{lem:bracket}. Put \(\mathcal D^0=0\).
Form the increasing sequence
\(\mathcal D^{i+1}=\mathcal D^i+[\mathcal D^1,\mathcal D^i]\)
at a general point, taking the saturation of each term in \(T_X\).
Write
\[
 G_i=\mathcal D^i/\mathcal D^{i-1},\qquad b_i=\rk G_i,\qquad
 a_i=\deg_C\det G_i,\qquad C=\pi^{-1}([f]).
\]
Here \(C\) is general and the degree uses the pullback by \(e\).
We take \(1\le i\le s\), stopping at the last nonzero layer.
The Jacobi identity gives
\([\mathcal D^i,\mathcal D^j]\subset\mathcal D^{i+j}\), so the final
distribution is integrable. Work off a closed set of codimension at
least two where all the terms and quotients are bundles. A general
member of the minimal family avoids this set, by smoothness of \(e\).
The final distribution contains \(\mathcal D^1\), so the general
minimal curve is tangent to it. Lemma~\ref{geom:integrable}
therefore gives \(\mathcal D^s=T_X\). In particular,
\(\sum b_i=n\) and \(\sum a_i=p+2\).

On this open set the right-nested bracket gives a generically
surjective bundle map \((\mathcal D^1)^{\otimes i}\to G_i\).
All derivatives of coefficients disappear in the quotient, and the
bracket inclusions extend across rank jumps by saturation. Evaluate
on \(i\) independently chosen velocities \(T_\pi\to e^*\mathcal D^1\).
On the \(i\)-fold fibre product of \(\su\) over \(X\), with structure
map \(e_i\), this gives
\[
                 e_i^*G_i^\vee\longrightarrow\cL^{\boxtimes i}.
\]
The induced linear map \(G_{i,x}^\vee\to H^0(F^i,L^{\boxtimes i})\)
is injective for general \(x\) since the velocities span
\(\mathcal D^1_x\). Take the full relative jets over \(X\) and restrict
their values to the small diagonal. Thus \(e^*G_i^\vee\) is filtered
by the order of vanishing at the moving point \((o,\ldots,o)\), in
all \(i\) variables. The subquotient at order \(j\) admits an injection
\begin{equation}\label{direct:jet}
 \mathcal B_{ij}\lhook\joinrel\longrightarrow
 \cL^i\otimes\Sym^j((T_e^\vee)^{\oplus i}),
 \qquad m_{ij}=\rk\mathcal B_{ij},\qquad \sum_jm_{ij}=b_i.
\end{equation}
Indeed the kernels of the successive jet maps are coherent and the
principal parts sequence gives the injection. The filtration is finite
since infinite order implies zero on a general fibre and the initial
bundle is torsion free. Generic flatness for the finitely many kernels
and cokernels over \(X\) and over \(\sm\), separately, preserves the
exact sequences on a general \(F\) and a general \(C\).

\begin{proposition}\label{direct:bound}
Measure degrees on \(F\) by dividing intersection with \(L^{p-1}\)
by \(L^p\). The integers
\[
 z_{ij}=(pi-jI)m_{ij}-p\deg_F\mathcal B_{ij},\qquad
 u_{ij}=(j-2i)m_{ij}-\deg_C\mathcal B_{ij}
\]
are nonnegative. Moreover
\begin{equation}\label{direct:loss}
 I a_i-id b_i=\sum_j(z_{ij}+Iu_{ij}),\qquad
 dn\le d\sum_i i b_i\le I(p+2).
\end{equation}
Call a term higher if \(m_{ij}>0\) and either \(i=1,j\ge2\) or
\(i\ge2\). If any higher term has \(z_{ij}=0\), there is a nonzero
parallel subbundle of \(\Sym^2\Omega_F^1\) whose quadrics at a general
\(o\) vanish on all of \(S\). Otherwise
\begin{equation}\label{direct:strict}
 Ia_i-id b_i\ \ge\
 \sum_{j\ \mathrm{higher}}[-jI m_{ij}]_{p,+}
 \ \ge\ \gcd(p,I)\,\#\{j\text{ higher in layer }i\},
\end{equation}
where \([v]_{p,+}\) denotes the least strictly positive residue modulo \(p\).
Every layer contains a higher term.
\end{proposition}
\begin{proof}
Choose a Kähler form \(\omega\) in \(c_1(L)\) on \(F\).
By Lemma~\ref{direct:stable}, \(T_F\) is slope stable with respect
to \(\omega\). Hence \(T_F\) admits a Hermitian--Einstein metric
by the Donaldson--Uhlenbeck--Yau theorem \cite{directUY}.
The induced metric on the target in \eqref{direct:jet} is
Hermitian--Einstein of slope \(i-jI/p\), taking also a
Hermitian--Einstein metric on \(L\). Indeed the scalar mean
curvatures add under tensor product and change sign under duality.
This gives semistability. For a rank \(m\) subsheaf of larger
slope the determinant map would give a nonzero section of the
\(m\)-th exterior power twisted by the inverse determinant, of
negative mean curvature, contrary to the Bochner formula.

On \(F\) the filtered bundle is trivial, and the normalized
degree is integral since it equals the degree on a line.
On \(C\) the target is a sum of copies
of \(\OO(j-2i)\) by Lemma~\ref{minimal:polar}, while the filtered
bundle has degree \(-a_i\). This gives the two nonnegative
integers. For each \(j\), the combination \(z_{ij}+Iu_{ij}\)
cancels the jet order and equals
\[
 -id\,m_{ij}-p\deg_F\mathcal B_{ij}-I\deg_C\mathcal B_{ij}.
\]
The two sums of degrees are \(0\) and \(-a_i\), respectively.
Summing first over \(j\) and then over \(i\) gives
\eqref{direct:loss}, since \(\sum a_i=p+2\) and \(\sum b_i=n\).

The first layer has \(m_{10}=1,\ m_{11}=p,\ m_{12}>0\), since the
tangent morphism is finite, generically immersive and nonlinear. Indeed,
if its second fundamental form vanished generically its tangent spaces
would be constant. For \(i\ge2\), fix the outer inputs. The two innermost
inputs now give a scalar component \(\omega\) of the Frobenius tensor
of \(\mathcal D^1\), since terms in \(\mathcal D^1\) disappear after
bracketing in the remaining quotient. Lemma~\ref{lem:bracket} gives
\(\omega(f,f_k)=0\) for local cone lifts, hence
\(\omega(f_k,f_l)=\omega(f,f_{kl})=0\). The section vanishes to order
at least three on the diagonal of these last two variables. Thus every
nonzero multihomogeneous component of a leading term has degree
\(r\ge2\) in at least one variable.

Suppose \(z_{ij}=0\) for a higher term. Twist the image on \(F\) by
\(L^{-i}\) and take its saturation \(A\) in
\(V_j=\Sym^j((\Omega_F^1)^{\oplus i})\). Semistability gives
\(\mu(A)=\mu(V_j)\). For \(m=\operatorname{rank}A\) the determinant map
\(\det A\to\bigwedge^m V_j\) extends across codimension two.
With a Hermitian--Einstein metric on \(\det A\), the map is a
holomorphic section of a Hermitian--Einstein bundle of slope zero,
hence parallel by the Bochner formula. Its values are nonzero
decomposable \(m\)-vectors in a local trivialization of \(\det A\),
since this holds generically and parallel transport preserves exterior
products. The resulting parallel subbundle equals \(A\) by saturation.
Project to a nonzero multihomogeneous component and choose a
variable of degree \(r\ge2\) there. Tensor with the tangent factors
dual to all but two slots in this variable, and to all slots in
the other variables. Contraction gives a parallel map to
\(\Sym^2\Omega_F^1\), nonzero by polarization. Parallel transport
keeps its rank constant, so its image is a parallel subbundle.

To check the resulting quadrics, take a general \(o\) where the
kernel and image computations agree with those on fibres. In the
other variables take derivatives of total order \(j-r\) at \(o\).
The resulting section of \(L\) vanishes to order at least \(r\) at
\(o\). On each line through \(o\) its successive normal terms through
order \(r-2\) vanish. In fact the term at each stage is a section of
\(\OO(1)\otimes\Sym^a N_{D/F}^\vee\) with summands of degree at most
one, vanishing to order at least \(r-a\ge2\) at \(o\). Here we
use the splitting along a line in \S\ref{direct:stable-section}.
In local coordinates along the line, every monomial of the
degree \(r\) symbol therefore has at least \(r-1\) normal factors.
Two inputs tangent to the line kill it, as required.
In the absence of equality each positive \(z_{ij}\) bounds its least
positive residue from above, proving \eqref{direct:strict}.
\end{proof}

\begin{corollary}\label{direct:orders}
The third jet on \(H^0(F,L)\) is injective at a general point. Put
\(q=m_{12},\ t=m_{13}\). Then \(b_1=1+p+q+t\)
and \(q\le\binom{M+1}{2}\). Without a strict slope assumption,
\begin{equation}\label{direct:first-bracket}
 a_1\ge p+2-t,\qquad \sum_{i\ge2}a_i\le t .
\end{equation}
\end{corollary}
\begin{proof}
The direction variety \(S\) is irreducible and spans by
Proposition~\ref{direct:connected}. The planes spanned by
triples from \(S\) fill the ambient space after closure. In fact let
\(c'\) be the codimension of its secant variety. If \(c'>0\), project
from the span of two general tangent spaces to \(\PP^{c'-1}\). The
centre has this codimension by Terracini's lemma. If the image \(Z\)
is proper, it spans and is nonlinear. The source \(S\) is
smooth and irreducible, so \eqref{direct:projection} gives
\[
 c'-2\ge\dim Z\ge\delta(Z)\ge\delta(S)=d-2+c'\ge c'-1 .
\]
This contradiction proves dominance. The differential at a third
general point now gives the assertion. A leading term of degree at
least four vanishes on every sum of three cone vectors by the repeated
input calculation above, so is zero. The second symbols are quadrics
through \(S\). Cut successively to a nondegenerate finite set in
\(\PP^M\) by general hyperplanes. Before each cut the variety is
irreducible and spans, so restriction of its ideal quadrics is injective.
The final set contains \(M+1\) independent points, giving the bound.

On \(C\), sum \(u_{1j}\ge0\). The four ranks are \(1,p,q,t\),
so \(a_1\ge2b_1-\sum_j j m_{1j}=p+2-t\). Subtract this from
\(\sum a_i=p+2\) to obtain the second assertion of
\eqref{direct:first-bracket}.
\end{proof}

\begin{corollary}\label{direct:integer}
Suppose there is no higher term with \(z_{ij}=0\). For any available
upper bound \(Q\ge q\) put
\[
 Q_u=\min\{Q,\lfloor(pu-1)/d\rfloor\},\qquad
 T_u=\max\{0,\lfloor(p(M-u)-1)/(I+d)\rfloor\}.
\]
Then
\begin{equation}\label{direct:integer-bound}
 n\le\max_{1\le u\le M}\big(1+p+Q_u+T_u+
             \max\{0,\lfloor(IT_u-1)/(2d)\rfloor\}\big).
\end{equation}
\end{corollary}
\begin{proof}
Write \(u=-\deg_F\mathcal B_{12},\ v=-\deg_F\mathcal B_{13}\).
The first two subquotients have degrees at most \(1,p-I\), so
\(u+v\le M\). Strictness gives \(dq<pu\) and \((I+d)t<pv\)
if \(t>0\), while \(v=0\) if \(t=0\). Hence \(1\le u\le M\), \(q\le Q_u\) and \(t\le T_u\).
By \eqref{direct:first-bracket} and \eqref{direct:loss},
\(2d(n-b_1)\le I\sum_{i\ge2}a_i\le It\). This gives \(n=b_1\)
if \(t=0\). For \(t>0\) the bound \(2d(n-b_1)<It\) is strict
by \eqref{direct:strict} if there is a second layer, and
immediate otherwise. Taking the integral part gives
\eqref{direct:integer-bound}.
\end{proof}

For the low differences used below, taking \(Q=\binom{M+1}{2}\)
from Corollary~\ref{direct:orders} in \eqref{direct:integer-bound}
gives the following maxima. The third row records a maximizing \(u\).
\begin{equation}\label{direct:bounds}
\begin{array}{c|rrrrrr|r}
d&1&1&1&1&1&1&2\\
I&5&6&8&9&11&14&7\\ \hline
u&2&2&3&3&3&4&4\\
\text{bound on }\dim X&38&56&91&117&168&268&39
\end{array}
\end{equation}

\subsection{Polars of cubic symbols}

Write \(\mathcal C\subset\Sym^3 T_o^*F\) for the \(t\)-dimensional
space of third symbols in the first layer. The same contraction
that controls their degree along a line also controls the brackets.

\begin{lemma}\label{direct:cubic-bracket}
If \(C\mapsto C(a,-,-)\) on \(\mathcal C\) is injective for
general \([a]\in S\), then
\[
 -\deg_F\mathcal B_{13}\ge t,\qquad b_2\le t,\qquad
 G_i=0\quad(i\ge3),\qquad n\le1+p+q+2t ,
\]
where a missing layer has rank zero.
It suffices that \(M+t\le6d-3\).
\end{lemma}

\begin{proof}
A general line through \(o\) avoids the nonfree locus of the
kernel of the second jet and its quotient in the trivial bundle,
by \S\ref{direct:stable-section}. This kernel is \(\mathcal B_{13}\)
by Corollary~\ref{direct:orders}. A section on the line is constant.
The corresponding linear form vanishes to order at least three all
along the line, so differentiating its second jet gives
\(C(a,-,-)=0\). Injectivity forces \(C=0\), hence the section
vanishes by the same corollary. Riemann--Roch gives the degree bound.

For a local cone lift \(f\), every scalar component \(\omega\)
of the Levi bracket satisfies
\[
 \omega(f_i,f_j)=\omega(f,f_{ij})=0,\qquad
 \omega(f_i,f_{jk})=-\omega(f,f_{ijk})
\]
by Lemma~\ref{lem:bracket}. Thus \(\omega(f,-)\) belongs to
the second jet kernel at every mark on a general line. Suppose it vanishes at
\(o\) as a linear form. Along the line of direction \([a]\)
the lift can be taken as \(f+t\,\dd f(a)\), since the
polarization has degree one. Hence \(\omega(\dd f(a),-)\)
is a constant section of the kernel there and so vanishes.
The directions span, giving \(\omega(\dd f(u),-)=0\) for
every \(u\).

Thus the kernels of \(\omega\mapsto\omega(f,-)\) have zero
differential in the Grassmannian as \(o\) varies. They are
constant, hence zero since the velocities span. This gives
\(b_2\le t\). By the displayed identities and third jet
injectivity, the brackets \([f_i,f_{jk}]\) span \(G_2\).
Both entries commute with \(f\) in the graded Lie algebra.
Jacobi gives \([f,G_2]=0\), hence \(G_3=0\) by spanning.

We prove the numerical criterion by contraposition. If injectivity
fails, choose rationally a nonzero \(C_a\) in the kernel. Put
\(e=\codim\Sec S\), so \(\delta(S)=d-2+e\).
For general cone points \(x,a\), the quadric \(C_a(x,-,-)\)
is nonzero, contains \(S\) and is singular at \(a\). It descends
to the projection of \(S\) from the tangent space at \(x\), since
\(C_a(x,x,-)=0\) identically on the cone. The image has codimension
\(e\) by Terracini's lemma. The quadric vanishes on the tangent
space at the image of \(a\), so its rank is at most \(2e\).
Projecting \(S\) to its essential variables gives a nonlinear
image of dimension at least \(\delta(S)\) by
\eqref{direct:projection}. Thus \(2e\ge\delta(S)+2\), or \(e\ge d\).

Now divide out the radical of a general \(C_a\), leaving \(r\)
variables, and call the image of \(S\) in \(\PP^{r-1}\) \(Y\).
Its secants lie in the cubic. At a general point of \(Y\)
the polar quadric is nonzero and descends as above to the
tangential projection \(B\) of \(Y\). Both \(Y\) and \(B\)
are therefore nonlinear projections of the original smooth \(S\).
By \eqref{direct:projection} both defects are at least \(\delta(S)\).
Terracini's lemma gives
\[
 \dim B\ge\delta(B),\qquad
 r-2\ge\dim\Sec Y=2\dim B+1+\delta(Y)\ge3\delta(S)+1.
\]
But the general fibre of \([a]\mapsto[C_a]\) has dimension at
least \(I-1-t\) and lies in the projectivized radical. Hence
\(M+t-1\ge r\ge3\delta(S)+3\ge6d-3\), as claimed.
\end{proof}

\subsection{Index eight in difference one}
\begin{corollary}\label{direct:eight}
If all higher slope inequalities are strict, \(d=1,\ I=8\)
imply \(n\le80\).
\end{corollary}
\begin{proof}
Here \(p=15,\ q\le36\). Put \(e=\codim\Sec S\).
For \(e>0\) the tangential projection in \(\PP^7\) has
dimension \(7-e\), and its secants fill by the spanning of
triples. Thus \(8-2e\ge\delta(S)=e-1\) by
\eqref{direct:projection}, so \(e\le3\).
A cubic in \(\mathcal C\) is determined by its ten values on
distinct triples of five general cone points. Indeed for two
general inputs the possible linear forms in the third slot
annihilate both affine tangent spaces, so are detected by the
other three points. Free the three slots successively.
Thus \(t\le10\). For \(t=10\), Corollary~\ref{direct:integer}
gives \(q\le14,\ n\le16+14+10+39=79\).
For \(t<10\) no coordinate axis lies in the image, since by
generality all would. The kernel \(P_a\) of contraction with
one of the points \(a\) is supported on the four triples
omitting it. Hence \(\dim P_a\le3\) and \(P_a\cap P_b=0\)
for general \(a,b\).

Use the bracket identities for \(f,\omega\) in the proof of
Lemma~\ref{direct:cubic-bracket}. At a general mark let
\(K\subset G_2^\vee\) be the kernel of \(\omega\mapsto\omega(f,-)\),
of codimension at most \(t\). For \(\omega\in K\),
\(\omega(f_u,-)\) vanishes through order two, with cubic symbol
\(D_u\in\mathcal C\). Differentiating
\(\omega(f_u,f_{uu})=-\omega(f,f_{uuu})\) gives \(D_u(u,u,u)=0\).
Polarizing with two inputs equal to a cone point \(a\) gives
\(D_a\in P_a\), since every cubic symbol vanishes on repeated
cone inputs. Four general values \(D_a\) determine \(D\).
Indeed if they vanish, polarization with any three of the four
points and a fifth general point \(b\) gives zero on that
triple for \(D_b\). Since \(D_b\in P_b\), all ten values vanish.

The kernel of \(\omega\mapsto D\) in \(K\) annihilates
\(f,f_u\) by third jet injectivity. Differentiate a local section
of this kernel in direction \(b\), keeping the graded Lie algebra
fixed. Its derivative belongs to \(K\) and pairs with \(f_a\)
as \(-\omega(f_{ab},-)\). By symmetry the latter has symbol
in \(P_a\cap P_b=0\). Thus the derivative remains in the kernel
by spanning. The kernel is constant, hence zero since the
velocities span.
This gives \(b_2\le t+12\).

Brackets within the second osculating space span \(G_2\).
A form killing them belongs to \(K\) by the bracket identities
and third jet injectivity.
Differentiating \(\omega(f_i,f_{jk})=-\omega(f,f_{ijk})\) gives
\(\omega(f_i,f_{jkl})=-\omega(f_l,f_{ijk})\), hence zero by
symmetry in the last three slots. Thus \(D=0\).
The second osculating space commutes with \(f\), so Jacobi and
spanning give \(G_3=0\). Now \(n\le16+q+2t+12\le80\), using
\(q\le29\) for \(t=9\) by Corollary~\ref{direct:integer}.
\end{proof}
\section{From one parallel system of quadrics to homogeneity}\label{direct:equal}

\begin{theorem}\label{direct:rigid}
Under \eqref{primitive:range}, suppose that on a general \(F\) there
is a nonzero parallel subbundle \(E\subset\Sym^2\Omega_F^1\) for the
Chern connection of a Hermitian--Einstein metric on \(T_F\) with
respect to a Kähler form representing \(c_1(L)\), supplied by
Lemma~\ref{direct:stable} and the existence theorem used in the
proof of Proposition~\ref{direct:bound}. Suppose that the quadrics of
one fibre \(E_o\) have a common zero in \(\PP(T_oF)\).
Then \(X\) is rational homogeneous. In particular this holds if
\(z_{ij}=0\) for a single higher term of Proposition~\ref{direct:bound}.
\end{theorem}

\begin{proof}
Put \(W=T_oF\) and let \(H\subset\GL(W)\) stabilize \(E_o\).
Parallel transport identifies the systems of quadrics at any two
points of \(F\). In particular the frames carrying \(E_o\) to
\(E\) form a principal \(H\)-bundle. This reduction is holomorphic.
Indeed a parallel subbundle is holomorphic, and in local frames
the resulting map to the Grassmannian takes values in a single
orbit, over which the orbit map has local holomorphic sections.

The quotient by \(H^0\) is a finite unramified covering of \(F\).
It is trivial by the Euler characteristic argument in
Lemma~\ref{minimal:lem:LH}, since \(-K_F=IL\) is ample. Choose
the component through the identity frame at \(o\). Parallel
transport stays in this component, so \(H^0\) contains the holonomy
group. A nonzero proper invariant subspace would give a parallel
subbundle of \(T_F\) of the same slope, contradicting stability.
Thus \(H^0\) acts irreducibly. Its unipotent radical fixes a
nonzero vector. By normality its fixed subspace is invariant,
hence all of \(W\). The action is faithful, so \(H^0\) is reductive.

Finally \(H^0\) preserves the common zero set of \(E_o\), a
nonempty proper subset of \(\PP(W)\) since \(E_o\ne0\).
This excludes \(\GL(W)\). We have obtained a holomorphic
structure with connected reductive group acting faithfully and
irreducibly on \(W\). Lines cover the projective manifold \(F\),
so Hwang and Mok's characterization
\cite[Main Theorem, p.~55, and \S1, p.~57]{directHM97} identifies \(F\) with an irreducible
compact Hermitian symmetric space. The identification is algebraic
by GAGA.

By \eqref{minimal:rigidity} applied to the smooth proper
evaluation, every \(F_x\) is isomorphic to \(F\).
Now \eqref{minimal:all-fibres} applies to \(X\).
\end{proof}
\section{Primitive strings and the dimension of the base}\label{direct:det}

The bracket estimate bounds \(n\) from above. For the reverse
inequality we construct a quotient of \(B=H^*(X,\Q)\) in which
each Lefschetz string of the fibre contributes exactly its length
to the top weight.

With the notation of \S\ref{q:trace}, full detection means that
\(Dx|_F\bmod L\), for \(x\in B_+\), spans \(W\), including
the unit \(DH\). Let \(s_i\), \(1\le i\le a\), be the starts
of the strings of \(V\), counted with multiplicity.

Choose lifts \(v_i\) of a primitive basis to \(A=H^{\rm ev}(\su,\Q)\).
Since \(c|_F=-L\), the \(c^jv_i\), \(0\le j\le p-2s_i\),
form a \(B\)-basis. Thus \(A/cA\) has generators \(v_i\)
and one relation of weight \(p+1-s_i\) for each \(i\), given
by the constant part of the expansion of \(c^{p+1-2s_i}v_i\).
Indeed only the last member of each string can contribute such
a part under multiplication by \(c\).

\begin{proposition}\label{direct:pairs}
Under full detection \(B\) surjects onto a graded complete
intersection with variable weights \(s_i+1\) and relation weights
\(p+2-s_i\). In particular \(n\ge\dim V\). In case of equality
the surjection is an isomorphism and \(G_X=(p+2)\dim V\).
\end{proposition}
\begin{proof}
Write \(B=P/J\) minimally, \(P=\Q[X_1,\ldots,X_m]\), and
\(u_i=\wt X_i\). Order the variables so that \(D x_i\), \(i\le a\),
give a basis modulo \(B_+\) in \(A/cA\), where \(x_i\) denotes
the class of \(X_i\). Thus \(u_i=s_i+1\) for \(i\le a\).
An invertible homogeneous change of generators replaces \(v_i\)
by these \(D x_i\). Adjoin the remaining \(D x_i\), each with
its defining relation of weight \(u_i-1\).

Lift the resulting relation matrix to \(P\). Contract each column
with the row \((u_i X_i)_i\) and let \(K\) be the ideal of the
\(m\) resulting forms. For homogeneous \(f\in J\), its gradient
modulo \(J\) is a relation among the \(D x_i\), since \(D\bmod c\)
is a derivation. Hence Euler's formula gives
\[
             (\wt f) f \in K+P_+J .
\]
Induction on weight gives \(J\subset K\). Thus \(P/K\) is finite
and its \(m\) equations form a regular sequence. Those for \(i>a\)
eliminate the extra variables in increasing weight. The others
have weights \(p+2-s_i\), so the top weight is
\(\sum_i(p+1-2s_i)=\dim V\). If this equals \(n\), Poincar\'e
duality forces the kernel in \(B\) to vanish. Formula
\eqref{primitive:g} gives the assertion on \(G_X\).
\end{proof}

\begin{corollary}\label{direct:full-end}
Under full detection, \(d\dim V\ge I(p+2)\) implies homogeneity
of \(X\). In particular this settles the nonunit alternative
\(d=2k\) of \eqref{nu:indices}.
\end{corollary}
\begin{proof}
By Propositions~\ref{direct:pairs} and~\ref{direct:bound},
\[
 d\dim V\le dn\le d\sum_i i b_i\le I(p+2).
\]
Equality forces a higher term of equal slope, so
Theorem~\ref{direct:rigid} applies. For \(d=2k\),
Proposition~\ref{primitive:slope} gives \(T=0\) and full detection.
With \(I=Nk\), Proposition~\ref{primitive:profile} gives
\(\dim V=N((N-1)k+1)=I(p+2)/d\).
\end{proof}

\section{A noninvertible quantum polarization}\label{nu:section}

\begin{theorem}\label{nu:theorem}
Under \eqref{primitive:range}, suppose that \(L\) is not a unit
after inverting \(\mathbf q\). Then \(X\) is rational homogeneous.
\end{theorem}

By \eqref{nu:indices} and Corollary~\ref{direct:full-end} only
\(d=k\ge3\) odd remains, with \(I=Nd,\ p=(2N-1)d,\ M=(N-1)d+1\).
The starts are \(0,d,\ldots,(N-1)d\), with possibly one torsion
line of weight \(j=M/2\) by Proposition~\ref{primitive:torsionline}.
Its generator \(x\) satisfies \(x^2=xv=0\) in \(W\).
Thus \(v\) and, when present, \(x\) are detected by the generation
result~\ref{sphere:gen}, since their classes are indecomposable.
The other powers are detected by Proposition~\ref{primitive:slope}.

For \(N\ge3\), Corollary~\ref{primitive:torsionshort} gives
\((N,d)=(4,3)\) if \(T\ne0\). If \(T=0\), apply
Lemma~\ref{primitive:axislemma} to \(v^a\), \(a=\lfloor(N-1)/2\rfloor\).
One of \(Nd,Nd+1\) equals \(t(ad+1)+id\), with \(t\ge1,\ 0\le i\le a\).
Since \(2a<N\), \(t=1\) is impossible. Congruence gives \(t\ge d\),
hence \(N\ge ad+1\), again leaving only \((4,3)\).
For \(N=2,\ T\ne0\) use the same lemma on \(x\).
One of \(2j,3j-1,4j-2\) equals \(t(j+1)+ij\), \(i=0,1\),
by Corollary~\ref{primitive:torsionCI}. Thus \(j+1\) divides one
of \(2-i,4-i,6-i\), giving \(d=3,5,7,9\).

\proofheading{Dimension bounds}
Assume strict slope for every higher term by Theorem~\ref{direct:rigid}.
For \(N=2\), \eqref{direct:strict} gives \(n\le6d+3\).
Equality requires just one higher term, of order two by
Corollary~\ref{direct:integer} and its proof. Thus the directions
\(S^{2d-2}\subset\PP^{3d-1}\) then admit at least \(3d+2\)
independent quadrics.

We give a bound on quadrics also used in \S\ref{done:bounds}.
In the cases
\[
 (p,I)=(21,12),\ (24,13),\qquad W_2=0,
\]
the smooth irreducible \(S^s\subset\PP^{s+c}\) spans by
Lemmas~\ref{direct:connected} and~\ref{geom:span}(1), and \(c_1(S)=b'Y\) for the hyperplane
class by \eqref{geom:line-chern}. Cut to a curve and then to
\(D\ge c+1\) points in \(\PP^c\) by general hyperplanes.
They are in linear general position since ordered pair incidence
is irreducible and ordinary tangency gives a transposition.
Their Hilbert function is at least \(\min(D,ci+1)\) in degree
\(i\), by grouping points on hyperplanes. If \(D\le2c\),
summing the deficits gives genus \(g\le D-c-1\), and \(2^s>D\)
makes \(Y\) primitive modulo torsion. Hence
\(-D<2g-2=(s-1-b')D<D\) gives \(b'=s-1\).
A surface section is del Pezzo, so \(D=10-b_2\le9\), impossible.
Thus \(q\le\binom{c+2}2-(2c+1)=\binom c2\) by restricting
quadrics, injectively since the sections span.

For \(N=4\) this gives \(q\le45\). We claim \(n\le73\).
If \(n\ge74\), \eqref{direct:integer-bound} forces \(u\ge6\),
so \(v\le4\) in that notation and \(t\le5\) since \(15t<21v\)
when \(t>0\). As \(M+t\le6d-3\), Lemma~\ref{direct:cubic-bracket}
gives \(t\le v,\ n\le22+q+2t\). For \(t\le3\) this is at most 73.
Otherwise \(t=v=4,\ u=6\) and \(q<7u=42\), again impossible.

\proofheading{A bound on the last relation}
For \(N=2,\ T=0\) put \(b=\dim V=4d+2,\ Q_0=\dim B\) and
\(R=r_m\). In a nonzero specialization of Theorem~\ref{q:tops}
the integer matrix \(K=bP\) of Corollary~\ref{q:markov} has
\(Kh=(b/2)h\) since \(I(1+t_+)=p\) by
Lemmas~\ref{minimal:polar} and~\ref{q:ordtrace}.
On the principal submatrix \(K'\) for \(h_x\ne0\), scaling by
\(\mu_R\) acts freely on indices, so \(q_x\le Q_0/R\).
The \(b/2\)-eigenspace contains a primitive character, hence has
dimension at least \(\varphi(R)\) by rationality.

Modulo both endpoint maximal ideals the marked algebra is generated
by \(Db_0\) for a class \(b_0\) detecting \(v\). Indeed \(z\)
is fixed there, and generation over the first base by \(z,Db_0\)
follows by filtration from the central fibre. The monic quadratic
relation for \(Db_0\) over \(B[z]\) lifts since \(2d<R\).
Between distinct adjacent points \(h_x\ne h_y\), so the divided
difference fixes \(Db_0\) too. Nakayama gives \(K_{xy}\le q_y\)
for \(x\ne y\) and \(K_{xx}\le2q_x\). By self-adjointness,
\begin{equation}\label{nu:square}
 \varphi(R)b^2/4\le\Tr((K')^2)
 \le\sum_{x,y}'q_xK_{xy}+\sum_x'q_xK_{xx}
 \le bQ_0+2Q_0^2/R .
\end{equation}
Put \(w=d+1\). By the first row below, \(w\le u_i<2w\) for
\(i>1\) and \(r_i\ge\max(2u_i,2w)\). Thus \(2\le m\le4\)
since \(n\le6w-3\). By arithmetic and geometric means,
\[
 \frac{Q_0}{b}\le
 \frac{(6w-3+\sum u_i)^m}{m^m b\prod u_i}
 \le\frac27(1+5/m)^m<15/2 .
\]
Indeed the middle fraction decreases in each \(u_i,\ i>1\),
and \(b\ge7w/2\). If \(R>120\), \eqref{nu:square} gives
\(\varphi(R)<34\). Four distinct prime factors give at least 48,
and otherwise \(\varphi(R)\ge4R/15>32\), contrary to evenness.
Thus \(3d+2\le R\le120\), or \(d\le39\).

\proofheading{Weights}
Proposition~\ref{primitive:profile}, Corollary~\ref{primitive:torsionCI},
Lemmas~\ref{primitive:relative} and~\ref{primitive:gap} and
\eqref{primitive:basebounds}--\eqref{primitive:g} give the following
required variables, ranges for extra variables and lower bounds
\(R_0\) for relations.
\[
\begin{array}{cc|c|c|c|c}
 N&T&\text{required }u&\text{extra }u&R_0&G_X\\\hline
 2&0&1,d+1&[d+2,2d+1]&2d+2&(3d+2)(7d+5)\\
 2&\ne0&1,j+1,d+1&[j+2,2d]&2d+2&2(3d+2)^2\\
 4&0&1,4,7,10&[5,13]&14&2346\\
 4&\ne0&1,4,6,7,10&[5,12]&14&2116
\end{array}
\]
Apply \eqref{primitive:enumeration} with \(n_0=6d+3\) or 73
and the divisibility counts. In the first row with \(R\le120\)
the pairs \((d,R)\) are
\((7,32)\), \((9,32)\), \((11,50)\), \((19,72)\), \((27,94)\),
\((29,109)\), \((29,110)\), \((31,120)\), \((33,114)\),
all violating \eqref{nu:square}.
The other rows give
\[
\begin{array}{cc|c|c|c}
 N&d&u&r&n\\\hline
 2&3,5,9&1,j+1,d+1&2d+2,3d+2-j,3d+3&6d+3\\
 4&3&1,4,7,10,13&14,14,20,21,39&73
\end{array}
\]
The last row is impossible. In the presentation of \(A/cA\)
in \S\ref{direct:det} only the start 9 contributes to the
kernel in weight 13, so it has dimension at most one.
The gradients of the two relations of weight 14 contracted with
representatives of the \(Dx_i\) lie in this kernel. Some nonzero
combination therefore gives polynomial identities, since all
coefficients have weight below 14. Its part of least ordinary
degree can involve only the extra variable, as the four required
variables give independent constant columns. But 13 does not divide 14.

\subsection{Quadrics singular at three points}\label{new:secant}
The remaining cases require \(3d+2\) quadrics.
For \(d=3\) there are at most ten by Corollary~\ref{direct:orders}
and its proof. For \(d=5,9\) write \(U_i\) for the affine tangent
spaces to \(S\) at three general cone points \(x_i\) and
\(E_{ij}=U_i\cap U_j\). Successive contractions with \(x_i\)
on the preceding kernels have ranks at most \(d+1,d,d-1\),
since the preceding points are independent modulo \(U_i\).
Thus some nonzero quadric \(Q\) is singular at all three.
Expansion along arcs gives \(Q|_{U_i}=0\).

For projection from a vector subspace \(H\) with image smaller
than the target, the general fibre dimension \(l=\dim(H\cap U_x)\)
satisfies \(2l\le\dim H\) and
\((\C x+(H\cap U_x))\cap U_y=0\) for general \(x,y\).
Indeed the tangents along a general fibre closure lie in the
inverse image of the image tangent space, of projective dimension
\(\dim S-l+\dim H\). Use \eqref{direct:join} as in
Lemma~\ref{direct:stable}, then Terracini on the join.
If secants do not fill, take \(H=U_2\). Then
\(\dim E_{12}=d-1\) and \(U_1=\C x_1\oplus E_{12}\oplus E_{13}\),
and cyclically. Since \(U_1+U_2\) is a hyperplane, the three
points and intersections span. Any two intersections lie in a
common \(U_i\), giving \(Q=0\).

Otherwise each \(E_{ij}\) has dimension \(d-2\) and lies in
\(\rad Q\). Write \(l=\dim\bigcap U_i\). Taking \(H=E_{12}\)
gives \(2l\le d-2\). Modulo \(\sum E_{ij}\) the three images
are pairwise complementary of dimension \(3+l\). Identifying
the third with the diagonal, \(Q\) pairs the axes by an alternating
form. If \(2l=d-3\), the images of \(x_1,x_2\) cannot both vanish,
since \(H=E_{12}+\C x_1+\C x_2\) would give \(2(l+2)\le d\).
Thus in this case the alternating form has a kernel.
In either case \(\rk Q\le d+1\), hence at most \(d-1\)
by divisibility by four. But projection from its radical gives
a nonlinear image \(Z\) whose secants fill, so
\(d-2=\delta(S)\le\delta(Z)\le\rk Q-2\) by \eqref{direct:projection}.
This contradiction proves Theorem~\ref{nu:theorem}.

\divisionbreak
\division{Multiplication at fixed polarization}
\section{Four-point insertions and multiplication symmetries}\label{q:four}

By Theorem~\ref{nu:theorem} we can now assume that \(L\) is
invertible after localization. By Proposition~\ref{sphere:gen} the
images of the divided difference generate the primitive quotient.
We now study the relations among these generators by varying
the product at the two ends of a minimal curve.

Write \(\langle\, ,\,\rangle_F\) for the ordinary fibre pairing.
With the fourth index raised by this pairing, let \(C_x(y,z)\)
denote the genus-zero primary four-point invariants with all
degrees recorded by \(\mathbf q\). We use
\(\C[\mathbf q,\mathbf q^{-1}]\)-multilinear extension. Their
constant term for ordinary insertions is zero. The product
\(\star+\epsilon C_x\), \(\epsilon^2=0\), is associative with the
same unit. Indeed forget the fifth mark in the five-mark space and
compare the two boundary points for the other four marks.
Splitting places the fifth insertion on either component, giving
the four terms in the linearized associativity equation, by
\cite{qBehr}.
Odd intermediate classes
do not occur for even inputs. This proof also applies to the
products restricted to vertical degrees. The divisor equation
takes the form
\begin{equation}\label{q:eq:divisor}
 C_L(u,v)=-\mathbf q\,\partial(\partial_{\mathbf q})(u,v),
 \qquad \partial A(u,v)=uA(v)+vA(u)-A(uv).
\end{equation}
In the second formula \(\partial\) denotes a multiplication
coboundary, and \(\partial_{\mathbf q}\) differentiates coefficients
in the ordinary basis. The two uses of \(\partial\), here and for
a divided difference, will be distinguished by the argument.

\subsection{The formal product and its symmetries}
\label{q:missed}

Work at \(\mathbf q=1\). For each basis element \(a\) of \(V\)
fix a homogeneous lift to \(\su\), taking \(1,\ell\) for the
unit and \(L\). Introduce formal parameters \(u_a\) for additional
marks on the second factor, with the usual reciprocal factorials
for identical insertions. For any fixed monomial, the weight
condition allows only finitely many curve degrees.
Use \(\circ\) for the resulting big product on the even fibre,
\(\mathscr P_B\) for its relative version, and \(\nabla\) for the
trivial connection in the ordinary fibre basis. Thus
\(C_x=\nabla_x\circ\) at every formal point and
\(\mathscr E=I L+\sum_a(1-\wt a)u_a a\)
is the Euler vector field. Put
\(\mathcal B(x)=\mathcal L_x(\circ)=C_x+\partial(\nabla x)\)
for the Lie derivative of multiplication, where
\((\nabla x)b=\nabla_bx\). A multiplication symmetry is a field
with \(\mathcal B(x)=0\).

The divisor equation and homogeneity give
\(\mathcal B(\mathscr E)=\circ\). Moreover
\begin{equation}\label{q:eq:bsymmetry}
          \mathcal B(x\circ y)
              =x\circ\mathcal B(y)+y\circ\mathcal B(x).
\end{equation}
Indeed for \(J(b)=C_x(y,b)\), first-order associativity and
four-point symmetry give
\(C_{x\circ y}-x\circ C_y-y\circ C_x=-\partial J\).
But \(\nabla(x\circ y)=J+x\circ\nabla y+y\circ\nabla x\).
All other marks distribute over the two branches of a splitting
with exactly the factorials above. In particular the product of symmetries of Euler
brackets \(-(i+1)x,-(j+1)y\) is a symmetry of bracket
\(-(i+j+1)(x\circ y)\).

\subsection{The equation at coincident roots}
Put \(R=(A/(c))^{\rm ev}\), and write \(\rho:B\to R\) for the
coefficient map and \(\delta_0b=\partial b\bmod c\) for the
induced derivation. Write \(\mathfrak e_R\) for the weight
derivation. The calculation also applies to the quotient \(W\)
over a specified point of \(X\). Then all positive base coefficients
die under \(\rho\), and the images of \(\delta_0\) in positive
weight are the \(D_i\).

\begin{lemma}\label{q:coincident}
Use the section construction of Theorem~\ref{q:shift} with arbitrary
free insertions on the second factor. Write \(s\) for the value of
the resulting \(S\) on \(1\) at coincident roots, in the even block.
Then \(s\) is a unit in the relative big product over \(R\) and
\begin{equation}\label{q:eq:sfield}
             \mathcal L_s\mathscr P_R=s\circ\delta_0\mathscr P_B,
       \qquad [\mathfrak e_R+\mathscr E,s]=(p-1)s .
\end{equation}
\end{lemma}
\begin{proof}
With arbitrary free insertions the horizontal-degree-zero term
of multiplication by \(h\) is still ordinary multiplication by
\(h\) by the divisor equation. The horizontal-degree-one term
for the lift of \(a\) is obtained by differentiating the one for
\(h\) in direction \(a\), since the extra \(h\) can be forgotten
with factor one. The ordered-root calculation of
Theorem~\ref{q:shift} gives, before setting \(\mathbf q=1\),
\(N_a S-SN_a^\sigma=c\,\partial_{u_a}S\).
Again use Lemma~\ref{q:basechange}. At equal roots
\(S^{(0)}=M_s\) by commutation with all multiplications.
Its residue at zero parameters and base augmentation is
multiplication by \(P_F\), proving invertibility.

As in Theorem~\ref{q:logarithm} apply the dual-number map with
values in \(R[\varepsilon]/(\varepsilon^2)\), retaining the full
quotient before taking the even block. Put
\(K'=\delta_0\mathscr P_B\). The term linear in \(\varepsilon\) is
\[
    [M_a,S^{(1)}]+K'_aM_s+M_sK'_a
              =2M_{\partial_{u_a}s}+2C_s(a,-).
\]
Use \([K'_a,M_s]=[K'_s,M_a]\), set
\(J=M_s^{-1}(K'_s-S^{(1)})/2\) and
\(J'=J-M_{J(1)}\). We obtain
\[
    K'_a-M_s^{-1}C_s(a,-)
             =M_{s^{-1}\circ\partial_{u_a}s}+[M_a,J'] .
\]
Evaluating at \(1\) gives \(J'(a)=s^{-1}\circ\partial_{u_a}s\),
so \(K'=s^{-1}\circ C_s+\partial J'\). This is the first
formula. For the second, a term of coefficient weight \(j\),
output weight \(e\), vertical degree \(b\), with additional
insertions \(a_\nu\), satisfies
\[
              e+j+bI=p+\sum_\nu(\wt a_\nu-1).
\]
The divisor identity \(\partial_{u_L}s=\mathbf q\partial_{\mathbf q}s\)
now gives the bracket.
\end{proof}
\section{Setting the quantum polarization equal to one}
\label{q:algebra}

We return to \eqref{primitive:range} and assume for the unit
case that \(L\) is invertible after inverting \(\mathbf q\).
We work on even cohomology over \(\C\), retaining the rational
structure when required. Recall
\(M=p+1-I\) and \(d=2I-p=I+1-M\).

We need both the primitive degree of a class and the product of
its lifts. Setting \(L=0\) keeps the degrees, whereas setting
\(L=1\) gives an algebra in which to multiply lifts. The filtration
on the latter recovers the former. More precisely, with \(\cup\)
denoting the ordinary product, put
\[
 \mathcal Q=(V[\mathbf q],\star),\quad
 E=\mathcal Q/(L-1),\qquad U=\mathcal Q/(L),\qquad
 W=V/(L)=U/(\mathbf q).
\]
Write \(q\in E\) for the image of \(\mathbf q\).
This is a unit, since \(L\) is nilpotent at \(\mathbf q=0\).
The class
\(\mu=(L\star P_F/\mathbf q)|_{L=1}\)
is defined before localization since \(L\cup P_F=0\), and is a
unit in \(E\) by Theorem~\ref{q:shift}.

\subsection{The filtration and its two pairings}
\begin{proposition}\label{q:filtration}
The quantum algebra is free over \(\C[L]\) on any homogeneous
lifts of a homogeneous basis of \(U\). If \(F_i=E_{\le i}\) is
the image of weights at most \(i\), then
\(\operatorname{gr}E=U\), a duality algebra of top weight \(M\).
Set \(F_i=0\) for \(i<0\). We have \(W=U\) for \(d\ge2\) and
\(W=U/U_I\), \(U_I=\C\mathbf q\), for \(d=1\).
The functional \(\mathfrak t\) killing \(F_{M-1}\) and taking
value \(1\) on \(\mu\) satisfies
\[
 \mathfrak t(a)=\int_F L^{M-1}a\ \ \text{in }Q,\qquad
                  (F_i)^{\perp_{\mathfrak t}}=F_{M-1-i},
\]
where \(Q=\mathcal Q/(\mathbf q-1)\) and \(E\) is identified with
its degree-zero block modulo \(I\).
\end{proposition}

\begin{proof}
Multiplication by \(L\) is injective before localization since
\(\mathcal Q\) is free over \(\C[\mathbf q]\). The basis generates
by induction on weight. For independence, divide a relation by the
largest common power of \(L\) and reduce modulo \(L\). This also
proves the assertion on associated gradeds. The duality of \(U\)
and the statements on \(W\) follow from
Proposition~\ref{primitive:torsion}. The top pairing there is the
coefficient of \(\mathbf q^{-1}\) in
\(\langle L^{-1}u,v\rangle_F\), with the Poincaré pairing extended
over the Laurent ring. Inserting \(L\star P_F/\mathbf q\) against
the unit gives \(1\). Perfection on complementary graded pieces
now proves the orthogonality assertion and defines \(\mathfrak t\).

The localized algebra \(\mathcal P=\mathcal Q[\mathbf q^{-1}]\)
is \(E[L,L^{-1}]\) by homogeneous lifting to degree zero, with
\(\mathbf q=L^I q\). Thus \(Q=E[L]/(L^I q-1)\).
For a homogeneous polynomial representative \(u\) of weight
\(i<M\), integration of \(L^{M-1-i}u\) is zero by degree.
For \(\mu\) the same evaluation uses \(L^{M-1}\mu=P_F\)
in \(Q\). Indeed \(\mathbf q=L^I q\), \(P_F\) has degree
\(p=I+M-1\), and we have set \(\mathbf q=1\).
This proves the first formula for \(\mathfrak t\).
\end{proof}

For a basis of \(W_i\) with ordinary dual vectors
\(w\in\ker(L\cup-)\cap V_{p-i}\), the corresponding columns
of \(\mathcal Y=\delta/q\) after \(L=1\) are the images of
\(L\star w/\mathbf q\), of weight \(M-i\). Here \(\delta\)
is as in Section~\ref{q:trace}. The same pairing calculation gives
\begin{equation}\label{q:eq:moments}
 Y[i]\in W_i\otimes F_{M-i},\quad
 (\id\otimes\mathfrak t)\big((1\otimes a)Y[i]\big)
        =\sigma_i(a)\quad(a\in F_i,\ W_i=U_i).
\end{equation}
Here \(\sigma_i\) is the symbol map and \(Y[i]\) denotes first
weight \(i\). We put \(\mathcal Z=\mathcal Y/\mu\). Thus
\(Y[0]=\mu\) and \(\mathcal Z[0]=1\).
The logarithm of \(\mathcal Z\) is exactly the specialization of
the logarithm used in Theorem~\ref{q:logarithm}.

\subsection{The real structure}\label{q:signature}
Let \(v=\int_F L^p\). Choose primitive representatives of \(W\)
for the free basis, adding \(\mathbf q\) if \(d=1\).
Write \(\lambda\) for the coordinate of \(1\). Denote the images
of the ordinary primitive spaces for \(i<M\) by \(P_i\), and put
\(P_M=\C q\). Complex conjugation followed by the Weil operator
on Hodge components defines an antilinear involution \(\dagger\)
of the even quantum algebra fixing \(L,\mathbf q,P_F\). Indeed
the structure constants come from algebraic correspondences and
the Hodge differences add. The involution descends to \(E\).

\begin{proposition}\label{q:signs}
One has
\[
 \mathfrak t(x)=v\lambda(qx),\qquad
 \lambda(q^2)\ne0,\qquad
 qF_i=(F_{M-i-1})^{\perp_\lambda}
                =\bigoplus_{j\ge M-i}P_j\quad(0\le i\le M).
\]
The \(P_i\) are mutually orthogonal for \(\lambda(xy^\dagger)\).
On \(P_i\), \(i<M\), this form has sign \((-1)^i\), and the
same holds for \(P_M\) if \(d\ge2\). In particular,
\begin{equation}\label{q:both-pairings}
 E=F_i\oplus qF_{M-i-1},\qquad
 (x,y)\longmapsto\mathfrak t(q^{\pm1}xy)
 \ \text{is nondegenerate on }F_i\quad(0\le i\le M).
\end{equation}
\end{proposition}
\begin{proof}
For any polynomial homogeneous class \(u\) of weight \(w\le p\),
\(v\lambda(u|_{L=1})=
        \int_F\left.(L^{p-w}u)\right|_{\mathbf q=0}\).
Indeed the nonconstant primitive strings do not reach weight \(p\),
and the extra vector \(\mathbf q\) when present vanishes on the right.
Hence \(\lambda(qF_{M-1})=0\), and \(v\lambda(q\mu)=1\)
using the point representative \(P_F\) of \(q\mu\). The displayed
rule also applies to products of two representatives from layers
below \(M\), since \(2M-2\le p\). Ordinary Lefschetz decomposition
and the Hodge--Riemann relations give the orthogonality and signs
there. In particular \(\lambda(xy)\) is nondegenerate on each
\(F_i\) below \(M\), so \(q\notin F_{M-1}\).
As the latter is exactly the kernel of \(\mathfrak t\), we have
\(v\lambda(q^2)=\mathfrak t(q)\ne0\).
If \(d\ge2\), \(2M\le p\), so the signs apply also to the top
primitive space, which is the orthogonal complement of
\(F_{M-1}\). Finally the assertion about \(qF_i\) follows by
inclusion and equality of dimensions using
Proposition~\ref{q:filtration}. This proves the direct sum in
\eqref{q:both-pairings}. The two radicals are
\(F_i\cap q^{\mp1}F_{M-i-1}=0\), by the direct sums at \(i\)
and \(M-i-1\) (at \(i=M\) use that \(q\) is a unit).
\end{proof}

\subsection{High-weight projections}
For \(0\le r<I\) project \(L^r E=Q_r=V_r\oplus V_{r+I}\)
onto its second summand in \(Q\), and transport the projection
to \(E\) by multiplication by \(L^{-r}\). Denote it by
\(\Pi_r\) and set \(G=\sum_{r=0}^{I-1}\Pi_r\).
For \(r\ge M\) it vanishes. In every case its kernel is \(F_r\).
Indeed the specialization of the weight \(r<I\) piece before
inverting \(\mathbf q\) is \(V_r\), and the free module description
identifies its image at \(L=1\) with \(F_r\).
For \(0\le r<M\), the complementary block \(L^{M-1-r}E\)
pairs with \(L^rE\) by \(\mathfrak t\). The two low summands are
orthogonal to each other, and so are the two high ones. Thus,
with adjoint for \(\mathfrak t\),
\begin{equation}\label{q:eq:projections}
         \Pi_r^*=1-\Pi_{M-1-r},\qquad G^*=M-G .
\end{equation}
The image of \(1-\Pi_r\) is \(F_r\). Therefore \(G\) preserves
the filtration and acts on \(U_i\) by \(i\). In particular it is
diagonalizable, the sum of all eigenspaces with index at most \(i\)
being \(F_i\). We use the resulting homogeneous lifts to \(E\)
when referring to the \(G\)-splitting.

Write \(S_i=E^{(i)}=\ker(G-i)\). The symbol map identifies
\(S_i\) with \(U_i\). Thus \(F_i=\bigoplus_{j\le i}S_j\), and
a product of elements of \(S_i\) and \(S_j\) agrees with the
graded product only modulo \(F_{i+j-1}\).

The kernel of the low projection at weight \(i-1\) contains the
lifts of \(U_i\) furnished by \eqref{q:eq:moments} for
\(0<i<M\). Indeed \(L^{i-1}Y[M-i]\) has second coordinates in
\(V_{I+i-1}\) at \(\mathbf q=1\). The same statement at \(i=M\)
uses \(\mu\) and \(P_F\). Thus for any such column \(u\)
\begin{equation}\label{q:eq:adjacent}
                  (G-i)u\in F_{i-2} .
\end{equation}
Indeed \(\Pi_r u=0\) for \(r\ge i\), \(\Pi_{i-1}u=u\)
and \(\Pi_r u-u\in F_r\) for \(r<i-1\).
\section{Tests on a single base direction}\label{q:axes}

Write \(\mathcal A\) for the vertical even quantum algebra of
\(\su\to X\), including the parameter \(\mathbf q\). It is free
over \(B[\mathbf q]\) on homogeneous fibre lifts by
Lemma~\ref{q:basechange}. It is also free over \(B[z]\), with \(z\)
now a polynomial variable acting by the relative lift \(h-c\)
of \(L\), on homogeneous lifts of a basis of \(U\).
Indeed on the associated gradeds for the finite filtration by
powers of the positive base ideal the map from this free module
is the fibre isomorphism tensored with \(\operatorname{gr}B\).
Here both sides are free over \(B\). Put
\(\mathcal U=\mathcal A/(z)\). In particular
\(\mathcal U/(\mathbf q)=A^{\rm ev}/(z)\).
The same freeness holds for \(\ell=h+z\) and, by the same
filtration and Proposition~\ref{primitive:torsion}, with both
parities included. Indeed the even inverse of \(L\) after
localization acts also on the odd part, so graded reduction
modulo \(L\) again gives the fibre basis.

Return to the axis test of \S\ref{primitive:axis}.
A presentation of \(U\) lifts to \(\mathcal Q\) over \(\C[L]\)
by freeness and graded Nakayama. Imposing \(\mathbf q=0\)
presents \(V\), adding \(L\) and one relation of weight \(I\).
In particular a complete intersection gives one on \(V\), by
finiteness, and then on \(B\) by Lemma~\ref{primitive:relative}.
Proposition~\ref{q:axisrank} applies to these relation weights.
Retaining the last equation until the axis has been chosen gives
a second test.
In this section write \(u_i=\dim U_i\).

\begin{proposition}\label{q:axisparameter}
For \(0<l<I\) and \(w=l+1\), set \(i_a=I-aw\), \(j_b=bw+l-I\).
Then
\begin{equation}\label{reduced:axisq}
 \dim D_l\le\sum_{b\ge1} u_{j_b},\qquad
 \dim D_l\le\sum_{a\ge1} u_{i_a}\quad(d\ge2).
\end{equation}
\end{proposition}
\begin{proof}
Choose the space of functionals \(\alpha\) as in
Proposition~\ref{q:axisrank}.
Run \eqref{q:eq:curve} on the \(B\)-basis of \(\mathcal U\).
Lift the classes \(Dx\bmod z\) arbitrarily and homogeneously from
\(\mathcal U/(\mathbf q)\). In weight \(l<I\) the functional
\(\alpha\) on \(W_l\) extends uniquely by zero on the other
basis weights. Choose polynomial representatives for the base
coefficients of \(\mathbf q\), the products, and the lifted
differences. For \(\alpha\ne0\) let \(b_0\) be the first
exponent of a nonzero specialized base relation. Some basis
vector \(e\) satisfies
\begin{equation}\label{q:eq:honest}
             \alpha\big((\mathbf q e)(s)\big)\ne0\pmod{s^{b_0}} .
\end{equation}
Otherwise after base change to \(\C[s]/(s^{b_0})\) the
functional would kill \(\mathbf q\mathcal U\), hence descend to
the ordinary quotient at \(h=z=0\), contradicting
Lemma~\ref{primitive:axisobstruction}.

A basis vector of weight \(j\) contributes only when
\(I+j-l=b'w\), \(b'\ge1\). Its coefficient is homogeneous of
degree \(b'+1\) in \(\alpha\). By \eqref{q:eq:honest}
these coefficients have no common zero off the origin, giving
the first bound by the height theorem. For \(d\ge2\) write
\(\mathbf q(s)=\sum_{a\ge1}s^aQ_a\) since \(U_I=0\).
The coordinates of \(Q_a\in U_{i_a}\) are homogeneous of degree
\(a\) and cannot all vanish either, giving the second bound.
\end{proof}

\section{Four-point insertions at fixed polarization}
\label{q:fixedtensor}\label{q:relative}
We compare the two markings of a vertical curve. The kernel of
the polarization gives the top pairing when the two polarizations
coincide. Its first derivative gives the weight operator, and a
second division recovers the four-point operation. To vary a
product at fixed polarization we first record the correction for
passing to the quotient.

Let \(B\to S\) be a homogeneous map to a finite connected graded
algebra, \(\mathcal A_S=S\otimes_B\mathcal A\), and write
\(\mathcal D=\mathcal A_S/(z-1)\). A bar means passage to
\(\mathcal D\), with \(q_S=\overline{\mathbf q}\).
Choose a homogeneous basis over \(S[z]\) lifting a \(G\)-eigenbasis
on the closed fibre, with the unit lifted by the unit.
Use the resulting \(S\)-linear section \(v\mapsto\widehat v\).
We count coefficient weights in the filtration \(F\).
Inverting either \(z\) or \(\mathbf q\) inverts both, by reduction
modulo the nilpotent positive ideal. In ordinary lift coordinates put
\[
 \mathscr R=\mathbf q\partial_{\mathbf q},\qquad
 \Lambda V=\frac{V-\widehat{\bar V}}{z-1},\qquad
 R(V)=\overline{\mathscr R(\Lambda V)} .
\]
These operations extend to Laurent inputs. For polynomial \(V\) of
weight \(i\), division lowers the filtration by one, so
\begin{equation}\label{q:eq:divide}
 R(zV)-R(V)=\overline{\mathscr R V},\qquad
 R(V)\in q_S F_{i-1-I}\quad\text{on polynomial inputs}.
\end{equation}
In particular \(R\) vanishes on polynomial inputs of weight
at most \(I\). This makes \(R\) independent of the chosen
homogeneous basis. Indeed two lifts of the same basis vector
of filtration at most \(M\) differ by \(z-1\) times a polynomial
of filtration at most \(M-1<I\), whose ordinary coefficients
are independent of \(\mathbf q\).

\subsection{Projection of an insertion}
For a symmetric unital multiplication cocycle \(D\) write
\(\pi D\) for the variation on setting \(z=1\) in the product
\(m+\epsilon D\) and using the same basis. This basis stays free
over the Laurent ring to first order by reduction modulo \(\epsilon\).
The new quotient map is \(\bar V+\epsilon h_D(V)\), where
\begin{equation}\label{q:eq:fixed}
 h_D(V)=-\overline{D(z,\Lambda V)},\qquad
 (\pi D)(b,c)=\overline{D(\hat b,\hat c)}+h_D(\hat b\hat c).
\end{equation}
Indeed the new multiple of \(z-1\) by \(\Lambda V\) vanishes.
Write \(N\) for the basis weight operator including the weight
derivation \(D_0\) on \(S\). Thus
\(\overline{\Lambda(\hat b\hat c)}=(\partial N)(b,c)\)
by counting the powers of \(z\) in the product.
Write \(\partial_S\) for the multiplication coboundary in \(\mathcal D\).

Let \(C_A\) be the vertical four-point insertion of
\S\ref{q:four}, extended by Laurent multilinearity. For lifts
\(A,B',V\) of \(a,b,v\), respectively, put
\begin{equation}\label{q:eq:relsym}
 q_S\mathcal P(a,b,v)=
 \overline{C_A(B',V)}-R(AB'V)+
       \sum_{\rm cyc}aR(B'V)-\sum_{\rm cyc}abR(V).
\end{equation}
\begin{theorem}\label{q:relativekernel}
The tensor \(\mathcal P\) is well defined, symmetric and zero
with a unit. Each \(\mathcal P_a=\mathcal P(a,-,-)\) is a
multiplication cocycle, with
\(\mathcal P(F_r,F_i,F_j)\subset F_{r+i+j-1-I}\).
For any lift \(A\) of \(a\) one has
\begin{equation}\label{q:eq:relativeP}
 \mathcal P_a=\pi(\mathbf q^{-1}C_A)+\partial_S J_A
       -q_S^{-1}\overline{\mathscr R A}\,\partial N,\qquad
 J_A(b)=q_S^{-1}\big(R(A\hat b)-bR(A)\big).
\end{equation}
\end{theorem}
\begin{proof}
Linearized associativity and the divisor equation give
\begin{equation}\label{q:eq:movez}
 C_{zA}-zC_A=-\partial\big(V\mapsto
              \mathscr R(AV)-V\mathscr R(A)\big).
\end{equation}
By \eqref{q:eq:divide} this is precisely the change cancelled
by the \(R\)-terms in \eqref{q:eq:relsym}. Thus the symmetric
expression descends. It vanishes with a unit and has the stated
bound since \(I+1=M+d\) and the degree-zero four-point term
vanishes. To obtain \eqref{q:eq:relativeP}, use
\[
 q_S h_{\mathbf q^{-1}C_A}(V)
  =-R(AV)+R(A\widehat{\bar V})+aR(V)
                    +\overline{\mathscr R A}\,\overline{\Lambda V}
\]
from \(\Lambda(AV)=A\Lambda V+\Lambda(A\widehat{\bar V})\)
and the divisor equation. Substitute \(V=\hat b\hat v\) in
\eqref{q:eq:fixed}. All terms in \eqref{q:eq:relativeP} are
cocycles, including \(\partial N\) by the product rule on coefficients.
\end{proof}

\subsection{The weight operator}
For each homogeneous \(V\) of weight \(i\) set
\begin{equation}\label{q:eq:weightdef}
 \mathfrak G\bar V=i\bar V+R(V)-q_S^{-1}R(\mathbf q V).
\end{equation}
Equation~\eqref{q:eq:divide} shows that this is unchanged on
multiplying \(V\) by \(z\), and \(\mathfrak G-N\) is \(S\)-linear
and strictly lowers total weight. On the closed fibre a
weight-zero lift \(v\in E\) satisfies
\[
 R(v)=Gv,\qquad R(\mathbf q v)=0.
\]
Indeed \(L^I v,\mathbf q v\) are polynomial of weight \(I\).
For \(0\le r<I\), the ordinary coordinates of \(L^rv\)
contain just a low term and a high term with coefficient
\(\mathbf q^{-1}\). Hence
\(R(L^{r+1}v)-R(L^rv)=-\Pi_r v\).
In particular \(\mathfrak G\) specializes to \(G\).

\subsection{Coincidence of the two polarizations}\label{joined:operator}

Keep the two quantum parameters \(u=\mathbf q_1,v=\mathbf q_2\)
independent. Use \(s,t\) for the two polarizations.
We view the ordinary relative diagonal \(\Delta\) as the identity
matrix by contracting the first factor with ordinary integration.
For a polynomial class \(A\), write \(A(u)\) for its multiplication
matrix. Define the two-marked kernel
\begin{equation}\label{undetected:independent}
 K_A=\frac{A(v)-A(u)}{v-u},\qquad
 (v-u)K_A=(A_2-A_1)\Delta,\qquad
 (A_2-A_1)K_L=(t-s)K_A .
\end{equation}
The second formula uses ordinary dual bases and Frobenius symmetry,
and \(K_L\) denotes the kernel for \(z\), of weight \(M\).
At \(u=v=0\) an ordinary insertion gives its degree-one
correspondence. We use the even part throughout.

To restrict this correspondence at given polarizations, put
\[
 Z_s=(M_z-s)^{-1}=\sum_{j\ge0}s^j M_z^{-j-1},\qquad
 T_s(U)=[u^{-1}]\int_F Z_s U.
\]
On polynomial classes \(T_s\) kills multiples of \(z-s\) and has
weight \(-M\). On the free basis it is thus the constant top row
by Proposition~\ref{q:filtration}. For a series in ordinary
coordinates write \(H_+\) for its polynomial part in \(u\).
Contracting the first mark by \(T_s\) gives
\begin{equation}\label{joined:transport}
 K_L(s,t)\bar U_s=\bar U_t+(s-t)\overline{(Z_sU)_+(v)}_t .
\end{equation}
Indeed expand at \(u=\infty\), using
\([u^{-1}]H/(u-v)=H_+(v)\) and \(M_z Z_s=1+s Z_s\).
All extractions are coefficientwise in \(s\), and on polynomial
inputs only finitely many powers contribute by weight.

Thus \(K_L(s,s)\) is the inverse tensor of the top pairing.
In the fixed free basis its derivative in the second mark is
\[
          \partial_t K_L(1,t)|_{t=1}=\mathfrak G-N .
\]
For \(Z_s\widehat y\) the polynomial part has only a constant
term since \(M-1<I\). Hence for polynomial \(U\)
\[
       q_S^{-1}R(U)=\overline{\big((Z_1U)_+\big)'}
\]
by subtracting \(Z_1\widehat{\bar U}\), where the prime means
ordinary coordinate differentiation in the parameter. Apply
this to \(U=\mathbf q\widehat y\) and use \eqref{q:eq:weightdef}.
In the closed fibre, identifying the quotient at \(t\) with
\(E\) by weight adds \(N\), so this derivative is \(G\).
Differentiating \eqref{undetected:independent} at \(s=t=1\)
gives, for \(A\) homogeneous of weight \(i\) and \(a=\bar A\),
\begin{equation}\label{joined:first}
                  K_A(1,1)=i M_a+[M_a,\mathfrak G] .
\end{equation}
Indeed the derivative of multiplication by \(A\) at the second
mark in the fixed basis is \(iM_a+[M_a,N]\) by homogeneity.

\begin{proposition}\label{q:fourthrelative}
For the constant top functional \(T=T_1\),
\begin{equation}\label{short:relative}
 T(\mathcal P)=0,\qquad T(u\mathcal P(a,b,y))
 \ \text{is symmetric in all slots},\qquad
 \mathcal P_{q_S}=-\partial\mathfrak G .
\end{equation}
\end{proposition}
\begin{proof}
Divide a second time. For polynomial lifts \(A,B'\) of \(a,b\),
put \(H=C_A(B',-)/\mathbf q\), a polynomial matrix.
In the tensor notation set
\[
     J=\frac{(B'_2-B'_1)K_A-(t-s)H(v)}{v-u}.
\]
Its numerator vanishes for \(u=v\). Indeed differentiating
commutation of the two multipliers \(z,B'\) under insertion
of \(A\) gives \([M_{B'},A']=[M_z,H]\) by the divisor equation,
where \(A'\) differentiates the matrix \(A(u)\).
The extra multiplier from differentiating the coordinates of
\(A\) commutes with \(M_{B'}\). Replacing \(H(v)\) by
\((H(v)+H(u))/2\) changes \(J\) by a multiple of \(t-s\).
The latter choice is invariant under interchange of the two
marks since \(H\) is self-adjoint. Thus \(J(1,1)\) is self-adjoint.

Contract with \(Z_1\widehat y\) as in \eqref{joined:transport},
now using \([u^{-1}]H_0/(u-v)^2=(H_{0,+})'(v)\).
The term involving \(H(v)\) gives \(-\overline{H\widehat y}\).
The four remaining terms give
\[
 q_S^{-1}\!\left(R(AB'\widehat y)-aR(B'\widehat y)
          -bR(A\widehat y)+abR(\widehat y)\right).
\]
Consequently \eqref{q:eq:relsym} reads
\[
        -\mathcal P(a,b,-)=J(1,1)-M_{J(1,1)1}.
\]
This operator is self-adjoint and kills the unit, proving both
assertions on the pairing. For \(A=\mathbf q\) one has \(J=K_{B'}\),
so the last assertion follows from \eqref{joined:first}.
\end{proof}

\subsection{The closed tensor}
Write \(K=-\mathcal P|_0\), \(K_{x,y}=K(x,y,-)\),
\(D(x,y)=(\partial G)(x,y)\), and \(C^0(x,y,v)\) for the
specialization of the vertical insertion on weight-zero lifts.
The notation \(Df\) with a single argument still denotes the
divided difference. Identify \(a\otimes b\) with the operator
\(v\mapsto a\mathfrak t(bv)\).

\begin{theorem}\label{q:fourthtensor}
The tensor \(\mathfrak t(uK(x,y,v))\) is symmetric and vanishes
with a unit. One has
\begin{align}
 K_{x,y}q &=D(x,y),\qquad
 qK(x,-,-)=\partial D(x,-)-C^0(x,-,-),\label{q:eq:kq}\\
 K_{x,y}&\in(E\otimes E)_{\le i+j-d}
                     \quad(x\in F_i,\ y\in F_j).\label{q:eq:kweight}
\end{align}
\end{theorem}
\begin{proof}
Apply \eqref{short:relative} and use \(R=G\) on degree-zero
lifts in \eqref{q:eq:relsym}. The filtration bound of
Theorem~\ref{q:relativekernel} gives the tensor bound by
\((F_l)^{\perp_{\mathfrak t}}=F_{M-1-l}\).
\end{proof}

We will use the cocycle identity and its antisymmetrization
\begin{equation}\label{q:eq:assoc}
 K_{a,bc}=M_bK_{a,c}+K_{a,b}M_c-M_{K(a,b,c)},\qquad
 [M_b,K_{a,c}]=[M_c,K_{a,b}].
\end{equation}

\section{Logarithmic symmetries and marked insertions}
\begin{theorem}\label{q:omitted}
For \(i>0\) and \(\alpha\in W_i^\vee\) annihilating \(D_i\)
there is a multiplication symmetry \(Y_\alpha\) on the formal
fibre with
\[
 Y_\alpha(0)=(\alpha\otimes1)\mathcal L_i|_{\mathbf q=1},\qquad
           [\mathscr E,Y_\alpha]=-(i+1)Y_\alpha .
\]
It is nilpotent in the formal algebra, even if an original local
factor splits at its generic point.
\end{theorem}
\begin{proof}
Use \(R\to W\) and its augmentation. Let \(s_0\) be the first
weight-zero term of \(s\). Then
\(\mathcal B(\log_\circ(s\circ s_0^{-1}))
                 =K'-K'[0]\)
by \eqref{q:eq:bsymmetry}. The logarithm is finite in positive
first weights. Its \(i\)-th part paired with \(\alpha\) is
\(Y_\alpha\), since \(K'[i]\) has coefficients in \(D_i\).
The stated value follows from \(s(0)=\delta\), and the bracket
from \eqref{q:eq:sfield} and the weight addition rule.

Extend the coordinate derivations to a finite splitting extension
of the fraction field of the formal base. This extension is unique
in characteristic zero. For a local idempotent \(e\) of length
\(n_e\) the character is the one-form
\(\chi(a)=\Tr(M_eM_a)/n_e\). It is closed. Indeed the derivative of
\(M_e\) has only off-diagonal blocks relative to the projection,
whereas \(M_a\) preserves the blocks. The remaining derivative
is symmetric by \(C_x(a,-)=C_a(x,-)\).
Differentiating \(e\circ e=e\) along a symmetry \(Y\) and along
\(\mathscr E\) gives \([Y,e]=0\), \([\mathscr E,e]=-e\).
The Lie derivatives of the trace formula therefore give
\(\mathcal L_Y\chi=0\), \(\mathcal L_{\mathscr E}\chi=\chi\).
Thus \(\chi=\dd(\chi(\mathscr E))\), and for \(Y=Y_\alpha\),
\[
  \chi(Y)=Y(\chi(\mathscr E))=\chi([Y,\mathscr E])=(1+i)\chi(Y).
\]
All these characters vanish on \(Y\). The \(\dim Q\)-th power
of its multiplication matrix is zero over the extension, hence
over the original power series ring.
\end{proof}

\subsection{One additional insertion}
Let \(\tilde a\) be a lift of \(a\in V_r\) invariant under \(\sigma\).
Use \(v-h\partial v\) as in \S\ref{minimal:small}. Put
\(C_{\tilde a}=\partial_0\partial_1\tilde a\) in the notation
of Section~\ref{q:planes}. Since \(\partial_0\tilde a=0\),
the braid relation gives \(\partial_1 C_{\tilde a}=0\).
It can therefore be inserted in the two-point line correspondence
on either side. Denote this correspondence, restricted to \(F\)
and projected in the first marking to \(W\), by
\(\mathcal R_{C_{\tilde a}}\).

\begin{lemma}\label{q:freemark}
For \(\xi\in W_i^\vee\) and \(p+r-i-1<2I\),
\[
 (\xi\otimes1)\partial_{u_a}s(0)
       =(\xi\otimes1)\mathcal R_{C_{\tilde a}}\quad(\mathbf q=1).
\]
In particular the expression is zero if \(\tilde a=Db\).
\end{lemma}
\begin{proof}
With the kernel notation of Theorem~\ref{q:shift}, we have
\(S(1)=D(h)-hD(1)=D(h)\), also with a free mark. The first
identity uses \(\partial(hv)-h\partial v=\sigma(v)\) entrywise,
the second the unit axiom. The insertion therefore contributes
two \(h\)'s in the three-point multiplication formula, the
additional \(\tilde a\), and an output test. Remove the two
\(h\)'s by the divisor equation. In vertical degree zero the
mark runs on the fixed minimal curve, and \(\partial_0\tilde a=0\).
In degrees at least two the output has negative weight by hypothesis.

In degree one the extra mark projects with degree one to the
pencil at \(\gamma\), including the exceptional component when present, by the full transform in Theorem~\ref{q:incidence}.
Since \(\tilde a\) comes from \(\sm\), this gives \(\partial_1\tilde a\)
there. The first marked incidence of that proof is a tower of
projective lines over \((x,C)\), choosing \(D_x\), then
\(\gamma\in D_x\). Integrating out \(\gamma\) gives
\(\partial_0\partial_1\tilde a\) at \((x,D_x)\), leaving the two marks
\(C,D_x\) as required. For a divided difference use \eqref{geom:braid}.
\end{proof}

\section{The divided difference on the second marking}
\label{q:polar}\label{q:reachable}
Write \(w=\ell-h\) for the second polarization, denoted earlier by \(z\).
Let \(R_B=A/(w-h)\), and let \(\delta\) be the divided difference
on \(B\) followed by projection to \(R_B\). This is a derivation
relative to the structural map from \(B\), with \(\delta h=1\).
The second mark is obtained by extension of scalars to the first.
Take this derivative before any quotient of the first mark.

Use \(z,w\) for the two polarizations, with parameters
\(\mathbf q_1,\mathbf q_2\), and the kernels of
\S\ref{joined:operator}. Specialize the first mark to \(z=h,\ \mathbf q_1=0\).
From now on \(s\) denotes \(S(1)\) at zero free insertions and at
these first-mark values. This is the image of \(\Delta\). The
degree-one term vanishes by the section calculation of
Section~\ref{q:family}, and the degree bound for the other terms
is \(p-2I<0\).

\subsection{Differentiating the flag before reducing the parameter}
Use an invariant ordinary basis as in \S\ref{minimal:small},
including \(1,\ell\). In the small product $m$ put
$\kappa=\delta_{\rm coeff} m$, using this fixed basis.
Let $\Pi$ be $K_L$ with first mark in $R_B$ and retain the
second quantum parameter, so $\mathbf q\Pi=(w-h)s$.
Write $Y_s(a)=\nabla_a s$ for the derivative in a free insertion,
extended linearly from the ordinary basis, and use $C_a$ for a
single four-point insertion. Equation~\eqref{q:eq:sfield},
the divisor equation, and linearized associativity give
\[
 s\kappa=C_s+dY_s,\qquad C_\ell=\mathbf q\,\partial_{\mathbf q}m,\qquad
 C_{(w-h)s}=(w-h)C_s+s C_\ell-d(C_\ell(s,-)).
\]
The first equality holds with the parameter retained by homogeneity
in each ordinary coordinate. The degree-zero term of $Y_s(a)$ on
a fixed lift is the integral along the first line of the divided
difference contribution, hence zero by invariance. A four-point
insertion has zero constant term as well. Consequently
\[
 J=\frac{(w-h)Y_s+C_\ell(s,-)}{\mathbf q},\qquad
 dJ=\Pi\kappa+s\,\partial_{\mathbf q}m-C_{\Pi}
\]
are polynomial identities. Define the map to $R_B\otimes_B\cA$
\[
 \widehat{\mathcal D}a=\Pi\,\delta_{\rm coeff}a+
                         s\,\partial_{\mathbf q}a+J(a).
\]
Then
\begin{equation}\label{undetected:lift}
 \widehat{\mathcal D}(ab)-a\widehat{\mathcal D}b-b\widehat{\mathcal D}a
                 =C_{\Pi}(a,b),\qquad
 \widehat{\mathcal D}b=\Pi\,\delta b\quad(b\in B).
\end{equation}

We need this lift on divided differences modulo \(\mathbf q\).
Denote pushforward from the two-marked line cycle by \(\mathcal R[-]\).
On a basis lift \(v\), invariant under the first interchange,
the degree-one calculation in Lemma~\ref{q:freemark} with
both evaluations retained gives
\[
 [\mathbf q]Y_s(v)=\mathcal R[\partial_0\partial_1v],
 \qquad [\mathbf q]C_\ell(s,v)=\mathcal R[\partial_1v].
\]
Indeed the second formula is the diagonal followed by the
degree-one three-point product. Write \(a=\sum b_i v_i\)
in the ordinary basis. At the first mark \(z=h\), the terms
from differentiating its coefficients insert
\(\sum(\delta b_i)(v_i)_2\) in \(\mathcal R\), since
\(\Pi\bmod\mathbf q=\mathcal R[1]\).
Using \((v_i)_2=(v_i)_1+(w-h)\partial_1v_i\) and
\(\partial_1 b_i=0\), we obtain
\[
 \widehat{\mathcal D}a\equiv
 \mathcal R[\partial_0a+\partial_1a+(w-h)\partial_0\partial_1a]
                                            \pmod{\mathbf q}.
\]
Here the divided differences are taken before setting \(z=h\).
For the second polarization the first two contributions cancel.
For \(Db\) the first and third vanish by the square and braid
relations. Integration of \(Db\) on the line gives the remaining
insertion \(\partial_1Db\). Consequently
\begin{equation}\label{undetected:ordinaryD}
 \widehat{\mathcal D}w\equiv0,\qquad
 \widehat{\mathcal D}(Db)\equiv
       K_{Db}|_{z=h,\ \mathbf q_1=0}\pmod{\mathbf q_2}.
\end{equation}

\subsection{A single operator at fixed polarization}

Use \(w\) as the second polarization and a bar for \(w=1\).
Extend the constructions of \S\ref{q:relative} over the first
mark, counting coefficient weights there in \(D_0\).
We have the exact equality
\(\widehat{\mathcal D}w=\mathscr R(\Pi)\).
Indeed \(Y_s(\ell)=0\), since \(\partial_1\ell=1\) in the
degree-one calculation and \(p<2I\) excludes higher terms.
Also \(s\ell=\mathbf q\Pi+2hs\), so
\(C_\ell(s,\ell)=\mathscr R(s\ell)=\mathbf q(\Pi+\mathscr R\Pi)\).
Subtract \(\widehat{\mathcal D}h=\Pi\).

At \(w=1\) the kernel \(\Pi\) is a unit, since its residue at
the first augmentation and the closed base is \(\mu\).
As in \eqref{undetected:lift}, the inputs below are on the
second marking over \(B\), and the outputs take coefficients
on the first marking. Define
\begin{equation}\label{lp:lift}
 \Pi\nabla u=\overline{\widehat{\mathcal D}V}-R(\Pi V)+\Pi R(V),
                         \qquad u=\bar V .
\end{equation}
The right side kills \((w-1)V\) by \eqref{q:eq:divide} and
\[
 C_\Pi(w,V)=\mathscr R(\Pi V)-\Pi\mathscr R(V)-V\mathscr R(\Pi).
\]
Here and below we identify \(\Pi\) with its value at \(w=1\)
in the target. Write \(q_B=\overline{\mathbf q}\).
Equations~\eqref{undetected:lift} and \eqref{q:eq:relsym} give
\begin{equation}\label{lp:leib}
 \nabla(uv)=u\nabla v+v\nabla u+
                 (q_B/\Pi)\mathcal P(\Pi,u,v),\qquad
 \nabla|_B=\delta .
\end{equation}
Indeed \(R(\Pi)=0\) by weight. Also
\(\widehat{\mathcal D}\mathbf q=s\) and \(R(\mathbf q)=0\),
so \eqref{q:eq:weightdef} gives
\begin{equation}\label{lp:dq}
  \nabla q_B=q_B\left((1-h)^{-1}-M+\mathfrak G\Pi/\Pi\right).
\end{equation}
For \(a=Df\) of weight \(i<I\), we have
\begin{equation}\label{short:relrow}
 \nabla\bar a=\frac{\bar a-\delta f}{1-h}+
                  (q_B/\Pi) E_a,\qquad E_a\in F_{i-d}.
\end{equation}
Indeed \((w-h)K_a=\Pi(a-\delta f)\) by
\eqref{undetected:independent}. After division by the parameter,
both the error in \eqref{undetected:ordinaryD} and the term
\(R(\Pi a)\) have filtration at most \(M+i-1-I=i-d\).
All formulas may be restricted after differentiation.
\section{The first primitive layer}\label{lp:common}\label{q:triangular}

Continue in the unit case of \S\ref{q:algebra}. Write
\(\tau=\mathfrak t,\ \sK_a=K(a,-,-),\ \Tr(u)=\tr M_u\),
and \(a\odot b=a\otimes b+b\otimes a\).
Write \([a]\) for a symbol in \(U\) and use the same notation
for its image on the first mark in \(W\). In particular
\(\mathcal Y=\mu\mathcal Z\) denotes the two-marked kernel of
\eqref{q:eq:moments}. We first give a formula that will also apply
to relations of higher generators.

\subsection{Divided differences on the two markings}
Choose homogeneous base generators \(b\) so that the nonzero
\(X_b=[Db]\) form bases of the detected spaces, including \(X_h=1\).
Sum only over these directions. Use a homogeneous free basis over the
base and the second polarization, lifting the unit by the unit.
At polarization one the variations of multiplication and of the
parameter on the \(b\)-axis satisfy
\begin{equation}\label{detected:axis}
 C_b(F_i,F_j)\subset F_{i+j-|b|},\qquad q'_b\in F_{I-|b|}.
\end{equation}
Call an ordinary basis lift \(\widetilde a=Df\) of weight \(i<I\)
an actual row, and write \(a\) for its value in \(E\).
Rows with independent symbols extend both to the free basis
just chosen and to the ordinary invariant lifts used in
\eqref{lp:lift}, by lifting homogeneous bases on the closed fibre.

\begin{lemma}\label{q:actual}
On constant basis lifts set
\(\Psi(a)=(\Pi\nabla\widetilde a)|_0\in W\otimes E\), closing the
base after differentiation. With
\(\partial\Psi(a,v)=a\Psi(v)+v\Psi(a)-\Psi(av)\) we have
\begin{align}
 \partial\Psi(a,-)&=qK_{a,\mathcal Y}
                +\mathcal Y\sum_b X_b C_b(a,-),\label{first:product}\\
 \Psi(a)&=(a-[a])\mathcal Y+q e_a,\qquad
 e_a[l]\in W_l\otimes F_{i-d-1-l}
                   \quad\text{on actual rows}.\label{first:row}
\end{align}
Here \([l]\) indexes the first weight, including zero.
\end{lemma}
\begin{proof}
Apply \eqref{lp:leib} to the product table, using
\(\delta b|_0=X_b\) and \(\mathcal P|_0=-K\).
For the second identity take \(\pi\in W_l^\vee\) with ordinary
dual \(w_\pi\in V_{p-l}\) and put \(u=\pi\mathcal Y\).
For the ordinary restriction \(V\) of the row, \eqref{lp:lift} gives
\begin{equation}\label{tensor:column}
 \pi\Psi(a)=ua+q^{-1}\overline{Y_{s,\pi}(V)}
                  -R\big((w_\pi\star V)/\mathbf q\big),
\end{equation}
where \(Y_{s,\pi}=\pi Y_s|_0\). Indeed \(R(V)=0\), and
\(C_\ell(w_\pi,V)=\mathscr R(w_\pi\star V)\) cancels the parameter
derivative in \eqref{q:eq:divide} apart from \(ua\).
The ordinary term \((w_\pi\cup V)/\mathbf q\) contributes
\(\pi([a]\mathcal Y)\) under \(R\). Multiplying it by \(L\)
makes it polynomial of weight \(M-l+i\le M\) when nonzero,
so this follows from \eqref{q:eq:divide} and ordinary duality.
The remaining input is polynomial of weight \(M-l+i-1\), giving
the stated error. In \(Y_{s,\pi}\) the constant term vanishes
by invariance and degree one vanishes by the calculation of
Lemma~\ref{q:freemark}. Higher degrees \(j\) have output weight
\(p+i-l-1-jI\), giving the same bound after division by \(q\).
\end{proof}

For a relation \(R(a_1,\ldots,a_v)=0\) of filtered degree \(b_0\)
on actual rows of weights \(w_i\), put \(R_i=(\partial_iR)(a)\).
Let \(B_R(C)\) denote its variation under the product
\(uv+\epsilon C(u,v)\) with inputs fixed. It is \(E\)-linear in
\(C\), and \(B_R(\partial\Psi)=\sum R_i\Psi(a_i)\) by telescoping.
Thus \eqref{first:product}--\eqref{first:row} give the flag identities
\begin{align}
 P\mathcal Y&=qQ,\qquad
 P=\sum_i(a_i-[a_i])R_i-\sum_b X_b B_R(C_b),\label{detected:flag}\\
 \pi Q&=B_R(\sK_{\pi\mathcal Y})-\sum_i R_i\pi e_{a_i}
                      \in F_{b_0-l-d}\quad(\pi\in W_l^\vee).
                                                        \label{detected:variation}
\end{align}
Indeed \(B_R(C_b)\in F_{b_0-|b|}\), and the second bound follows
by varying each product using \eqref{q:eq:kweight}. One can
substitute translated variables in the polynomial \(R\), keeping
the original rows in the formula for \(P\).

\subsection{A trace test for a generator}
\begin{proposition}\label{lp:main}\label{detected:first}
Let \(p\ge8\) and suppose \(U\) has an intermediate weight.
For its first positive weight \(k\) one has
\[
       D_k=U_k,\qquad \dim U_k=1,\qquad
                   K_{x,x}\ne0\quad(0\ne x\in S_k).
\]
\end{proposition}
\begin{proof}
By the generation result~\ref{sphere:gen}, \(W\) is generated by the \(D_i\).
In particular \(D_k=U_k\). Suppose \(K_{x,x}=0\) for some such
\(x\), and put \(X=[x]\). We can take \(x\) itself as an actual
row by adding a multiple of \(D(H^{k+1})\).
Write \(N=M_x\) and \(B(a,z;t)=\tr(M_tK_{a,z})\).

\proofheading{Nilpotence and traces}
The cocycle rule \eqref{q:eq:assoc} gives
\(K_{x^i,x^j}=0\) and \(K_{x^i,z}=iN^{i-1}K_{x,z}\).
Then \eqref{q:eq:kq} gives \(Gx^i=ikx^i\), so \(x\) is nilpotent.
Let \(e=x^n\) be its last nonzero power and \(w=nk\).
In particular \(X^n\ne0\). The operator \(K_{x,z}\) commutes
with \(N\) and is killed by \(M_e\). Thus its image contains
no nonzero scalar. For \(z\in F_j\) its tensor has weight at most
\(k+j-d\). Projecting one leg modulo \(F_{j-d}\) leaves only
scalars on the other, hence gives zero. Symmetry now gives
\[
        K_{x,z}F_i\subset F_{\min(i,j)-d}.
\]

We record the two trace consequences
\begin{equation}\label{first:traces}
              B(E,E;xE)=B(xE,E;E)=0.
\end{equation}
Indeed \((\operatorname{ad}N)^2 K_{a,b}=0\), since the first
commutator is \([M_b,K_{a,x}]\). Also
\(N\in\im(\operatorname{ad}N)^2\). On a Jordan string
\(e_i=N^i e_0\) of length \(l\), the map
\(Ce_i=i(l-i)e_{i-1}\) gives \([N,[N,C]]=-2N\).
Thus \(\tr(ND K_{a,b})=0\) whenever \(D\) commutes with \(N\).

More generally, let \(T_z=K_{y,z}\) commute with \(N\) and
be nilpotent for every \(z\), with \(T_y=ND_0\) for some
\(D_0\) commuting with \(N\). Then \(B(y,E;E)=0\).
In a trace of a word in \(M_v,T_z\), interchanging adjacent
letters costs \(\pm\tr([M_y,K_{v,z}]D)\). Move the commutator
onto \(D\). As \([M_y,T_z]=[M_z,T_y]\), the result is zero
by the preceding calculation. Hence
\(\tr((M_vT_z)^r)=\tr(M_v^rT_z^r)=0\) for all large \(r\),
so \(M_vT_z\) is nilpotent. Apply this with \(y=x\).
Taking the trace against every multiplier in \eqref{q:eq:assoc}
first for \(K_{x,ab}\) gives \(\Tr(tK(x,a,b))=0\) for every \(t\).
Doing so for \(K_{a,xb}\) gives \eqref{first:traces}.

\proofheading{The constant column and one other column}
For any multiplier \(M_t\) we have
\(\tr(M_t\partial\Psi(a,-))=\Tr(t\Psi(a))\) by cyclicity.
Apply this to \eqref{first:product} at \(x\) with
\(t=\mathcal Y^{-1}\), tracing in the second factor. Every
positive direction has \(|b|\ge k+1\), so \(C_b(x,-)\)
strictly lowers weight. Write \(e_x=-\gamma\), a scalar by
\eqref{first:row}. Subtract the constant column. With
\(g=q/\mu,\ b_*=\dim E\), we get
\begin{equation}\label{first:sum}
       \gamma\Tr\big(g(1-\mathcal Z^{-1})\big)=b_* X .
\end{equation}
Thus \(\gamma\ne0\) and \(k>d\).

Let \(\pi\in W_j^\vee\), \(0<j<M\), kill positive products and
pure powers of \(X\), with \(\pi([a])=1\) for an actual row \(a\).
Put \(u=\pi\mathcal Y[j],\ \ell=u/\mu\).
Take this column of \eqref{first:product} at \(a\) minus
\(\ell\) times the constant column. Trace against \(M_{1/\mu}\).
Only directions of weight \(j+1\) survive among the base
variations, and \(C_b(a,-)\) then lowers weight. Thus
\begin{equation}\label{first:extra}
 -b_*-\Tr(g\ell e_a[0])=B(a,u;g)-B(a,\mu;g\ell).
\end{equation}
This is impossible if \(u\in xE\), by \eqref{first:traces}
and nilpotence. It is also impossible if \(B(a,E;E)=0\)
and \(F_{j-d-1}\subset\C[x]\). Indeed
\eqref{first:sum} gives \(\Tr(g\ell)=0\), and the nonconstant
part of \(e_a[0]\) is nilpotent.

\proofheading{An extra generator}
We will use the implication
\begin{equation}\label{first:series}
 eE\cap F_{w-1}=0\quad\Longrightarrow\quad
             e\mathcal Z=e(1-X/(\gamma g))^{-1}.
\end{equation}
Expand the power \(A^{n+1}\) of the actual lift of \(x\) in
the relative basis at second polarization one. Apply \(\nabla\)
and close the base. Only the coefficient derivatives remain,
of second weight at most \(w+k-i-1<w\) in each positive first
weight \(i\ge k\). By \eqref{lp:leib} the result is
\((n+1)e\nabla A\), since \(K_{x^a,x}=0\).
Thus all positive columns vanish, giving \eqref{first:series}
by \eqref{first:row}.

If \(X\) does not generate \(U\), let \(j\) be the first weight
with an extra generator, possibly \(j=k\). It is intermediate
by duality. First take \(j\le w\). Multiplication by \(X\)
is injective below \(j\), so by duality and lifting symbols
\(E=F_{M-j}+xE\). Choose an extra actual row \(a\) of weight \(j\)
and let \(y\in S_j\) be its leading component. Then
\(a-y\in\C[x]\). The image of \(K_{x,y}\) is stable under \(N\)
and lies in \(F_{j-d}\subset\C[x]\). If nonzero it contains \(e\),
which is impossible. Thus \(K_{x,y}=0\).

Again put \(T_z=K_{y,z}\). These operators commute with \(N\)
and are nilpotent. Indeed write \(z=z_0+xz_1\),
\(z_0\in F_{M-j}\). Then \(T_z=T_{z_0}+NT_{z_1}\).
The first term strictly lowers weight by \eqref{q:eq:kweight}
and gives the action on each \(x^iE/x^{i+1}E\).
In \(T_y\), projecting one leg modulo \(\C[x]\) leaves only
powers of weight below \(j\) on the other leg. Since \(x\)
acts equally on the two legs, the highest such power cannot
occur, as it can still be multiplied by \(x\). Thus both legs
lie in \(\C[x]\), and equating the two actions gives
\[
              T_y=P(N)\sum_{i=0}^n x^i\otimes x^{n-i}.
\]
If \(P(0)=0\), our word trace argument gives \(B(y,E;E)=0\),
hence \(B(a,E;E)=0\). This contradicts \eqref{first:extra}
for a column dual to \([a]\) modulo pure powers.

Suppose \(P(0)\ne0\). On \(R=(0:e)/xE\) all \(T_z\)
are defined, and \(T_y=0\) since
\(T_y z\equiv P(0)\tau(ez)\bmod xE\).
Thus \([M_y,T_z]=[M_z,T_y]=0\) on \(R\). Taking traces there in
\[
                 T_{yz}=M_yT_z+T_yM_z-M_{T_y z}
\]
gives \(P(0)\tau(ez)\dim R=0\). Hence \((0:e)=xE\).
On \(E/xE\) the functional \(\lambda(z)=\tau(ez)\)
now gives a perfect pairing and \(T_y=P(0)\,1\otimes1\).
Let \(r\) be the first index with \(\lambda(y^r)\ne0\).
Indeed as long as the preceding moments vanish, the displayed
recursion gives \(T_{y^s}=P(0)\sum_{i=0}^{s-1}y^i\otimes y^{s-1-i}\).
If all moments vanished, the first dependence among the powers
would give a new independent tensor on the right. At \(s=r+1\)
subtract \(P(0)\lambda(y^r)\id\) from the sum. Its zero trace
gives \(\dim(E/xE)=r+1\), and \(1,\ldots,y^r\) are independent
by the moments. So \(x,y\) generate \(E\), whence \(K_{x,E}=0\)
by \eqref{q:eq:assoc}. In particular \(G(ez)=wez+eGz\), giving
the hypothesis of \eqref{first:series}. It follows that
\(u\in(0:e)=xE\), again contradicting \eqref{first:extra}.

If \(j>w\), multiplication by \(X\) is injective below \(w\),
so \eqref{first:series} holds since \(xe=0\).
Every intermediate symbol of \(eE\) is a pure power by contracting
that series times \(\mu\) against \(\tau(v\,\cdot)\) and using
\eqref{q:eq:moments}. It is killed by \(X\), hence proportional to
\(X^n\). Thus \(X^n U_i=0\) for \(0<i<M-w\). Pairing with
\(X^n\) in \(U\) gives a nonzero functional \(\pi\) of weight
\(M-w\) killing products and pure powers. By generation it is
nonzero on some actual row.
Normalize the row to value one. Now \(u\in F_w=\C[x]\)
and \(eu=0\) by \eqref{first:series}, so \(u\in xE\).
This contradicts \eqref{first:extra} in weight \(M-w\).

\proofheading{The last two powers}
We have \(U=\C[X]/X^{n+1}\), \(M=nk\), \(n\ge2\),
\(E=\C[x]/x^{n+1}\) and \(K=0\).
At its unique character \(\chi\), \eqref{first:sum} gives
\(\chi(\mathcal Z)=(1-X/\beta)^{-1}\) with
\(\beta=\gamma\chi(g)\ne0\). By the logarithm criterion~\ref{sphere:log} every power
surviving in \(W\) is detected. For \(d=1\) the ordinary
relation weights are \(nk,(n+1)k\). By Lemma~\ref{primitive:axislemma}
one equals \(a((n-1)k+1)+ik\) with \(a\ge1,\ 0\le i\le n-1\).
Thus \(k\mid a\) and \((n-1)k\le n\), forcing \(n=k=2\)
against \(p\ge8\). For \(d\ge2\), detection in weight \(M\)
requires \(U_{d-2}\ne0\) by Proposition~\ref{q:axisparameter}
since \(I<2(M+1)\). As \(d<k\), this leaves \(d=2,\ k\ge3\).

Take the two square-zero directions \(s,t\) of \(X^n,X^{n-1}\)
together, with \(|s|=I=M+1,\ |t|=M-k+1\), over
\(\Lambda=\C[s,t]/(s,t)^2\). Set \(h=0\). Differentiate
over the full base before restricting. Use actual powers of
the first row as bases at both marks, writing \(A\) at the
second polarization one and \(X\) at the first polarization zero.
Before restriction write
\[
        A^{n+1}=\sum_{i=0}^n r_i A^i,\qquad
        q_B=\sum_{i=0}^n b_i A^i ,
        \quad \wt r_i\le(n+1-i)k,\quad \wt b_i\le I-ik.
\]
The proof of \eqref{first:series} gives zero positive columns
of \(\sum_i(\delta r_i)|_0 x^i\). Thus \(r_i|_\Lambda=0\)
for all \(i\), and taking the constant in \(A\) is a character
\(\chi_\Lambda\).

Also \(\mathfrak G A=kA\) on these axes since the difference has
weight below \(k\) and zero closed value. By the relative bound
of Theorem~\ref{q:relativekernel}, the only possible term of
\(\mathcal P(A,A,v)\) is \(ct\,\tau(v)\) when \(n=2\).
Then expand \(\mathfrak G(A^3)=0\) by \eqref{short:relative}
and the cocycle rule. This gives
\[
       0=ct\big(2A\tau(q_B)+\tau(Aq_B)-q_B\tau(A)\big).
\]
The coefficient of \(tA\) gives \(c=0\) since \(\tau(q)\ne0\).
Thus \(\mathcal P=0\) by the cocycle rule, and \(\mathfrak G\)
is the weight derivation.

Apply \(\nabla\) to the first expansion and take the coefficient
of \(A^n\). Then \((n+1)\chi_\Lambda(\nabla A)=\delta r_n\),
of weight at most \(k-1\), hence constant with value
\(-(n+1)\beta\). The error coefficient in \eqref{short:relrow}
likewise remains \(-\gamma\). Therefore, putting
\(\mathcal B=\chi_\Lambda(q_B)=q_0+b_s s+b_t t\), we have
\[
      P=\chi_\Lambda(\Pi)=\frac{\gamma\mathcal B}{\beta-X},
      \qquad b_s s+b_t tX/\beta=0 .
\]
The last equality reads weight \(I\), since \(P\) has weight
at most \(M\) and \(k\nmid I\). Here the first parameter has
been set to zero. Before doing so \(s,tX\) are independent,
and the parameter is \(b_s s+\nu tX\), with both coefficients
nonzero. Indeed \(2|t|>I\), so the nonzero parameter term in
the proof of Proposition~\ref{q:axisparameter} on either axis
must be linear. The coefficient of \(s\) is unchanged on
setting the polarization to zero by homogeneity. Hence
\(s\ne0\) in the quotient.

Finally apply \(\nabla\) to the parameter expansion and take
the constant in \(A\). By \eqref{lp:dq} and
\(\chi_\Lambda(\mathfrak G\Pi)=D_0P\), this yields
\[
 (1-M)\mathcal B+D_0\mathcal B+k\mathcal B X/(\beta-X)
      =\chi_\Lambda(\nabla q_B)=\delta b_0-\beta b_1 .
\]
The right side has weight at most \(I-1\). In weight \(I\) we
obtain \(2b_s s+k b_t tX/\beta=0\), impossible since \(k>2\).

\proofheading{Dimension of the first layer}
We have excluded every nonzero \(x\in S=S_k\) with \(K_{x,x}=0\).
Suppose \(\dim S>1\). Write \(K_{x,y}=1\odot u_{xy}\) with
\(u_{xy}\in F_{2k-d}\) by \eqref{q:eq:kweight}. Then
\begin{equation}\label{detected:wedge}
 1\wedge(u_{xy}z)+u_{xy}\wedge z
            =1\wedge(u_{xz}y)+u_{xz}\wedge y .
\end{equation}
Indeed this is \eqref{q:eq:assoc}. Reduce modulo the unit on
both legs for independent \(y,z\). Thus \(u_{xy}=c_{xy}+T_x y\)
with \(c_{xy}\) scalar, and \(T_x\) preserves every plane in \(S\)
with trace zero there. If \(T_x=0\), \eqref{detected:wedge}
gives \(c_{xy}=0\) for all \(y\), forcing \(x=0\). Hence
\(d\le k,\ \dim S=2\), since in larger dimension each \(T_x\)
would preserve every line and so be scalar.

For \(M=2k\) the support is \(0,k,2k\). If \(d=1\), then \(k\ge3\)
and no \((b-1)k+b,\ b\ge1\), occurs. Otherwise
\((2-a)k+d-1-a\) can occur only for \(d=2,a=1\) or \(d=3,a=2\).
For \(d=2\) only \(b=1\) gives a weight \((b-1)(k+1)\).
Thus Proposition~\ref{q:axisparameter} gives \(\dim D_k\le1\).

For \(M>2k\) take \(x\ne0\). The nonzero binary quadratic
\(f=(T_xy)z-(T_xz)y\) has product in \(F_k\) by
\eqref{detected:wedge}. Apply \(K_{v,-}\) to that product
for \(v\in S\) and reduce both legs modulo the unit. The weight
bound and \eqref{q:eq:assoc} give
\((T_v\otimes1+1\otimes T_v)f=0\), since \(K(v,S,S)=0\).
The infinitesimal stabilizer of \(f\) in \(\mathfrak{sl}_2\)
is a line, as seen on \(y^2\) and \(yz\). This contradicts
injectivity of \(v\mapsto T_v\).
\end{proof}
\subsection{Differentiating a coefficient which vanishes}

Let \(Z=L\circ s/\mathbf q\) with first mark in \(W\), using
Lemma~\ref{q:coincident} and restoring the Laurent parameter
by homogeneity. Bars denote the closed value at \(L=1\), so
\(\bar Z=\mathcal Y\). For an actual row with ordinary class
\(A\) and image \(T\in E\), differentiate along \(\mathbf q^{-1}A\).
Set
\[
 \mathcal D V=\overline{\dot V}-
       q^{-1}\big(R(A\bar V_{\rm hom})-T R(\bar V_{\rm hom})\big),
\]
where \(\bar V_{\rm hom}\) denotes the homogeneous closed input
before setting \(L=1\). Since \(R(A)=0\), \eqref{q:eq:relsym}
makes this the first variation for
\begin{equation}\label{vert:plane}
 b\circ_\epsilon b'=bb'-\epsilon\sK_T(b,b'),\qquad
 \mathcal D Z=(T-[T])\mathcal Y/q+ e_T.
\end{equation}
Indeed \(R(Z|_0)=0\) by weight and
\(\dot Z=(C_A(L,s)+L\star Y_s(A))/\mathbf q^2\)
at the origin. Using \eqref{q:eq:divide} gives
\(\mathcal D Z=\Psi(T)/q\) by the calculation of \eqref{first:row}.

In particular, if \(F_{|T|-d-1}\subseteq\C\,1\), the error
\(e_T\) is a scalar in the constant column, denoted by \(c_T\).
It is zero when \(|T|\le d\).

For a tensor \(K_{a,b}\) let \(m(K_{a,b})\) denote the product
of its legs. Put
\[
 \mathfrak N=\{v\in\sqrt{(0)}:
                 v\,m(K_{a,b})=0\text{ for all }a,b\in E\}.
\]
Here \(0\) denotes the zero ideal of \(E\).
\begin{lemma}\label{moving:actual}
If a homogeneous expression \(V\) belongs to the ideal of
coefficients of \(\log_\circ(Z/Z[0])\) paired in first weight
\(i>0\) against functionals killing \(D_i\), then
\(\bar V=0\) and \(\mathcal D V\in\mathfrak N\).
\end{lemma}
\begin{proof}
The closed value is zero by Proposition~\ref{sphere:log},
so the correction in \(\mathcal D\) vanishes. At
\(\mathbf q=1\), \(V\) is formally nilpotent by
Theorem~\ref{q:omitted}. In the big product the traces
\[
 \tr M_{wV},\qquad \tr\big(M_{wV}C^{\rm big}_a(b,-)\big)
\]
vanish for every \(w,a,b\). Indeed triangularize all
multiplication operators over a finite splitting field.
The derivative of \(M_b\) is then triangular up to a commutator
with \(M_b\), by differentiating the change of basis. The
commutator pairs to zero with \(M_{wV}\) by cyclicity, and
this multiplier is strictly upper triangular. Differentiate
at the origin. Only the derivative of \(V\) contributes.

To descend these identities write
\(Q=\bigoplus_{i=0}^{I-1}L^i E\) and take \(a,b\) in degree
zero modulo \(I\). An arbitrary multiplier \(w\) adjusts the
degree of the derivative to zero for the first trace and one
for the second. On \(cE\), \(c=L^i\), linearized associativity gives
\[
 c^{-1}LC_a(b,cz)=C^0(a,b,z)+[c^{-1}LC_a(c,-),M_b]z
                    \qquad(z\in E).
\]
Thus the second trace is \(I\) times the trace against
\(C^0(a,b,-)\) in \(E\), and the first gives nilpotence in
\(E\) by the ordinary trace pairing. Coboundaries pair to zero
with nilpotent multipliers since
\(\partial A(b,-)=M_{A(b)}+[M_b,A]\). By
\eqref{q:eq:kq}, the second vanishing therefore holds for
\(K_{a,b}\). This is the assertion by
\(\tr(M_uK_{a,b})=\tau(u\,m(K_{a,b}))\)
and arbitrary multipliers.
\end{proof}
\section{Two Lefschetz strings}\label{sp:two}

Suppose \(U\) has no weight strictly between \(0\) and \(M\).
Then \(W\ne\Q\) by Lemma~\ref{direct:string}, so \(d\ge2\)
and \(W=U=\Q[X]/X^2\) with \(k=|X|=M\).
The case \(d=2\) is covered by Lemma~\ref{minimal:middle}.
Since \(D_k=W_k\), \eqref{primitive:linebound} and
Corollary~\ref{direct:full-end} leave \(2<d<2k\).
Proposition~\ref{q:axisparameter} requires
\(k+d-1-a(k+1)\in\{0,k\}\) for some \(a\ge1\), so
\(d=k+2\) or \(k+3\).
We compare the discriminant predicted by the two markings with
the integral intersection pairing on a middle cohomology group.

Take an actual lift \(T\) of \(X\) translated so \(GT=kT\).
Since \(G^*=k-G\) and \(\tau(T)\ne0\), \(T^2=\lambda\) is
scalar. In the notation of \eqref{q:eq:moments} set
\[
 \gamma=1/\tau(T),\quad t=\tau(q),\quad Q=q/(\gamma t)=T+u,
 \qquad Y=\mathcal Y/\gamma=T+c+X .
\]
Here \(t\ne0\) by Proposition~\ref{q:signs}. Let \(g_i,Q_i\)
be the changes of \(T^2-\lambda\) as a monic relation and of
\(Q\) in the power basis along the polarization and the axis
of \(X\), for \(i=0,1\), keeping the scaling fixed.
In particular \(g_1\) is scalar. Write
\(H=\gamma t K(T,T,T)\). As \(2k-d<k\), the tensor
\(K_{T,T}\) is proportional to \(1\otimes1\). Its relative
version and \(\mathfrak G T\) are unchanged on the second
axis by weight. Thus \eqref{short:relative} on
\(T^2=\lambda-\epsilon g_1\) gives
\[
 H(1+\epsilon Q_1')=2k\lambda-(k-1)\epsilon g_1 .
\]
Indeed the Euler operator acts on \(\epsilon\) with weight
\(k+1\). Equations \eqref{lp:leib}--\eqref{short:relrow}
give \(\nabla T=T-X\) on closing the base and hence
\[
\begin{aligned}
 HQ&=(g_0+g_1X+2T(T-X))Y,\\
 (Q_0+Q_1X)Y&=Q\big(kT+(1-k)Y+kX\big)-(T-X)Y .
\end{aligned}
\]
Eliminating \(g_0,Q_0\) by the two columns gives
\[
 (k-1)\lambda=c^2-cg_1,\qquad
 2k\lambda u=4c\lambda-g_1(\lambda+c^2),\qquad
 (Q_1-1)(T+c)^2=kc(T+u).
\]
If \(\lambda=0\), then \(g_1=c=0\), contradicting
invertibility of \(T+c\). Thus \(c\lambda\ne0\).
The last identity gives
\(Q_1'=kc(\lambda+c^2-2cu)/(\lambda-c^2)^2=c/\lambda\).
Substituting in the first variation yields
\[
 \frac{c^2}{\lambda}=\frac{(k-1)^2}{3k-1},\qquad
 u^2-\lambda=
 \left(\frac{c(k^2-5k+2)}{k(k-1)(3k-1)}\right)^2(k^2-3k+1).
\]

Set \(a=\lfloor p/2\rfloor\). For \(p\) even take \(F\), and
for \(p\) odd take a smooth general section \(F_1\). It has
no new middle class by \eqref{new:moment}, since \(x=\pm k\)
on the two starts and \(d>1\). Let \(A\) be the ordinary
weight-\(k\) representative of \(T\). As \(2k<I\),
the middle pairing in the rational basis
\(L^a,L^{a-k}A\), restricted to the section if needed, is
\[
       \left(\int_F L^p\right)
       \begin{pmatrix}1&-u\\-u&\lambda\end{pmatrix}.
\]
Indeed the ordinary leading coordinate kills \(q\) by
Proposition~\ref{q:signs}. The integral pairing modulo torsion
is unimodular. Hence the absolute value of this determinant
must be a rational square. For \(k\ge4\),
\(k^2-3k+1\) lies strictly between \((k-2)^2\) and \((k-1)^2\),
a contradiction. Thus \(k=3,\ d=5\), giving \(p=9,\ I=7\).

\divisionbreak
\division{Powers and products of primitive classes}
\section{The shape of the primitive quotient}\label{detected:section}
Write \(S=S_k\) for the first positive eigenspace of \(G\).
If \(U\) is generated by \(S\) it is a truncated polynomial
ring by Proposition~\ref{detected:first}. Otherwise the four-point
tensor determines the weight and the products of a second generator.

Assume \(K_{S,S}\ne0\) and \(U\) is not generated by its first
positive layer. By Proposition~\ref{detected:first} and
\eqref{q:eq:kweight},
\(S=\C x,\ K_{x,x}=1\odot u,\ 0\ne u\in F_{2k-d}\).
Write \(X=[x]\). For \(d\ge k\) only the first case below can occur.

For a polynomial \(f\) put
\(\Delta f=(f(T)-f(T'))/(T-T')\), evaluated after division
at \(x\otimes1,1\otimes x\).
\proofheading{The middle generator}
Suppose $u=ax+b$. There is a first $n$ with $\tau(x^n)\ne0$.
Otherwise \eqref{q:eq:assoc} gives
$K_{x,f(x)}=(1\odot u)\Delta f$ for every polynomial. For the
minimal polynomial the right side is $2(u\otimes1)\Delta f$,
nonzero since $\Delta f$ has invertible antitriangular coefficient
matrix on the powers. The formula still holds on powers of exponent
$r<n$. Using $G(xv)=kxv+xGv-K_{x,v}(q)$ gives triangular action
on the powers through $n$ with diagonal $rk$. Thus $M=nk$,
and $V=\langle1,x,\ldots,x^n\rangle$ is nondegenerate.
Take an eigenvector $y$ of lowest weight $h$ in $V^\perp$,
which is nonzero by the generator hypothesis. Then $k<h\le M/2$.
The weight bound gives $K_{x,y}=1\odot v+P$ with $P$ a tensor of
positive powers of weights at most $h-d$ in each leg.
By $[K_{x,y},M_x]=[K_{x,x},M_y]$,
\(1\wedge xv+v\wedge x+[P,M_x]=1\wedge uy+u\wedge y\).
Projecting modulo scalars gives $v=-ay+v_0$ with $v_0\in V$.
Since $h+k-d<M$, $xv_0\in V$. The remaining terms give
$(ax+b)y\in V$, so $a\ne0$. Put $\xi=-b/a$, $t=x-\xi$.
Then $ty$ pairs to zero with $1,\ldots,x^{n-1}$ and hence is
a scalar $p_0$. The tensor $-a\,1\odot y$ has the required
commutator, and the difference in $V\otimes V$ is zero since its
total weight is $<M$ and multiplication by $T-T'$ on those
polynomials is injective.
Project
$\xi K_{y,y}=M_x K_{y,y}+K_{y,x}M_y-M_{K(y,x,y)}$
on both legs to $V^\perp$. The first tensor drops out because it
has a leg below $h$ which remains in $V$ after multiplication
by $x$. Thus $y\otimes y=\tau(y^2)\id_{V^\perp}$ under the pairing.
This forces $2h=M$, $\dim V^\perp=1$. Rescale $y$ to obtain
\begin{equation}\label{detected:central}
 U=\C[X,Y]/(XY,Y^2-X^n),\quad M=nk=2h,\quad
 K_{t,t}=a\,1\odot t,\quad K_{t,y}=-a\,1\odot y .
\end{equation}
Moreover $d\le k$, $k\xi=-a\tau(q)$ and
$(h+k)p_0=-a\tau(qy)$ by \eqref{q:eq:kq}.

\proofheading{A second generator below $2k$}
Suppose $u\notin F_k$. Let $h$ be the second positive weight,
$k<h\le2k-d$. For a lift $z$ of this weight,
$K_{x,z}=1\odot v+c\,x\otimes x$ by the weight bound.
The analogue of \eqref{detected:wedge} gives
\(1\wedge uz+u\wedge z=1\wedge vx+v\wedge x+c\,x\wedge x^2\).
Project both factors modulo $F_k$. Thus $U_h$ is a line and
$y=u$ has weight $h$. Setting $z=y$ gives
$v=a/2+bx+cx^2$ and
\begin{equation}\label{detected:plane}
 y^2=f(x)=cx^3+bx^2+ax+e_0,\qquad K_{x,y}=\Delta f,\qquad
 Gy=hy+sx+t_0 .
\end{equation}
In particular \(Y\in D_h\) by Proposition~\ref{sphere:gen}.
Order $x^r,x^ry$ by their distinct formal weights. Some moment is
nonzero. Otherwise the minimal polynomial $P$ of $x$ gives
$(1\odot y)\Delta P=0$. Project the first leg modulo $\C[x]$ and
use the full rank of $\Delta P$ to get $y\in\C[x]$, then $y=0$.
Through the first nonzero moment $G$ acts triangularly with the
formal weights on the diagonal. Indeed omission of multiplication
corrections in \eqref{q:eq:assoc} gives
\[
 B_r=K_{x,x^r}=(1\odot y)\Delta T^r,\qquad
 K_{x,x^ry}=M_yB_r+(\Delta f)M_{x^r}.
\]
For $G(x^{r+1})$ the corrections have moment weights at most
$(r-1)k+h<(r+1)k$, and for $G(x^{r+1}y)$ the extra correction
$-M_{(\Delta f)(x^r)}$ uses powers through $(r+2)k<(r+1)k+h$.
The first legs in the latter formula reduce by $y^2=f(x)$ to
powers through $r+2$ and mixed terms through $x^{r-1}y$.
This proves triangularity. Thus the first nonzero moment has
weight $M$, and every monomial of formal weight at most $M$ with
zero symbol is in the span of its predecessors, by diagonalizing
modulo that span.

If \(M=nk+h\), then \(n\ge1\). In this case
\(X^nY\ne0\) and all powers and mixed monomials through exponent
\(n\) have independent symbols. There is no weight
$(n+1)k$ by duality with $h-k$. Express $x^{n+1}$ by earlier
terms. Computing $K_{x,x^{n+1}}$ from these terms
gives a tensor on their span together with $x^ny$, whereas direct
recursion gives $(1\odot y)\Delta T^{n+1}-\tau(x^ny)\id$.
Full rank therefore gives
\begin{equation}\label{detected:rectangle}
 U=\C[X,Y]/(X^{n+1},Y^2-\kappa X^3),\qquad M=nk+h ,
\end{equation}
with \(\kappa=0\) unless \(2h=3k\) and \(n\ge3\).

If $M=nk$, let $r$ be least with $X^rY=0$. Then $r\le n-2$
by the gap at $2k-h$. Express $x^ry$ by earlier terms and project
both legs of $K_{x,x^ry}$ modulo the span of $1,\ldots,x^n$.
Direct recursion contributes
$\sum_{i+j=r-1}x^iy\otimes x^jy$, independent of all lower sums.
The only possible correction is $-M_{(\Delta f)(x^r)}$, forcing
$r=n-2$, $c\ne0$. This correction is $-c\tau(x^n)\id$, hence
the powers and the $x^iy$ through $i=n-3$ span by full rank.
Duality at $3k-h$ now forces $2h=3k$.
If $n\ge5$, write $K_{y,y}=1\odot v+b_1 x\otimes x+b_2 x\odot y$
and let $l$ be the coefficient of $xy$ in $v$. Comparing
$x^2\wedge y,x\wedge xy,1\wedge x^2y$ in
$[K_{y,y},M_x]=[K_{y,x},M_y]$ gives
$-b_2=c$, $-l+b_2=c$, $l=c$, impossible. Therefore
\begin{equation}\label{detected:short}
 U=\C[X,Y]/(X^{n-2}Y,Y^2-cX^3),\quad
 n=3,4,\quad (k,h)=(2t,3t),\quad 1\le d\le t .
\end{equation}

For these presentations we use Propositions~\ref{q:axisrank}
and~\ref{q:axisparameter}, adding the parameter relation of
weight \(I\) to the two displayed relation weights.

\proofheading{The remaining mixed products}
For \eqref{detected:rectangle} with $n\ge2$ write
$K_{y,y}=1\odot p+x\odot r$, $r=p_1x+p_2x^2+v y$ by weight.
In the commutator with $M_x$ the equation is
\[
 1\wedge xp+p\wedge x+x\wedge xr+r\wedge x^2
 =c(1\wedge x^2y+x^2\wedge y+x\wedge xy)
       +b(1\wedge xy+x\wedge y)+a\,1\wedge y.
\]
The two positive legs and then the scalar leg give
\begin{align}
 v&=-c,\qquad p=-by-2cxy+2p_1x^2+p_2x^3+p_0x+p_{00},\notag\\
 f'(x)y&=p_2x^4+2p_1x^3+p_0x^2+2p_{00}x+c_0 .\label{detected:poly}
\end{align}
For $n\ge4$, or $n=3$
and $p_2=0$, independence forces
$a=b=c=0$ and $K_{yy}=K_{xy}=0$. Then
$G(y^2)=2yG(y)$ forces $e_0=s=t_0=0$. Thus
\begin{equation}\label{detected:zero}
                     y^2=0,\qquad Gy=hy,\qquad K_{y,E}=0 .
\end{equation}
For $n=3,p_2\ne0$, $2h\ge3k+d$ and
$(4k-G)x^4=\sum_{r=1}^3 x^{3-r}B_r(q)$ has $x^2y$ coefficient
$3\tau(q)$, one contribution from each $x^{r-1}y\otimes1$.
Comparing this term in \eqref{detected:poly} and $x^3$ in
$(2h-G)y^2=K_{yy}(q)-2y(sx+t_0)$ gives
$p_2\tau(q)=(2k-h)c=(2h-3k)c$. Since $\tau(q)\ne0$, $h=5k/3$.

For $n=2$ write $x^3=A_1xy+B_1x^2+C_1y+D_1x+E_1$.
The same leading comparison gives $(2k-h)A_1=2\tau(q)\ne0$.
Now \eqref{detected:poly} at $x^2y$ gives $p_2 A_1=3c$.
If $c\ne0$ this requires $2h\ge3k+d$. Otherwise
$p_1 A_1=b$ by the $xy$ coefficient, and the $x^2$ coefficient
of the defect of $y^2$ gives $2(h-k)b=(2k-h)b$.
Thus either $3h=4k$, or
$b=0$, when the $y,x^2,x$ coefficients of \eqref{detected:poly}
give $a=p_0=p_{00}=0$ and \eqref{detected:zero} holds again.
\section{A single primitive generator}\label{powers:common}

Assume \(p\ge8\) and
\[
 U=\Q[X]/X^N,\qquad |X|=k\ge2,\qquad N=m+1,\qquad
 M=km,\quad m\ge2,\quad I=M+d-1 .
\]
By Proposition~\ref{lp:main} we have \(D_k=U_k\) and
\(K_{T,T}\ne0\) for a lift of \(X\), so \(d\le2k\).
Call \(X^i\) detected if \(D_{ki}\ne0\), for \(1\le i\le m'=m-[d=1]\).
In difference one,
\begin{equation}\label{vp:axis}
                  D_{ki}\ne0\quad\Longrightarrow\quad ki\le m .
\end{equation}
Indeed Lemma~\ref{primitive:axislemma} writes \(km\) or \(kN\)
as \(a(ki+1)+kj\) with \(a\ge1,\ 0\le j\le i\), so \(k\mid a\).
Thus \(m=2,\ d=1\) is excluded by \(p\ge8\).

\subsection{Two variations in the power basis}
Choose an actual lift \(T\), translatable by \(D(H^{k+1})\).
By Propositions~\ref{q:filtration} and~\ref{q:signs},
\eqref{q:eq:moments} and \eqref{q:eq:kweight}, we can write
\[
 \begin{gathered}
 E=\Q[T]/g,\qquad \tau=\mathfrak t=\gamma^{-1}[T^m],\qquad
 q=\gamma t Q,\qquad t=\tau(q)\ne0,\\
 y=\mathcal Y/\gamma=\sum_{i=0}^{m'} y_i X^i,\qquad
 y_i=T^{m-i}+\cdots,\qquad \ell_i=[X^i]\log(y/y_0),\\
 K_{T,T}=1\odot u,\qquad v=tu=\alpha T+\nu,\qquad H=2v .
 \end{gathered}
\]
Here \(g,Q\) are coprime monic polynomials of degrees \(N,m\),
\(y_0\) is a unit and coordinates are read after monic reduction.
Differentiate polynomial representatives before reduction.
We work over the rationals, extending scalars as needed,
and allow multiple roots.

\proofheading{A divided difference}
Let \(B_f(C)\) vary \(f(T)\) under the multiplication cocycle
\(C\) with \(T\) fixed. Use actual powers as coordinates.
For \(\deg f\le N,\ \deg z\le m\), put
\(\Delta f=(f(T)-f(Z))/(T-Z)\). Then
\[
 B_f(\mathscr K_z)=
 \tau_Z\big((u(T)+u(Z))z(Z)\partial_T\Delta f\big)
                                    -u'([T^N]f)z/\gamma .
\]
Indeed induction by \eqref{q:eq:assoc} gives \(K_{T,T^i}(z)\) for \(i\le m\)
by using \(\Delta(T^i)\) in place of the derivative and
\([i=m]\) in place of \([T^N]f\). Sum with multipliers
\(([T^j]f) T^{j-1-i}\) for \(1\le i<j\). Thus
\begin{equation}\label{vp:mono}
 \begin{aligned}
 \gamma B_g(\mathscr K_z)&=2u z'-u'([T^m]z)g',\\
 \gamma(B_f(\mathscr K_z)-B_z(\mathscr K_f))
                         &=u'\big(([T^m]f)z'-([T^m]z)f'\big)\qquad(\deg f\le m).
 \end{aligned}
\end{equation}
For the first use \(\gamma\tau_Z(z(Z)\Delta g)=z(T)\) and
\(uz\bmod g=uz-u'([T^m]z)g\). For the second the coefficient at
the highest possible \(Z\)-power \(m-1\) of
\(z(Z)\Delta f-f(Z)\Delta z\) is \(([T^m]f)z(T)-([T^m]z) f(T)\).

\proofheading{The first missing powers}
Set \(\rho=\alpha+t c_T\) with \(c_T\) from \eqref{vert:plane}.
In that formula \(\mathcal DT=0\), since \(2k-1<I\).
Passing to powers of \(T\) adds
\(B_{y_i}(\sK_T)=u'[i=0]/\gamma\) to the column variation.
Thus \eqref{vp:mono} gives
\[
       \gamma t\,\dot g=H,\qquad
       \gamma t\,\dot y=(T-X)y/Q+\rho .
\]
For a homogeneous expression \(C\) in the columns belonging to the
ideal of omitted logarithms we have \(C=0\bmod g\) by the logarithm criterion~\ref{sphere:log}, and
\begin{equation}\label{vp:inf}
                 v\big(\gamma t\,\dot C-H C/g\big)=0\bmod g .
\end{equation}
Indeed reduction by the varying relation subtracts
\(\dot g\,C/g\). Apply Lemma~\ref{moving:actual}, since
multiplication of the two legs of \(K_{T,T}\) gives \(2u\).
Denominators \(y_0\) are allowed here.

If the square and cube both occur and are missed, take
\(C=3y_1y_3-2y_2^2\). Both \(C\) and
\(q\dot C=2TC+y_1y_2-3y_0y_3\) lie in the ideal.
Then \(g\mid vH C/g\), impossible by degree and the leading term.
If the square is missed put \(U_0=y_0,\ V=y_1,\ W_2=y_2\).
For \(P=2U_0W_2-V^2\), write \(P=g\Phi\). Since
\(\gamma t\,\dot P=2TP/Q+2\rho W_2\), \eqref{vp:inf}
gives \(v\Phi=\rho W_2\) by degree. Thus a missed square requires
\begin{equation}\label{vp:square}
 m\ge3,\qquad \alpha=\rho\ne0,\qquad
            W_2=(v/\rho)\Phi .
\end{equation}

\subsection{The first further detection}
Let \(s>1\) be the least further detected exponent, whenever
it exists. Compare its actual row with its polynomial
\(f=T^s+\cdots\) on the closed fibre. Equations
\eqref{detected:flag} and \eqref{detected:variation} give
\begin{equation}\label{vp:flag}
 \begin{gathered}
 Dy=QK+gR_*\bmod X^{m'+1},\qquad D=X^s+AX+B,\\
 A\sim-sT^{s-1},\qquad B\sim(s-1)T^s,\qquad
             \deg K_j,\ \deg [X^j]R_*\le s-1-j .
 \end{gathered}
\end{equation}
Here \(K_j=[X^j]K\) and \(\sim\) gives the leading term.
Indeed the left bracket is
\(f'(T)(T-X)-f+X^s-\sum B_f(C_j)X^j\), with product variation
\(C_j\) on axis \(j\). The variation has weight at most
\(ks-kj-1\), and the right bracket at most \(ks-kj-d\).
Thus \(y_{j-s}+Ay_{j-1}+By_j=0\) exactly for \(j\ge s\).

\begin{corollary}\label{pow:scalar}
If \(d\ge k\) and \(v\) is constant, all powers are detected.
\end{corollary}
\begin{proof}
Here \(c_T=\rho=0\) by \eqref{first:row}, so \(s=2\) by
\eqref{vp:square}. Then \(K\) is constant, since
\(K_{T,T}\) has scalar legs and the row errors have weight
at most \(2k-d-1<k\). As \(B y_0=QK\bmod g\) and \(B\)
is monic quadratic, \(K\ne0\) and \(B\) is a unit.
Logarithmic differentiation of \(Dy=B y_0\) gives
\(iB^i\ell_i=H_i\) with \(H_0=2,\ H_1=-A\) and
\(H_i=-AH_{i-1}-BH_{i-2}\). Their leading terms \(2T^i\)
for \(i\le m\) exclude any omission by \ref{sphere:log}.
\end{proof}

For \(k<d\le2k\) the weight bound makes \(v\) constant.
Detection at \(M\) requires
\(U_{d-2}\ne0\) by Proposition~\ref{q:axisparameter},
hence \(d=k+2\). For \(j=\lfloor m/2\rfloor\),
Lemma~\ref{primitive:axislemma} writes \(kN\) or \(kN+1\)
as \(a(kj+1)+ik\), \(0\le i\le j\), with \(a\ge1\).
Since \(2j<N\), \(a=1\) is impossible and \(a\ge k\)
by congruence. Thus \(kj\le m\), leaving \(k=2\) or
\((k,m)=(3,3)\).

\subsection{Variations along the base}
Suppose now \(d\le k\).
Use the axis of \(X^j\) of weight \(kj+1\) at each detection,
including the polarization for \(j=0\). Let \(g_j,Q_j\) now
denote the variations of the monic relation and normalized
parameter in actual powers of \(T\), zero on missing axes.
By \eqref{detected:axis},
\(\deg g_j\le m-j,\ \deg Q_j\le\lfloor(I-kj-1)/k\rfloor\).
Write \(G T=k(T-h_*),\ r=h_*-\alpha/k,\ S=T-r\).
\begin{align}
 HQ'&=kSg'-kNg, \label{vp:ode}\\
 HQ_j'&=kSg_j'-(k(N-j)-1)g_j-2\eta_j Q'
                         \qquad (1\le j\le m'),\label{vp:euler}
\end{align}
where \(\eta_j=0\) for \(j>1\) or \(d=k\), and
\(g_m=0\) for \(2\le d\le k\).

Indeed over the dual numbers of a positive axis write
\(g_\epsilon=g+\epsilon g_j,\ Q_\epsilon=Q+\epsilon Q_j\).
The top row is unchanged by weight. By Theorem~\ref{q:relativekernel}
and Proposition~\ref{q:fourthrelative},
\(\mathfrak GT=k(T-h_*)\) and \(-\mathcal P_{T,T}=1\odot
(u+\epsilon\eta_j/t)\), as the tensor weight is at most \(2k-d\)
and \(kj+1>k\). Hence \eqref{vp:mono} still applies.
Use \(\partial\mathfrak G=-\mathcal P_{q_\epsilon}\) on the relation to obtain
\[
 D_0g_\epsilon+k(T-h_*)g_\epsilon'
     =(H+2\epsilon\eta_j)Q_\epsilon'-\alpha g_\epsilon'
                                                     \pmod{g_\epsilon}.
\]
Subtracting the right side from the left gives \(kN g_\epsilon\)
by degree and monicity.
Use \(D_0\epsilon=(kj+1)\epsilon\). The final axis when present
has \(g_m,Q_m\) constant, giving the assertion.

Set \(\mathcal G=\sum g_j X^j,\ \mathcal Q=\sum Q_j X^j\).
Apply \(\nabla\) to the relation and parameter in the power basis,
then close the base. By \eqref{first:row} and \eqref{lp:leib},
\(\nabla T=T-X+(\rho-\alpha)Q/y\), with correction
\(-q B_f(\mathscr K_y)/y\) to the ordinary rule for \(f(T)\).
Thus \eqref{vp:mono} and \eqref{lp:dq} give modulo \((g,X^{m'+1})\)
\begin{align}
 HQ y_T&=\mathcal G y+g'((T-X)y+\rho Q),\label{vp:row}\\
 \mathcal Q y&=Q\big(k S y_T+(1-M+kX\partial_X)y\big)
                -Q'((T-X)y+\rho Q). \label{vp:parameter}
\end{align}
Indeed the parameter identity before simplification is
\[
 \mathcal Q y=q B_Q(\mathscr K_y)-Q'y\nabla T
                +Q(1-M+G+kX\partial_X)y .
\]
Substitute \(Gy=k(T-h_*)y_T-\gamma t B_y(\mathscr K_Q)\) and use
the second identity of \eqref{vp:mono}.

When \(s\) exists multiply \eqref{vp:row} by \(D/Q\)
and read column \(s\). Since
\[
 H[X^s](D y_T)=[X^s](K\mathcal G)+(\rho-K_{s-1})g'\pmod g ,
\]
we have \(K_{s-1}=\rho\). Indeed the first two terms have degree
at most \(m-1\), since \([X^s](Dy_T)=-A'y_{s-1}-B'y_s\)
has cancelling leading terms.

\begin{lemma}\label{pow:next}
For \(d\le k\) the square is detected unless \(d=1,\ m=3\).
\end{lemma}
\begin{proof}
A missed square outside the exception forces \(m'\ge3\)
and \(s=3\) by the fibre variation. By \eqref{vp:square} put
\(w=v/\rho\), monic linear, so \(W_2=w\Phi,\ V^2=\Phi(2wU_0-g)\).
With \(K=\rho(L+ZX+X^2)\), \eqref{vp:flag} gives
\[
 BU_0=\rho QL,\quad AU_0+BV=\rho QZ,\quad AV+BW_2=\rho Q\pmod g .
\]
Thus \((W_2,g)=1\), since a common root kills \(V\) and then
\(Q\). Eliminating \(A\) gives
\(\rho Q(U_0-ZV+LW_2)=BP\bmod g\), so \(U_0=ZV-LW_2\) by degree and
\[
                  B(V-ZW_2)-ALW_2=Jg,\qquad \deg J\le1 .
\]

If \(m>3\), \(2wU_0-g\) is prime to \(W_2\), since every root
of \(\Phi\) kills \(V,U_0\). Thus \(\Phi=D_*^2\) with
\(D_*\mid U_0,V,W_2\). If \((B,D_*)=1\), the recurrence
\(B y_j=-A y_{j-1}-y_{j-3}\) gives \(D_*\mid y_{m'}\).
This is impossible since \(y_m=1\) for \(d\ge2\), while
\(d=1\) gives \(m\ge6\) by \eqref{vp:axis}, so
\(2\deg D_*=m-3>2\deg y_{m'}\).
Thus \(B,D_*\) have a common root, giving a double zero
of \(J\), so \(J=0\).

Now \(B/A=LW_2/(V-ZW_2)\) is divisible by \(wD_*\) locally
along \(W_2\), since \((V/D_*)^2=2wU_0-g\). The recurrence gives
\[
            U_0=-AW_2-By_3=-AW_2+(B/A)V+(B^2/A)y_4 .
\]
Thus \(W_2=wD_*^2\) divides \(U_0\), so \(W_2\mid ZV\) and
\(wD_*\mid Z\). This is impossible since \(Z\) is monic
linear by leading terms in \(B(V-ZW_2)=ALW_2,\ U_0=ZV-LW_2\).

For \(m=3\), \(g=P,\ w=W_2,\ d\ge2\).
Then \(g_2=g_3=0\) by omission and \eqref{vp:euler}.
Eliminating \(Tg'+g_0\) by the top column of \eqref{vp:row} gives
\[
 HQ=(g_1-g')(V-W_2^2),\qquad HQ V'=(g_1-g')(U_0-W_2V)\pmod g .
\]
Thus \(g\mid v((V-W_2^2)V'-U_0+W_2V)\). The bracket has degree
at most two, so vanishes. At \(W_2=0\) it gives \(U_0=VV'\), hence
\(g'=0\), so \(g=0\) by \eqref{vp:ode}, contrary to \((W_2,g)=1\).
\end{proof}

\subsection{The quadratic relation and its last column}\label{dtwo:two}
For \(s=2\) translate the actual row to make \(A=-2T\), and
take all variations in this basis. Write \(Z=T-X\). Then
\[
 D=Z^2-aT-b,\qquad B=T^2-aT-b,\qquad
 K=K_0+\rho X,\qquad R_*=Z+\beta
\]
by comparing leading terms of the first two columns in \eqref{vp:flag}.
Multiplying \eqref{vp:row} and \eqref{vp:parameter} by \(D/Q\)
eliminates the common bracket beyond column one.
For \(2\le j\le m'\) we get
\begin{equation}\label{vp:rec}
 \begin{aligned}
 K_0g_j+\rho g_{j-1}&=H E_j,\qquad E_j=2y_{j-1}-(2T-a)y_j,\\
 K_0Q_j+\rho Q_{j-1}&=-k\big((aT+2b)y_j+r E_j\big).
 \end{aligned}
\end{equation}
Indeed \([X^j]D y_T=E_j\), while
\([X^j]D X y_X=2Ty_{j-1}-2y_{j-2}\), by differentiating
\eqref{vp:flag}. The identities are exact by degree.

\begin{corollary}\label{powers:consecutive}
For \(d\le k,\ s=2\) no two consecutive powers in \(W\) are missed.
\end{corollary}
\begin{proof}
If the left sides vanish for \(j\), we get \(E_j=a=b=0\).
Hence \(y_i=T^{j-i}y_j\) for \(i\le j\) by the recurrence,
so \(T\) is a unit and \(\ell_j=T^{-j}/j\), impossible for
a missed power by \ref{sphere:log}.
\end{proof}

For \(3\le d\le k\), detection of \(X^i\) requires
\(I-a(ki+1)\) to be a nonnegative multiple of \(k\)
by Proposition~\ref{q:axisparameter}. Thus \(a\ge d-1\)
and \((d-1)i\le m\). Detection of the square forces \(m\ge4\),
so the last two powers are both missed, a contradiction.

It remains to treat differences one and two. For difference one
we take \(m\ge4\). For difference two we take \(m\ge3\) or
\(m=k=2\), leaving the already fully detected \(m=2,\ k\ge3\)
to the three-mark argument. In these ranges \(s=2\)
by Lemma~\ref{pow:next}. We use two tests at \(j=m'\).

\proofheading{A zero of the linear coefficient}
If \(H=h S,\ h\ne0,\ \rho\ne0\), then \(X^j\) must be detected.
Indeed \(g(r)=0\) by \eqref{vp:ode}. In both differences
\(g_j=0,\ Q_j\) is constant by \eqref{vp:euler} or omission
by \eqref{vp:axis}. Put \(B_i=[X^i](\rho/y)\).
Divide \eqref{vp:row} and \eqref{vp:parameter} by \(Qy\), using
\eqref{vp:ode} before reduction. Then
\[
 hS\ell_j'=g' B_j,\qquad
 (h/k)Q_j/Q=N(g/S)B_j+hj\ell_j\pmod g .
\]
If \(r\) has multiplicity \(e\), apply \(S\,d/dT\) to the second
identity modulo \(S^e\). Since \(SQ'=0\bmod S^e\), the first
identity gives \((N(e-1)+je)B_j(r)=0\).
Now \(K/y=D/Q\) at \(r\). Since \([X]K=\rho\ne0\),
descending from degree \(j\) gives \(B_i(r)=0\) for
\(2\le i\le j\) and \(B_1(r)=1/Q(r)\).
Thus \(1/y\) is affine through degree \(j\) at \(r\), with
nonzero slope, so \(\ell_j(r)\ne0\).

\proofheading{The preceding axis}
When \(X^{j-1}\) is detected, assuming \(Q_m\ne0\) in difference
two, put \(p=Q_{j-1}'\) in difference two and \(p=0\) otherwise.
Then
\begin{equation}\label{vp:pair}
 K(Q_{j-1}-pX)+R_*g_{j-1}=-\rho p D .
\end{equation}
Use the square-zero axis \(\epsilon\) of \(X^{j-1}\), adding
that of \(X^m\) in difference two. Set \(h=0\), first and second
polarizations zero and one. The first relation stays \(X^N=0\)
by weight. The ordinary parameter imposes \(X^m=0\) in difference
one and \(Q_m\epsilon_m+pX\epsilon=0\) in difference two.
Eliminate \(\epsilon_m\) when present. The second relation and parameter polynomial
are \(g+\epsilon g_{j-1},\ Q+\epsilon(Q_{j-1}-pX)\).
Lift the quadratic relation in actual powers before applying
\(\nabla\). After multiplication by \(\Pi\), the brackets have
weights at most \(2k,2k-d\) by \eqref{lp:leib} and \eqref{short:relrow}
since \(\mathcal P\) lowers weight by \(I+1\). Thus only the
left bracket can change, by a scalar \(\epsilon v_*\) if \(k=m=2\).
Writing \(\Pi/\gamma=y+\epsilon u\), subtract the closed flag to get
\[
              D u+v_* y=K(Q_{j-1}-pX)+R_*g_{j-1}.
\]
Here \(\deg u\le m-j\). Both sides have total degree at most \(j\),
so the equality is polynomial. If \(k=m=2\), set \(X=T\) and
compare degree two to obtain \(3v_*=0\).
Comparison in \(X\) now gives \eqref{vp:pair}.

\begin{lemma}\label{done:length}
In difference one \(m=3,\ k=2,3\).
\end{lemma}
\begin{proof}
If \(m\ge4\), \(X^{j}\) is missed by \eqref{vp:axis}, so \(X^{j-1}\)
is detected. In \eqref{vp:rec} the two left sides cannot both
vanish by the proof of Corollary~\ref{powers:consecutive}.
Thus \eqref{vp:pair} gives \(g_{j-1}=\rho Q_{j-1}\ne0\).
Here \(\deg Q_{j-1}\le1\) and
\((k S-H/\rho)Q_{j-1}'=(3k-1)Q_{j-1}\) by \eqref{vp:euler}.
Hence \(H'/\rho=1-2k\). But \(H\mid Q_{j-1}\) by \eqref{vp:rec},
so \(H\) is proportional to \(S\). The first test excludes this.
Now \(k\le m\) by \eqref{vp:axis}.
\end{proof}

\proofheading{Difference two}
Here \(j=m\). We exclude \(m\ge3\) and \(m=k=2\).
Put \(Y_i=y_{m-i}\), so \(Y_0=1,\ Y_1=T+c\).
Continue \(Y_{i+1}=2T Y_i-BY_{i-1}\) through \(Y_N\).
Put \(C=a+2c,\ W=r+c\). The flag and \eqref{vp:rec} give
\begin{equation}\label{vp:top}
 \begin{aligned}
 Y_N&=g-\rho Q,\qquad B Y_m=(T+\beta)g+K_0 Q,\\
 \rho g_{m-1}&=CH,\qquad K_0 Q_m+\rho Q_{m-1}=-k(aT+Cr+2b).
 \end{aligned}
\end{equation}
At \(i=m-1,m\), detection implies \([T^{m-i}]Q_i\ne0\)
by Proposition~\ref{q:axisparameter}, since \(2(ki+1)>I\).
For \(k=2\) we have \(K_0'=\alpha=\rho\), since only \(K_{T,T}\)
contributes linear terms in \eqref{detected:variation}.

Write \((T-Z)^i=C_i-ZV_i\) on \(Z^2=aT+b\), so
\(Y_i=C_i+cV_i,\ Y_{i+1}-(T+c)Y_i=A_* V_i\) with
\(A_*=aT+b-c^2\). If \(A_*=0\), then \(Y_i=(T+c)^i\),
and column \(m\) of \eqref{vp:row} divided by \(Qy\) gives
\(0=H\ell_m'=-H(T+c)^{-N}\bmod g\), impossible.
Taking column \(m-1\) minus \(T+c\) times column \(m\) of
\eqref{vp:parameter} and \eqref{vp:row} gives by \eqref{vp:top}
and leading coefficients
\begin{equation}\label{vp:sub}
 \begin{aligned}
 (kW+\rho Q_m)Q &= A_*\Big(Q'-\sum_{i=1}^m Q_iV_i\Big),\\
 HQ &= A_*\Big(\sum_{i=1}^m g_iV_i-g'\Big)+(H'+Na)g .
 \end{aligned}
\end{equation}

Suppose \(C=0\). If \(\rho\ne0\), \eqref{vp:top} and
\eqref{vp:euler} give \(g_{m-1}=Q_{m-1}'=0\), so this axis
is missed, \(Q_{m-1}=0,\ m\ge4\).
Set \((i,J)=(m-2,\rho)\) in this case and \((m-1,K_0)\)
otherwise, where \(K_0\ne0\) since \(B y_0=QK_0\bmod g\).
For \(i\ge2\), column \(m-1\) of \eqref{vp:rec} reads
\[
 V=(aT+2b)(T-a/2),\qquad Jg_i=HV',\qquad JQ_i=-k(V+rV').
\]
Since \(A_*\ne0\), \(e=\deg V\) is one or two.
Leading terms in \eqref{vp:euler} give
\(k\deg Q_i=(k(N-i-\deg g_i)-1)e\).
Thus \(k\mid e\), so \(k=e=2\) and \(J\) is constant
as \(K_0'=\rho\) for \(k=2\). Now \(\deg Q_i=e\), impossible.
If \(i=1\), then \(m=k=2,\ \rho=K_0'=\alpha=0\).
Hence \(a=c=0\) by \eqref{vp:top}, so \(g=T^3+3bT\).
By \eqref{vp:sub} at degree two \(H=-3b\), whereas
\eqref{vp:ode} gives \(H=-3kb\).

Thus \(C\rho\ne0\) by \eqref{vp:top}. Put
\[
 K_0=\rho(\pi T+w),\quad L_0=(1+\pi)T+w,\quad
 P_i=\rho Q_{m-i},\quad p_i=[T^i]P_i,\quad G_i=\rho g_{m-i}/H .
\]
By \eqref{vp:rec} the \(G_i\) are polynomials of degree at most \(i-1\) for \(0\le i<m\),
with \(G_0=0,\ G_1=C\). Now
\(p_1 H=C(kSH'-(2k-1)H)\) by \eqref{vp:euler},
so \(H\) is constant or proportional to \(S\).
For \(L=2k-1-k\deg H\), we have
\[
 p_1=-LC,\qquad p_{i+1}=-ka-\pi p_i\quad(0\le i\le m-2).
\]
If \(p_0\ne0\), write \(P_1=p_1(T+d_0)\). On \(Z^2=aT+b\)
equation \eqref{vp:pair} gives
\((L_0-Z)(Z+d_0)=(Z+\beta)H/(\rho L)\), hence
\begin{equation}\label{vp:two}
 H/\rho=L(L_0-d_0),\qquad aT+b=(d_0-\beta)L_0+\beta d_0 .
\end{equation}

\proofheading{Leading coefficients at the last axis}
If \(H\) is linear, the first test gives \(Y_i(r)=W^i,\ W\ne0\),
since \(y_m=1\). The recurrence and the flag at \(r\) give
\(A_*=aS,\ L_0(r)=c\). Thus \((A_*,Q)=1\), since \(g(r)=0\).
For constant \(H\) the same coprimality follows from the
second equation of \eqref{vp:sub} if \(a\ne0\), and is clear
otherwise. The first equation therefore gives
\(p_0=-kW,\ Q'=\sum Q_iV_i\) by degree. By leading terms
and \eqref{vp:ode},
\[
 m\rho=\sum_{i=0}^{m-1}(m-i)p_i,\qquad
       mH'=-k\big(\rho+N(W+ma/2)\big).
\]

Suppose \(p_0\ne0\). Then \(p_1=p_0\).
Indeed for constant \(H\), \eqref{vp:two} gives \(\pi=-1,\ a=0\).
For linear \(H\), it gives \(d_0=c\), so \eqref{vp:top}
at \(r\) gives \(LC=kW\). With \(u_*=1+\pi\) we obtain
\(a=Wu_*,\ H'=L\rho u_*\) and every \(p_i=p_0\).
Thus \(2\rho=-kNW,\ m(L-1)u_*=2-k\). Constant \(H\)
would give \(u_*=0\) and \(k=2\), although \(K_0'=\rho\)
then gives \(u_*=2\). For linear \(H\), \eqref{vp:two} gives
\(\beta=c-W\). Subleading terms in \eqref{vp:top} give
\[
        \rho u_*=-Na-c-\beta=-ma-W/L,\qquad (kN-2m)u_*=2/L .
\]
Thus \(u_*>0\), impossible for \(k>2\) since \(L=k-1\).
For \(k=2\) this gives \(u_*=1\) instead of two.

Finally \(p_0=0\) requires constant \(H,\ k\ge3,\ m\ge3\)
and gives \(ka=LC\ne0,\ \rho=-Nma/2\).
Since \(\deg g_1<m-1\), \(\eta_1=0\) by \eqref{vp:euler}.
For \(l_0=0,\ l_i=[T^{i-1}]G_i\) at \(i>0\), we obtain
\(i p_i=-L l_i\) and \(l_{i+1}=C+2ia-\pi l_i\)
by \eqref{vp:euler} and \eqref{vp:rec}, using
\([T^{i-1}]Y_i=ic+\binom i2 a\).
Hence \(p_{i+1}=-(k+(3k-2)i)a\). The sum gives
\[
      3m(m+1)=(m-1)((3k-2)m-3k+4).
\]
For \(m\ge4\) the right side is at least \((m-1)(7m-5)>3m(m+1)\).
For \(m=3\) this would require \(k=10/3\).
\section{Two generators when the first tensor is nonzero}\label{mixed:section}

Assume \eqref{detected:central}, \eqref{detected:rectangle} or
\eqref{detected:short}. We use \ref{sphere:gen} and \ref{sphere:log}
throughout. In particular both indecomposable classes are detected.
We use the two ordinary relation weights and \(I=M+d-1\) in
\eqref{reduced:axisrank}, and the support of \(U\) in
\eqref{reduced:axisq}. We may adjust an actual row by lower
actual rows via \(D(H^i b)|_F=L^i Db|_F\) for positive \(b\).
Over \(\C\) we normalize the indicated top moment to one.
In \eqref{detected:plane} rescale \(x,y\) by \(u,u^2\),
respectively. In \eqref{detected:central} rescale \(t,y\)
by \(u,u^{n/2}\), replacing \(a\) by \(ua\).

\begin{proposition}\label{mixed:list}
The only possibilities are as follows.
\begin{enumerate}
\item In \eqref{detected:central}, \(d=2,\ n=3,\ k=2,4\).
At least one of \(X^2,X^3\) is detected.
\item In \eqref{detected:rectangle}, \(d=1,\ h=2k-1\).
Either \(n=1,\ k=2,3,5\), or \(n=3,\ k=3\).
In the latter case \(f\) is cubic and \(X^2\) is detected.
\item In \eqref{detected:short}, either \(d=1,\ (n,k,h)=(4,2,3)\)
or \(d=2,\ n=3,4,\ (k,h)=(4,6)\).
The square \(X^2\) is detected, as is \(XY\) for \(d=1\).
\end{enumerate}
\end{proposition}

\subsection{Two low coefficients}
Write \(V,D,W_1,S\) for the columns of \(\mathcal Y\) at
\(X,X^2,Y,XY\) when present. We record precisely the use of
\eqref{vert:plane} and Lemma~\ref{moving:actual}. For an omitted
logarithmic coefficient, cleared of denominators, its first
variation along an actual row \(T\) at the closed fibre is
annihilated by every \(\mathrm m(K_{a,b})\).
In the applications \(2|T|-1<I\) and
\(F_{|T|-d-1}\subseteq\C\,1\). We vary the product by
\(-\epsilon\mathscr K_T\) and add \(\epsilon c_T\) at the point.
Indeed the common multiplier in \eqref{vert:plane} adds only
a detected direction to the positive logarithm.

\proofheading{The two coefficients in the plane case}
For \eqref{detected:plane} take \(x,y\) actual, and normalize
\(\tau(x^n y)=1\) in a rectangle, \(\tau(x^n)=1\) in a short algebra.
If \(c\ne0\) and \(X^2\) survives in \(W\), it is detected.
Otherwise \(2\mu D=V^2\). Vary along \(x\), and pair with
\(y=\mathrm m(K_{x,x})/2\). By \eqref{q:eq:moments} and
\(K_{x,y}=\Delta f\) this gives
\[
  0=2c_x\tau(yD)-2\tau(DK_{x,y}(\mu))+\tau(VK_{x,y}(V))
    =0-2c+c .
\]

In the short algebra at \(n=4,\ d=t=1\) we also detect \(XY\).
Indeed \(K_{y,y}=1\odot P+\lambda x\otimes x+v x\odot y\).
The \(x^2\wedge y,x\wedge xy\) entries of
\([M_x,K_{y,y}]=[M_y,K_{x,y}]\) give
\(v=-c,\ [xy]P=-2c\).
If \(\mu S=VW_1\), vary along \(y\) and pair with \(y\).
Here \(h-d-1=1<k\), and the result is
\[
  0=c_y\tau(yS)-\tau(SK_{y,y}(\mu))+\tau(W_1 K_{y,y}(V))
    =0+2c-c .
\]

\proofheading{A common presentation}
For \(XY=0,\ Y^2=c_0 X^3,\ M=3k=2h,\ c_0\ne0\), write
\(k=2t,\ h=3t,\ \tau(x^3)=1\), using a lift of \(X\).
The \(Y\)-axis and \(d\le k\) leave \(d=2,3\). Indeed the weights
\(5t,6t,6t+d-1\) must include a residue \(0,3t\) modulo \(3t+1\).
If both \(X^2,X^3\) are missed, \ref{sphere:log} gives
\[
            2\mu D=V^2,\qquad
            \mu-VD/3-c_0 W_1^2/2=0 .
\]
The top pairing of the second equation is \(1-1/3-1/2\ne0\).
This excludes \(d=3\), since neither axis has
\(I-a(l+1)\) in the support of \(U\) for \(a>0\), \(l=2k,3k\).
For \(d=2\), the \(X\)-axis requires one of
\(5t,6t,6t+1\) to have residue \(0,2t\) modulo \(2t+1\),
leaving \(t=1,2\).

\subsection{Rectangles}\label{rect:sec}
Write \(h=k+t,\ 1\le t\le k-d\). For \(n=1\), if \(d>2\),
the only possible nonnegative \(I-a(k+1)\) are
\(h+d-2,t+d-3\). Both miss the support. For \(d=2\) the
\(Y\)-axis gives \(j_b=b(h+1)+h-I=t,2h-k+1\) in the range
\([0,M]\), again impossible. Hence \(d=1\), and
\(2k,2h,k+h\) modulo \(h+1\) force \(h=2k-1\).
Modulo \(k+1\) they are now \(-2,-6,-4\), one of which
must give \(0,-1\). This leaves \(k=2,3,4,5\).
For \(k=4\), \(j_b=5b-7\) misses \(\{0,4,7,11\}\).

\proofheading{A square-zero lift}
Suppose \(y^2=0\) and \(n\ge2\) or \(y^2=0\) and \(k=2\).
For \(n\ge2\) we have \eqref{detected:zero}. For \(n=1\),
\((2k-G)x^2=K_{x,x}(q)\) gives \(x^2\) a nonzero \(y\)
coefficient, so \(x\) generates \(E\). Since \(K_{x,x}\)
commutes with \(M_y\), \(K_{x,y}\) commutes with \(M_x\)
and kills the unit. Thus again \(K_{y,E}=0\).

Write \(E=\C[x,y]/(y^2,F(x)+yL_0(x))\), with \(F\) monic
of degree \(n+1,\ \deg L_0\le n-1\). Put \(A=E/(y)\) and
write \(m,u,v,w\) for the images of \(\mu,V,W_1,D\), omitting
\(w\) if \(n=1\). Evaluating \eqref{first:product} on \(y,y\)
gives \(2y\Psi(y)=\mathcal Y\sum_b X_b C_b(y,y)\). Thus
each \(C_b(y,y)\in yE\) by invertibility of \(\mathcal Y\)
and independence of the \(X_b\). Every term in the flag of
\(y^2\) is therefore divisible by \(2y\).
As \((0:y)=yE\), divide and read in \(A\):
\[
           (B-\alpha X-Y)\overline{\mathcal Y}
                      =\bar q(e+\eta X).
\]
Here \(B,e\) are at most affine, \(\alpha,\eta\) are scalars,
and \(\eta=0\) at \(k=2\) by \(h-k-d-1<0\).
Indeed division by \(y\) lowers the filtration by \(h\) in
the basis \(x^i,x^iy\). In particular
\(Bm=e\bar q,\ Bv=m,\ Bu=\alpha m+\eta\bar q\), and \(B\)
is a unit.

Write the other flag as \(T\overline{\mathcal Y}=\bar q Z\).
By weight \(T_X\sim-(n+1)x^n,\ \deg T_Y\le n-1,\ 
\deg T_{X^2}\le n-2\).
Since \(\mathscr K_{yz}=y\mathscr K_z\), the tensor descends
to \(A\), with \(K^A_{x,x}=1\otimes1\) for
\(\tau_A(z)=\tau(yz)\).
Thus \(\overline{B_{F+yL_0}(\mathscr K_z)}=(\bar z)'\):
only \(F\) contributes, and
\(\tau_{A,Z}(\bar z(Z)\Delta F)=\bar z(x)\) for the representative
of degree at most \(n\). Differentiating in \(x\) gives the
variation by \eqref{q:eq:assoc}. With the same lift error this gives
\[
     Z_X=u'+\eta L_0,\qquad Z_Y=v',\qquad Z_{X^2}=w'.
\]
If \(n\ge2\), the first flag gives \(Bw=\alpha u\).
Take \(\alpha\) times the \(X\) column of the other flag minus
\(B\) times its \(X^2\) column, and divide by \(\bar q\). We get
\[
  -\eta T_X-eT_{X^2}=B'w+\alpha\eta L_0 .
\]
Here \(\deg w\le n-1\) since \(h<2k\), so \(Bw\) needs no
reduction. Hence \(\eta=0\) in all cases. Now \(u=\alpha v\)
and \(Z_X=\alpha Z_Y\), forcing \(T_X=\alpha T_Y\), impossible.

\proofheading{A nonzero square for \(n\ge2\)}
The comparisons after \eqref{detected:poly} leave \(n=2,3\).
For \(n=3\) we have \(k=3r,\ h=5r,\ d\le r,\ c\ne0\)
and support \(r\{0,3,5,6,8,9,11,14\}\).
If \(d\ge2\), the \(Y\)-axis test on \(I-a(h+1)\) gives \(d=2\).
Then the candidates for \(j_b\) are \(r+1,6r+2,11r+3\),
none in the support. For \(d=1\) they are
\(r+2,6r+3,11r+4\), forcing \(r=1\).

Suppose \(n=2,\ c\ne0\), so \(2t\ge k+d\).
The detected square requires \(3k,2h,3k+t+d-1\) to include
a residue \(0,k,2k\) modulo \(2k+1\), by
Lemma~\ref{primitive:axislemma}. The residues are
\(k-1,2t-1,k+t+d-2\), so \(2t=k+1,\ d=1\).
But then for the same square \(j_1=t,\ j_2=2k+t+1\)
and \(j_3>M\), impossible.

Finally let \(n=2,\ c=0,\ b\ne0\). Then
\(k=3r,\ h=4r,\ d\le2r\), and \(p_1 A_1=b\ne0\)
in \eqref{detected:poly}. For \(r\ge2\), the residues of
\(8r,9r,10r+d-1\) modulo \(4r+1\) are
\(4r-1,r-2,2r+d-3\), forcing \(r=2\).
If \(r\le d\), vary a missed square \(2\mu D=V^2\)
along \(y\), allowed since \(h-d-1<k\).
Pairing with \(y\) gives \(0=-4p_1+2p_1\) by
\eqref{detected:poly}. Thus \(X^2\) is detected.
But modulo \(6r+1\) the residues \(2r-1,3r-1,4r+d-2\)
can include \(0,3r,6r\) only for \(r=d=1\), when the
\(X\)-axis has \(j_b=4b-7\) outside the support.
If \(r=2,d=1\), the same residues exclude \(X^2\), and
\(16,18,20\) modulo \(15\) exclude \(XY\) as well.
Hence \(2\mu D=V^2,\ \mu S=VW_1\), so \(VS=2DW_1\).
Their top coefficients are \(1,2\), a contradiction.

\subsection{The short algebras}

In \eqref{detected:short} write \(k=2t,\ h=3t,\ d\le t\).
For \(n=3\) the common presentation above leaves \(d=t=2\).
For \(n=4,\ d=1\), the \(Y\)-axis on \(7t,6t,8t\) gives
\(t=1,2\), and \(14,12,16\) modulo nine exclude the detected
square at \(t=2\). For \(n=4,\ d\ge2\), the support is
\(t\{0,2,3,4,5,6,8\}\). On the \(Y\)-axis the possible
\(I-a(h+1)\) are \(5t+d-2,2t+d-3\), leaving \(d=2,3\).
For \(d=3\) the candidates \(j_b=t,4t+1,7t+2\) all fail.
For \(d=2\) they are \(t+1,4t+2,7t+3\), giving \(t=2,3\).
At \(t=3\) on the normalized axis of weight ten neither
relation of weight \(21,18\) can change in \(\mathcal U\):
\(11,1,8\) are absent. The parameter of weight \(25\)
can only be a multiple of \(sXY\). All its multiples lack a
\(Y\) term, contradicting \eqref{q:eq:honest}.

\subsection{A middle generator}\label{middle:common}

Use \eqref{detected:central}, with \(M=nk=2h\). The common presentation
settles \(n=3\). Assume \(n\ge4\).
In \eqref{reduced:axisrank} for \(Y\), \(k+h,2h\)
give residues \(k-1,h-1\), both useless. Thus \(2h+d-1\)
contributes and \(d=2,3\), since \(1\le d\le k\).
Moreover \(D_h=\C Y'\), where \(Y'=Y+\zeta X^r\),
\(r=\lfloor n/2\rfloor\) and \(\zeta=0\) for odd \(n\).
Normalize \(\tau(t^n)=\tau(y^2)=1\) and take \(t\) actual.
By \eqref{q:eq:assoc},
\[
 M_t K_{y,y}=a(1\otimes y^2+y\otimes y-\id).
\]
On \(y\) the right side is \(a\tau(y^3)\), whereas the
left side lies in the positive powers of \(t\) by weight.
Thus \(\tau(y^3)=0\) and orthogonality gives
\[
 E=\C[t,y]/(ty-p_0,y^2-f(t)),\qquad
 f\text{ monic of degree }n,\qquad Gt=kt-a\tau(q),\quad Gy=hy .
\]
Indeed \(tf=p_0 y\), and \(1,t,\ldots,t^n,y\) are independent.

\proofheading{A missed square on the curve}
In the basis \(X^i,Y'\), let \(z_i=[X^i]\mathcal Y\).
Its polynomial part is monic of degree \(n-i\).
Suppose \(X^2\) has no separate detection, so \(2\mu D=V^2\)
for \(V=z_1,D=z_2\). We claim that on \(ty=p_0\) one has
\begin{equation}\label{mixed:curve}
 (2\mu+y^2-f)D=V^2,\qquad c_t=0,\quad [y]D=0 .
\end{equation}
In particular \(\zeta=0\) at \(n=4\).
Indeed the first variation along \(t\) is killed by \(t,y\),
since these span the products of the two displayed tensors
in \eqref{detected:central}. It has weight at most \(M-k-d\)
by \eqref{q:eq:kweight}, hence vanishes: multiplication by \(t\)
is injective on polynomials of degree below \(n\), and the
remaining generator \(y\) pairs with itself.

In \(m-\epsilon\mathscr K_t\), the two relations become
\(ty=p_0,\ y^2-f=2a\epsilon\). Indeed
\(\mathscr K_t\) fixes powers below \(t^n\) and varies
\(t^n,y^2\) by \(a,-a\). Consequently, in polynomial coordinates
only \(\mu\) changes, to \(\mu+(a+c_t)\epsilon\), and we work
modulo \(ty-p_0,(y^2-f)^2\) by surjectivity and dimension.
A nonzero multiple of the square on this curve has weight
at least \(2M\), since \(y^4+t^{2n}\) is regular modulo \(ty\).
Thus \(2(\mu+(a+c_t)(y^2-f)/(2a))D=V^2\) already on the
curve. Compare \(t^{2n-2}\), then \(y^3\), to get
\eqref{mixed:curve}. If \(n\ge4\) and the cube has no separate
detection either, then \(3Vz_3=2D^2\) by the two logarithms.
This identity lifts unchanged by the same argument (its
variation has weight at most \(M-3k-d\)), contradicting the
\(t^{2n-4}\) coefficient.

\proofheading{A detection below the middle}
Suppose there is an additional pure detection below \(h\),
and let \(s\) be its least exponent.
Then \(s=2,3,\ 2s<n\). Compare its actual row with a monic
polynomial in \(t\) by \eqref{detected:flag}:
\[
 (B+AX+X^s)\mathcal Y=q\sum_{i<s}K_i X^i,\quad
 B\sim(s-1)t^s,\quad A\sim-st^{s-1},\quad \deg K_i\le s-1-i .
\]
All coefficients are polynomials in \(t\). In the original
\(Y\) column this gives \(B(y+P_0(t))=0\), \(\deg P_0<n/2\).
Multiplying by \(t\) gives \(B(p_0+tP_0)=0\), of degree at most
\(n\). Thus \(p_0=P_0=B(0)=0\). In the original basis write
\(\mathcal Y=yY+\sum_i z_i X^i\). The last \(s\) pure columns
are polynomials by weight. So are all the others by
\[
               z_i=-A z_{i+s-1}-B z_{i+s}\qquad(0\le i\le n-s).
\]
Also \(q\) is polynomial since \(\tau(qy)=0\).

For an actual \(v=y+P_*(t)\) lifting \(Y'\), take the flag of
\(tv-tP_*(t)-p_0=0\). The terms involving \(y\) in the pure
coefficients of the left bracket are \((\delta-X)y\).
Indeed the linear term is \(-y+tP_*'(t)\) modulo \(F_{h-1}\).
All higher coefficients are below \(h\), as are the positive
coefficients on the right. Comparing \(yX^i\) for \(1\le i<n\)
gives \(\delta z_i(0)=z_{i-1}(0)\), with
\(z_0(0)=\mu(0)\ne0\). Thus modulo \(t\) the pure logarithm
coefficients through \(X^{n-1}\) are \(\delta^{-i}/i\).
For \(n=2r\), the coefficients at \(X^r,Y\) are
\(\delta^{-r}/r,y/\mu(0)\) in \(\C[y]/(y^2-f(0))\), impossible
for the single direction \(Y'\). For every \(n\ge6\) there is a detection below the middle beyond
\(X\). Indeed,
at \(n=6\) a separate cube at the middle is impossible, and
otherwise the square or the cube is below \(h\).
This excludes all even \(n\ge6\).

For odd \(n\ge5\) with a detection below the middle beyond
\(X\), all pure powers through \(X^{n-1}\) are detected. The last of these excludes \(d=3\) by
\eqref{reduced:axisq}, since \(k+1\) is absent.
For \(d=2,\ j=(n-1)/2\), send \(Y\) to zero and truncate at
\(X^{j+1}\) in Lemma~\ref{primitive:axislemma}. Some relation
weight is \(b(jk+1)+ik,\ 0\le i\le j,\ b>0\).
For \(k+h\) one has \(b\ge k/2\) by congruence. For \(nk,nk+1\)
one has \(b\ge k\), since \(b=1\) would require \(i=n-j>j\).
Thus \(kj\le n+1\), impossible for even \(k\ge4\).
\proofheading{Odd length and a detected square}
Suppose \(n\ge5\) is odd and the square is detected.
Then \(k=d=2,\ h=n\) and
\begin{equation}\label{midend:flag}
   \big(t(t-b)-(2t+\beta)X+X^2\big)\mathcal Y=a q(t+X).
\end{equation}
Indeed \(K_{t,t}\) gives \(a(t+\tau(t\mu)),a\) in the first
two columns. The square lift errors have weights at most
\(1,-1\), and the scalar correction on the right is fixed
by reduction modulo \(t\).
Set \(u_i=z_{n-i}\), so \(u_0=1,\ u_1=t+w\) and
\[
         u_{i+1}=(2t+\beta)u_i-t(t-b)u_{i-1}.
\]
The linear column gives \(aq=-u_{n+1}\) in \(E\).
At \(t=0\), \(\mu(0)=\beta^{n-1}w\ne0\) and \(\delta=\beta\).

In the mixed flag the \(Y\) coefficients of \(P,Q\) are
\(e-t,-a\), respectively, by weight and \(K_{t,y}(y)=-a\).
The polynomial part of the \(Y\) column gives
\((t-e)\mu=aq+\beta f\). Multiply by \(t\) and use
\eqref{midend:flag} to get \(e=b\). Since the monic relation
is \(tf=0\), comparing the two expressions for \(aq\) gives
the polynomial identity
\[
                 (2t+\beta)f=u_{n+1}+(t-b)u_n.
\]
At \(c=-\beta/2\) the right side is
\((-c(c-b))^{(n-1)/2}(c-b)w\), forcing \(b=c\).
Then \(u_i\) is divisible by \((t-c)^{\lfloor i/2\rfloor}\)
by the recurrence. Thus \(f(c)=\mu(c)=0\), contrary to
invertibility of \(\mu\).

\proofheading{A missed square at small \(n\)}
In the remaining cases \(n=4,5\) the square is missed and \(Y'=Y\). For \(n=4\)
take \(y\) actual. In the flag of \(ty-p_0\) write
\(P=B+AX,\ Q=C+JX\) through the square column.
Then
\[
 \begin{gathered}
 A\sim-y,\quad B\in F_{h+k-1},\quad C=-ay+C_0(t),\\
 J=J(t),\quad J(0)=-a[y]V,\quad
 \deg C_0\le2,\quad\deg J\le1 .
 \end{gathered}
\]
In fact the left square coefficient is zero by the omission.
On the right \(K_{t,y}=-a\,1\odot y\), the error for \(t\)
vanishes by \eqref{mixed:curve}, and that for \(y\) is
multiplied by \(t\) and vanishes on \(D\) since \(h\le2k\).
Putting \(g=q/\mu\), the three columns give
\[
           B=gC,\qquad A=g(J-CV/\mu),\qquad CD=JV .
\]
The last identity holds already on \(ty=p_0\), since terms
reduce to degree at most \(n\) plus a scalar multiple of \(y\).
By \eqref{mixed:curve},
\[
          (CV-(2\mu+y^2-f)J)V=0
\]
on the reduced curve. Cancel \(V\) on \(t\ne0\).
If it vanishes identically on a component \(t=0\), then
\([y]V=J(0)=0\), so the first factor vanishes there as well.
Thus \(CV=2\mu J\) in \(E\), giving \(AC=-BJ\).
But \(AC\) has symbol \(aY^2\ne0\) and \(BJ\) is below the top.

For \(n=5\) the cube is detected. Take the mixed flag for
\(v=y+P_*(t)\), \(\deg P_*\le2\), and the flag comparing the
actual cubic row with its expression in \(t,v\).
The pure parts of their left brackets through degree four are
\[
 B+AX+\delta X^3,\qquad B'+A'X+X^3,
 \qquad A\sim-y,\quad \deg A'\le2 .
\]
Here \(B,B'\) are polynomials of degree at most three plus
scalar multiples of \(y\). In columns three and four the right
brackets vanish by weight, except possibly the third of the
mixed flag. This too vanishes since
\(K_{t,y}(z_3)-t B_{P_*}(\mathscr K_{z_3})=0\)
and both rows have weight below \(3k\).
Put \(A_0=A-\delta A'\) and \(B_0=B-\delta B'\).
Comparing the two columns gives
\[
 \begin{array}{ll}
 B'z_4+A'z_3=-V, & B'z_3+A'D=-\mu,\\
 B_0z_4+A_0z_3=0, & B_0z_3+A_0D=0 .
 \end{array}
\]
All four hold on \(ty=p_0\), by the same degree test.
If \(z_3^2=z_4D\), write \(z_3=z_4 Z,\ D=z_4 Z^2\)
with \(Z\) monic linear. Then \(\mu=Z V\) makes \(V\) a unit
in \(E\), so \(V=2ZD\), impossible in degree four.
Thus the determinant is nonzero and \(A_0=B_0=0\) on \(t\ne0\).
Since \([y]A_0=-1\), we have \(p_0=0,\ A_0=-y,\ B_0=\chi y\).
On \(t=0\) the four equations give
\(z_3(0)=\chi z_4(0),\ D(0)=\chi z_3(0),\ \mu=\chi V\).
Modulo \(y^2-f(0)\), \(V\) is therefore a unit and
\(V=2\chi D(0)\). Being at most linear in \(y\), it is constant
on the whole axis, as is \(\mu\). This contradicts
\eqref{mixed:curve} there.

This proves Proposition~\ref{mixed:list}.

\divisionbreak
\division{From the primitive quotient to homogeneity}
\section{The remaining primitive quotients}\label{done:section}

Assume \eqref{primitive:range} with \(L\) a unit after
localization. We now use the positions of \S\ref{q:edgegraph}.
The dimension of their rational span will have two conflicting
bounds, one from the relation weights on \(X\), the other from
the rank of point multiplication on \(F\).

First we collect the alternatives.
With two strings, \S\ref{sp:two} leaves only \(p=9,\ I=7\).
If there is an intermediate weight, the first positive
layer is a single line by Proposition~\ref{detected:first}.
When it generates \(U\), \S\ref{powers:common} leaves
\[
\begin{array}{c|c|l}
d & U & \text{weights or multiplicities}\\\hline
1 & \Q[X]/X^4 & k=2,3\\
2 & \Q[X]/X^3 & k\ge3\\
>2 & \Q[X]/X^{m+1} & (k,d)=(2,4)
                   \text{ or }(k,d,m)=(3,5,3) .
\end{array}
\]
The last row has full detection. For \(d=2k\),
\(\dim V=(m+1)I\) by Proposition~\ref{primitive:profile} and
Corollary~\ref{direct:full-end} applies. At \((3,5,3)\),
\eqref{primitive:moment} gives \(G_X=7084/5\), impossible.
All remaining algebras on two generators occur in
Proposition~\ref{mixed:list}. We use the indicated detections
there and the detection of the square for the one-generator
row with \(d=2\).

In all these cases \(V\) and \(B\) are complete intersections
by \S\ref{q:axes} and Lemma~\ref{primitive:relative}.
In particular the ordinary relation weights for \(V\) are
those in the presentation of \(U\) together with \(I\).
All ordinary cohomology here is diagonal by
Proposition~\ref{sphere:gen}. Write \(b=\dim V,\ m=bd/I\)
as in \S\ref{q:edgegraph}, and use \(R\) for the largest
base relation weight. In the dimension estimates we assume
strict inequality in the higher slopes, by Theorem~\ref{direct:rigid}.

\subsection{The low central case}\label{dtwo:section}
The central case for \(d=k=2\) has
\((p,I)=(12,7)\), relation weights \(5,6,7\) on \(F\),
and \(G_X=686\) by \eqref{primitive:g}. The detected weights
give base variables of weights \(1,3,4\) and at least one of
\(5,7\). All others have weights five to seven by
Lemmas~\ref{direct:betti} and~\ref{primitive:relative}.
Run \eqref{primitive:enumeration} with \(R_0=8\)
and \(n_0=39\) by \eqref{direct:bounds}, imposing
\eqref{primitive:basebounds} and the divisibility counts.
The sole pair is
\[
              (u_i)=(1,3,4,5),\qquad (r_i)=(8,9,10,23).
\]
But the two smallest relation weights must be at least \(8,10\)
respectively. Indeed use the construction of
Proposition~\ref{direct:pairs} with the four detected starts
\(0,2,3,4\). Add a lift of the remaining start \(6\) to the
generators of \(A/cA\) and append zero to the contracting row
and to each gradient. The same Euler argument puts the ideal
of base relations inside an ideal generated in weights
\(8,10,11,12,14\). Its part below weight ten cannot contain
two members of a regular sequence. This excludes the pair.
\subsection{Bounds for the largest relation}\label{done:bounds}
Suppose first that \(d=1\). We list \(I,m\), the required
variable weights, and a bound \(n_0\) for \(\dim X\)
from \eqref{direct:bounds} and Corollary~\ref{direct:eight}.
Write \(G=G_X\) in this table, as computed by
\eqref{primitive:g}. By Lemma~\ref{primitive:relative} and
\eqref{primitive:basebounds}, \(u_i\le a\le r_i\) for the
indicated \(a\). If \(R\le T\), the identity
\[
 G_X=(a+T-1)n-\sum_i(a-u_i)(T-u_i)-\sum_i(r_i-a)(T-r_i)
\]
would give \(G_X\le G_0\), where \(G_0\) retains only
the required variables in the first sum and drops the second.
\[
\begin{array}{cc|l|rrrr|r}
 I&m&\text{required }u_i& n_0&a&T&G_0&G\\\hline
 5&4&1,3,4&38&8&18&700&704\\
 6&4&1,3&56&9&18&1230&1248\\
 8&4&1,4,6&91&10&23&2532&2822\\
 9&4&1,4&117&12&26&3878&4104\\
 14&4&1,6,10&268&18&41&14196&14906\\
 8&7&1,3,4,5,6&80&11&30&2242&2312\\
 14&8&1,4,6,7&268&14&35&11684&11774
\end{array}
\]
Thus \(R>T\) in every row.

For \(d=2\) consider first \(U=\Q[X]/X^3,\ k\ge3\),
so \(I=2k+1,\ b=3I,\ m=6\). We claim \(R>18\).
This is automatic for \(k\ge5\) by \(R\ge2I\).
For \(k=3,4\), \eqref{direct:integer-bound} gives
\(n\le39,65\), respectively. The required variables are
\(1,k+1,2k+1\). Use the same identity with \(a=3k,\ T=18\),
assuming \(R\le18\). A negative contribution
\((r_i-a)(T-r_i)\) can occur only for \(2k+2\le r_i<3k\)
and \(2u_i\le r_i\), so the two summands for that index
have nonnegative sum. For \(k=4\) this gives
\(1890\le29\cdot65\), impossible. For \(k=3\) the required
variables cost at least \(126,60,22\) respectively, even if
\(r_i=8\) occurs. This gives \(854\le26\cdot39-208\), again
impossible.

The other two cases for \(d=2\) have the common presentation
\[
 U=\C[X,Y]/(X^{N-2}Y,Y^2-cX^3),\quad (|X|,|Y|)=(4,6),\quad
 N=3,4,\quad c\ne0 .
\]
Here \(M=4N,\ I=M+1,\ m=10,14\), respectively. We claim
\(R>30\). This is clear for \(N=4\) by \(R\ge2I\).
For \(N=3\), \(W_2=0\), so the estimate on quadrics in
\S\ref{nu:section} gives \(q\le66\). Then
\eqref{direct:integer-bound} gives \(n\le130\).
Take \(a=13,\ T=30\) in the identity above, assuming \(R\le30\).
With \(G_X=4706\) and mandatory weights \(1,5,7\), the remaining
budget for the two sums is \(42\cdot130-4706-686=68\).
At least one of \(9,13\) occurs by Proposition~\ref{mixed:list}.
The former costs \(84\), so we have \(13\), requiring a relation
of weight \(26\) by divisibility. This costs \(52\). No fifth
variable is possible, since it would cost at least \(18\) or
require a second such relation. But \(n\ge129>4\cdot30\).

\subsection{The obstruction at three marks}
We prove the vanishing in Proposition~\ref{q:obstruction}. The
class \(P\) there has weight \(p+M-R\). For \(x=Df\) lifting
\(X\), the endpoint formula gives
\[
      d_fP=(a_0 x_0+a_1 x_1+a_2 x_2)P=0,\qquad
      (a_0,a_1,a_2)=(h-z,w-h,z-w).
\]
For \(d=1\) the weight is negative except in the last row of
the table, where it is at most five. Take \(1,x,y,x^2,xy\)
among the lifts in Lemma~\ref{q:edgebasis}, with \(y\) an
actual lift of \(Y\). There is no relation in the output weight.
The only positive inputs are \(x_i,y_i\). Comparing
\(x_i^2,x_i y_i\), then the linear terms, gives \(P=0\).

For \(d=2\) the input has weight at most \(M-2\), the output
at most \(M+k-1\). Filter the chosen polynomial representatives
by the sum of the three primitive weights. In forming the
product the leading operator is \(\sum a_i X_i\) on \(U^{\otimes3}\).
Indeed any base coefficient transferred from copy two into
copy zero acquires a factor \(a_0\) if it introduces a primitive
variable, hence contributes strictly less than its own weight.
By Lemma~\ref{q:edgebasis}, in the output we must allow the
three top string relations \(T_i\) of weight \(M+1\), and
base relations of weights at least \(M+2\). Their multipliers
depend only on the polarizations by Lemma~\ref{primitive:gap}.
Write the string part as
\[
 r_0T(h,z)+r_1T(h,w)+r_2T(z,w),
\]
with the base change by \(\sigma\) in the last term.
In \(T(s,t)\) the top vector has coefficient \(t-\Gamma s\).
At primitive weight \(M\) only the last term can have mixed
coefficients, all on copies zero and two, and all constant
multiples of \(r_2 a_0\) by the weight-one bound.

\proofheading{Two generators}
For \(N=3,4\) the operator \(\sum a_iX_i\) is injective in
primitive weights below \(3M/2\), over the fraction field of
the coefficients. Indeed the two \(X\)-strings start at \(0,6\),
have lengths \(N+1,N-2\) and are both centered at \(M/2\).
Rescale each copy by \(a_i\) and use hard Lefschetz on a product
of three projective spaces. Thus the highest primitive part
of \(P\) has weight at most \(M-4\).

At weight \(M-4\) only pure powers of the \(X_i\) can occur,
apart from \(Y_iY_j\) for \(N=4\), excluded by comparing the
product with \(X\) on the third copy. For the pure part \(P_*\)
we obtain, without truncation,
\[
           P_*\sum a_i X_i=u X_1^N+F(X_0,X_2).
\]
Substituting \(a_1X_1=-a_0X_0-a_2X_2\) makes \(F\) proportional
to \((a_0X_0+a_2X_2)^N\). If nonzero, two adjacent mixed
coefficients have nonconstant ratio, which is impossible by
the preceding description. Thus \(P_*=0\). Reading the top
vectors on copies \(2,1,0\) gives \(r_2=r_1=r_0=0\).
The same injectivity now gives \(P=0\).

\proofheading{One generator}
Here \(M=2k\), so \(P\) is affine in the \(x_i\).
Choose a base variable \(g\) with \([Dg]=X^2\), the other
variables of that weight having zero symbol. Write the first
string relation, with roots \(s,t\), as
\[
 T(s,t)=(t-\Gamma s)x^2+(\lambda f+P_0(s,t))x+\nu g+\cdots .
\]
Here the remaining terms have no explicit \(x\) or \(g\).
We have \(\nu\ne0\). Indeed on the axis of \(X^2\)
only this relation can contribute, as the other ordinary
relation of weight \(3k\) leaves residue \(k-1\) modulo
\(2k+1\). Apply Lemma~\ref{primitive:axisobstruction}.
Exchanging \(s,t\) preserves the unique relation in this weight,
by its coefficient on \(g\). Comparing \(x^2\) gives
\[
             t-\Gamma s=s-\Gamma t-(\lambda+\nu)(s-t).
\]
Indeed below the weight of \(g\), a single exchanged variable
cannot introduce \(x^2\), and two variables of weight at
least \(k+1\) already exceed this weight.

Comparing \(x_0x_1,x_1x_2\)
gives the linear part of \(P\) as
\(C(a_0x_0-a_1x_1+a_2x_2)\).
The coefficients of \(x_2^2,x_0x_2\) then give
\[
 r_2(w-\Gamma z)=a_2^2 C,\qquad
                 -r_2\lambda a_0=2a_0a_2 C.
\]
The mixed term uses \(\sigma f=f-a_0x_0\).
Thus \(C\ne0\) would give \(\Gamma=1,\ \lambda=2\) and
hence \(\nu=0\). So \(C=0\). Reading the square terms in
order \(2,1,0\) gives \(r_i=0\), and the linear terms
now give \(P=0\).

\subsection{The rank of point multiplication}
We improve the estimate \(v\ge I+1-m\) in four cases.
Write \(g=q/\mu\), the value of
\(\mathbf q^2/P_F=C+B'/\mathbf q\) at \(L=1\).
If \(G_*\in U_j\) is its leading symbol, then
\begin{equation}\label{q:inverse-rank}
 v=\sum_{i=d}^{I-1}\rk(g:F_{i-d}\longrightarrow E/F_i)
     \ge (j-d)\rk(M_{G_*}|_U).
\end{equation}
Indeed \(gu\in F_i\) for \(u\in V_{i-d}\simeq F_{i-d}\)
means \(B'\star u\) is divisible by the parameter by injectivity
at fixed weight, equivalently \(B'\cup u=0\).
Higher source weights give zero by degree.
Independent symbol images from weight \(s\) contribute for
\(s+d\le i<s+j\). In particular \(j>d\) when \(v>0\).

For \(m=7,8,14\), compare the square of an actual lift \(x\)
of \(X\) with an actual lift of \(X^2\) by
\eqref{detected:flag}--\eqref{detected:variation}. Their
difference is a combination of \(1,x,y\) by weight, where \(y\)
is an actual lift of \(Y\). The constant column reads
\[
         P_0=gQ_0,\qquad [P_0]_{2k}=X^2,\quad [Q_0]_{2k-d}=Y .
\]
Indeed \(K_{x,x}(\mu)=y+\tau(y\mu)\), and the errors have
weight at most \(2k-d-1\). Thus \(j\ne k\) since \(XY\ne0\).
The remaining possibilities and the multiplication ranks
in the order displayed are
\[
\begin{array}{c|l|l|r}
 m&j&\rk M_{G_*}& v\text{ at least}\\\hline
 7 &3,4,5,6,8 &4,3,2,2,1&7\\
 8 &5,6,8,9,11,14 &4,4,3,2,2,1&14\\
 10&4,6,8,12 &3,2,2,1&6\\
 14&6,8,10,12,16 &4,3,2,2,1&14
\end{array}
\]
Only \(m=8,\ j=14\) needs one further unit of rank. At
\(i=4\) in \eqref{q:inverse-rank} both \(1,x\) contribute.
Otherwise \(g(x-a)=w\in F_4=F_3\) for some scalar \(a\).
Then \(P_0(x-a)=Q_0w\) has symbol \(X^3\) at weight nine
on the left, and weight at most eight on the right.

\subsection{The position inequalities}
The dimension \(D\) of the position space is at least
\(\varphi(R)\) by \eqref{q:eq:topdimension}. Thus \(D\ge8\)
for \(m=4,6\) and \(D\ge12\) for \(m=7,8,10,14\), since the
largest integers of totient below eight and twelve are eighteen
and thirty. Apply Proposition~\ref{q:edgeposition}. Recall
\(\gamma\equiv m\pmod 2\).
For \(\gamma<0\), \(D\le(2m-\gamma)/(m^2/b-\gamma)\),
too small in every case. For \(\gamma=0\), \(A_0D\le2b\),
strictly if \(A_0>m\). But \(A_0\) is at least
\(I,I-1,19,12,22\) for \(m=4,6,8,10,14\), respectively,
another contradiction.

For positive \(\gamma\), \eqref{q:positive-projection} gives
\(2\gamma v\le(m-2)(m-\gamma)\). If \(m=10,\gamma=4\)
this is equality, so both projections in its proof are sharp.
Thus the maximum \(p_i/H\) is \(2/3\), and every \(p_i\)
is zero or \(2H/3\). Consequently
\(H+4H^2=\sum p_i^2=(2H/3)mH\), so \(H=3/8\) and
\(D\le(2m-\gamma)H=6\).

In the remaining cases put \(\alpha=m^2/b\) and
\(\delta=\gamma-\alpha>0\). Summing \eqref{q:centered-edge}
using \(p_i\ge0,\ \sum p_i^2=H+\gamma H^2\) and
\(\sum|\alpha_i|^2=D+\gamma H\) gives
\[
 D\le\frac{2b}{A_0}-\frac{\alpha H-\delta b/A_0^2}{1+\delta H}.
\]
Here are all possibilities and lower bounds to substitute.
\[
\begin{array}{c|c|c|c|c}
 m&I&\gamma&A_0&H\\\hline
 6&7,9&2&I-2&4/5\\
 7&8&1&11&12/13\\
 10&13&2&11&2/3\\
 14&17&2,4&20&12/26
\end{array}
\]
The right side is below eight in the first row and below
twelve in the others, as required.

\begin{theorem}\label{small:main}
Under \eqref{primitive:range}, \(d=1\) implies homogeneity of
\(X\).
\end{theorem}
\begin{proof}
The polarization is invertible after localization by
Lemma~\ref{dtwo:unit}. The preceding exclusions exhaust
difference one.
\end{proof}
\subsection{The last two-string case}\label{high:section}
In difference at least two with invertible quantum polarization
only \(p=9,\ I=7\) in \S\ref{sp:two} remains. Here
\eqref{primitive:moment} gives \(G_X=176\). The two strings
give \(\dim V=14\), and both starts are detected.
Proposition~\ref{direct:pairs} and \eqref{direct:loss} yield
\(14\le n\le77/5\). At \(n=14\) the same proposition gives
\(G_X=14\cdot11\), impossible. Thus \(n=15\).
\section{The complete tangent system in dimension nine}\label{direct:spinor-section}

\begin{theorem}\label{high:main}
Under \eqref{primitive:range}, if \(d\ge2\) and \(L\) is a unit
after localization, then \(X\) is rational homogeneous.
\end{theorem}
\begin{proof}
By \S\ref{high:section} we need only treat \((p,I,n)=(9,7,15)\).
We first show that the velocities span at a general point of
\(X\). A degree comparison will then give the complete tangent
system on every evaluation fibre.

The smooth irreducible directions \(S^5\subset\PP^8\) on a
general \(F\) span by Proposition~\ref{direct:connected}.
Their secants fill \(\PP^8\). Otherwise projection from a general
tangent space gives a spanning image of dimension at most one
in \(\PP^2\) by Terracini's
lemma, of defect at least \(\delta(S)\ge4\) by
\eqref{direct:projection}, impossible. Thus the second jet
on \(H^0(F,L)\) is injective at a general point. Indeed the
third jet is injective by Corollary~\ref{direct:orders}, and
a leading cubic vanishes on every secant by the repeated-input
calculation in Proposition~\ref{direct:bound}.

Consequently \(t=0\) in \eqref{direct:first-bracket}.
Since \(I a_i\ge i d\,b_i\) by \eqref{direct:loss}, there is only
one bracket layer, so the velocities span at a general point of \(X\).
Hence \(15\le h^0(F,L)=8+g\) by \S\ref{q:marked-system} and
Lemma~\ref{minimal:models}(2). The genus \(g=1+L_x^9/2\) is
constant and \(\Pic F_x=\Z L_x,\ -K_{F_x}=7L_x\) on every fibre
by Proposition~\ref{minimal:geometric}. Thus the same lemma gives
\(g=7\) and embeds every \(F_x\) by \(|L_x|\) as a smooth
hyperplane section of \(\mathbb S_5\).

Put \(\cL=T_\pi^\vee\), and write the relative jet sequence
\begin{equation}\label{geom:jet-seq}
 0\to T_e^\vee\otimes\cL\to\cJ=J^1_{\su/X}\cL\to\cL\to0.
\end{equation}
By base change \(\mathcal E=e_*\cL\) has rank 15, and the velocity
map \(\Omega_X^1\to\mathcal E\) is generically an isomorphism.
On a general fibre \(C\) of \(\pi\), the first jet evaluation
\(e^*\mathcal E|_C\to\cJ|_C\) is onto by the complete embeddings.
On its kernel the second jet map to
\((\cL\otimes\Sym^2 T_e^\vee)|_C=\OO_C^{45}\) is generically
injective, hence injective as a sheaf map since the kernel is
locally free. Thus by \eqref{geom:jet-seq} and
Lemma~\ref{minimal:polar},
\[
 \deg_C e^*\mathcal E\le\deg_C\cJ=-2-9=-11=\deg_C e^*\Omega_X^1 .
\]
The determinant of the velocity map is generically nonzero.
Any nonempty zero divisor would have positive degree on \(C\)
since \(\rho(X)=1\), contrary to this inequality. Hence the
velocity map is an isomorphism everywhere, and the tangent map
gives the complete embedding on every fibre.

These hyperplane sections are projectively equivalent. Indeed
in the half-spin model of the dual space we may move a nonzero
form so its scalar coordinate is nonzero, by irreducibility.
After rescaling, exterior multiplication by the exponential
of a two-form removes its degree-two coordinate. The remaining
four-form in five variables is either zero, giving the closed
orbit, or is nonzero and belongs to a single projective orbit
with scalar coordinate one by change of basis. Only the second
orbit gives smooth sections, since a pure spinor gives a
tangent hyperplane. For instance the scalar functional on
even forms vanishes on the affine tangent space at the pure
spinor $e_1\wedge e_2\wedge e_3\wedge e_4$, whose infinitesimal
spin variations change exterior degree by at most two.

By Proposition~\ref{minimal:prop:families} the dominating unsplit
family has smooth evaluation, so it is beautiful in the sense of
\cite[\S2.4]{front:OSWF}. The tangent embeddings just obtained
satisfy the hypothesis at every point of the smooth Fano variety
\(X\) of Picard number one. Hence \(X\simeq F_4(4)\) by
Occhetta, Solá Conde and Watanabe \cite[Theorem~2.1]{front:OSWF}.
\end{proof}
\subsection{The characterization in Picard number one}
\begin{theorem}\label{family:main}
Let \(X\) be a smooth complex projective variety of Picard
number one. If \(X\) admits a beautiful family of rational
curves, then \(X\) is rational homogeneous.
\end{theorem}
\begin{proof}
Suppose there is a counterexample. Choose one of least dimension
\(n\) and then of largest pseudoindex. It is Fano by
Proposition~\ref{minimal:prop:families}. Hence \(n\ge2\),
and the pseudoindex is the degree \(p+2\) of the given family
by Proposition~\ref{family:descent}. It is bounded by \(n+1\)
by the proof of Proposition~\ref{q:generators}, justifying the
choice. By Theorem~\ref{minimal:theorem}
we may assume \eqref{primitive:range}, including the covering
lines on every evaluation fibre and the diagonal Hodge structure
of \(X\).

Theorem~\ref{q:shift} makes the point class of \(F\) invertible
after inverting \(\mathbf q\). If the polarization \(L\) is
not invertible there, Theorem~\ref{nu:theorem} gives the result.
In the unit case, Theorems~\ref{small:main} and~\ref{high:main}
cover all positive differences \(d=2I-p\), completing the induction.
\end{proof}
\divisionbreak
\division{Several contractions}
\section{The induction in Picard number at least two}\label{rays:section}

\subsection{Smooth contractions from families of curves}

Call a smooth projective variety \(X\) \emph{convex} if
\(H^1(\PP^1,\gamma^*T_X)=0\) for every morphism
\(\gamma:\PP^1\to X\). Equivalently, every such morphism is
free, since a negative summand would give nonzero first
cohomology after a double cover. Rational chain connectedness
means that a general pair of points can be joined by a chain of
rational curves. We can take such chains in one algebraic
family by countability, working over \(\C\).
In the convex case this also gives rational connectedness
directly. On a chain the normalization sequence gives
\(H^1(f^*T_X)=0\) by removing one end at a time. Thus its
two-marked stable map deforms to a map with smooth source,
allowing the two images to move. A component containing a
family dominant at the two ends therefore still dominates
\(X^2\) on its smooth-source locus.

\begin{lemma}\label{rank:contractions}
Let \(X\) be smooth projective, convex and rationally chain
connected. Then \(X\) is Fano and its curve cone is simplicial.
Every contraction of a face is smooth with convex, rationally
chain connected base and fibres. The curve cone of a fibre
maps isomorphically onto the face.
\end{lemma}
\begin{proof}
Consider numerical classes of nonconstant rational curves
which cannot be written as sums of two or more such classes.
They span the classes of all rational curves by induction on
degree for a fixed ample divisor. Select a maximal independent
set \(\beta_1,\ldots,\beta_r\) among them and a family for each.
They are proper since splitting and multiple covers are excluded.
The proof of Proposition~\ref{minimal:prop:families} gives
smooth surjective evaluations with connected fibres, using
Lemma~\ref{family:chain} for simple connectedness of \(X\).

For each subset \(J\) take the quotient \(q_J\) by chains of
the selected families in \(J\), as in
Lemma~\ref{minimal:smoothquotient}. Use the identity for the
empty set. In each fibre \(G\) the indicated curves have
independent classes even on \(X\), and their degrees determine
degree-two classes on \(G\). Thus \(b_2(G)=|J|\) and the image
of \(N_1(G)\) in \(N_1(X)\) is exactly the span of the
\(\beta_j\) for \(j\in J\).

The full quotient contracts every rational curve, so it is a
point. Consequently \(r=\rho(X)\). For each \(i\) take the
quotient omitting just \(i\). An ample class pulls back to a
positive multiple of the dual of \(\beta_i\), by the preceding
description of the fibre. Thus the dual basis is nef. The cone
is generated by the \(\beta_i\), and \(-K_X\) is ample since
it is positive on them all. The \(q_J\) are precisely the
contractions of the faces. Indeed, for \(J\subset K\) the
map \(q_K\) is constant on the connected fibres of \(q_J\)
and so factors through its normal base \(Z_J\). Thus the dual
classes with indices outside \(J\) descend to \(Z_J\), giving
\(\rho(Z_J)=r-|J|\) since every pullback annihilates the
indicated face. The dual classes with indices in \(J\) restrict
to a nef dual basis on the fibre.

The base and fibres are rationally chain connected, by
projection and construction respectively. On a rational curve
in \(G\) the pullback of \(T_G\) is the kernel of a surjection
from a generated bundle to a trivial bundle, hence generated
by splitting on \(\PP^1\). Any rational curve on the base lifts
over its normalization by Corollary~\ref{front:section-invariants},
since \(G\) is simply connected by Lemma~\ref{family:chain}.
The pullback of the base tangent bundle is therefore generated
as a quotient. This proves both convexity assertions.
\end{proof}

\begin{proposition}\label{rays:induction}
Suppose every smooth projective convex rationally chain
connected variety of dimension less than \(n\) is rational
homogeneous. Then so is every such \(X\) of dimension \(n\)
with \(\rho(X)\ge2\).
\end{proposition}

By Lemma~\ref{rank:contractions} and induction, contractions
with positive-dimensional base and fibres are smooth with both
homogeneous. When \(\rho(X)\ge3\), two-ray fibres either yield
a transitive action or force a product. For \(\rho(X)=2\) the
two bases replace the two-ray fibre. Their polarizations and
relation degrees determine which action to lift or which
incidence to recover.

\subsection{Lifting an action from a contraction}

Let \(a\) be a contraction with positive-dimensional base and
fibres. Each fibre \(D\) is a flag variety, so \(H^1(D,T_D)=0\)
by \cite[Theorem~2, p.~182]{raysDemazure}. Embed by a sufficiently
large anticanonical power. The Euler and normal sequences make
the projective orbit open in the Hilbert scheme. Thus the fibre
type is constant on the connected base, and isomorphism frames
give an algebraic principal bundle. The base is simply connected,
so we may reduce to \(\mathsf K=\Aut^0(D)\). This group is
semisimple of adjoint type by the corollary to
\cite[Theorem~1, p.~182]{raysDemazure}. For \(d=\dim D\),
\begin{equation}\label{rays:push}
 a_*c_1(T_a)^{d+1}=a_*\big(c_1(T_a)c_d(T_a)\big)=0 .
\end{equation}
Both are pullbacks of fibre integrals in \(H^2(B\mathsf K,\Q)=0\).

Suppose first \(\rho(X)\ge3\) and some contraction of a two-dimensional
face to \(W\) has indecomposable fibre \(D\). Then \(\mathsf K\) is simple
and \(D\) has two marks. One of its elementary projections \(D\to S\)
induces an isomorphism \(\mathsf K\simeq\Aut^0(S)\). Indeed
the only exceptional maximal parabolics for a simple adjoint group
are \(C_l(1),B_l(l),G_2(1)\), at most one per diagram. See
\cite[p.~118, footnote]{raysTits} for the complex case and
\cite[\S2 and Theorem~1, pp.~181--182]{raysDemazure} for the
parabolic formulation. As the connected group preserves
this projection, the elementary contraction base \(Y\) over \(W\)
is the associated \(S\)-bundle. This follows by uniqueness of the
contraction, since the two rays of each fibre map to the given rays
of \(X\). Thus the original principal bundle is a component of the
bundle of isomorphisms from \(S\) to the fibres of \(Y\to W\).

By induction \(Y\) is homogeneous, so \(Y\to W\) is a flag projection.
Indeed a supporting line bundle is a sum of the generators for the
marks retained on the base, with positive coefficients. Retain the simple factors
acting nontrivially on \(W\), take their simply connected covers and
write \(W=G/P\) for the resulting action. Composition on frames preserves
the chosen component by connectedness. A frame at the base point gives
\(P\to\mathsf K\) and \(X=G\times^P D\). The unipotent radical of \(P\)
acts trivially on \(S\), being normal and contained in the smaller
parabolic of a flag projection. Hence the action on \(D\) factors
through a Levi subgroup \(L\).

We use convexity to rule out a proper closed
\(L\)-orbit with a nontrivial normal action. For a maximal torus \(T\subset L\), take a generic positive integral
combination \(\lambda\) of \(w\alpha^\vee\), with \(\alpha\)
marked and \(w\in W_L\). These span by successive unmarked
reflections along each diagram. Choose the coefficients so that \(\lambda\)
separates distinct torus weights of an equivariant
anticanonical embedding. In this embedding
take a point \(x\in D\) of lowest \(\lambda\)-weight.
Such a point exists by taking a lowest weight limit, and
is fixed by \(T\) and the lowering Borel of \(L\).
All nonzero \(T\)-weights on \(T_xD\) pair positively with \(\lambda\).

For the closed orbit \(G\times^P Lx\), let
\(N=T_xD/T_x(Lx)\) be its normal space at \(x\).
On the simple root line through \(w^{-1}x\) for \(\alpha\),
the normal determinant has degree
\(-\langle\det N,w\alpha^\vee\rangle\ge0\).
Indeed the positive root group acts trivially on the fibre,
and the normal bundle of this orbit is generated along the
line as a quotient of the pullback of \(T_X\). Summing with the coefficients of \(\lambda\)
gives \(\langle\det N,\lambda\rangle\le0\). Thus all \(T\)-weights on \(N\) vanish. Hence \(L_x\) acts trivially,
since root operators shift weights. The normal bundle of \(Lx\)
in \(D\) is trivial, so every nonzero weight field in
\(\Lie\mathsf K\) is tangent to \(Lx\), its normal section vanishing
at \(x\). The fields tangent to a closed subvariety form a Lie subalgebra.
The nonzero weight spaces generate an ideal, since the zero
weight space normalizes them. By simplicity either \(T\) and hence
\(L\) act trivially, or \(Lx=D\). This gives a product or a
transitive action.

\proofheading{Complementary contractions}
Still assuming \(\rho(X)\ge3\), suppose every two-ray fibre
splits. Fix an elementary contraction \(p:X\to Y\)
and the complementary contraction \(q:X\to Z\). Put \(e=\dim X-\dim Y\).
On each two-ray fibre containing the first ray, \(p\) induces a product
projection. Thus \(M=c_1(T_p)\) vanishes on all other rays and is the
pullback of an ample rational class on \(Z\). As \((p,q)\) is finite
onto its image, \(\dim Z\ge e\). Strict inequality would give
\(\int_X M^{e+1}p^*A^{\dim Y-1}>0\) for \(A\) ample, contrary to
\eqref{rays:push}. Indeed at a general point \(\dd q\) is injective on
\(\ker\dd p\) and one more independent image direction is available,
so the product of the pulled back positive forms is strictly positive there.

For any complementary contractions with \(\dim Z=e\), including those
in Picard number two, write \(M=q^*D+p^*B\) using the complementary
divisor spaces. Then \eqref{rays:push} gives
\((e+1)B p_*((q^*D)^e)=0\), so \(B=0\). Likewise \(c_1(T_q)\) comes from
\(Y\). Comparing the expressions for \(-K_X\) shows that the ramification
divisor of the finite surjection to \(Y\times Z\) is numerically trivial.
It is empty, and the product is simply connected, so
\((p,q)\) is an isomorphism. This finishes the case
\(\rho(X)\ge3\) and the case of complementary dimensions
when \(\rho(X)=2\).

\subsection{Two contractions and a divisibility property}\label{rays:two}

Take \(\rho(X)=2\) and complementary contractions as above.
Only strict inequality remains. Write
\[
\begin{gathered}
 Y\xleftarrow{p}X\xrightarrow{q} Z,\quad E=X_y,\quad F=X_z,\\
 (e,f)=(\dim E,\dim F),\qquad c=\dim Z-e=\dim Y-f>0.
\end{gathered}
\]
All four spaces \(Y,Z,E,F\) are homogeneous of Picard number one.
Write \(H,K\) for the ample generators on the two bases and their
pullbacks. For a space \(V\) of Picard number one with ample generator
\(A\), put \(P_V(t)=\chi(V,tA)\), \(i_V A=-K_V\).

\begin{lemma}\label{rays:divides}
The restrictions \(K|_E,H|_F\) are primitive and
\[
 P_E(b)P_F(a)\mid\chi(X,aH+bK),\qquad P_E\mid P_Z,\quad P_F\mid P_Y.
\]
\end{lemma}
\begin{proof}
Form the full flag bundle of the principal bundle for \(p\). Characters
in the root lattice define line bundles, giving rational classes
\(D_\lambda\) for rational weights, with dominant weights relatively nef.
The Euler polynomial of \(D_\lambda+p^*M\), with \(M\) any base class,
is alternating in \(\lambda+\varrho\), where \(\varrho\) is the half sum
of positive roots. Indeed for a simple projection with fibre \(\one\)
the relative anticanonical class \(l=D_\alpha\) has square pulled back
from its base by the argument after \eqref{front:pushmoment}.
For fibre degree \(d\), subtracting \(dl/2\) leaves a
pullback. The remaining factor in Riemann--Roch is
\(e^{(d+1)l/2}(l/2)/\sinh(l/2)\). Even powers of \(l\) push forward
to zero, and the shifted simple reflection reverses \(d+1\) while
preserving the pullback part.

Thus all positive coroot forms on the shifted weight divide the
polynomial simultaneously. If \(K|_E=t\omega_i\), take
\(\lambda=bt\omega_i\) and adjust \(M\) linearly to obtain the pullback
of \(aH+bK\). The flag projection to \(X\) preserves Euler characteristics.
The product of the forms gives the factor \(P_E(bt)\) by the Weyl formula.
At \(a=0\) this divides \(P_Z(b)\). Its root \(-1/t\) is at most \(-1\),
since each Weyl root of the latter polynomial is minus the height of a
positive coroot divided by one of its nonzero simple coefficients.
Thus \(t=1\). Interchange the projections and use coprimality.
\end{proof}

For \(Z=\PP^d\) or a smooth quadric \(Q^d\) (\(d\ge3\) for
quadrics), this gives \(E=\PP^{r-1}\), \(r=i_E\).
Indeed \(P_E\) has roots \(-1,\ldots,1-r\) by Kodaira vanishing,
and none outside \([1-r,-1]\) by the Weyl formula and Serre duality.
In \(P_Z\) only the extra quadric root \(-d/2\) could increase
the count in this interval. Symmetry would force \(r=d\), hence
\(e=d\), contrary to \(c>0\). Thus \(r=e+1\) and
\eqref{minimal:high-index} applies.
Also, for \(Z=S_m=\OG^+(m+1,2m+2)\), \(m\ge3\),
the root \(-2\) is simple (the relevant heights are \(2m+2-i-j\)
for \(1\le i<j\le m+1\)). This rules out \(E=\Gr(k,r)\) with
\(2\le k\le r-2\), where the two neighbours already give a double root.

\subsection{Two contractions and their Chern numbers}

Set \((y,z,r,s)=(i_Y,i_Z,i_E,i_F)\) and \(u=y-s,\ v=z-r\). Then
\[
 c_1(T_p)=rK-uH,\qquad c_1(T_q)=sH-vK .
\]
By \eqref{rays:push}, \(p_*K^{e+1}=(e+1)(u/r)(\int_E K^e)H\).
The positivity argument above, with \(\dim Z>e\), gives \(u,v>0\).

For a one-marked space \(V=G/P_i\) use the signed list
\(n(V)=\sum n_j[j]\) defined by
\(\sum b_{2j}(V)t^j=\prod(1-t^j)^{n_j}\). Let \(h_V\) be its largest
weight. With \(C_{ij}=\langle\alpha_i,\alpha_j^\vee\rangle\) put
\[
 L_V=\frac{2\int_V A c_{\dim V-1}(T_V)}{\chi_{\rm top}(V)}
      =(2C^{-1}\mathbf 1)_i,\qquad \Delta_V=L_V-\dim V .
\]
Here we used \eqref{front:root}. Applying \eqref{front:pushmoment}
and Lemma~\ref{minimal:lem:LH} to the two contractions gives
\begin{equation}\label{rays:pair}
 n(Y)+n(E)=n(Z)+n(F),\qquad
 L_Z=L_E+(u/r)L_Y,\quad L_Y=L_F+(v/s)L_Z .
\end{equation}
For instance the functional on \(K\) computed over \(Y\) has fibre
contribution \(L_E\), and \(p_*(Kc_e(T_p))=\chi_{\rm top}(E)(u/r)H\)
by \eqref{rays:push}. In particular \(uv<rs\).

The signed list subtracts the Levi Weyl degrees (including one)
from the full Weyl degrees. Indeed the compact groups are connected
of equal rank, so apply
\cite[Théorème~26.1(b),(c) and Proposition~27.1, pp.~191,194]{rankBorel}
and \cite[Theorems~A,B, pp.~778--779]{rankChevalley}.
Thus \(h_V\) is the Coxeter number, one above the highest coroot
height, and occurs once.

\begin{lemma}\label{rays:top}
One has \(h_Y=h_Z=h>\max(h_E,h_F)\).
\end{lemma}
\begin{proof}
The two Serre symmetries turn divisibility of the Hilbert
polynomials into a translation of their roots. We keep track of
the denominator to compare heights across different root systems.
Let \(a\) be the marked coefficient of the highest coroot for \(F\).
The Weyl root \(-t=-(h_F-1)/a\) of \(P_F\) has reduced denominator
\(a\). Indeed in classical types \(a\le2\) and \(h_F\) is even
when \(a=2\), while in exceptional types \(h_F-1\) is prime.
Serre duality on \(F\), divisibility \(P_F\mid P_Y\) and Serre
duality on \(Y\) give successively the roots \(t-s\) and
\(-t-u\). The latter still has denominator \(a\), so its coroot
in \(Y\) has marked coefficient at least \(a\). Hence
\(h_Y-1\ge a(t+u)>h_F-1\).
Similarly \(h_Z>h_E\), and \eqref{rays:pair} proves the claim.
\end{proof}

\proofheading{A pairing on divisor classes}
We shall compare the roots of the same vector bundle on two flag
spaces. For this we need a pairing that is preserved by smooth
pullback and makes the relative roots orthogonal to the base.
The functional in \eqref{front:pushmoment} gives the first term.
On a smooth projective \(N\)-fold with Euler number \(e_0\ne0\), put
\[
 [A,B]=\frac{\mathfrak c(A)\mathfrak c(B)}{e_0^2}
       -\frac{1}{e_0}\int AB\,c_{N-2}(T).
\]
The tangent sequence shows that smooth pullback preserves this
form when defined on both spaces. Indeed for pulled-back classes
only the top relative Chern class contributes after integration
along the fibre, and its integral cancels against the Euler factor.
We take negative Chern indices to give zero.

On a full flag bundle with connected structure group the pairing is
Weyl invariant on the relative weights, which are orthogonal to
the base. Indeed for each simple line projection the relative root
\(l\) satisfies \(\mathfrak c(l)=e_0\) and \(l^2\) is pulled back.
The tangent
sequence then gives \(\int l A c_{N-2}(T)=\mathfrak c(A)\) for any
pullback \(A\) along that projection. Thus \([l,A]=0\). This is
the orthogonality for the simple reflection, since every invariant
weight descends rationally to the partial flag. Here one can take
a multiple in the root lattice to work with adjoint groups.

On an absolute full flag of a simple group this form is positive
definite. By irreducibility it suffices that
\(\sum_{\alpha>0}[\alpha,\alpha]>0\), which follows since
\(\sum_{\alpha>0}\alpha^2=0\) by the trivial adjoint bundle.
In particular \([H,H]>0\) by comparing \(X\) and the full flag
over \(Y\). On the flag refining \(p\), the sum of the relative
positive roots outside the Levi is \(c_1(T_p)=rK-uH\).
This identifies the marked relative weight, and likewise for \(q\).
Orthogonality of the relative
weights \(K-(u/r)H\), \(H-(v/s)K\) to their respective bases gives
\begin{equation}\label{rays:means}
 (u/r)[H,H]=[H,K]=(v/s)[K,K].
\end{equation}

We need a constraint on both ratios in \eqref{rays:pair}.
Take a line in \(F\). By Lemma~\ref{rays:divides} it maps
isomorphically to a line in \(Y\) and so gives a section of
\(p\) over that line with \(K\)-degree zero. By
\cite[Théorème~1.1 and Corollaire~1, p.~122]{minimal:Groth}
for the connected reductive group \(\Aut^0(E)\), the restriction
of the principal bundle for \(p\) comes from a dominant cocharacter
\(\lambda\), taking weight \(d\) to degree \(d\).
Write \(E=G/P_i\). The highest weight point gives a section
\(C_0\) of minimum \(K\)-degree. Indeed embed by a multiple of
\(\omega_i\) in the root lattice. The highest weight line is a
summand of maximum degree in the associated vector bundle, hence
has degree at least that of any line subbundle. The relative
hyperplane class differs from the corresponding multiple of \(K\)
only by a class from the base. As \(K\) is nef, \(K C_0=0\).
The relative tangent bundle has degree
\(-r\langle\omega_i,\lambda\rangle\) on \(C_0\), so
\begin{equation}\label{rays:small}
 \frac ur=\langle\omega_i,\lambda\rangle
       \in\sum_j\Z_{\ge0}(C^{-1})_{ij}.
\end{equation}
The same condition holds for \(v/s\) with the diagram of \(F\).
Since \(uv<rs\), we may interchange the sides to have \(u<r\).
The entries below one of \(C^{-1}\) suffice. In \(A_{r-1}\) the
entry is \(\min(i,j)(r-\max(i,j))/r\), so \(u\) is a multiple of
\(i\) or \(r-i\), since contributions from both sides sum to at least
one. Using the full connected automorphism group, the remaining entries
are \(1/2\) between vector and spinor nodes in \(D\), \(3/4\) between
spinor nodes of \(D_5\), and \(2/3\) between \(1,6\) in \(E_6\), up to
symmetry. Indeed the small entries in \(B,C\) are in the exceptional
rows for the automorphism group. Thus \(E\) is ordinary Grassmann,
an even quadric, spinor, or \(E_6(1)\), and \(h_E=r,\ L_E=e\).
The same rule applies to \(F,v/s\) if \(v<s\).

\begin{lemma}\label{rays:surface}
If \(e>u\) or \(f>v\), the class \(HK\) is outside the sum of the
two pullback spaces in degree four and the restrictions
\(H^4(Y,\Q)\to H^4(F,\Q)\), \(H^4(Z,\Q)\to H^4(E,\Q)\) are injective.
\end{lemma}
\begin{proof}
For \(e>u\) the relative space of lines of \(q\) maps to the space
of lines of \(Y\) with dimension difference
\((\dim Z+f+s-3)-(\dim Y+y-3)=e-u\), by freeness and primitivity.
Some line admits a complete curve of lifts. Its parameter curve is
nonconstant in \(Z\), since the inverse image of a line under the
finite map \(F\to Y\) has only finitely many curve components.
On the universal surface the two base classes of degree four vanish
and \(HK\) has positive degree. The other inequality works symmetrically.

The two pullback rings intersect in constants by
Lemma~\ref{front:reach}, taking \(X\times_Y X\) and
\(X\times_Z X\) as steps. Indeed both contractions are smooth
and any prime divisor meets the general fibre of at least one
of them, since the two rays span. Now the kernel of restriction to \(F\)
in degree four is \(q^*H^4(Z,\Q)\oplus\Q HK\) by Leray--Hirsch.
Interchange the sides for \(E\).
\end{proof}

\subsection{Subspace incidence}

We first treat classical bases. Use \(A_i=\Gr(i,h)\) and, for \(h=2m\),
\[
\begin{aligned}
 B_i&=\OG(i,2m+1),&\qquad C_i&=\IG(i,2m),\\
 D_i&=\OG(i,2m+2),&\qquad S_m&=\OG^+(m+1,2m+2).
\end{aligned}
\]
Here \(i<m\) in \(B,D\), \(i\le m\) in \(C\).
The maximal odd orthogonal space is also \(S_m\). Count \(C_1\) as
projective, \(Q^4\) as \(\Gr(2,4)\), \(S_3\) as \(Q^6\).
Write \(T(d)=d(d+1)/2\). The Weyl degrees and inverse Cartan
matrices give \(\Delta_V=T(d)\) with the following values of
\(d\) and \(L_V\).
\begin{equation}\label{rays:classical}
\begin{array}{c|ccccc}
 V&A_i&B_i&C_i&D_i&S_m\\\hline
 d=h-i_V&0&i&i-1&i-1&0\\
 L_V&i(h-i)&i(h+1-i)&i(h-i)&i(h+1-i)&T(m)
\end{array}
\end{equation}
Moreover
\begin{align*}
 n(A_i)&=\sum_{k=1}^i([h-i+k]-[k]),&
 n(B_i)=n(C_i)&=\sum_{k=1}^i([h-2i+2k]-[k]),\\
 n(D_i)&=n(B_i)+[m+1]-[m+1-i],&
 n(S_m)&=n(C_m).
\end{align*}
For all types \(i_V\le h_V\). Recall the neighbour count
for \(b_4(V)\) before \eqref{front:root}.

\begin{lemma}\label{rays:parameter}
Let \(W\) be the space of \(k\)-planes in one of the four ambient
spaces above, isotropic when there is a form. Fix a component, and
write \(P\) for the Plücker class, \(-K_W=aP\). Let \(\delta=1\) for
an orthogonal form and \(0\) otherwise. Suppose \(V\) is a classical
one-marked space with \(h_V=h\) and \(g:V\to W\) pulls \(P\) back to
\(t>0\) times the ample generator. If
\[
 i_V=ta,\qquad tL_V=k(h+\delta-k),
\]
then \(g\) is an isomorphism.
\end{lemma}
\begin{proof}
In types \(A,B,C,D\) respectively, adjunction gives
\(a=h,h-k,h+1-k,h+1-k\) and in all cases
\[
 \dim W=k(h+\delta-k)-T(h-a).
\]
Indeed a form cuts out the zero locus of its restriction to the
tautological bundle, a section of the symmetric or exterior square
of the dual. This includes the submaximal even orthogonal case.
For \(t=1\) the dimensions agree by \eqref{rays:classical}.
Since \(ta\le h\), the only other possibility is \(t=2,\ a=m\)
at a maximal orthogonal space. Then \(i_V=h\) and
\(\dim V=L_V=T(m)=\dim W\). Thus \(g\) is finite surjective, and
\(g^*(-K_W)=-K_V\) gives empty ramification divisor. Now \(W\)
is simply connected.
\end{proof}

\proofheading{Recovering an incidence family}
Suppose every \(q|_{E_y}\) is an isomorphism onto a translate of the
standard subvariety in \(Z=G/P_j\) of a fixed connected subdiagram
\(J\) containing \(j\). Its stabilizer is the parabolic marked at the
outside neighbours \(\partial J\). Indeed the subvariety is the orbit
of that parabolic, and adding a negative simple root group at the
boundary enlarges the component through \(j\), increasing its dimension.
The finite map to the product is a closed immersion by fibrewise
surjectivity on structure sheaves and Nakayama's lemma. Hence \(Y\)
maps to the closed Hilbert orbit \(G/P_{\partial J}\) and \(X\) is the
pullback of its universal incidence. Each projection to \(G/P_k\),
\(k\in\partial J\), is nonconstant since otherwise all members lie in
a translate of the proper orbit of \(P_k\) through the base point of
\(Z\). Thus \(\dim Y\le\dim G/P_k\) by Picard number one. If the boundary
is a singleton and the four spaces agree individually with those of
the corresponding flag, comparing \(rK-uH\) with the standard relative
anticanonical class shows that the parameter map preserves the ample
generator since \(u>0\). Indeed the coefficient of \(H\) would
be \(-ut\) if the pullback were \(tH\). Equal dimension and
degree then give an isomorphism.
We use this argument in either direction.

\proofheading{Following neighbours}
Consider a polarized map of one-marked spaces, with simply laced
source and long target mark. By the discussion after
\eqref{front:root}, at a long mark \(c\) the line space is marked
at its neighbours, since the stabilizer of the simple Schubert line
contains the Borel and every negative simple root group
except the neighbours. Indeed the other groups preserve
the line by rank one or commutation, whereas adjoining a
neighbour sweeps out a higher-dimensional rank-two orbit.
The universal line has relative anticanonical
class \(\alpha_c=2\omega_c-\sum_{d\sim c}(-\langle\alpha_c,\alpha_d^\vee\rangle)\omega_d\).
The map sends lines isomorphically to lines. Comparing these classes
on the universal families assigns each source neighbour to exactly
one target neighbour across a single edge, since the pullback
coefficients are nonnegative integers. Indeed the coefficients
of each source generator in the neighbour sum must add to one.

An unused target neighbour gives a constant parameter.
A neighbour used once gives a polarized map between the two
corresponding one-marked spaces, since its parameter pulls back
just one generator. This map preserves incidence with the preceding
map, so we can repeat. The preceding parameter is prescribed because
a line incident throughout to a fixed neighbour has that parameter,
by the line description inside the subdiagram deleting that neighbour.
Since adjacent incident pairs extend to marked lines, the preceding
parameter pulls back precisely the preceding generator. Thus we
continue without backtracking.

All unused parameters fix a subdiagram variety containing the
original image. Indeed the successive parameters of any source
flag are incident on adjacent vertices and hence form one flag,
since different branches at a vertex vary independently under
the Levi factors. These constructions work in connected families
with connected structure group, by constancy of the coefficients
and descent under flag projections. In particular an unused
parameter for \(F_z\to Y\) gives a map from \(Z\), nonconstant
by surjectivity of \(p\).

For \(\Gr(b,W)\to\Gr(j,V)\) the two source neighbours, if assigned
to one vertex, force the image into a star or top by the unused
parameter (immediate at an end). Otherwise the entire chain embeds,
as there is at most one forward neighbour. Its boundary gives an
interval \(A\subset U\subset B\) with \(\dim B/A=\dim W\) and
\(\dim U/A=b\) or \(\dim W-b\). Equality of dimension and degree
gives an isomorphism onto it. A star fixes a \((j-1)\)-plane below
the members and a top a \((j+1)\)-plane above them.

Let \(Z\) be an internal Grassmannian, meaning \(A_j\) with
\(2\le j\le h-2\), or \(B_j,C_j,D_j\) with \(2\le j<m\).
If \(u<r\), then after possible duality in type \(A\) we claim
\begin{equation}\label{rays:interval}
 X=\Gr_Y(j,B),\quad g:Y\to Z_r,\quad B_y=g(y),\quad
 c_1(B^*)=\nu H,\quad u=j\nu .
\end{equation}
Here \(Z_r\) parametrizes \(r\)-planes in the same vector space,
totally isotropic in the presence of a form, in a fixed component.
If \(E\) is nonlinear, \(e\ge r>u\), so Lemma~\ref{rays:surface}
gives \(b_4(E)\ge2\). The list after \eqref{rays:small} forces an
ordinary Grassmannian. If one image lies in a star or top they all
have the same type. Indeed the pullback rank in degree four from
the ambient ordinary Grassmannian is two for nonlinear intervals
by the second Chern classes of the tautological and quotient bundles,
at most one for stars or tops, and constant in the family. The latter
two types are closed and disjoint. Their fixed spaces vary nontrivially
since \(q\) is onto. For the tautological \(U\) and the centre \(A\)
or ambient \(B\), with \(c_1(A^*)=\mu H,\ c_1(B^*)=\nu H\), one has
respectively
\[
 c_2(U)=c_2(A)+\mu H(K-\mu H),\qquad
 c_2(B)=c_2(U)-K(K-\nu H).
\]
Both contradict Lemma~\ref{rays:surface}. A linear image is itself
an interval, so all images are intervals of width \(r\).

Intersection and span have constant dimensions by semicontinuity,
since their difference is fixed. They define subbundles \(A,B\).
Indeed the incidence of a space contained in every member is closed
by openness of the smooth family map, and likewise for containment
in the other direction. In constant dimension the reduced graph is
finite birational over a normal base. Thus \(X=\Gr_Y(a,B/A)\),
\(a=j-\rk A\). Computing \(c_1\) of \((U/A)^*\otimes(B/U)\) gives
\(u=(r-a)\mu+a\nu<r\), so one end is constant. By surjectivity it is
zero or the whole ambient space. The latter would make a nonzero
lower space orthogonal to the ambient space when a form is present.
After possible duality, \(A=0\). Every pair of vectors in \(B_y\)
fits in one member, proving isotropy and \eqref{rays:interval}.

\proofheading{Internal bases}
Let \(Z\) be any internal Grassmannian with \(u<r\).
This always applies to internal ordinary \(Z\), since
\(z=h\ge y\) and \(uv<rs\) imply \(r+s>y\).

The tautological \(j\)-plane \(U\) pulled back from \(Z\)
is a subbundle of the \(r\)-plane pulled back from \(Y\).
To determine the index of \(Y\), compare the Chern roots of \(U^*\)
using these two descriptions.
On the complete flag bundle of \(B\) over \(Y\), let
\(x_1,\ldots,x_r\) be the roots of \(B^*\), the first \(j\)
those of \(U^*\), using \eqref{rays:interval}.
They are symmetric for \([\ ,\ ]\) by relative Weyl invariance,
since their mean comes from \(Y\).
The first two can also be compared on the full flag over \(Z\),
since both flags map smoothly to the flag of \(U\) over \(Z\).
In ordinary type all \(h\) coordinates there are symmetric
with sum zero, so \([x_1,x_2]=-[x_1,x_1]/(h-1)\).
In isotropic type \([x_1,x_2]=0\) by Weyl sign changes,
using a third position in even orthogonal type.

All diagonal entries agree and are positive, as can be
checked on the full flag over \(Z\). Summing the first \(j\) or all \(r\) roots gives
\[
 \frac{[K,K]}{\nu^2[H,H]}=\frac jr
 \begin{cases}
 (h-j)/(h-r)&\text{ordinary},\\
 1&\text{isotropic}.
 \end{cases}
\]
By \eqref{rays:means}, \(s=\nu(h-j)\) or \(s=\nu v\),
respectively. Thus \(y=s+j\nu\) is \(\nu\) times the
Plücker coefficient of \(-K_{Z_r}\), and
\(\nu L_Y=r(h+\delta-r)\) by \eqref{rays:pair}, with
\(\delta=1\) in orthogonal type, zero otherwise.
Lemma~\ref{rays:parameter} gives the flag.

Finally \(Z=C_m,\ m\ge3,\ u<r\) is impossible. Its Veronese
line directions (see the discussion after \eqref{front:root})
exclude planes. All possibilities for \(E\)
after \eqref{rays:small} except \(\one\) contain planes, for instance
from a marked \(A_2\). Hence \(r=2,\ u=1\) and \eqref{rays:pair}
gives \(L_Y=2(m^2-1)>m(m+1)\), exceeding the nonordinary classical bound.

\subsection{Lifting vector fields}

We use only \(E=\PP^{r-1}\), \(Q^5\) or \(S_t\) with \(t\ge2\),
where \(S_2=\PP^3\). Put \(\mathsf K=\Aut^0(E)\).
Let \(\pi:D\to Y\) be the associated bundle of closed orbits in
\(\PP(\Lie\mathsf K)\), with relative hyperplane bundle \(L\).
For projective space this is the incidence of lines and hyperplanes
(rank-one operators of square zero). For the orthogonal group in
dimension \(r+2\) it is the isotropic two-plane variety, by the
exterior square description of the adjoint representation.

\begin{lemma}\label{rays:lift}
Suppose \(\rk\mathsf K<\rk\Aut^0(Y)\). If \(L+bH\) is nef
with \(rb<y\), then \(X\) is homogeneous. One may take
\(b=u\) for projective space and \(b=2u/r\) for \(Q^5\).
\end{lemma}
\begin{proof}
By adjunction in the product of dual projective spaces or in
the two-plane Grassmannian,
\(-K_D=(r-1)L+yH\), since the fibre group has no characters.
Thus \(L-K_D=r(L+bH)+(y-rb)H\) is ample by relative ampleness.
Kodaira vanishing gives \(H^1(D,L)=0\).
The adjoint representation is a summand of the hyperplane
sections by simplicity, the Killing form and complete reducibility.
Thus \(p_*T_p\) is a summand of \(\pi_*L\), so Leray gives
\(H^1(X,T_p)=0\) since \(R^1p_*T_p=0\).

The connected automorphism group of \(X\) preserves the contracted
ray and hence acts on \(Y\), surjectively by the tangent sequence.
A simple factor in a Levi subgroup therefore lifts the action of
the simply connected cover \(G\) of \(\Aut^0(Y)\), since
\(\Aut^0(X)\) is linear by anticanonical embedding.
Write \(X=G\times^P E\). By rank, the Lie kernel on the Levi
of \(P\) contains its centre or a simple factor. Either acts
nontrivially on the marked simple root space, since every Levi
component meets the mark. Thus this root space acts trivially
on \(E\), and generates the unipotent radical under the Levi and
brackets. The preceding Levi argument applies.

For projective fibres write \(X=\PP_Y(V)\),
\(V^*=p_*\OO(K)\) by primitivity, so \(c_1(V^*)=uH\).
At a flag \(\ell\subset W\) of line and hyperplane,
\(L+uH=c_1(\ell^*)+c_1(W^*)\) is nef.
Indeed the second term is the pushforward of \(K^{r-1}\)
on \(\PP_D(W)\). For \(Q^5\), push \(K^2\) along the universal
line on \(D\). This gives \(L+(2u/r)H\), since \(K-(u/r)H\)
is the orthogonal hyperplane class.
\end{proof}

\subsection{Projective spaces and quadrics}

Here \(Y=\PP^{h-1}\) or \(Q^{h-\epsilon}\). Take
\((\delta,\epsilon)=(1,0)\) for projective space and \(\delta=0\),
\(\epsilon=0,1\) for quadrics. Give priority to projective space and
retain \(Q^3\), with \(Q^4\) already treated. No inequality \(u<r\)
is assumed. By Lemma~\ref{rays:divides} and its consequence,
\(F=\PP^{s-1}\). The images in \(\PP(V)\) are linear, giving
\(X=\PP_Z(B)\) in the lines convention and
\(g:Z\to\Gr(s,V)\) with \(c_1(B^*)=vK\) by the relative Euler
sequence. For quadrics the spaces are totally isotropic and
\(s\le m+1-\epsilon\). Put \(D=h-z\). By \eqref{rays:pair},
\begin{equation}\label{rays:linear}
\begin{aligned}
 vL_Z&=s(h+1-\delta-s),\qquad r=h-D-v,\qquad u=h-\epsilon-s,\\
 \Delta_Z-\Delta_E&=u(D+v-\delta)/r-1+\delta.
\end{aligned}
\end{equation}
The first
equality already supplies the \(L\)-condition of Lemma~\ref{rays:parameter}
for the map from \(Z\) to the space of linear spaces in \(Y\).

Suppose \(D=0\). For projective \(Y\) we get \(v=1\) since
\(\Delta_Z=0,\ \Delta_E\ge0\). For a quadric \(Y\), the same signs give
\(uv\le h-v\) and \(u\ge m-1\), so \(v\le2\). If \(v=1\) the integer
\(\Delta_E=1-u/(h-1)\) lies strictly between zero and one.
Thus \(v=2,\ u=m-1,\ s=m+1-\epsilon\). In either case \(z=h\)
is \(v\) times the Plücker coefficient of the target anticanonical
class, so the lemma applies.

If \(Z=Q^{h-1}\), interchange two quadric bases to put any even
quadric in the preceding case. Then \(E\) too is projective and
\(r=s\le m\). For projective \(Y\) we get \((h-s)^2=h\), giving
only \(h=4,s=2,v=1\), covered by Lemma~\ref{rays:lift} on \(Q^3\).
For odd quadric \(Y\) we get \((h-s)^2=h+s\), which forces \(m\le3\)
and gives only two copies of \(Q^5\) with \(r=s=3\).
Here \(X=\PP_Z(B)\) with \(B\subset V\otimes\OO_Z\)
of rank three and \(c_1(B^*)=2K\). A jumping line will give a rational curve
which is not free.

Indeed some line \(l\subset Z\) has \(B|_l=\OO^2\oplus\OO(-2)\).
Otherwise all splittings are \(\OO\oplus\OO(-1)^2\), so every
line has a unique lift of \(H\)-degree zero. Such a lift lies in a fibre of \(p\) and is a line there
since its \(K\)-degree is one. Conversely every line in a
\(p\)-fibre maps isomorphically to a line in \(Z\).
The relative line
space of \(p\) would map finitely and birationally to \(\OG(2,7)\),
hence isomorphically by normality. But the former is a dual
plane bundle of Picard number two and the latter has Picard number one.
For \(S=\PP_l(\OO^2)\subset X\) use the normal sequence
through \(q^{-1}(l)\). The inner normal line is the homomorphism
bundle from the tautological subline to \(\OO_l(-2)\), and
\(N_{l/Z}=\OO(1)^3\oplus\OO\) by the quadric equation. This gives
\[
 0\longrightarrow\OO(-2,1)\longrightarrow N_{S/X}
 \longrightarrow\OO(1,0)^3\oplus\OO\longrightarrow0 .
\]
Put \(U,V\) equal to the spaces of linear forms on the first
and second factor of \(S\), respectively. By Serre duality the
three extension classes from \(\OO(1,0)\) belong to
\(H^1(\OO(-3,1))=U^\vee\otimes V\). There is a nonzero map
\(A:V\to U\) annihilating all three under the trace pairing,
since \(\dim\Hom(V,U)=4\).

If \(A=u\otimes v^\vee\) has rank one, restrict to the horizontal
line over \([v^\vee]\). After twisting by \(-1\), the boundary
map from the three constant sections to
\(H^1(\OO(-3))=U^\vee\) has image annihilated by \(u\).
Thus \(H^1(N_{S/X}|_{\PP^1}(-1))\ne0\).
If \(A\) is invertible, restrict to the graph of the isomorphism
inducing \(A\) on linear forms. On the graph the three extension
classes in \(H^1(\OO(-2))\) are their contractions with \(A\),
hence zero. The fourth lies in \(H^1(\OO(-1))=0\), so
\(\OO(-1)\) is a quotient of the restricted normal bundle.
Both cases contradict generation of the normal bundle along
every rational curve by convexity.

For \(Z=B_k,C_k,D_k,\ k\ge2,\ m\ge3\), including \(C_m\), we may assume
\(u\ge r\) by the internal isotropic case. Thus
\(s\le D+v-\epsilon\le k+v\).
If \(v\ge2\), then
\[
 2k(h-k)\le vL_Z\le s(h+1-s)
\]
forces \(s>k+1\), since the right side is at most
\((k+1)(h-k)\) up to \(k+1\) on integers. But then
\(vk(h-k)\le s(h+1-s)<s(h-k)\), contradicting \(s\le k+v\le kv\).
Thus \(v=1\) and \(s\le D+1\le m<z\).
Apply Lemma~\ref{rays:lift} to the projective bundle over \(Z\),
whose fibre group has rank \(s-1<m\).

\subsection{Spinor bases}

Let \(Z=S_m,\ m\ge4,\ u<r\), and put \(M=T(m)\).
We may assume \(Y=S_m\) or \(Y=B_i,C_i,D_i\) with \(i\ge2\).
For \(E=\one\) apply Lemma~\ref{rays:lift}.
By \eqref{rays:small} and the double-root exclusion after
Lemma~\ref{rays:divides}, the remaining possibilities are projective
space, \(S_t\) for \(t\ge3\), \(Q^{2t}\) for \(t\ge4\), and \(E_6(1)\).

Follow neighbours for \(E\to S_m\) starting at \(m+1\).
At the next vertex \(m-1\), leaving \(m\) or \(m-2\) unused
puts the image in the \(\PP^m\) of neighbours of an opposite
maximal space or in \(S_2=\PP^3\), respectively. In the second
case either both are unused or the full \(S_2\) occurs, by the
list and dimension. Using both vertices requires a fork at the
second source vertex, so \(E=S_t\). The assignment then continues
along the chains (an arm of length greater than one
cannot terminate at \(m\)), giving the full standard \(S_t\) by dimension
and degree.

For a full \(S_t\), including \(t=2\), let \(U\) be the spinor
tautological bundle and \(B\subset U\) the fixed subspaces over \(Y\)
of rank \(a=m-t\). Then \(T_p=\bigwedge^2(U/B)^*\) gives
\(t c_1(B^*)=uH\), so \(u=t\). By \eqref{rays:pair},
\[
 L_Y=2(M-T(t))=a(2m+1-a).
\]
For \(Y\ne S_m\) this implies \(a\ge2\) and \(i<2a\), since
\(L_Y\ge i(2m-i)\). Hence always \(y>2t\) and
\(\rk\Aut^0(Y)>t+1\). Apply Lemma~\ref{rays:lift} since
the adjoint orbit for \(B^\perp/B\) parametrizes isotropic
two-planes \(C/B\), so \(L+H=c_1(\det C^*)\) is nef.

Otherwise \(e\le m\) and the opposite parameter gives
\(\dim Y\le M\). If \(Y=S_m,C_m\), then
\(s\le h_F=h_E=r\le m+1\).
For \(Y=S_m\) this forces \(r>m\), giving the full space of
neighbours and the standard incidence. For \(Y=C_m\) we have
\(2u-r=r(m-2e)/m^2\). Since \(e\ge r-1\), the right side is nonintegral for
\(r=m+1\). Otherwise it has absolute value less than one except
at \(r=e=m\), which would give \(2u<r\) for a nonlinear fibre.
But \(2u=r,\ m=2e\) give \(s=m+1-r/2>r\) as \(m\ge 2r-2\) and \(r>2\).

Finally put \(b=m-i>0\), and \(\epsilon=1\) in type \(D\),
zero otherwise, with \(S_1=\one\). We have
\[
 i(b+\epsilon)\le T(b),\qquad
 n(F)+n(S_b)=n(\Gr(i,m+\epsilon))+n(E)
\]
by the dimension bound and \eqref{rays:pair}. Hence
\(2i-1\le b\) and \(2b\le\max(m+\epsilon,r)\le m+1\).
Only \(b=3,i=2,\epsilon=0,r=6\) remains, when
\(L_Yu=60\) with \(L_Y=16,18\) is impossible.

\subsection{Exceptional bases}

Use the full connected automorphism group to label each space, so
\(G_2(1)=Q^5\). With at least one exceptional base, the arithmetic
in \S\ref{rays:checks} gives precisely the quadruples of individual
spaces from two distinct marks of one exceptional diagram. We use
\eqref{rays:small} in both directions.

Write \(Y=G/P_i,\ Z=G/P_j\) and \(d_b^i\) for the dimension at \(i\)
after deleting \(b\), so \(f=d_j^i\).
Orient pairs as \(i|j\). First take any pair in type \(E\), the pair \(2|1\) in \(G_2\)
or \(1|2,1|3,2|3\) in \(F_4\).
Follow neighbours for \(F_z\to Y\), whose source diagram is
the component through \(i\) after deleting \(j\).
There is an unused parameter \(b\) by distance
\(\operatorname{dist}(i,j)\). Indeed at each distance the source
has at most as many vertices as the target, strictly fewer at that
distance. Until an unused parameter occurs, the assignment at each
level must therefore be bijective and continues at every vertex.

The unused parameter gives
\[
 \operatorname{dist}(i,b)\le\operatorname{dist}(i,j),\qquad
 \dim G/P_b\ge\dim Z,\qquad d_b^i\ge f .
\]
These tests leave only \(j\) up to symmetry fixing \(i\).
Indeed comparing dimensions by subtracting the positive root counts
of the unmarked components gives, among ordered pairs in
\(E_6,E_7,E_8\), respectively \(8,0,0\) additional choices,
precisely the reflections in \(E_6\) for
\(i\in\{2,4\},\ j\notin\{2,4\}\).
Thus the image equals the prescribed subdiagram variety by dimension
and degree. The incidence argument finishes.

For \(2|4,3|4\) in \(F_4\), apply Lemma~\ref{rays:lift}
over \(Y\) with projective fibres and \((r,u,y)=(3,1,5),(2,1,7)\).
For \(4|1\) use the same lemma with fibre \(Q^5\) and
\((r,u,y)=(5,5,11)\).

\subsection{Finite calculations for the induction}\label{rays:checks}

We give the rules and counts for the finite arithmetic. A verification
using integer and rational operations is provided in \path{checks/rays.py}.
Use Bourbaki numbering, with node two attached to four in type \(E\).
For a marked diagram subtract the Weyl degrees of the unmarked components
and \([1]\) from the full list to get \(n(V)\). The classical degrees are
\(2,\ldots,l+1\) for \(A_l\), \(2,4,\ldots,2l\) for \(B_l,C_l\), and
\(2,4,\ldots,2l-2\) with \(l\) adjoined for \(D_l\).
The index is the sum of the positive roots involving the mark paired
with its simple coroot. The following entries are in node order, keeping
only nodes \(1,\ldots,4\) in \(E_6\) by symmetry.
\[
\begin{array}{@{}c|l|l|l@{}}
 &\text{degrees}&i_V&L_V\\\hline
 G_2&2,6&5,3&6,10\\
 F_4&2,6,8,12&8,5,7,11&22,42,30,16\\
 E_6&2,5,6,8,9,12&12,11,9,7&16,22,30,42\\
 E_7&2,6,8,10,12,14,18&17,14,11,8,10,13,18&34,49,66,96,75,52,27\\
 E_8&2,8,12,14,18,20,24,30&23,17,13,9,11,14,19,29&92,136,182,270,220,168,114,58
\end{array}
\]
In particular \(\Delta_V=L_V-\sum j n_j\ge0\).

\proofheading{Numerical pairs}
List one-marked spaces of highest weight below \(h\) by the key
\((n(V),i_V)\), identifying isomorphic spaces and using \(S_3=Q^6\).
For two ordered bases of highest weight \(h\) and a lower space \(E\)
with \(e<\dim Z\), compute
\[
 v=z-r,\qquad u=r(L_Z-L_E)/L_Y,\qquad s=y-u .
\]
Require \(v>0,\ s\ge2,\ 0<u<r\) integral and the possibilities of
\eqref{rays:small}. Look up \(F\) at
\((n(Y)+n(E)-n(Z),s)\). Check \(s(L_Y-L_F)=vL_Z\) and
\eqref{rays:small} for \(v/s\) in all cases. Require at least one exceptional
base, counting \(G_2(1)\) as classical. The counts are
\[
\begin{array}{c|rrrr}
 h&6&12&18&30\\\hline
 \text{lookups}&3&390&332&740\\
 \text{entries found}&1&20&23&28\\
 \text{retained}&1&15&21&28
\end{array}
\]
Identify reversed pairs at the last step. Compare
with the four spaces obtained for each pair of marks by deleting each
mark and keeping the component of the other. This gives all distinct
pairs from \(G_2,F_4,E_6,E_7,E_8\), respectively \(1,6,9,21,28\) up
to diagram symmetry.

\begin{proof}[Conclusion of Proposition~\ref{rays:induction}]
For \(\rho(X)\ge3\) we obtained a product or a transitive
action. In Picard number two the two families either give
such an action or recover a homogeneous incidence variety.
\end{proof}
\section{Conclusion of the induction}\label{direct:conclusion}

\begin{theorem}\label{convex:main}
Every smooth complex projective variety that is convex and
rationally connected is a rational homogeneous space.
\end{theorem}
\begin{proof}
We use the equivalent chain formulation of rational connectedness
in the convex case, as explained before Lemma~\ref{rank:contractions}.
Argue by induction on dimension, starting with a point.
In Picard number one the family associated with any
indecomposable class in Lemma~\ref{rank:contractions} is
beautiful. Apply Theorem~\ref{family:main}. In higher Picard
number use Proposition~\ref{rays:induction}.
\end{proof}

\begin{corollary}[Campana--Peternell conjecture]\label{direct:main}
Let \(X\) be a smooth complex projective Fano manifold with nef
tangent bundle. Then \(X\) is a rational homogeneous space.
\end{corollary}
\begin{proof}
Every rational curve is free by nefness of \(T_X\).
By Koll\'ar, Miyaoka and Mori \cite[Theorem~0.1, p.~766]{gfrKMM},
\(X\) is rationally connected. Apply Theorem~\ref{convex:main}.
\end{proof}

\smallskip
\noindent\textit{Use of artificial intelligence.}
With the assistance of GPT Astra-6.3, we developed the present
proof by drawing on the argument in the previous version of this
paper and the data obtained from its case analysis. We believe
that we have found a more conceptual approach to the proof.
\printbibliography[heading=combined]
\end{document}